\documentclass[11pt,a4paper]{amsart}
\usepackage[margin=2.5cm]{geometry}
\usepackage{contactgmt-macros}
\usepackage{xcolor}
\usepackage[colorlinks=true,linkcolor=blue!45!black,citecolor=green!35!black,urlcolor=blue!45!black]{hyperref}
\usepackage[expansion=false]{microtype}
\theoremstyle{plain}

\theoremstyle{definition}

\providecommand{\cN}{\mathcal N}
\providecommand{\cT}{\mathcal T}

\providecommand{\cB}{\mathcal B}

\providecommand{\cA}{\mathcal A}
\providecommand{\cE}{\mathcal E}
\providecommand{\cO}{\mathcal O}
\providecommand{\cG}{\mathcal G}

\newcommand{\bb}{\mathsf b}
\newcommand{\Kreg}{\mathcal K}
\newcommand{\dd}{\mathsf d}
\newcommand{\Kb}{K_{\mathrm{box}}}

\newcommand{\LR}[1]{\hyperlink{cite.Regularity}{\textup{LR\,#1}}}
\hypersetup{pdftitle={Two-plane tangent flows and angle concentration for Legendrian and Lagrangian mean curvature flow},pdfauthor={Shu-Cheng Chang, Hongbing Qiu, Liuyang Zhang}}
\begin{document}
\title[Two-plane tangent flows and angle concentration]{Two-plane tangent flows and angle concentration for Legendrian and Lagrangian mean curvature flow}
\author[Chang]{Shu-Cheng Chang}
\author[Qiu]{Hongbing Qiu}
\author[Zhang]{Liuyang Zhang}
\date{23 November 2026}
\begin{abstract}
Consider a closed Legendrian mean curvature flow with bounded angle in a compact Sasakian manifold, and let the angle satisfy the angle evolution equation. Suppose that, at a point of the first singular time, one tangent flow consists of two multiplicity-one planes whose projections are transverse and whose real Legendrian angles are different. Then the tangent flow is unique. It corresponds to two smooth sheets that meet with bounded curvature and with transverse projected tangent planes. No global projection along the Reeb field is required. Without assuming anything about the tangent flow, we show that at each fixed negative rescaled time the angle on each local component concentrates in measure at one of finitely many values. A Legendrian lift gives the analogous two-sheet result for closed zero-Maslov rational Lagrangian flows in $\C^n$, for every $n\ge1$. For these flows, on a fixed window of negative rescaled times, the angle on each local component concentrates uniformly at one of finitely many values. At good times, any sequence of local components in a rescaled ball $B_{4R}$ that meet $B_R$ has a subsequence whose associated currents converge weakly in $B_{2R}$ to the restriction of a non-zero special Lagrangian cone current. No almost calibration is assumed.
\end{abstract}
\maketitle
\tableofcontents
\section{Introduction}\label{sec:intro}

In the early 2000s, Thomas and Yau put forth criteria on phase and volume for an initial Lagrangian and predicted that either condition would imply long-time existence and convergence to a special Lagrangian in the Hamiltonian deformation class of the initial submanifold \cite[Conjecture~7.3]{ty02}. More than a decade later, Joyce proposed continuing the flow by surgery at finite-time singularities \cite[\S3.2 and Conjecture~3.34]{Joy15}. Doing that, of course, presupposes a way of describing the singular behaviour locally.

When two planes appear in a blow-up at the first singular time, do two smooth sheets meet, or does the curvature become unbounded? As we know, in a Legendrian flow, each separate piece has an angle besides an associated tangent plane. At a fixed negative rescaled time, different Legendrian angles place the two planes at different heights. We take this separation into account to locally describe the behaviour near the final point. The argument takes place in the contact manifold and requires no global projection. It also gives information about Lagrangian flows for which a Legendrian lift is available.

\subsection{Two sheets of a Legendrian flow}
We take a closed Legendrian mean curvature flow on a compact Sasakian manifold
with bounded real angle, with the usual equations from Section~\ref{sec:inputs}.
We assume that for some sequence of rescalings at $(p,T)$, the tangent flow
consists of two multiplicity-one lifted planes whose projections intersect only
at the origin and whose real Legendrian angles are distinct. Then any weak
contact tangent flow at $(p,T)$ is this one. The flow is composed of two sheets
near $(p,T)$. Both sheets are smooth up to time $T$, and their projected tangent
planes at $p$ are transverse. Specifically the curvature is bounded there
(Theorem~\ref{thm:one-transverse}).

The real angles control the leading order of a geometric quantity. Above
the intersection of the projections, the sheets are joined by a short Reeb chord.
If $\bar\theta_1<\bar\theta_2$ are the terminal angles, its action is
$2(\bar\theta_2-\bar\theta_1)(T-t)+o(T-t)$
(Theorem~\ref{thm:C}). The transversality and the difference of angles play a
role in different parts of the proof. The projected planes are separated on an
annulus. Near the time axis, it is the heights which separate them. It is the
height-localized density from \cite{PaperI} which differentiates the sheets.
We use the local regularity theorem from our companion \cite[Theorem~2.15]{Regularity}
for each piece.

The angle is the real primitive in the flow equation. If we substitute
$\theta+c_0e^{(K+2)t}$ then we obtain a flow which is the composition of this
one with a time-dependent Reeb translation \cite[Remark~2.1]{PaperI}.
For ancient Lagrangian flows whose blow-down is two planes with different angles
meeting on a line, a translator theorem is true under hypotheses of
\cite[Theorem~1.1]{lss24}.

The other result does not assume anything about the form of the tangent flow.
Then for each fixed negative rescaled time, for a bounded region each local
connected component is uniformly close to some one of finitely many heights. Its
angle is close to the corresponding angle outside a set of vanishing
rescaled area. The label may depend on the component and the scale, but we can
fix it via a subsequence
(Theorem~\ref{thm:single-angle}).

\subsection{The Lagrangian application}
Neves determined, for bounded angle zero-Maslov flows in $\C^n$, the finite set
of angles for special Lagrangian cones in a tangent flow independent of the
rescaling sequence \cite[Theorem~A]{nev07}. For rational almost-calibrated
initial data, the component theorem gives a single Lagrangian angle for a
limiting component, after taking a subsequence, at almost every time, after
rescaling \cite[Theorem~B]{nev07}. In his subsequent survey, Neves offers a
formulation requiring almost calibration only for $n>2$
\cite[Theorem~4.2]{nev11}. For rational zero-Maslov initial data in $\C^2$
Neves' survey rules out a blow-up at a curvature singularity which, along even
one sequence, consists of two transverse multiplicity-one planes with different real
Lagrangian angles \cite[Corollary~4.3]{nev11}.

Consider now a closed, zero-Maslov, rational initial Lagrangian immersion in $\C^n$.
By rationality and period preservation, there is a Liouville primitive taking
values modulo period group \cite[\S6]{nev07}. Lift the flow to a
Legendrian flow in a compact quotient of Heisenberg group (Lemma~\ref{lem:lift}).
The Liouville primitive on time slices, in Heisenberg model, is half the Reeb
height. Neves \cite[\S6]{nev07} takes the combination that is half the
angle-corrected Reeb height. This angle-corrected height is used to localize the transverse Gaussian in the Reeb direction in \cite{PaperI} giving two-sheet result for closed flows in any dimension
(Corollary~\ref{cor:one-transverse-lag}). There is no almost
calibration for closed Lagrangian immersions in $\C^n$ (Remark~\ref{rem:single-angle-lag}).
A single tangent flow, with two transverse multiplicity-one planes having different
real Lagrangian angles, is enough. By fibre structure of
Theorem~\ref{thm:lagA}, Theorem~\ref{thm:lagB} is available in two cases: the
sheets lift to the same point of fibre or different points of fibre. The signed
primitive difference of the sheets at their intersection records which case occurs (Corollary~\ref{cor:primitive}). For $n=2$ this result covers the closed flow case in
Neves' corollary. Neves' setting also allows non-compact data.

The angle concentration fact is passed on a different way. For any negative
rescaled time $s_0$ and any sequence $\lambda_i\to\infty$ of rescalings, the rescaled primitive,
normalized with respect to a point of the fibre, is uniformly close to $2|s_0|\bar\theta$ on each local
component, where $\bar\theta$ is in a finite set of angles which depends only on the
lifted flow on the fibre over the blow-up centre, up to an error which goes to
zero uniformly for all components. This is measure concentration of the angle at
$\bar\theta$. In fact, the angle is uniformly close to $\bar\theta$ on each component
for the whole sequence without taking good times. It is uniformly close to
$\bar\theta$ on a given window of negative rescaled times on bounded spacetime
regions. The localized dissipation in Gaussian $L^2$ (space-time integral of
squared mean curvature with backward Gaussian kernel) tends to zero uniformly
at the centre of the kernel. For any $n\ge2$, the rescaled parameter area of a component in
$B_{4R}$ intersecting $B_R$ is $\ge c_nR^n$ in $\overline{B_{3R/2}}$ for the whole
sequence, for $c_n$ which depends only on $n$. At good times, for any sequence
of local components, there is a subsequence for which $\bar\theta$ is constant, and
the corresponding currents weakly converge in $B_{2R}$ to a current $\mathbf L$, the
restriction of a special Lagrangian cone current of angle $\bar\theta$ to $B_{2R}$. The
limit may be zero for an arbitrary sequence of components. If the chosen
components intersect $B_R$ for all sufficiently large $i$, then the limit is
non-zero in every dimension $n\ge1$ and for any $0<r\le2R$ we have $\|\mathbf
L\|(B_r)\ge\omega_nr^n$, where $\omega_n$ is the volume of the unit ball in
$\R^n$ (Theorem~\ref{thm:single-angle-lag}).

Lotay, Schulze and Sz\'ekelyhidi show that for a zero-Maslov rational flow in a
compact Calabi--Yau surface if a tangent flow to the singularity is a pair of
transverse multiplicity-one planes then it is unique, and they describe the shrinking
Lawlor neck \cite[Theorems~1.1 and~8.3 and \S9]{LSS22neck}. Li and Sz\'ekelyhidi obtain
a Lawlor neck along a Type~II blow-up sequence for exact immersed flows which
satisfy their hypotheses \cite[Theorem~3]{LiSz24}. Stolarski and Su find
non-compact examples in $\C^n$, $n\ge3$. Their examples with $G=SO(n)$ have a unique tangent flow of two
transverse planes of the same phase with specified rates of blow-up
\cite[Theorem~1.1, Remark~1 and \S2.2]{StSu26}. We remind the reader of the difference between their examples and the closed construction outlined in their Remark~9 (Remark~\ref{rem:one-transverse-lag}).

\subsection{How the results fit together}
The estimates for a single sheet and a local criterion for its smooth arrival at the terminal time are given in Section~\ref{sec:inputs}. Section~\ref{sec:twoplanes} first treats the case where all tangent flows are transverse, and then recovers that conclusion from a single sequence. It ends with the component result, which only needs the height bands. Section~\ref{sec:lagrangian} constructs the lift, compares the measures over a fibre, and gives the two applications.
\section{The single-sheet results used here}\label{sec:inputs}

Here we will use the Monotonicity and Tangent Flows theorem proved in the paper \cite{PaperI}. Everywhere in this text \textup{LR} followed by a number refers to the corresponding item in our companion paper on local regularity \cite{Regularity}. We will remind the corresponding local results and formulate terminal proofs.

\subsection{The local theorem}
We have a compact Sasakian manifold $(M,\eta,\xi,\Phi,g)$. We have a smooth normally 
parametrized Legendrian flow with a real angle $|\theta|\le C_\theta$ and for a constant $K$ 
\[
  H=\Phi\nabla\theta,\qquad \partial_tF=H-2\theta\xi,\qquad
  (\partial_t-\Delta)\theta=(K+2)\theta .
\]
These are general hypotheses on the flow. They hold in the $\eta$-Einstein case with exact mean curvature 
form. There exists $r_0,z_0>0$ depending only on $(M,\eta,g)$ such that by Fact~\LR{2.1} there is a normal 
chart $\Upsilon_q\colon U_q\to\{|w|<r_0,\ |z|<z_0\}$ for all $q\in M$ with $\Upsilon_q(q)=0$, horizontal 
coordinates $w$, Reeb coordinate $z$, then $f_q=|w|^2/16$, $z_q=z$. The chart 
cut-off is $\psi_q=(\zeta_*\circ\Upsilon_q)^2$ (extended by 0) with some fixed 
$\zeta_*\in C^\infty_c(\{|w|<r_0,\ |z|<z_0\})$ such that $0\le\zeta_*\le1$, $\zeta_*=1$ on 
$\{|w|<r_0/2,\ |z|<z_0/2\}$ (paragraph after Fact~\LR{2.1}). We have the contact dilation 
$\delta_\lambda(w,z)=(\lambda w,\lambda^2z)$ and in the model the transverse metric 
is $|dw|^2/4$ and the Reeb field is $2\partial_z$. 
We use $\ell_y$ to denote the left translation with $y$ in the Heisenberg group. 
$\cC_r(X)$ denotes the cylinder $\{Y:\|Y-X\|_X<r\}$. We use quasi-distance for 
$X=(q,t),Y=(q',t')$ in the chart at $q$ 
\[
 \|Y-X\|_X=\max\{|w_q(q')|,\ \bb^{-1}|z_q(q')|^{1/2},\ |t'-t|^{1/2}\},
 \qquad \bb^2=8C_\theta+4.
\]
and this is infinite if $q'$ is outside the chart. 
The spatial box with rescaled coordinates is $\cB_R=\{|w|<R,\ |z|<\bb^2R^2\}$. For quasi-triangle 
estimate we take $r_\triangle=r_M$ in the proof of Lemma~\LR{2.6}. We have for 
$r\le r_M$, $q\in U_p$ and $\delta_{1/r}\Upsilon_p(q)\in\cB_8$ 
the rescaled $p$-chart to $q$-chart transition on $\cB_8$ is different from a unitary 
rotation composed with a Heisenberg translation by at most $C^{\rm tr}r^2$ in $C^{k_0}$ (with $k_0=8$), 
Lemma~\LR{2.7}(b), see Definition~\LR{2.8}. 
In the notation of these results, $\delta_*=\min\{\delta_0(n),1/16\}$ is the prescribed chart 
tolerance and 
\[
 r_M=\min\{r_0/64,r_*,(z_0/(128\bb^2))^{1/2},1,
             (\delta_*/(729C_\sharp))^{1/2},(\delta_*/C^{\rm tr})^{1/2}\}.
\] We set $r_1=\min\{r_M,|K+2|^{-1/2}\}$ (ignoring the second term if $K=-2$).
Centred chart at scale $r$ :
$\Lambda_{X,r}(q',t')=(\delta_{1/r}\Upsilon_q(q'),(t'-t)/r^2)$.

In the chart of a centre $(q,t_*)$, put $\tau=t_*-t$. The transverse Gaussian with the potential $f_q$ is multiplied by
\[
 \exp\!\left(-a\left(\frac{z_q-a_K(\tau)\theta}{\tau}\right)^2\right),
 \qquad 0<a<1/32,\qquad
 a_K(\tau)=\frac{4(e^{(K+2)\tau}-1)}{K+2},
\]
where $a_{-2}(\tau)=4\tau$. The density results from integration of the obtained kernel against the parameter area, where the chart cut-off $\psi_q$ applies; in the case of a local flow, the integral is restricted to its domain at $t_*-\tau$ (\LR{2.9}).
It is the height-localized kernel of \cite{PaperI}, for which the height $z_q$ distinguishes sheets over the same transverse point, whereas the angle shifts the centre of the weight to $a_K(\tau)\theta$.

Introduce the space-time map $\hat F(x,t)=(F_t(x),t)$ and denote its trace by $\cM$. Assume that $X$ is a point on the trace in an open space-time set $\cU$ and consider
$d(X,\cU)=\inf_{Y\notin\cU}\|Y-X\|_X$. In $d^-(X,\cU)$ the infimum is taken only over those points with $t(Y)\le t(X)$. The truncated distances are defined via $d_1=\min\{d,r_1\}$ and $d_1^-=\min\{d^-,r_1\}$.
Here $\Kreg(\cM,X)$ stands for the reciprocal of the supremum of the admissible graph radii $r\le r_1$ at $X$, with value $+\infty$ if there are none (Definition~\LR{2.11}).
The density condition $(\mathrm H_\eps)$ demands that $\Theta_X^\chi(\sigma)\le 1+\eps$ for every $X\in\cM$ and $0<\sigma<d_1(X,\cU)^2$ (Definition~\LR{2.14}).
In view of Theorem~\LR{2.15}, one gets a bound on $d_1(X,\cU)\Kreg(\cM,X)$, with a single graph at a comparable scale and injectivity provided by Lemmas~\LR{3.4} and~\LR{5.2}.
A local flow may have a closed upper end. Under $(\mathrm H^-_\eps)$ the density bound extends up to $d_1^-(X,\cU)^2$ with the same strict upper bound on $\sigma$, and one obtains from Corollary~\LR{2.16} a bound on $|B|(X)$ by $C'/d_1^-(X,\cU)$.
For the graph filling and derivative estimates invoked below, we use Lemmas~\LR{3.4} and~\LR{3.5}.

\subsection{Passing to the terminal time}\label{subsec:terminal-input}
For a closed flow meeting conditions (S) and (F) of \cite[\S2.2]{PaperI}, a single strict inequality $\Theta^\chi(p,T)<1+\eps$ already entails an empty neighbourhood or one embedded sheet, covered once and smooth up to $T$ (Theorem~\LR{6.2}). Here $\eps=\eps(n,a,\tfrac12,C_\theta)$ is the threshold of Theorem~\LR{2.15} for $\alpha=1/2$. The proof proceeds by beginning from a scale on which the density is strictly below the threshold. The key is Lemma~\LR{6.1}, whereby this margin transfers to nearby centres through comparison in a fixed chart. For $0<t_*\le T$, (\LR{6.4}) gives the closed-flow estimate
\[
 \Theta^\chi_{q,t_*}(\sigma')\le\Theta^\chi_{q,t_*}(\sigma)+C_5\sigma
 \qquad (0<\sigma'\le\sigma\le\min\{\tau_0,t_*\}).
\]
Here $C_5$ is independent of the centre, while (\LR{6.2}) sets
$\tau_0=\min\{1,|K+2|^{-1},z_0/(32C_\theta+1)\}$ with the same convention when $K=-2$. The constant $D_0$ bounds the projected area by $D_0 R^n$ for $0<R\le r_0$ in (\LR{6.1}), and the dimensional comparison constant $C_6$ is that of Lemma~\LR{6.1}. The function $\tail(R,Z;\sigma)$ in (\LR{6.5}) bounds the part of the density outside $\{f_q<R^2,\ |z_q|<Z\}$. On truncations $T_i\uparrow T$ the local theorem then gives a uniform admissible graph radius $r_{\rm adm}$.

We shall need the terminal argument for a part of a closed flow. In the two applications the work is to establish the density bound on that part. The proposition adapts Steps~3--5 of the proof of the closed-flow theorem \cite[Theorem~6.2]{Regularity} to these restrictions. Write $V_d=\Upsilon_p^{-1}(\delta_d\cB_1)$ and $X=(p,T)$.

\begin{proposition}[terminal regularity of a local flow]\label{prop:local-terminal}
Let $F$ be a closed flow satisfying (S) and (F) as above, let $\mathcal D\subset\Sigma\times[0,T)$ be a parameter domain, and set $\cM_{\mathcal D}=\hat F(\mathcal D)$.
Consider a fixed $0<d\le r_1$ such that $d^2<T$ and write $\cU=\cC_d(X)$.
Assume that for some $t_k\uparrow T$ such that $t_k<T$, each restriction
\[
 F\big|_{\mathcal D\cap\hat F^{-1}(\cU)\cap\{t\le t_k\}}
\]
is a smooth local Legendrian flow in $\cU$ with upper endpoint $t_k$, endowed with its induced real angle, and that its space-time map is proper in $\cU$ (see Definition~\LR{2.3}).
Moreover, suppose that each restriction satisfies $(\mathrm H_\eps)$ in $\cU$ for the threshold $\eps$ specified above.
In this setting, $\hat F$ is injective on $\mathcal D\cap\hat F^{-1}(\cU)$.
There exists some $0<\varrho<d/100$ so that at least one of the following two situations occurs.
\begin{enumerate}[(a)]
\item $X\notin\overline{\cM_{\mathcal D}}$ and $\cM_{\mathcal D}\cap\overline{\cC_\varrho(X)}=\emptyset$.
\item $X\in\overline{\cM_{\mathcal D}}$. There is then some point $Y_0$ on the trace and an admissible radius $r_{\rm adm}$ at $Y_0$ for all sufficiently late truncations.
In one rotated chart $\tilde U\Lambda_{Y_0,r_{\rm adm}}$, the closed cylinder $\overline{\cC_\varrho(X)}$ is included in $\{|x|<1/4,\ |y|<2,\ |z|<\bb^2,\ |s|<1/16\}$.
We define $T'=(T-t(Y_0))/r_{\rm adm}^2$, as well as $Q=\{|x|<1/2,\ |s|<1/4,\ s\le T'\}$. In the closed cylinder, the trace is exactly the part of a single Legendrian graph $(x,u(x,s),\zeta(x,s))$ over $Q\cap\{s<T'\}$.
The Legendrian graph as well as its smooth real angle $\theta$ can be extended to $s=T'$ smoothly, the terminal sheet is embedded and passing through the point $p$, the slices converge smoothly to this final sheet within compact subsets of $V_\varrho$ and $|B|$ is bounded on $\mathcal D\cap\hat F^{-1}(\overline{\cC_\varrho(X)})$.
\end{enumerate}
We assume now that, in addition, $0\le\omega\le\psi_p\circ F$ on $\mathcal D$ and that $\omega=\psi_p\circ F$ on $\mathcal D\cap\hat F^{-1}(W)$ for some neighbourhood $W$ of $X$. Let $I(\sigma)$ be the integral of $\omega\rho^\chi_{p,T}$ over $\mathcal D(T-\sigma)$ against parameter area.
Then $I(\sigma)\to0$ as $\sigma\downarrow0$ in case (a), and $\liminf_{\sigma\downarrow0}I(\sigma)\ge1$ in case (b).
\end{proposition}

\begin{proof}
Lemma~\LR{5.2} guarantees injectivity on each truncation since $1+\eps<2$. Any two parameters at the same time $t<T$ with their images in $\cU$ are both included in all sufficiently late truncations. That the trace is relatively closed in $\cU\cap\{t<T\}$ also comes from properness: near any preterminal point, we may choose a single $t_k$ later than all times under consideration.

Choose $C\ge3$ from Theorem~\LR{2.15}. Given $Y$ within the trace in $\cC_{d/6}(X)$, by Lemma~\LR{2.6}, we have $\cC_{d/6}(Y)\subset\cU$, since $3(d/6+d/6)=d\le r_M$, and so $d_1(Y,\cU)\ge d/6$. The bound $d_1\Kreg\le C$ on each truncation, together with downward admissibility (Lemma~\LR{2.12}(a)), ensures existence of an admissible radius $r_{\rm adm}=d/(12C)$ at $Y$ whenever $t_k\ge t(Y)$. In particular, $\cC_{3r_{\rm adm}}(Y)\subset\cU$.

Define $\varrho=r_{\rm adm}/100$. If $X$ lies outside the closure, make $\varrho$ even smaller, so that the closed cylinder becomes disjoint from the trace. The integral $I(\sigma)$ is then bounded from above by the tail of the closed-flow density outside $V_\varrho$ for $\sigma<\varrho^2$. This tail converges to zero by (\LR{6.5}).

Otherwise, take a point $Y_0\in\cM_{\mathcal D}\cap\cC_\varrho(X)$. Similarly to Step~4 of the proof of Theorem~\LR{6.2}, changing the centre gives
\begin{equation}\label{eq:reverse-centre}
 \|X-Y\|_Y\le2\|Y-X\|_X\qquad (0<\|Y-X\|_X\le r_M).
\end{equation}
Indeed, at scale $\|Y-X\|_X$ the inverse of the centred model translation has spatial gauge at most one at the origin. Using the transition estimate of Lemma~\LR{2.7}(b), we see that this gauge changes by at most $2\sqrt{\delta_*}\le1/2$. Since the absolute time difference is symmetric, applying Lemma~\LR{2.6} again, we obtain $\|Z-Y_0\|_{Y_0}\le9\varrho<r_{\rm adm}/4$ on the closed target cylinder. This cylinder is therefore contained in the stated chart box for every unitary rotation, with a positive margin in the base. Moreover, $0<T'<10^{-4}$.

We take graph witnesses to the truncations at $Y_0$ and consider subsequences of the unitary rotations tending to $\tilde U$. By Lemma~\LR{3.4}, we fill in each graph with the trace and obtain the graph and angle equations (\LR{3.2}) (\LR{3.6}) for each graph until $s_k=(t_k-t(Y_0))/r_{\rm adm}^2$. We remark about smooth estimates which hold as $s_k\uparrow T'$: at this fixed scale, compactness of $U(n)$ gives us uniform estimates of all orders for the coefficients of the rotated ambient structures. From Lemma~\LR{3.5}(i), we have the initial interior estimate for the graph function. We differentiate the graph equation with respect to space, then use one-sided Schauder (Theorem~\LR{A.5}) on nested cylinders with radii dropping from $9/16$ down to $17/32$ with cutoff at $s_k$. The differentiation preserves the main operator unchanged at each stage and also the terms which can be estimated from the previous one. We can recover time derivatives from the equation. We now have uniformly smooth coefficients for the linear angle equation. We repeat the process from Lemma~\LR{3.5}(iv), but this time on decreasing radii from $17/32$ down to $1/2$ for each derivative of the real angle. Then we have estimates for the spatial and time derivatives of $\zeta$ from the height equations (\LR{2.8}), (\LR{3.5}). $\zeta(0,0)=0$ centred in each chart.

A diagonal subsequence converges smoothly on compact subsets of $Q\cap\{s<T'\}$.
The upper bounds for the next derivative yield consistent one-sided limits at $T'$
for all derivatives. So the graph, height and angle equations pass to the limit.
According to Def.~\LR{2.11}(i), any trace point in the closed target at $t<T$ is on any
late enough witness. And its base coordinates are in a compact subset of the
limiting base below $T'$, so the point lies on the limit graph. And every graph point there is
limit of points on witnesses at the same time (by the filling in Lemma~\LR{3.4}). Relative closedness in $\cU$
below $T$ places it in the trace (even side and bottom face points on the target).
This establishes the claim of identification.
Smooth convergence of slices is also established. And upper slice contains $X$ by closure.
Bound of curvature by fixed radius follows from Lemma~\LR{3.5}(iii).

Finally, we will localize the smooth graph to a smaller neighbourhood of
$X$, where both weights coincide.
The (space-time) trace of it (including the last slice) is then
relatively closed on it.
We can subtract the tangential velocity (via a local reparametrization)
and obtain a local smooth flow through $X$. It has upper end $T$ and lower
density at least $1$ (Lemma~\LR{5.2}). The previous slices are now in $\mathcal
D$ with inherited angle, covered once by injectivity. The density is
at most $I(\sigma)$ for sufficiently small $\sigma$. This gives (b).
\end{proof}

\emph{From a density gap to the hypothesis on truncations.}
We proceed as in Steps~1--2 of the proof of Theorem~\LR{6.2}. In our terminology, $I_{q,t}(\sigma)$ is the density with the cut-off of the piece, and $J_{q,t}(\sigma)$ its integral against $\psi_q$ over the full parameter piece. Near $X$, the estimates below hold by Lemmas~\ref{lem:sheet-mono} and~\ref{lem:sheet-compare} for an angle sheet, and by Lemma~\ref{lem:piece-mono} for a fixed-scale piece:
\begin{itemize}
\item $I_{q,t}(\sigma')\le I_{q,t}(\sigma)+C'_5\sigma$ for $0<\sigma'\le\sigma$;
\item the fixed-scale comparison of Lemma~\LR{6.1} applies to $I_{q,t}$ and a continuous fixed-chart integral $\tilde I_{q,t}$ coinciding with $I_{p,t}$ at $q=p$;
\item $0\le J_{q,t}(\sigma)-I_{q,t}(\sigma)\le e(\sigma)$, with
$\sup_{0<\sigma'\le\sigma}e(\sigma')\to0$.
\end{itemize}
For the rest of the proof, all scales and centres are taken inside the windows of these estimates.
With this reduction in place, assume that $\lim_{\sigma\downarrow0}I_{p,T}(\sigma)=1+\eps-2g$ with $g>0$.
First choose $\Lambda\ge1$ so that the comparison tail
$C(n)D_0(e^{-\Lambda^2/8}+\Lambda^ne^{-a(\bb^2\Lambda^2-8C_\theta)_+^2})$
is at most $g/8$. Then decrease the chart radius $r_{\rm c}\le r_M$ until
$\epsilon_1=2C^{\rm tr}r_{\rm c}^2\Lambda^2\le1$, $e^{\epsilon_1}\le1+g/8$ and
$C_6D_0\epsilon_1\le g/8$. At $\sigma_*=r_{\rm c}^2/\Lambda^2$ we may also
require $C'_5\sigma_*,\sup_{0<\sigma'\le\sigma_*}e(\sigma')\le g/8$ and
$I_{p,T}(\sigma_*)<1+\eps-7g/4$.
Now, by continuity, we choose $0<\rho_1\le\min\{r_{\rm c},\sqrt{\sigma_*}\}$ such that
$\tilde I_{q,t}(\sigma_*)<1+\eps-3g/2$ on $V_{\rho_1}\times(T-\rho_1^2,T]$.
The comparison bounds $I_{q,t}(\sigma_*)$ by
$(1+g/8)(1+\eps-3g/2)+g/8+g/8\le1+\eps-g$.
Then, with the help of the first and third estimates, $J_{q,t}(\sigma)\le1+\eps-3g/4$
throughout this neighbourhood for $0<\sigma\le\sigma_*$.
With $d=\min\{\rho_1,\sqrt{\sigma_*/2}\}$ the lower time face gives
$d_1(Y,\cC_d(X))^2\le t-(T-d^2)<2d^2\le\sigma_*$ at each preterminal
trace point $Y=(q,t)$ in the cylinder. The density of any truncation
restricted to $\cC_d(X)$ integrates over a subset of the full parameter
piece at $t-\sigma$. Hence it is at most $J_{q,t}(\sigma)$, as required.

In Propositions~\ref{prop:sheet-terminal} and~\ref{prop:piece-terminal}
we check the hypothesis on the truncations with different cut-offs and
time windows. In the proof of Corollary~\ref{cor:Cprime} we use Corollary~\LR{6.4}
and discuss again the way its proof collects planes according to their
height to get the multiplicity of each cone.

The closed Lagrangian flow is lifted as a closed flow in Section~\ref{sec:lagrangian}.
Thus we can apply Theorem~\LR{6.2} directly to low-density points of the
fibre. In the component result at the end of that section
we use the height bands.
\section{Two planes with different Legendrian angles}\label{sec:twoplanes}

Theorem~\ref{thm:C} describes two terminal sheets in the case that every tangent flow is made up of two planes with multiplicity one and real, different angles and transverse projections. Starting with one such tangent flow, by Steps~1--6 in the proof of Theorem~\ref{thm:one-transverse} we recover this hypothesis and identify the unique tangent flow. Step~7 then applies Theorem~\ref{thm:C}. For angle concentration at an arbitrary terminal point, Lemma~\ref{lem:bands-general} and Theorem~\ref{thm:single-angle} give a separate argument by means of height bands.  

In order to prove the first theorem, the important step is to verify a density bound at the scale of the distance to $(p,T)$ (denoted by $\dd$, see \eqref{eq:dd}). The explicit formula for the Gaussian integral of a lifted plane (Lemma~\ref{lem:gauss-plane}) shows that, at a centre on one of the planes and at the scale $\delta\dd^2$, the contribution of the other plane is small. This is due to transversality when the centre is far from the origin, and to the height difference induced by the angle gap when it is close to the origin (Lemma~\ref{lem:other-plane}). Together with the convergence of densities at moving centres \cite[Proposition~4.6]{PaperI}, the assumption needed in Theorem~\LR{2.15} holds at the scale of $\dd$ (Proposition~\ref{prop:scale-density}), and the curvature bound $|B|\le C/\dd$ is obtained (Proposition~\ref{prop:curv-bound}). The Legendrian angle then splits the flow near $(p,T)$ into two sheets (Lemmas~\ref{lem:grouping} and~\ref{lem:sheets}). A density estimate on each sheet verifies the assumptions of Proposition~\ref{prop:local-terminal}, see Proposition~\ref{prop:sheet-terminal}.

In what follows, \(F\colon\Sigma\times[0,T)\to M\) is a closed flow satisfying (S) and (F) of \cite[\S2.2]{PaperI}. We follow the notation of Section~\LR{6}: namely the trace \(\cM\), densities \(\Theta^\chi_{q,t}(\sigma)\) and \(\Theta^\chi(q,t)\), constants \(\tau_0,C_5\) of (\LR{6.2}) and (\LR{6.4}), tail \(\tail(R,Z;\sigma)\) of (\LR{6.5}) and the area bound (\LR{6.1}) with the constant \(D_0\).
Given \(p\in M\), we use the contact parabolic rescalings at \((p,T)\) as in \cite[\S2.6]{PaperI}.
For all \(\lambda > 0\) and \(s < 0\) such that \(\lambda^{-2}|s| \le \min\{ \tau_0 , T \}\), where \(\tau_0\) is the constant in \cite[\S2.6]{PaperI} (see the paragraph following (\LR{6.2})), define
\[
F^\lambda_s:=\delta_\lambda\circ\Upsilon_p\circ F_{T+\lambda^{-2}s}\qquad\text{on }
\Sigma^\lambda_s:=F_{T+\lambda^{-2}s}^{-1}(U_p),
\]
with the rescaled structure of Fact~\LR{2.1}(iii),
with the area measure \(\lambda^n\mu_{T+\lambda^{-2}s}\) on \(\Sigma^\lambda_s\), and with the Legendrian angle \(\theta(\cdot, T+\lambda^{-2}s)\). Let \(\mu^\lambda_s\) and \(\fm^\lambda_s\) denote the push-forwards of this measure under \(F^\lambda_s\) and \((F^\lambda_s,\theta)\). They are Radon measures on \(\Hn\) and on \(\Hn\times[-C_\theta,C_\theta]\), respectively.

For every instance in this section we choose
\[
S_0:=4
\]
(any $S_0>3$ suffices, cf. \cite[\S5.2]{PaperI}).
A \emph{weak contact tangent flow} at
$(p,T)$ is a limit $(\mu_s,\fm_s)_{s\in[-S_0,0)}$ of $(\mu^{\lambda_i}_s,\fm^{\lambda_i}_s)$
along a sequence $\lambda_i\to\infty$,
with weak convergence at each time $s\in[-S_0,0)$
(see \cite[Definition~4.1]{PaperI}).
If no other time interval is specified explicitly, the weak contact tangent
flows below are taken on the interval chosen above. Then for any sequence of rescalings $\lambda_i\to\infty$
there exists a subsequence with such a limit
(\cite[Proposition~4.2(c)]{PaperI}, applied with this $S_0$),
and every such limit takes the following form (cf.~\cite[Theorem~4.5(v)]{PaperI}),
\begin{equation}\label{eq:weak-form}
\mu_s=\sum_j\|\cC_j\|\times\delta_{4|s|\bar\theta_j},\qquad
\fm_s=\sum_j\big(\|\cC_j\|\times\delta_{4|s|\bar\theta_j}\big)\otimes\delta_{\bar\theta_j}
\qquad(s\in[-S_0,0)),
\end{equation}
having only finitely many
pairwise distinct Legendrian angles $\bar\theta_1<\dots<\bar\theta_N$
in $[-C_\theta,C_\theta]$, the same for all $s$ (see
\cite[Theorem~4.5(iv),(v)]{PaperI}), and
non-zero stationary integral Lagrangian cones $\cC_j$. For the cone $\cC_j$ we
let $m_j\ge1$ be its vertex density.
Then \cite[Corollary~4.7(a)]{PaperI} implies that the limit
\[
\cL_{p,T}(\varpi):=\lim_{t\to T}\int\psi_p\,\varpi(\theta)\,\rho^\chi_{p,T}\,d\mu_t
\]
exists for every $\varpi\in C^2(\R)$. In
addition, by \cite[Corollary~4.7(b)]{PaperI}
each weak contact tangent flow
at $(p,T)$ written as in \eqref{eq:weak-form} satisfies
$\cL_{p,T}(\varpi)=\sum_jm_j\,\varpi(\bar\theta_j)=\int\varpi\,d\nu_{p,T}$,
where
$\nu_{p,T}:=\sum_jm_j\delta_{\bar\theta_j}$. So the angle measure $\nu_{p,T}$ is the same for all weak contact tangent flows at $(p,T)$ and does not depend on the sequence of scales.

\subsection{Hypotheses and the set of plane pairs}\label{subsec:twoplane-hyp}

In the notation of \cite[\S5.2]{PaperI}, a \emph{two-plane configuration} is a weak contact tangent flow of the form
\[
\cP(P_1,P_2)\colon\qquad
\mu_s=(\cH^n\llcorner P_1)\times\delta_{4|s|\bar\theta_1}+(\cH^n\llcorner P_2)\times\delta_{4|s|\bar\theta_2}
\qquad(s\in[-S_0,0)),
\]
where $P_1$, $P_2\subset\C^n$ are multiplicity-one Lagrangian planes (with $\cH^n$ taken for $g_0$) with Legendrian angles $\bar\theta_1\ne\bar\theta_2$. By~\eqref{eq:weak-form}, its joint measure is $\fm_s=\sum_j(\cH^n\llcorner P_j\times\delta_{4|s|\bar\theta_j})\otimes\delta_{\bar\theta_j}$. We consider the following two hypotheses on the weak contact tangent flows at $(p,T)$:
\begin{enumerate}
\item[(P)] at least one weak contact tangent flow at $(p,T)$ is a two-plane configuration $\cP(P_1,P_2)$;
\item[(T)] every weak contact tangent flow at $(p,T)$ is a two-plane configuration $\cP(P_1',P_2')$ with $P_1'\cap P_2'=\{0\}$.
\end{enumerate}
If (P) holds, then the two angles are determined by $\nu_{p,T}=\delta_{\bar\theta_1}+\delta_{\bar\theta_2}$. We order them as $\bar\theta_1<\bar\theta_2$ and let
\begin{equation}\label{eq:Delta}
\Delta:=\bar\theta_2-\bar\theta_1>0 .
\end{equation}
One concludes by \cite[Proposition~5.7(a)]{PaperI} from (P) that every weak contact tangent flow at $(p,T)$ is a two-plane configuration with the angles $\bar\theta_1,\bar\theta_2$. So (T) only adds the transversality of the two planes. Let $\mathfrak P$ be the set of all pairs $(P_1',P_2')$ of Lagrangian planes such that $\cP(P_1',P_2')$, where $P_j'$ carries the angle $\bar\theta_j$, is a weak contact tangent flow at $(p,T)$ on $[-S_0,0)$ along some sequence of scales. Notice that the two height levels $4|s|\bar\theta_1$, $4|s|\bar\theta_2$ are distinct. Thus the measure $\mu_s$ at any one time $s$ determines the two planes of a configuration.

\begin{lemma}[the set of plane pairs]\label{lem:planes-closed}
Assume (S), (F), and (P). Then $\mathfrak P$ is a non-empty closed subset of $\mathrm{Lag}(n)\times\mathrm{Lag}(n)$, where $\mathrm{Lag}(n)$ is the compact Grassmannian of all Lagrangian subspaces of $\C^n$. Moreover, if (T) also holds, then
\[
c_T:=\inf\big\{\dist(w,P'_k):\ (P_1',P_2')\in\mathfrak P,\ \{j,k\}=\{1,2\},\ w\in P'_j,\ |w|=1\big\}>0 ,
\]
and $|w_1-w_2|\ge c_T\max\{|w_1|,|w_2|\}$ for all $(P'_1,P'_2)\in\mathfrak P$, $w_1\in P_1'$ and $w_2\in P_2'$.
\end{lemma}
\begin{proof}
In view of (P), $\mathfrak P\ne\emptyset$. We take a sequence of pairs $(P^k_1,P^k_2)\in\mathfrak P$ converging to $(P_1,P_2)$, and, for each $k$, a sequence of scales $(\lambda^k_i)_i$ along which $\cP(P^k_1,P^k_2)$ is the weak contact tangent flow. Fix a countable family $\{\phi_m\}_{m\in\N}$ in $C_c(\Hn)$ satisfying the support control below. For the compact sets
$K_l:=\{|w|\le l,\ |z|\le l^2\}$, $l\in\N$, let $\Phi_l$ be a countable subset of
$\{\phi\in C(\Hn):\ \spt\phi\subset K_{l+1}\}$
which is dense in this space in the uniform norm. A set of that type exists since the space is separable, being isometric to a subspace of $C(K_{l+1})$.
We let $\{\phi_m\}$ enumerate the elements of $\bigcup_l\Phi_l$. Any two Radon measures $\mu,\mu'$ on $\Hn$ coinciding on every $\phi_m$ are equal: a given $\phi\in C_c(\Hn)$
has support in some $K_l$ and is a uniform limit of functions $\phi_i\in\Phi_l$ supported in $K_{l+1}$, and $|\int\phi\,d\mu-\int\phi_i\,d\mu|\le\|\phi-\phi_i\|_\infty\,\mu(K_{l+1})\to0$, since the compact set $K_{l+1}$ has finite measure; the same applies to $\mu'$.

For each $k$ we select $i_k$ with $\lambda^k_{i_k}\ge k$ and
\[
\Big|\int\phi_m\,d\mu^{\lambda^k_{i_k}}_{-1}-\int\phi_m\,d\mu^{(k)}_{-1}\Big|\le\frac1k
\qquad(m\le k),
\]
where $\mu^{(k)}_{-1}:=(\cH^n\llcorner P^k_1)\times\delta_{4\bar\theta_1}+(\cH^n\llcorner P^k_2)\times\delta_{4\bar\theta_2}$
is the measure of $\cP(P^k_1,P^k_2)$ at $s=-1$. For the sequence $\lambda_k:=\lambda^k_{i_k}\to\infty$,
the assertion \cite[Proposition~4.2(c)]{PaperI}, with $S_0=4$,
gives a subsequence with
a weak contact tangent flow $(\mu_s,\fm_s)$ on $[-S_0,0)$. The last one is a two-plane configuration $\cP(P''_1,P''_2)$ by
\cite[Proposition~5.7(a)]{PaperI}. For every $m$,
\[
\int\phi_m\,d\mu_{-1}=\lim_k\int\phi_m\,d\mu^{\lambda_k}_{-1}=\lim_k\int\phi_m\,d\mu^{(k)}_{-1}
=\int\phi_m\,d\big((\cH^n\llcorner P_1)\times\delta_{4\bar\theta_1}+(\cH^n\llcorner P_2)\times\delta_{4\bar\theta_2}\big),
\]
where the last step holds because $\cH^n\llcorner P^k_j\to\cH^n\llcorner P_j$ weakly as $P^k_j\to P_j$:
for linear isometries $A_k\colon\R^n\to P^k_j$ converging to $A\colon\R^n\to P_j$, the
integrals $2^{-n}\int\phi(A_kx)\,dx$ converge by dominated convergence. Hence
$\mu_{-1}$ equals the measure on the right, and restricting both measures to the height level
$\{z=4\bar\theta_j\}$ gives $\cH^n\llcorner P''_j=\cH^n\llcorner P_j$, i.e.\ $P''_j=P_j$.
Thus $(P_1,P_2)\in\mathfrak P$.

Assumption (T) implies that each pair in $\mathfrak P$ is transverse. The mapping $(P_1',P_2',w)\mapsto\dist(w,P'_k)$ is positive and continuous on the compact set
$\{(P_1',P_2',w):\ (P'_1,P'_2)\in\mathfrak P,\ w\in P'_j,\ |w|=1\}$
and, hence, $c_T>0$. For $w_1\in P'_1$ and $w_2\in P'_2$, homogeneity gives
$|w_1-w_2|\ge\dist(w_1,P'_2)\ge c_T|w_1|$, and, by the symmetric argument,
$|w_1-w_2|\ge c_T|w_2|$.
\end{proof}

\subsection{Height bands and limits of flow points}\label{subsec:bands}

Set $\bb_{\rm I}^2:=8C_\theta+2$, and set as in \cite[\S5.2]{PaperI} for $q\in U_p$, $t<T$ \begin{equation}\label{eq:dd}
\dd(q,t):=\max\big\{|w_p(q)|,\ (T-t)^{1/2},\ \bb_{\rm I}^{-1}|z_p(q)|^{1/2}\big\},\qquad
(w_p,z_p)=\Upsilon_p .
\end{equation}
Note that $\bb$ in (\LR{2.2}) is different from $\bb_{\rm I}$ in \cite{PaperI}, and
$\bb_{\rm I}\le\bb\le\sqrt2\,\bb_{\rm I}$. We say that $X=(F_t(x),t)\in\cM$ is a \emph{flow point} if $t<T$. Set $\dd(X):=\dd(F_t(x),t)$. For a flow point $X=(q,t)$
in the cylinder $\cC_r(p,T)$, we have $\dd(X)\le\sqrt2\,r$ as $|w_p(q)|<r$, $T-t<r^2$ and
$\bb_{\rm I}^{-1}|z_p(q)|^{1/2}<\bb_{\rm I}^{-1}\bb\,r\le\sqrt2\,r$.

The clearing-out lemma \cite[Lemma~3.8]{PaperI} bounds from below the mass of the flow in a box $\cQ_\sigma(q)=\Upsilon_q^{-1}\{f_q<R_*^2\sigma,\ |z_q|<Z_*\sigma\}$ in the chart of a flow point $q$.
The rescalings at $(p,T)$ are made in the chart of $p$ and only see the flow in $U_p$. The following lemma moves such boxes to the chart of $p$.

\begin{lemma}[boxes at moving centres]\label{lem:box-transfer}
Let $\lambda_k\to \infty$, and let $q_k\in U_p$
be such that $\hat y_k:=\delta_{\lambda_k}\Upsilon_p(q_k)\to\hat y
	\in\Hn$. In addition, assume
that $\sigma_k>0$ and $\lambda_k^2\sigma_k\to c\in(0,\infty)$.
Finally let $R_*$ and $Z_*$ be the constants of \cite[Lemma~3.8]{PaperI}, and define
\[
\overline\cQ:=\ell_{\hat y}\{f\le R_*^2c,\ |z|\le Z_*c\}\subset\Hn ,
\]
with $\overline\cQ{}^\eta$ being the closed
$\eta$-neighbourhood (with respect to the Euclidean distance on $\C^n\times\R$)
of the set $\overline\cQ$.
\begin{enumerate}[(a)]
\item For all large $k$ we have $\cQ_{\sigma_k}(q_k)\subset
U_p$, and moreover,
for any $\eta>0$, the sets $\delta_{\lambda_k}
	\Upsilon_p(\cQ_{\sigma_k}(q_k))$ lie in $\overline\cQ{}^\eta$
for all large $k$.
\item Fix $s<0$ and assume that $\mu^{\lambda_k}_s\to\mu_s$ weakly.
Then, with $t'_k:=T+\lambda_k^{-2}s$,
\[
\mu_s(\overline\cQ)\ \ge\ \limsup_{k\to\infty}\,\lambda_k^n\,\mu_{t'_k}\big(F_{t'_k}^{-1}(\cQ_{\sigma_k}(q_k))\big).
\]
\end{enumerate}
\end{lemma}
\begin{proof}
(a) Let $\mathsf B_R:=\{|w|<R,\ |z|<R^2\}$ be the boxes from Fact~\LR{2.1}(iii) and
$\mathsf Q(a):=\{f<R_*^2a,\ |z|<Z_*a\}=\{|w|<4R_*\sqrt a,\ |z|<Z_*a\}$ be the centred boxes of
$\Hn$. Hence $\delta_{\lambda_k}\Upsilon_{q_k}(\cQ_{\sigma_k}(q_k))=\mathsf Q(a_k)$,
where $a_k:=\lambda_k^2\sigma_k\to c$. Choose the number $R_0\ge1$ so that the inequality
$|\hat y_{k,w}|+|\hat y_{k,z}|^{1/2}\le R_0$ is valid for all $k$, where
$\hat y_k=(\hat y_{k,w},\hat y_{k,z})$. Also, let
$R_1:=R_0+1+4R_*\sqrt{2c}+(2Z_*c)^{1/2}$ and $R_2:=3R_1$. Throughout the reasoning to follow we assume $k$ to be so large that
$a_k\le2c$ and that $\lambda_k$ exceeds the thresholds $\lambda_*(R_0)$, $\lambda_*(R_1)$ and
$\lambda_*(R_2)$ of Fact~\LR{2.1}(iii) (\cite[Lemma~2.7(c)]{PaperI}). These thresholds do not
depend on the two points in question. Here and in the sequel we denote by $C_0(R)$
the constant of that statement for the $C^0$ norm.

\emph{Step 1: the point $p$ in the chart of $q_k$.} From Fact~\LR{2.1}(iii) with
$R_0$ we deduce that the transition $T_k:=\delta_{\lambda_k}\Upsilon_{q_k}\Upsilon_p^{-1}\delta_{\lambda_k}^{-1}$
is defined on $\mathsf B_{R_0}$, hence at the origin in particular, which implies $p\in U_{q_k}$. Further,
$h_k:=T_k(0)=\delta_{\lambda_k}\Upsilon_{q_k}(p)$ satisfies
$|h_k-\tilde U_k\ell_{\hat y_k}^{-1}(0)|\le C_0(R_0)\lambda_k^{-2}$ for a certain element $U_k\in U(n)$.
Since $\ell_{\hat y_k}^{-1}(0)=(-\hat y_{k,w},-\hat y_{k,z})$ and $\tilde U_k$ preserves $|w|$
and $z$, we have $|h_{k,w}|+|h_{k,z}|^{1/2}\le R_0+1$ for large enough $k$.

\emph{Step 2: the box is included in the domain $U_p$, and its image is bounded.}
We use the same argument with the two points interchanged, that is, we apply once again
Fact~\LR{2.1}(iii) to the chart of the point $q_k$,
the point $p\in U_{q_k}$ with the rescaled coordinates $h_k$, and $R_1\ge R_0+1$. Then the transition
$S_k:=\delta_{\lambda_k}\Upsilon_p\Upsilon_{q_k}^{-1}\delta_{\lambda_k}^{-1}$ is defined on
$\mathsf B_{R_1}$, and $|S_k-\tilde U'_k\ell_{h_k}^{-1}|\le C_0(R_1)\lambda_k^{-2}\le1$ there for
some $U'_k\in U(n)$. As $\mathsf Q(a_k)\subset\mathsf Q(2c)\subset\mathsf B_{R_1}$, the set
$\cQ_{\sigma_k}(q_k)=\Upsilon_{q_k}^{-1}\delta_{\lambda_k}^{-1}(\mathsf Q(a_k))$ is included in the
domain $U_p$ of $\Upsilon_p$, and
$\delta_{\lambda_k}\Upsilon_p(\cQ_{\sigma_k}(q_k))=S_k(\mathsf Q(a_k))$. By the group law, for
$x=(x_w,x_z)\in\mathsf B_{R_1}$ the point $\ell_{h_k}^{-1}(x)$ has
$|w|\le|h_{k,w}|+|x_w|<2R_1$ and $|z|\le|h_{k,z}|+|x_z|+\frac12|h_{k,w}||x_w|<\frac52R_1^2$.
Therefore, $S_k(\mathsf Q(a_k))\subset\{|w|<2R_1+1,\ |z|<\frac52R_1^2+1\}\subset\mathsf B_{R_2}$.

\emph{Step 3: the image is near the model box.} By Fact~\LR{2.1}(iii) for
$p$, $q_k$ and $R_2\ge R_0$, the transition $T_k$ is well-defined on $\mathsf B_{R_2}$,
with $|T_k-\tilde U_k\ell_{\hat y_k}^{-1}|\le\epsilon_k:=C_0(R_2)\lambda_k^{-2}$ therein, for some
$U_k\in U(n)$. Choose $x=S_k(b)$, where $b\in\mathsf Q(a_k)$. Thus, $x\in\mathsf B_{R_2}$, and
$T_k(x)=b$, because $T_k\circ S_k$ equals the identity on its domain. Hence,
$x':=\ell_{\hat y_k}^{-1}(x)$ satisfies $|\tilde U_kx'-b|\le\epsilon_k$; hence
$|x'_w|<4R_*\sqrt{a_k}+\epsilon_k$ and $|x'_z|<Z_*a_k+\epsilon_k$. By radial scaling of
$x'_w$ and truncation of $x'_z$ we get a point $x''$ in the closed centred box
$\{f\le R_*^2c,\ |z|\le Z_*c\}$, where
$|x'-x''|\le\delta_k:=4R_*|\sqrt{a_k}-\sqrt c|+Z_*|a_k-c|+2\epsilon_k$. Now
$x=\ell_{\hat y_k}(x')$ and $\ell_{\hat y}(x'')\in\overline\cQ$, the points $x',x''$ remain in a
bounded set, $\hat y_k\to\hat y$ and $\delta_k\to0$. The uniform continuity of the map
$(y,x)\mapsto\ell_y(x)$ on compact sets yields
$\sup\{\dist(x,\overline\cQ):\ x\in S_k(\mathsf Q(a_k))\}\to0$.
This shows the second assertion of (a).

(b) Let $\eta>0$. By (a), for $k$ large, we have
$F_{t'_k}^{-1}(\cQ_{\sigma_k}(q_k))\subset F_{t'_k}^{-1}(U_p)=\Sigma^{\lambda_k}_s$, and
$F^{\lambda_k}_s$ maps this subset into $\overline\cQ{}^\eta$, implying
$\mu^{\lambda_k}_s(\overline\cQ{}^\eta)\ge\lambda_k^n\mu_{t'_k}\big(F_{t'_k}^{-1}(\cQ_{\sigma_k}(q_k))\big)$.
As $\overline\cQ{}^\eta$ is compact, weak convergence leads to the inequality
$\mu_s(\overline\cQ{}^\eta)\ge\limsup_k\mu^{\lambda_k}_s(\overline\cQ{}^\eta)$. Finally, we conclude
$\mu_s(\overline\cQ{}^\eta)\downarrow\mu_s(\overline\cQ)$ as $\eta\downarrow0$, since $\mu_s$ is
a Radon measure and $\overline\cQ=\bigcap_{\eta>0}\overline\cQ{}^\eta$ is compact.
\end{proof}

\begin{lemma}[height bands; limits of flow points]\label{lem:bands}
Assume (S), (F), and (P).
\begin{enumerate}[(a)]
\item For each $\eps\in(0,1]$, there is $r_{\rm b}(\eps)>0$ so that any flow point $X=(q,t)$ with $\dd(X)\le r_{\rm b}(\eps)$ must
also satisfy
\[
\min_{j=1,2}\big|z_p(q)-4(T-t)\bar\theta_j\big|\le\eps\,\dd(X)^2,\qquad\text{hence}\qquad
|z_p(q)|\le(4C_\theta+1)\,\dd(X)^2<\bb_{\rm I}^2\,\dd(X)^2 ,
\]
so that $\dd(X)=\max\{|w_p(q)|,(T-t)^{1/2}\}$ for such points.
\item Let $X_k=(q_k,t_k)$ be flow points with $r_k:=\dd(X_k)\to0$, define
$(\hat w_k,\hat z_k):=\delta_{1/r_k}\Upsilon_p(q_k)$ and $\hat s_k:=-(T-t_k)/r_k^2\in[-1,0)$,
and note that
$\max\{|\hat w_k|,|\hat s_k|^{1/2},\bb_{\rm I}^{-1}|\hat z_k|^{1/2}\}=1$.
Suppose that $(\hat w_k,\hat z_k,\hat s_k)\to(\hat w,\hat z,\hat s)$ and that the rescalings at $(p,T)$ by $\lambda_k:=1/r_k$ converge, for each
$s\in[-S_0,0)$, to a weak contact tangent flow $\cP(P_1',P_2')$. Then
$\hat w\in P'_j$ and $\hat z=4|\hat s|\bar\theta_j$ for some $j\in\{1,2\}$. In particular,
$\max\{|\hat w|,|\hat s|^{1/2}\}=1$.
\end{enumerate}
\end{lemma}
\begin{proof}
(a) is \cite[Proposition~5.7(b)]{PaperI}, including the bound on $|z_p|$ derived there from $T-t\le\dd^2$, $|\bar\theta_j|\le C_\theta$ and $\eps\le1$. It is also the case $N=2$ of Lemma~\ref{lem:bands-general}(b) below, whose proof uses neither this lemma nor any result derived from it.

(b) Let us take $c_B\in(0,\frac18)$. Because the point $q_k=F_{t_k}(x_k)$ belongs to the flow, we can use the
contrapositive of the clearing-out lemma \cite[Lemma~3.8]{PaperI} for $(q_k,t_k)$ and
$\sigma_k:=r_k^2(c_B+\hat s_k-\hat s)>0$, which is less than or equal to $2c_Br_k^2\le\min\{\tau_0,t_k,1/(4C_5)\}$
for large $k$. Then
\[
\mu_{t_k-\sigma_k}\big(F_{t_k-\sigma_k}^{-1}(\cQ_{\sigma_k}(q_k))\big)>c_{\rm cl}\,\sigma_k^{n/2},\qquad
\cQ_\sigma(q)=\Upsilon_q^{-1}\{f_q<R_*^2\sigma,\ |z_q|<Z_*\sigma\},
\]
with the constants $c_{\rm cl},R_*,Z_*$ of that lemma. The evaluation time is
$t_k-\sigma_k=T+r_k^2(\hat s-c_B)$, which corresponds to the \emph{fixed} rescaled time $\hat s-c_B\in[-S_0,0)$.
We use Lemma~\ref{lem:box-transfer} for the scales $\lambda_k$, the centres $q_k$ (whose rescaled coordinates $(\hat w_k,\hat z_k)$ converge to $\hat q:=(\hat w,\hat z)$),
the numbers $\sigma_k$ (with $\lambda_k^2\sigma_k=\sigma_k/r_k^2\to c_B$) and the time $s=\hat s-c_B$.
This lemma ensures that the closed model box
\[
\overline{\cQ}:=\ell_{\hat q}\{f\le R_*^2c_B,\ |z|\le Z_*c_B\}
\]
satisfies
\[
\mu_{\hat s-c_B}(\overline{\cQ})\ \ge\ \limsup_{k\to\infty}\lambda_k^n\,\mu_{t_k-\sigma_k}\big(F_{t_k-\sigma_k}^{-1}(\cQ_{\sigma_k}(q_k))\big)
\ \ge\ \lim_{k\to\infty}c_{\rm cl}\,(\lambda_k^2\sigma_k)^{n/2}=c_{\rm cl}c_B^{n/2}>0 .
\]
According to
\eqref{eq:weak-form} for $\cP(P_1',P_2')$, the measure $\mu_{\hat s-c_B}$ is supported on
$\bigcup_jP_j'\times\{4(|\hat s|+c_B)\bar\theta_j\}$. Hence there is a point $(w,z)$ in $\overline{\cQ}$
such that $w\in P'_j$ and $z=4(|\hat s|+c_B)\bar\theta_j$ for some $j=j(c_B)$. Because of the group
law, the point $\ell_{\hat q}(w',z')$ with $|w'|\le4R_*\sqrt{c_B}$, $|z'|\le Z_*c_B$
has horizontal component $\hat w+w'$. Its height is at most $\frac12|\hat w||w'|\le2R_*\sqrt{c_B}$ away from $\hat z+z'$, since $|\hat w|\le1$. Thus
\[
\dist(\hat w,P'_j)\le4R_*\sqrt{c_B},\qquad
\big|\hat z-4|\hat s|\bar\theta_j\big|\le Z_*c_B+2R_*\sqrt{c_B}+4c_BC_\theta .
\]
Taking a sequence of $c_B\to0$ for which $j(c_B)$ is constant yields $\hat w\in P'_j$ (it is closed)
and $\hat z=4|\hat s|\bar\theta_j$. Finally
$\bb_{\rm I}^{-1}|\hat z|^{1/2}\le\bb_{\rm I}^{-1}(4C_\theta)^{1/2}<1$. Thus we have
$\max\{|\hat w|,|\hat s|^{1/2}\}=1$ after normalization.
\end{proof}

\subsection{Density at the scale of the distance}\label{subsec:scale-density}

The initial step involves a calculation in the model. Consider a Lagrangian plane $P\subset\C^n$ and a point $w_0\in\C^n$, let $p_P$ be the orthogonal projection of $w_0$ onto $P$, and set
\begin{gather*}
d_P:=\dist(w_0,P)=|w_0-p_P|,\qquad \ell_P:=\tfrac12\omega_E(w_0,p_P),\\
q_P:=\big|\text{orthogonal projection of $J_Ew_0$ onto }P\big|,
\end{gather*}
where $\omega_E:=\sum_idx_i\wedge dy_i$ is the Euclidean symplectic form; thus $\omega_E=2\omega_0$ for the symplectic form $\omega_0:=d\overline\eta=d\overline\beta=\frac12\sum_idx_i\wedge dy_i$ of the model (Section~\LR{2.1}). Notation: $\langle\cdot,\cdot\rangle$ and $|\cdot|$ are the Euclidean inner product and length, and $J_E$ is the complex structure with $\omega_E(u,v)=\langle J_Eu,v\rangle$. In other words, $J_E\partial_{x_i}=\partial_{y_i}$ and $J_E\partial_{y_i}=-\partial_{x_i}$, so $J_E$ is multiplication by $i$ in $w=x+iy$. Hence $J_E=-J_0$, where $J_0$ is the complex structure of Section~\LR{2.1}, for which $\zeta_j=\frac12(x_j-iy_j)$ are holomorphic. The structure $J$ of Section~\ref{subsec:lag-setting} corresponds to $J_0$, not to $J_E$. The quantity $q_P$ and the condition $J_Ew_0\perp P$ remain invariant when $J_E$ is replaced by $J_0$. But the identity $\omega_E(u,v)=\langle J_Eu,v\rangle$ changes its sign, and so does the identity for $\omega_E(w_0,w)$ in the proof below; for this reason we keep $J_E$ there. We see that $q_P\le|w_0|$ and $|\ell_P|\le\frac12|w_0|^2$. Finally, if $w_0\in P$, then $d_P=q_P=\ell_P=0$, because in that case $p_P=w_0$, and $J_Ew_0\perp P$ since $P$ is Lagrangian.

\begin{lemma}[Gaussian integral of a lifted plane]\label{lem:gauss-plane}
Let $P\subset\C^n$ be a Lagrangian plane, and $Z,\bar\theta\in\R$ be fixed.
Given centre $(\hat y,\tilde t)$ with $\hat y=(w_0,h)\in\Hn$, consider for $s < \tilde t$ the time difference $\sigma := \tilde t - s$.
The integral of model kernel $\overline\rho^\chi_{\hat y,\tilde t}$ of \cite[Proposition~4.6]{PaperI} on lifted Lagrangian plane $P\times\{Z\}$, that has constant Legendrian angle $\bar\theta$, equals
\begin{equation}\label{eq:gauss-plane}
I=e^{-d_P^2/(16\sigma)}\Big(1+\frac{4aq_P^2}\sigma\Big)^{-1/2}
\exp\Big(-\frac{a\,(Z-h-4\sigma\bar\theta+\ell_P)^2}{\sigma^2+4a\sigma q_P^2}\Big)\ \le\ 1 ,
\end{equation}
As always, we only need absolute value $|\ell_P|$, not its sign, which depends upon the definition of the group multiplication law.
\end{lemma}
\begin{proof}
For $f_{\hat y}(w,z)=|w-w_0|^2/16$, and $z_{\hat y}(w,z)=z-h+\frac12\omega_E(w_0,w)$ as the
height of $\hat y^{-1}\cdot(w,z)=\ell_{(-w_0,-h)}(w,z)$ according to the formula for left
translations in Section~\LR{2.1} we find that the kernel on $P\times\{Z\}$ is
\[
(4\pi\sigma)^{-n/2}\exp\Big(-\frac{|w-w_0|^2}{16\sigma}\Big)
\exp\Big(-\frac{a\,\big(Z-h+\frac12\omega_E(w_0,w)-4\sigma\bar\theta\big)^2}{\sigma^2}\Big),\qquad w\in P .
\]
If $w=p_P+y$ for $y\in P$, then $|w-w_0|^2=|y|^2+d_P^2$ since $w_0-p_P\perp P$ and
$\omega_E(w_0,w)=2\ell_P+\langle J_Ew_0,y\rangle=2\ell_P+\langle m,y\rangle$ with $m$ as
the orthogonal projection of $J_Ew_0$ on $P$, i.e., $|m|=q_P$. Put $H:=Z-h-4\sigma\bar\theta+\ell_P$. The $g_0$-area of $P$ is $2^{-n}$ times the Euclidean area,
and in Euclidean coordinates on $P$ with $y=y_1e+y'$ for $e:=m/|m|$ (or any unit vector if
$m=0$) we get
\[
I=(4\pi\sigma)^{-n/2}2^{-n}e^{-d_P^2/(16\sigma)}\int_{\R^{n-1}}e^{-|y'|^2/(16\sigma)}dy'
\int_\R\exp\Big(-\frac{y_1^2}{16\sigma}-\frac{a(H+\frac12q_Py_1)^2}{\sigma^2}\Big)dy_1 .
\]
Here, the first integral is $(16\pi\sigma)^{(n-1)/2}$. For the second, we have exponent
$-Ay_1^2-By_1-aH^2/\sigma^2$, with $A=(\sigma+4aq_P^2)/(16\sigma^2)$ and $B=aHq_P/\sigma^2$, so the integral is $\sqrt{\pi/A}\,\exp\big(B^2/(4A)-aH^2/\sigma^2\big)$
with
\[
\frac{B^2}{4A}-\frac{aH^2}{\sigma^2}=-\frac{aH^2}{\sigma^2}\Big(1-\frac{4aq_P^2}{\sigma+4aq_P^2}\Big)
=-\frac{aH^2}{\sigma^2+4a\sigma q_P^2},\qquad
\sqrt{\pi/A}=(16\pi\sigma)^{1/2}\Big(1+\frac{4aq_P^2}\sigma\Big)^{-1/2}.
\]
Putting together factors and remembering that $(4\pi\sigma)^{-n/2}2^{-n}(16\pi\sigma)^{n/2}=1$ we get
\eqref{eq:gauss-plane}. Note that each of the three factors in this formula is at most $1$.
\end{proof}

\begin{lemma}[the other plane at the scale of the distance]\label{lem:other-plane}
Assume (S), (F), (P) and (T), and let $c_T$ be as in Lemma~\ref{lem:planes-closed}.
For every $\eps_A\in(0,\frac12]$ there is $\delta=\delta(\eps_A,c_T,\Delta,a)\in(0,\frac18]$ with the following property. Let $(P_1', P_2')\in \mathfrak P$ and $\{ j,k \}=\{ 1,2 \}$, and let $\hat y=(\hat w, \hat z)$ and $s_0\in [-1,0]$ satisfy
\[
\hat w\in P'_j,\qquad \hat z=4|s_0|\bar\theta_j,\qquad \max\{|\hat w|,|s_0|^{1/2}\}=1 .
\]
Then the integral of the model kernel $\overline\rho^\chi_{\hat y,s_0}$ over the time-$(s_0-2\delta)$ slice of $\cP(P_1',P_2')$ does not exceed $1+\eps_A/16$: the lifted plane $P_j'\times\{4(|s_0|+2\delta)\bar\theta_j\}$ contributes exactly $1$, and $P_k'\times\{4(|s_0|+2\delta)\bar\theta_k\}$ contributes at most $\eps_A/16$.
\end{lemma}
\begin{proof}
We set $\rho:=\min\{1,2\sqrt\Delta\}$ so $\rho^2\le4\Delta$. Then we can pick a
sufficiently small $\delta\in(0,\frac18]$ such that
\begin{equation}\label{eq:delta-choice}
e^{-c_T^2\rho^2/(32\delta)}\le\frac{\eps_A}{16},\qquad
\exp\Big(-\frac{4a\Delta^2}{4\delta^2+8a\delta\rho^2}\Big)\le\frac{\eps_A}{16}.
\end{equation}

With Lemma~\ref{lem:gauss-plane} we set $w_0=\hat w$, $h=\hat z$,
$\sigma=2\delta$,
$Z=4(|s_0|+2\delta)\bar\theta_m$ and $\bar\theta=\bar\theta_m$ for $m=j,k$. Then we get
$Z-h-4\sigma\bar\theta_m=4|s_0|(\bar\theta_m-\bar\theta_j)$. In case $m=j$ we get
$d_{P'_j}=q_{P'_j}=\ell_{P'_j}=0$ as $\hat w\in P'_j$. So the integral equals $1$.
In case $m=k$ we have two sub-cases. Either $|\hat w|\ge\rho$ then
$d_{P'_k}\ge c_T|\hat w|\ge c_T\rho$ using Lemma~\ref{lem:planes-closed}. Then the integral
is bounded by $e^{-c_T^2\rho^2/(32\delta)}\le\eps_A/16$. Or $|\hat w|<\rho\le1$ then
by normalization $|s_0|=1$ then $|Z-h-4\sigma\bar\theta_k|=4\Delta$. Further
$|\ell_{P'_k}|\le\frac12|\hat w|^2<\frac12\rho^2\le2\Delta$ and
$q_{P'_k}\le|\hat w|<\rho$. Then $|Z-h-4\sigma\bar\theta_k+\ell_{P'_k}|\ge2\Delta$. The
denominator $\sigma^2+4a\sigma q_{P'_k}^2$ is bounded by $4\delta^2+8a\delta\rho^2$. So
the integral is bounded by the second value in \eqref{eq:delta-choice}.
\end{proof}

\begin{proposition}[density at the scale of the distance]\label{prop:scale-density} Assume (S), (F), (P) and (T). Fix $\eps_A\in(0,\frac12]$ and $\delta=\delta(\eps_A,c_T,\Delta,a)$
from Lemma~\ref{lem:other-plane}. Then there exists $r_2>0$ with
\[
r_2\le\min\{r_1,\ \sqrt{\tau_0},\ \sqrt T/2\}
\]
such that every flow point $X=(q,t)$ with $\dd(X)\le r_2$ satisfies
\[
\Theta^\chi_{q,t}(\sigma)\le1+\eps_A\qquad\text{for all }0<\sigma\le\delta\,\dd(X)^2 .
\]
The density is defined for such $X$ and $\sigma$. We have $\sigma\le\delta r_2^2\le\tau_0/8$, and
$t\ge T-\dd(X)^2\ge T-r_2^2\ge\frac34T>\delta r_2^2$.
Hence we get $\sigma\le\min\{\tau_0,t\}$.
\end{proposition}
\begin{proof}
For a contradiction, suppose that no $r_2$ in the stated range has the property. This means that there are flow points $X_k=(q_k,t_k)$ with $r_k:=\dd(X_k)\to0$ and
scales $\sigma_k\in(0,\delta r_k^2]$ with $\Theta^\chi_{q_k,t_k}(\sigma_k)>1+\eps_A$. Denote by
$(\hat w_k,\hat z_k,\hat s_k)$ the rescaled coordinates of $X_k$ as in
Lemma~\ref{lem:bands}(b); they are bounded. Then there is a subsequence along which
$(\hat w_k,\hat z_k,\hat s_k)\to(\hat w,\hat z,s_0)$ and the rescalings at $(p,T)$ by
$\lambda_k:=1/r_k$ converge, for every $s\in[-S_0,0)$, to a weak contact tangent flow
(\cite[Proposition~4.2(c)]{PaperI} with $S_0=4$). By \cite[Proposition~5.7(a)]{PaperI}
and the definition of $\mathfrak P$, it follows that this limit is a two-plane configuration $\cP(P_1',P_2')$ with
$(P_1',P_2')\in\mathfrak P$. From Lemma~\ref{lem:bands}(b) it follows that $\hat w\in P'_j$ and
$\hat z=4|s_0|\bar\theta_j$ for some $j$, and $\max\{|\hat w|,|s_0|^{1/2}\}=1$.

Now set $s_*:=s_0-2\delta\in[-S_0,0)$ and $\sigma'_k:=r_k^2(\hat s_k-s_*)$. Since $\hat s_k\to s_0$,
for $k$ large $\sigma'_k\in[\delta r_k^2,3\delta r_k^2]$ and $\sigma'_k\le\min\{\tau_0,t_k\}$.
Apply \cite[Proposition~4.6]{PaperI} to the flow $F$ (all $F^i:=F$), the centres
$(q_k,t_k)$ and the rescalings at $(p,T)$ by $\lambda_k$, with $\varpi\equiv1$ and the
fixed time $s_*$. Thus, the rescaled centres become $\hat y_k=(\hat w_k,\hat z_k)\to\hat y:=(\hat w,\hat z)$,
the rescaled centre times are $\tilde t_k=\hat s_k\to s_0>s_*$, and
$\lambda_k^{-2}(\tilde t_k-s_*)=\sigma'_k$. The left-hand side of that proposition coincides with
$\Theta^\chi_{q_k,t_k}(\sigma'_k)$. On the other hand, its right-hand side is the integral of the model
kernel $\overline\rho^\chi_{\hat y,s_0}$ over the time-$s_*$ slice of $\cP(P_1',P_2')$, which
is at most $1+\eps_A/16$ by Lemma~\ref{lem:other-plane} (with $\sigma=s_0-s_*=2\delta$).
Hence $\Theta^\chi_{q_k,t_k}(\sigma'_k)\le1+\eps_A/8$ for $k$ large. By
(\LR{6.4}), as $\sigma_k\le\delta r_k^2\le\sigma'_k$,
\[
\Theta^\chi_{q_k,t_k}(\sigma_k)\le\Theta^\chi_{q_k,t_k}(\sigma'_k)+C_5\sigma'_k
\le1+\frac{\eps_A}8+3C_5\delta r_k^2<1+\eps_A
\]
for $k$ large, a contradiction.
\end{proof}

\subsection{The curvature bound and the angle grouping}\label{subsec:grouping}

We denote by $\eps=\eps(n,a,\frac12,C_\theta)\in(0,\frac12]$ and $C=C(n,a,\frac12,C_\theta)\ge3$ the constants given in Theorem~\LR{2.15} for $\alpha=\frac12$, by $\delta=\delta(\eps,c_T,\Delta,a)$ and $r_2$ the constants of Proposition~\ref{prop:scale-density} for $\eps_A:=\eps$, and by $C^{\rm tr}$ the transition constant of Lemma~\LR{2.7}(b). Set
\begin{equation}\label{eq:kappa}
\mathsf k:=\min\{\tfrac14,\ (\delta/8)^{1/2}\},\qquad
r_3:=\min\Big\{\frac{r_2}2,\ \frac{r_{\rm b}(1)}2,\ \frac{r_\triangle}4,\ \frac{r_M}4,\ \Big(\frac{\mathsf k}{2C^{\rm tr}}\Big)^{1/2}\Big\},
\end{equation}
where the number $\mathsf k$ is the ratio of the radius of the cylinders $\cU_Y$ below to the distance $\dd$; it has nothing to do with the constant $\kappa_\theta$ of (\LR{3.6}) or with the $\cD$-homothety parameter $\kappa$. The radius $r_{\rm b}(1)$ is taken from Lemma~\ref{lem:bands}(a), and $r_2\le\min\{r_1,\sqrt{\tau_0},\sqrt T/2\}$ follows from Proposition~\ref{prop:scale-density}. Hence $r_3\le r_1/2$, $\mathsf k r_3\le\min\{r_\triangle,r_M\}$, $2C^{\rm tr}r_3^2\le\mathsf k$ and $r_3^2\le T/16$. Given a flow point $Y=(q,t)$ with $\dd(Y)\le r_3$, we set
\[
\cU_Y:=\cC_{\mathsf k\,\dd(Y)}(Y),\qquad r_Y:=\frac{\mathsf k\,\dd(Y)}{12C}\le\frac{r_1}2 ;
\]
The lower time end of $\cU_Y$ is $t-\mathsf k^2\dd(Y)^2\ge T-2r_3^2\ge\frac78T>0$, because $T-t\le\dd(Y)^2\le r_3^2$.

\begin{proposition}[curvature bound at the scale of the distance]\label{prop:curv-bound}
Assume (S), (F), (P), (T). For a flow point $Y=(q,t)$ with $\dd(Y)\le r_3$, write $\dd:=\dd(Y)$. Then
\begin{equation}\label{eq:dd-compare}
\tfrac12\dd\le\dd(X)\le2\dd\qquad\text{for every flow point }X\in\cU_Y ,
\end{equation}
and, for each $T_i\in[t,T)$, the restriction to $\cU_Y$ of the truncation $F^{\le T_i}$ is a smooth local Legendrian flow in $\cU_Y$ with upper end $T_i$ satisfying $(\mathrm H_\eps)$ in $\cU_Y$. Its map $\hat F^{\le T_i}$ is injective on the preimage of $\cU_Y$. Let $\cM^{\le T_i}$ be the trace of $F^{\le T_i}$ in $\cU_Y$. Then
\begin{enumerate}[(a)] 
\item the number $r_Y$ is admissible for $(\cM^{\le T_i},X)$ for every $X\in\cM\cap\cC_{\mathsf k\,\dd/6}(Y)$ with $t(X)\le T_i$, and $\cC_{3r_Y}(X)\subset\cU_Y$;
\item $|B|(X)\le C_7/\dd(Y)$ for every flow point $X\in\cC_{\mathsf k\,\dd/6}(Y)$. Here $C_7:=12CC_1/\mathsf k$ and $C_1$ is the constant of Lemma~\LR{3.5}(iii). In particular $|B|(Y)\le C_7/\dd(Y)$.
\end{enumerate}
\end{proposition}
\begin{proof}
\emph{Comparison of the distances.} Let $r:=\dd\le r_3$. By Lemma~\ref{lem:bands}(a) at the point $Y$, which holds because of $\dd\le r_{\rm b}(1)$, the point $\hat y:=\delta_{1/r}\Upsilon_p(q)$ obeys the inequalities $|\hat y_w|\le1$ and
$|\hat y_z|\le4C_\theta+1<\bb^2$. Hence, $\hat y\in\overline{\cB_1}\subset\cB_8$. By Lemma~\LR{2.7}(b), for the pair $(p,q)$ at the scale $r\le r_M$, the transition map
$S:=\delta_{1/r}\Upsilon_q\Upsilon_p^{-1}\delta_r$ is $C^{\rm tr}r^2$-close in the space $C^{k_0}(\cB_8)$
to the map $\tilde U\ell_{\hat y}^{-1}$. The point $h':=S(0)=\delta_{1/r}\Upsilon_q(p)$ belongs to $\cB_8$ (the same computation occurs in the
proof of Lemma~\LR{6.1}): the difference between $h'$ and
$\tilde U\ell_{\hat y}^{-1}(0)=(-U\hat y_w,-\hat y_z)$ is at most $C^{\rm tr}r^2\le\mathsf k/2\le\frac18$, and
therefore $|h'_w|\le|\hat y_w|+\frac18\le\frac98$. By Lemma~\LR{2.7}(b), but for
the pair $(q,p)$, we have the expression $S':=\delta_{1/r}\Upsilon_p\Upsilon_q^{-1}\delta_r=\tilde U'\ell_{h'}^{-1}+E'$
on $\cB_8$, in which $\|E'\|_{C^0(\cB_8)}\le C^{\rm tr}r^2\le\mathsf k/2$. Consider a flow point
$X=(q',t')\in\cU_Y$. It has rescaled $q$-coordinates $(\tilde w,\tilde z):=\delta_{1/r}\Upsilon_q(q')$
with $|\tilde w|<\mathsf k$, $|\tilde z|<\bb^2\mathsf k^2$, and its rescaled $p$-coordinates are
$(\hat w',\hat z')=S'(\tilde w,\tilde z)$, while $\hat y=S'(0)$. By the group law,
$\ell_{h'}^{-1}(\tilde w,\tilde z)-\ell_{h'}^{-1}(0)$ has horizontal part $\tilde w$ and a vertical
part which differs from $\tilde z$ by at most $\frac12|h'_w||\tilde w|\le\mathsf k$, so
\[
|\hat w'-\hat y_w|\le\mathsf k+2C^{\rm tr}r^2\le2\mathsf k,\qquad
|\hat z'-\hat y_z|\le\bb^2\mathsf k^2+\mathsf k+2C^{\rm tr}r^2\le\bb^2\mathsf k^2+2\mathsf k .
\]
Hence $|w_p(q')|\le(1+2\mathsf k)r\le2r$, $T-t'\le(T-t)+\mathsf k^2r^2\le2r^2$, and, since
$\mathsf k\le\frac14$ and $\bb^2=8C_\theta+4$,
$|z_p(q')|\le(4C_\theta+1+\bb^2\mathsf k^2+2\mathsf k)r^2\le(4C_\theta+1+\tfrac12C_\theta+\tfrac34)r^2<\bb_{\rm I}^2r^2$.
Thus, $\dd(X)\le2r$. In its turn, $\dd(X)\le2r_3\le r_{\rm b}(1)$, and Lemma~\ref{lem:bands}(a) at the point
$X$ gives us the equality $\dd(X)=\max\{|w_p(q')|,(T-t')^{1/2}\}$. Suppose $\dd(Y)=|w_p(q)|$, then
$|w_p(q')|\ge(1-2\mathsf k)r\ge\frac12r$; otherwise, $\dd(Y)=(T-t)^{1/2}$, and then
$(T-t')^{1/2}\ge(1-\mathsf k^2)^{1/2}r\ge\frac12r$. This is \eqref{eq:dd-compare}.

{\em The density hypothesis.} For the truncation $F^{\le T_i}$ on $\cU_Y$ we have
a smooth local Legendrian flow with an upper end $T_i$ on $\cU_Y$, because
the lower end of the time interval in $\cU_Y$ is positive and hence we have $\cU_Y\cap\{t'\le T_i\}\subset
M\times(0,T)$, and moreover the map $\hat F$ is proper on $\Sigma\times[0,T_i]$
(Remark~\LR{2.4}(1),(2)), since $\Sigma$ is closed.
We take an arbitrary point $(q',t')$ in the trace of the flow (a flow point with $t'\le T_i$);
say $X=(q',t')$.
Assume $0<\sigma<d_1(X,\cU_Y)^2$. The point $(q',t-\mathsf k^2\dd^2)\notin \cU_Y$, so
$d(X,\cU_Y)\le|t'-t+\mathsf k^2\dd^2|^{1/2}\le\sqrt2\,\mathsf k\,\dd$.
By \eqref{eq:dd-compare} and \eqref{eq:kappa}
\[
\sigma<2\mathsf k^2\dd(Y)^2\le8\mathsf k^2\dd(X)^2\le\delta\,\dd(X)^2,\qquad \dd(X)\le2r_3\le r_2 .
\]
We have for the closed flow $\Theta^\chi_{q',t'}(\sigma)\le1+\eps$ by
Proposition~\ref{prop:scale-density}.
The density of the restriction of $F^{\le T_i}$ on $\cU_Y$
(\LR{2.9}) is bounded above by the density of the closed flow (Section~\LR{2.5}).
This is $(\mathrm H_\eps)$ on $\cU_Y$.
By Lemma~\LR{5.2} we have for $\eps<1$ injectivity of $\hat F^{\le T_i}$ on the preimage of $\cU_Y$.

\emph{(a).} By Theorem~\LR{2.15}, $d_1(X,\cU_Y)\Kreg(\cM^{\le T_i},X)\le C$
for any $X\in\cM^{\le T_i}$. Take $X\in\cM\cap\cC_{\mathsf k\,\dd/6}(Y)$ such that $t(X)\le T_i$.
Claim: $d(X,\cU_Y)\ge\mathsf k\,\dd/6$. Assume $\|Z-X\|_X<\mathsf k\,\dd/6$
for some $Z\notin\cU_Y$. Similarly, $\|X-Y\|_Y<\mathsf k\,\dd/6$. Then the right-hand
side in Lemma~\LR{2.6}, i.e.\ $3(\|X-Y\|_Y+\|Z-X\|_X)$, is smaller than
$\mathsf k\,\dd\le r_\triangle$, hence Lemma~\LR{2.6} is applicable and
we obtain $\|Z-Y\|_Y<\mathsf k\,\dd$, i.e.\ $Z\in\cU_Y$, a contradiction.
Therefore $d_1(X,\cU_Y)=\min\{d(X,\cU_Y),r_1\}\ge\mathsf k\,\dd/6$, since
$\mathsf k\,\dd/6\le r_3\le r_1$. So $\Kreg(\cM^{\le T_i},X)\le6C/(\mathsf k\,\dd)$.
The admissible $r_Y=\mathsf k\,\dd/(12C)<1/\Kreg(\cM^{\le T_i},X)$ is permitted
by Lemma~\LR{2.12}(a) (recall $r_Y\le r_1/2$ from \eqref{eq:kappa}).
And, because $3r_Y=\mathsf k\,\dd/(4C)\le\mathsf k\,\dd/12<d(X,\cU_Y)$,
we have $\cC_{3r_Y}(X)\subset\cU_Y$.

\emph{(b).} For a flow point $X\in\cC_{\mathsf k\,\dd/6}(Y)$, we shall set $T_i:=\max\{t(Y),t(X)\}<T$, 
and thus $T_i\in[t,T)$, $t(X)\le T_i$.
From (a), $r_Y$ is admissible for $(\cM^{\le T_i},X)$ with $\cC_{3r_Y}(X)\subset\cU_Y$.
Therefore, by Lemmas~\LR{3.4},~\LR{3.5}(iii) for $F^{\le T_i}$ in $\cU_Y$,
we obtain $|B|(X)\le C_1/r_Y=12CC_1/(\mathsf k\,\dd(Y))$. The second fundamental form for the
truncation at $X$ is the second fundamental form for $F$.
\end{proof}

\begin{lemma}[angle grouping]\label{lem:grouping} Assume (S), (F), (P), (T). There is $r_4\in(0,r_3]$ such that every flow point $X=(F_t(x),t)$ with $\dd(X)\le r_4$ satisfies
\[
\min_{j=1,2}\big|\theta(x,t)-\bar\theta_j\big|\le\frac\Delta8 .
\]
\end{lemma}
\begin{proof}
Suppose not. In this case there exist flow points $X_k=(q_k,t_k)=(F_{t_k}(x_k),t_k)$ for which
$r_k:=\dd(X_k)\to0$ and $\min_j|\theta(x_k,t_k)-\bar\theta_j|>\Delta/8$. We set
$C_8:=\operatorname{const.}~\mbox{of Lemma~\LR{3.5}}(iv)$ for $\alpha=\frac12$ so that we
have $|\theta(x,s)-\theta(0,0)|\le C_8(|x|+|s|^{1/2})$ for $(\Omega'_{T'})$ considered in
this lemma. Choose $\eta\in(0,\frac12]$ such that $2C_8\eta\le\Delta/16$. We also set
$c_0:=\mathsf k/(12C)$ so that $r_Y=c_0\dd(Y)$ in Proposition~\ref{prop:curv-bound}.

\noindent\emph{Graph piece with almost constant angle.} We can apply
Proposition~\ref{prop:curv-bound}(a) with $Y=X=X_k$ and $T_i=t_k$ and conclude that $c_0r_k$ is
admissible for $(\cM^{\le t_k},X_k)$ so that $\cC_{3c_0r_k}(X_k)\subset\cU_{X_k}$ with a witness
$(U_k,u_k,\zeta_k)$ in the chart $\tilde U_k\Lambda_{X_k,c_0r_k}$ above $\Omega_0=\{|x|<1,\
-1<s\le0\}$. For the whole graph $\hat\Gamma_{u_k,\zeta_k}(\Omega_0)$ we can find realization
with the trace of $F^{\le t_k}$ according to Lemma~\LR{3.4}. Also, from Lemma~\LR{3.5}(iv), we
have for the Legendrian angle $\theta_k(x,s)$ of the graph
$|\theta_k(x,s)-\theta(x_k,t_k)|\le C_8(|x|+|s|^{1/2})\le2C_8\eta\le\Delta/16$ on
$G_k=\{|x|<\eta,\ -\eta^2<s\le0\}$. Therefore
\begin{equation}\label{eq:angle-away}
\min_j|\theta_k-\bar\theta_j|\ge\frac\Delta8-\frac\Delta{16}=\frac\Delta{16}
\qquad\text{on the graph over }G_k .
\end{equation}

\emph{Rescaling at $(p,T)$.} Consider the rescaled coordinates $(\hat w_k,\hat z_k,\hat s_k)$ of $X_k$ as per Lemma~\ref{lem:bands}(b). After passing to a subsequence, they converge to $(\hat w,\hat z,s_0)$. Moreover, along this subsequence the rescalings at $(p,T)$ by $\lambda_k=1/r_k$ have, for every $s\in[-S_0,0)$, a weak contact tangent flow as their limit. This limit is a two-plane configuration
$\cP(P_1',P_2')$ with joint measures
$\fm_s=\sum_j(\cH^n\llcorner P_j'\times\delta_{4|s|\bar\theta_j})\otimes\delta_{\bar\theta_j}$
by \eqref{eq:weak-form}. Set also $s_*:=s_0-\frac12c_0^2\eta^2\in[-S_0,0)$. For $k$ large, we have
$\hat s_k-c_0^2\eta^2<s_*<\hat s_k$, so that the instant $t^k_*:=T+r_k^2s_*$ corresponds, in
the chart $\tilde U_k\Lambda_{X_k,c_0r_k}$, to the base time
$s^k:=(t^k_*-t_k)/(c_0r_k)^2=(s_*-\hat s_k)/c_0^2\in(-\eta^2,0)$. The slice of the graph over
$G_k$ at this time is nothing but the Legendrian graph of $u_k(\cdot,s^k)$ over $\{|x|<\eta\}$; furthermore, it constitutes a
piece of $F_{t^k_*}(\Sigma)$, on which $\min_j|\theta-\bar\theta_j|\ge\Delta/16$ by
\eqref{eq:angle-away}. For $k$ large its area for the metric of
the chart is at least $2^{-n-1}\omega_n\eta^n$. Indeed, on a Legendrian graph the metric of
the chart is $\pi^*h_k$, where $h_k$ is the base metric of the structure $\varsigma_{1/(c_0r_k)}$
at $q_k$, rotated by $U_k$. The projection to the base does not increase the $g_0$-area, and
the base ball $\{|x|<\eta\}$ has $g_0$-area $2^{-n}\omega_n\eta^n$. In view of
Corollary~\LR{2.9}(a) with $r=r_M$ and $\lambda=r_M/(c_0r_k)\ge1$, this structure is
$\delta_*(c_0r_k/r_M)^2$-close to the model on $\cB_8$, and the rotations $U_k$ preserve $g_0$. It follows that
$h_k\ge(1-\epsilon'_k)g_0$ there, with $\epsilon'_k:=C(n)\delta_*(c_0r_k/r_M)^2\to0$. Hence, the area
is bounded below by $(1-\epsilon'_k)^{n/2}2^{-n}\omega_n\eta^n\ge2^{-n-1}\omega_n\eta^n$ for $k$ large. The rescaling at $(p,T)$ by $\lambda_k$ differs
from the chart $\tilde U_k\Lambda_{X_k,c_0r_k}$ by the dilation by $c_0$ and by the
transition between the charts of $X_k$ and of $p$ at the scale $r_k$, which is
$C^{\rm tr}r_k^2$-close to a rotation composed with a left translation (proof of Proposition~\ref{prop:curv-bound}). Since the model metric is invariant under both the rotation and the left translation, the piece has $\mu^{\lambda_k}_{s_*}$-measure at least $c(n)(c_0\eta)^n$, with $c(n):=2^{-n-2}\omega_n$, for $k$ large. The piece is included in the fixed compact set
$\cK:=\{|w-\hat w|\le2,\ |z-\hat z|\le4\bb^2\}$, because its points have coordinates in
$\cB_1$ in the chart of $X_k$ at the scale $c_0r_k\le r_k$ and $\hat w_k\to\hat w$,
$\hat z_k\to\hat z$. Hence, for $k$ large,
\[
\fm^{\lambda_k}_{s_*}\big(\cK\times\{\vartheta:\ \min_j|\vartheta-\bar\theta_j|\ge\Delta/16\}\big)\ge c(n)(c_0\eta)^n .
\]

Let $\phi\in C_c(\Hn)$ be selected with $0\le\phi\le1$ and $\phi=1$ on $\cK$.
Moreover, select $\varpi\in C_c(\R)$ with $0\le\varpi\le1$, $\varpi=1$ on $\{\min_j|\vartheta-\bar\theta_j|\ge\Delta/16\}\cap[-C_\theta,C_\theta]$
and $\varpi=0$ on $\{\min_j|\vartheta-\bar\theta_j|\le\Delta/32\}$. Then we have
$\int\phi\varpi\,d\fm^{\lambda_k}_{s_*}\ge c(n)(c_0\eta)^n$ for large enough $k$, whereas the weak
limit gives
\[
\int\phi\varpi\,d\fm_{s_*}=\sum_j\varpi(\bar\theta_j)\int\phi\,d\big(\cH^n\llcorner P_j'\times\delta_{4|s_*|\bar\theta_j}\big)=0,
\]
a contradiction.
\end{proof}

\subsection{The two sheets as local flows}\label{subsec:sheets}

\begin{lemma}[the two sheets as local flows]\label{lem:sheets}
Assume (S), (F), (P) and (T), put $r_{\rm g}:=r_4/\sqrt2$,
\begin{gather*}
V:=\Upsilon_p^{-1}\{|w|<r_{\rm g},\ |z|<\bb^2r_{\rm g}^2\},\qquad
\cU_{\rm g}:=\cC_{r_{\rm g}}(p,T)=V\times(T-r_{\rm g}^2,T+r_{\rm g}^2),\\
\cU_{\rm g}^-:=V\times(T-r_{\rm g}^2,T),
\end{gather*}
and let
\begin{gather*}
\cN:=\hat F^{-1}(\cU_{\rm g})=\{(x,t)\in\Sigma\times(T-r_{\rm g}^2,T):\ F_t(x)\in V\},\\
\cN_j:=\{(x,t)\in\cN:\ |\theta(x,t)-\bar\theta_j|<\Delta/4\}\qquad(j=1,2).
\end{gather*}
Then the following hold true:
\begin{enumerate}[(a)]
\item every flow point in $\cU_{\rm g}$ obeys $\dd\le r_4$; consequently,
$\min_j|\theta-\bar\theta_j|\le\Delta/8$. Furthermore, we have $\cN=\cN_1\sqcup\cN_2$, where each $\cN_j$ is open in
$\Sigma\times\R$, closed in $\cN$, and
$\cN_j=\{(x,t)\in\cN:\ |\theta(x,t)-\bar\theta_j|\le\Delta/8\}$;
\item $\hat F$ is injective on $\cN$;
\item for $j=1,2$, the system $(\Sigma,\cN_j,F|_{\cN_j})$ constitutes a smooth local Legendrian flow in
$\cU_{\rm g}^-$ with upper end $T$ (Definition~\LR{2.3}), with injective
$\hat F$. Moreover, its trace $\cM_j:=\hat F(\cN_j)$ is relatively closed in $\cU_{\rm g}^-$, and
$\cM\cap\cU_{\rm g}=\cM_1\sqcup\cM_2$. For $T_i<T$ the truncation
$F_j^{\le T_i}:=F|_{\cN_j\cap\{t\le T_i\}}$ constitutes a smooth local Legendrian flow in
$\cU_{\rm g}$ with upper end $T_i$. The same property holds for its restriction to any open
$\cU'\subset\cU_{\rm g}$.
\end{enumerate}
\end{lemma}
\begin{proof}
(a) Since each flow point $X\in\cU_{\rm g}$ fulfils $\dd(X)\le\sqrt2\,r_{\rm g}=r_4$
(see Section~\ref{subsec:bands}), we can use Lemma~\ref{lem:grouping}. The inequalities
$|\theta-\bar\theta_1|<\Delta/4$ and $|\theta-\bar\theta_2|<\Delta/4$ exclude each other,
since $\Delta/4+\Delta/4<\Delta$. If a point of $\cN$ satisfied $\Delta/8<|\theta-\bar\theta_j|<\Delta/4$,
then it would satisfy $|\theta-\bar\theta_k|>\Delta-\Delta/4>\Delta/8$ for the other index $k$.
But this contradicts $\min_j|\theta-\bar\theta_j|\le\Delta/8$. Consequently, $\cN_j$ is just
the closed subset $\{|\theta-\bar\theta_j|\le\Delta/8\}$ of $\cN$, and
$\cN=\cN_1\sqcup\cN_2$. Also, each $\cN_j$ is open, since $\cN$ is open ($T-r_{\rm g}^2>0$ in view of
\eqref{eq:kappa}, and thus $\cN$ is an open subset of $\Sigma\times(0,T)$), whereas $\theta$ is
continuous.

(b) Suppose $(x,t),(x',t)\in\cN$ with $F_t(x)=F_t(x')=:q$, and let $X:=(q,t)$. So this is a flow point with
$\dd(X)\le r_4\le r_3$. As both parameter points lie inside the inverse image of $\cU_X$ under
$\hat F^{\le t}$, on which $\hat F^{\le t}$ is injective by
Proposition~\ref{prop:curv-bound}, it must be that $x=x'$.

(c) The set $\cN_j$ is relatively open in $\Sigma\times(-\infty,T]$, being open in $\Sigma\times\R$
and contained in $\Sigma\times(-\infty,T)$. The map $\hat F\colon\cN\to\cU_{\rm g}^-$ is
proper; this follows since any compact set $\cK\subset\cU_{\rm g}^-$ lies within $M\times[0,t_\cK]$ for some $t_\cK<T$,
and hence $\hat F^{-1}(\cK)$ is a closed set within the compact set $\Sigma\times[0,t_\cK]$. Since
$\cN_j$ is closed in $\cN$, the restriction $\hat F|_{\cN_j}$ is itself a proper map.
Conditions (b) and (c) of Definition~\LR{2.3} hold due to $F$ being a closed flow
satisfying (F). Relative closedness of the trace follows from properness, injectivity
from (b), and $\cM\cap\cU_{\rm g}=\hat F(\cN)=\cM_1\sqcup\cM_2$ from (a) and (b). For the
truncation, $\cN_j\cap\{t\le T_i\}$ is relatively open in $\Sigma\times(-\infty,T_i]$, and
for a compact $\cK\subset\cU_{\rm g}$ the set $\cK\cap\{t\le T_i\}$ is a compact subset of
$\cU_{\rm g}^-$, whose preimage is compact. Hence $\hat F_j^{\le T_i}$ is proper as a map into
$\cU_{\rm g}$, as in Remark~\LR{2.4}(2). The statement on restrictions to open subsets is
Remark~\LR{2.4}(3).
\end{proof}

\subsection{Terminal regularity of a sheet}\label{subsec:sheet-terminal}

All the way through this subsection we assume (S), (F), (P) and (T); the notation includes $r:=r_{\rm g}$ and
$V$, $\cU_{\rm g}$, $\cU_{\rm g}^-$, $\cN$, $\cN_j$, $\cM_j$ as in Lemma~\ref{lem:sheets}. Given
$\varrho>0$, let $V_\varrho:=\Upsilon_p^{-1}\{|w|<\varrho,\ |z|<\bb^2\varrho^2\}$ be the box with
radius $\varrho$. Therefore, $V=V_r$ and $\cC_\varrho(p,T)=V_\varrho\times(T-\varrho^2,T+\varrho^2)$. A
subscript always denotes the radius itself; e.g., $V_{r/4}$ means the box with radius $r/4$. By decreasing $r_4$, we may assume $r\le r_\triangle/8$ and $r\le r_M$.

Then we have $V\subset\Upsilon_q^{-1}\{|w|<r_0/2,\ |z|<z_0/2\}$, where $\psi_q=1$, for every
$q\in V_{r/16}$. Indeed, for $q'\in V$, the bound $\|p-q\|_q\le2\|q-p\|_p\le r/8$ from \eqref{eq:reverse-centre} and Lemma~\LR{2.6} give
$\|q'-q\|_q\le3(r/8+r)<4r$, resulting in $|w_q(q')|<4r\le r_0/2$ and $|z_q(q')|<16\bb^2r^2\le z_0/2$ by
Definition~\LR{2.8}. (Here and below this quasi-distance is considered between points of
$M$ at a common time, thus using only its spatial part.) Introduce the notation
\begin{equation}\label{eq:tau-r}
\tau_r:=\min\Big\{\tau_0,\ \frac{r^2}2,\ \frac{\bb^2r^2}{16\cdot48^2\,C_\theta}\Big\}
\qquad(\text{the last term omitted if }C_\theta=0).
\end{equation}

\emph{The interior cut-off.} Select $\zeta'\in C^\infty_c(\{|w|<r/2,\ |z|<\bb^2r^2/4\})$ with
$0\le\zeta'\le1$ and $\zeta'=1$ on $\{|w|<r/4,\ |z|<\bb^2r^2/16\}$, and introduce
$\psi':=(\zeta'\circ\Upsilon_p)^2$, extended by zero. In particular, $\psi'=1$ on $V_{r/4}$,
$\spt\psi'\subset\overline{V_{r/2}}\subset V$, $|\overline\nabla\psi'|^2\le C_\psi\psi'$ and
$|\overline\nabla^2\psi'|\le C_\psi$, with $C_\psi=C_\psi(r)$. Moreover, $\overline\nabla\psi'$ and
$\overline\nabla^2\psi'$ vanish outside $\overline{V_{r/2}}\setminus V_{r/4}$. For $j=1,2$
let
\begin{equation}\label{eq:Psi-sheet}
\Psi_j(x,t):=\begin{cases}\psi'(F_t(x))&\text{if }(x,t)\in\cN_j,\\ 0&\text{otherwise,}\end{cases}
\qquad(x,t)\in\Sigma\times(T-r^2,T),
\end{equation}
and $Z_j:=\mathbf 1_{\cN_j}\cdot\zeta'\circ\Upsilon_p\circ F$. Consequently, $\Psi_j=Z_j^2$.

\begin{lemma}\label{lem:Psi}
The functions $\Psi_j$ and $Z_j$ are smooth on $\Sigma\times(T-r^2,T)$. On $\cN_j$ all their derivatives are those of $\psi'\circ F$ and $\zeta'\circ\Upsilon_p\circ F$, respectively, and on the complement of $\cN_j$ they vanish together with all their derivatives. Further,
$\Psi_j(\cdot,t)\le\psi_q\circ F_t$ for every $q\in V_{r/16}$, and
$\Psi_1+\Psi_2=\psi'\circ F$ on $\cN$.
\end{lemma}
\begin{proof}
Take $(x_0,t_0)\in\Sigma\times(T-r^2,T)$. If $(x_0,t_0)\in\cN_j$, then $\Psi_j=\psi'\circ F$
on the open neighbourhood $\cN_j$ around $(x_0,t_0)$. If $(x_0,t_0)\notin\overline{\cN_j}$, then
we have $\Psi_j=0$ on a neighbourhood around $(x_0,t_0)$. Finally, if $(x_0,t_0)\in\overline{\cN_j}\setminus\cN_j$, then $(x_0,t_0)\notin\cN$
(by closedness of $\cN_j$ in $\cN$ from Lemma~\ref{lem:sheets}(a)). Therefore
$F_{t_0}(x_0)\notin V$. By compactness of $\spt\psi'$ as a subset of $V$ and continuity
of $F$ we have that $\psi'\circ F$ is zero on a neighbourhood around $(x_0,t_0)$,
thus $\Psi_j=0$ on this neighbourhood. This is similarly the case for $Z_j$. The inequality
$\Psi_j\le\psi_q\circ F_t$ follows from $\psi'\le1$ and $\psi_q=1$ on $V\supset\spt\psi'$
for $q\in V_{r/16}$. Further $\Psi_1+\Psi_2=\psi'\circ F$ on $\cN=\cN_1\sqcup\cN_2$.
\end{proof}

\emph{Sheet densities.} Suppose a pair $(q,t_*)$ is a centre satisfying $q \in V_{r/16}$ and $T - r^2/2 < t_* \le T$. For $0 < \sigma \le \tau_r$, so that $t_*-\sigma \in (T-r^2,T)$, define
\begin{equation}\label{eq:sheet-density}
\Theta'_{j;q,t_*}(\sigma):=\int_\Sigma\Psi_j(\cdot,t_*-\sigma)\,\rho^\chi_{q,t_*}\,d\mu_{t_*-\sigma}
=\int_{\cN_j(t_*-\sigma)}\psi'\,\rho^\chi_{q,t_*}\,d\mu_{t_*-\sigma} ,
\end{equation}
where $\cN_j(t)=\{x:(x,t)\in\cN_j\}$ and $\theta$ enters $\rho^\chi_{q,t_*}$ as the angle of $F$ at the time $t_*-\sigma$. By Lemma~\ref{lem:Psi}, $\Theta'_{j;q,t_*}(\sigma)\le\Theta^\chi_{q,t_*}(\sigma)$.

For the differential estimate we adopt the notation of Section~\LR{2.1}.

Define $\tau = t_*-t$, and set $v=(z_q-a_K(\tau)\theta)/\tau$, $\chi(v)=e^{-av^2}$, $c_\chi=1-32a$, $\cS_q=H+(\overline\nabla f_q)^\perp/\tau$ and
$D^\chi=|v\chi'(v)|/\tau+(\chi+16\chi'')(v)|\cS_q|^2$.

\begin{lemma}[almost monotonicity along a sheet]\label{lem:sheet-mono}
There are constants $C_2'$ and $C_5'$, depending on $r$, $\zeta'$ and the data of
(\LR{6.3}), such that for $j=1,2$, every centre $(q,t_*)$ with
$q\in V_{r/16}$ and $T-r^2/2<t_*\le T$, and $t\in[t_*-\tau_r,t_*)$, where $\tau:=t_*-t$,
\begin{equation}\label{eq:sheet-mono}
\frac{d}{dt}\int\Psi_j\,\rho^\chi_{q,t_*}\,d\mu_t\le-\frac34\int\Psi_jD^\chi\rho_{q,t_*}\,d\mu_t
+C_2'\Big(1+\tau^2\int\Psi_j|H|^2\rho_{q,t_*}\,d\mu_t\Big),
\end{equation}
where $\Psi_j=\Psi_j(\cdot,t)$, while the last term is integrable on $[t_*-\tau_r,t_*)$.
Thus the limit $\Theta'_j(q,t_*):=\lim_{\sigma\to0}\Theta'_{j;q,t_*}(\sigma)$ exists,
and
\begin{equation}\label{eq:sheet-almost}
\Theta'_{j;q,t_*}(\sigma')\le\Theta'_{j;q,t_*}(\sigma)+C_5'\sigma\qquad(0<\sigma'\le\sigma\le\tau_r).
\end{equation}
\end{lemma}
\begin{proof}
Adapting the energy and differential inequalities of
\cite[Propositions~3.4 and~3.5]{PaperI} and the integrated inequality in proof of \cite[Lemma~3.6]{PaperI}
to the cut-off $\Psi:=\Psi_j(\cdot,t)$ let $\rho=\rho_{q,t_*},\cS=\cS_q$.
Remember that $\Psi=Z^2$ where $Z=Z_j(\cdot,t)$ is a smooth non-negative function in the
closed manifold $\Sigma$, smoothly depending on $t$, Lemma~\ref{lem:Psi}, which has
support $F_t^{-1}(V)\subset F_t^{-1}(U_q)$ where $\rho^\chi_{q,t_*}$
is defined.

\emph{The identity.} Using the first variation of area (\LR{2.1}),
$\partial_t\,d\mu_t=-|H|^2d\mu_t$, the chain rule and integration by parts on $\Sigma$
(the integrand $\Psi\chi\rho$ being smooth on all of $\Sigma$), we obtain
\[
\frac{d}{dt}\int\Psi\chi\rho\,d\mu_t=\int\chi\,(\partial_t-\Delta)\Psi\,\rho
+\int\Psi\,(\partial_t-\Delta)\chi\,\rho-2\int\chi'(v)\langle\nabla\Psi,\nabla v\rangle\rho
+\int\Psi\chi\,(\partial_t+\Delta-|H|^2)\rho ,
\]
which is the identity in proof of \cite[Proposition~3.5]{PaperI} with $\Psi$ instead of
$\psi$. Note that the pointwise identities $(\partial_t+\Delta-|H|^2)\rho$,
$(\partial_t-\Delta)v,\nabla v$, \cite[Lemma~2.5(d),(e)]{PaperI}, use
(F) Legendrian angle equation, have no cut-off. Key terms add up to $-\int\Psi D^\chi\rho$. Terms
$R_1,R_2,R_3$ in the five remainders $R_1,\dots,R_5$ are bounded by
\cite[Lemma~2.5(e),(f)]{PaperI} and
\[
\int\Psi|e_u|^2\rho\le C\tau^2\int\Psi|H|^2\rho+C\tau D_0 ,
\]
where we just use that $0\le\Psi\le1$, that $\Psi$ is supported in $F_t^{-1}(U_q)$, and the area
bound \cite[Lemma~2.5(f)]{PaperI}. Cut-off is used in
\[
R_4=\int\chi\,(\partial_t-\Delta)\Psi\,\rho,\qquad R_5=-2\int\chi'(v)\langle\nabla\Psi,\nabla v\rangle\rho ,
\]
through $(\partial_t-\Delta)\Psi$, $|\nabla\Psi|^2/\Psi=4|\nabla Z|^2$ and the supports of $\nabla\Psi$ and
$(\partial_t-\Delta)\Psi$.

\emph{The cut-off terms.} On $\cN_j$ we have $\Psi=\psi'\circ F$, so
$(\partial_t-\Delta)\Psi=-2\theta\,\xi\psi'-\tr_\Sigma\overline\nabla^2\psi'$ (the terms
$d\psi'(H)$ cancel, as $\partial_tF=H-2\theta\xi$) and $|\nabla Z|\le|\overline\nabla(\zeta'\circ\Upsilon_p)|$.
Moreover, both quantities vanish outside $\cN_j$ by Lemma~\ref{lem:Psi}. Therefore, we obtain
$|(\partial_t-\Delta)\Psi|+|\nabla\Psi|^2/\Psi\le C(r)$, with both terms vanishing outside
$F_t^{-1}(\overline{V_{r/2}}\setminus V_{r/4})$. If $q'\in V\setminus V_{r/4}$, then
$\|q'-p\|_p=\max\{|w_p(q')|,\bb^{-1}|z_p(q')|^{1/2}\}\ge r/4$, while $\|q-p\|_p<r/16$ for
$q\in V_{r/16}$. Assuming now that $\|q'-q\|_q<r/48$, the right-hand side
$3(\|q-p\|_p+\|q'-q\|_q)$ of Lemma~\LR{2.6}, with the base point $p$, is less than
$3(r/16+r/48)=r/4\le r_\triangle$, so the lemma applies and gives $\|q'-p\|_p<r/4$, a
contradiction. We thus conclude that $\|q'-q\|_q\ge r/48$, that is,
\begin{equation}\label{eq:cutoff-sep}
|w_q(q')|\ge\frac r{48}\qquad\text{or}\qquad |z_q(q')|\ge\frac{\bb^2r^2}{48^2}.
\end{equation}
Now consider separately these two cases.
In the former one, $\rho\le(4\pi\tau)^{-n/2}e^{-r^2/(16\cdot48^2\tau)}$. In the latter one,
since $a_K(\tau)\le8\tau$ for $\tau\le\tau_0$ \cite[proof of Proposition~3.5]{PaperI},
we have $|v|\ge|z_q|/\tau-8C_\theta\ge\bb^2r^2/(2\cdot48^2\tau)$ for $\tau\le\tau_r$ by
\eqref{eq:tau-r}. It follows that $\chi(v)\le\exp(-a\bb^4r^4/(4\cdot48^4\tau^2))$ and
$\chi'(v)^2/\chi(v)=4a^2v^2e^{-av^2}\le Ce^{-av^2/2}$ decay in the same way, while
$\rho\le(4\pi\tau)^{-n/2}$. Thus, in both cases, $\sup_{0<\tau\le\tau_r}$ of the integrand is
bounded by a constant $C(r)$, and the area of $\Sigma_t$ is at most $\mu_0(\Sigma)$. Hence
$|R_4|\le C(r)\mu_0(\Sigma)$, and, exactly as in \cite{PaperI},
$|R_5|\le\frac{c_\chi}8\int\Psi\chi(|\cS|^2+|e_u|^2)\rho+C\int_{F^{-1}(\overline{V_{r/2}}\setminus V_{r/4})}\frac{\chi'^2}{\chi}|\nabla Z|^2\rho\le\frac{c_\chi}8\int\Psi\chi(|\cS|^2+|e_u|^2)\rho+C(r)\mu_0(\Sigma)$.
Collecting terms gives \eqref{eq:sheet-mono}.

\emph{Integrability.} The proof of \cite[Proposition~3.4]{PaperI} with $\Psi$ instead of $\psi$ relies on the
boundedness of $(\partial_t-\Delta)\Psi$ (in particular, here $C(r)$), the equality
$|\nabla\Psi|=2Z|\nabla Z|$ where $|\nabla Z|\le C(r)$, and \cite[Lemma~2.5(e),(f)]{PaperI}.
Therefore, we obtain $\frac{d}{dt}\int\Psi\theta^2\rho\le-\int\Psi|H|^2\rho+C(r)$ in
$[t_*-\tau_r,t_*)$. Then, $\int_{t_*-\tau_r}^{t_*}\int\Psi|H|^2\rho\,d\mu_t\,dt\le\int\Psi\theta^2\rho\,d\mu_{t_*-\tau_r}+C(r)\tau_r\le
C_\theta^2C(n)D_0+C(r)\tau_r$ \ (we used $\int\Psi\rho\le\int_{F^{-1}(U_q)}\rho\le C(n)D_0$
\cite[Lemma~2.5(f)]{PaperI}).

\emph{Consequences.} Let us set $E'(t):=C_2'(1+\tau^2\int\Psi_j|H|^2\rho\,d\mu_t)$
(this is integrable).
Since \[
t\longmapsto\int\Psi_j\rho^\chi_{q,t_*}\,d\mu_t-\int_{t_*-\tau_r}^tE'(t')\,dt'
\]
is non-increasing and bounded from below in $[t_*-\tau_r,t_*)$, it has a limit when $t\to t_*$,
and so has $\Theta'_j(q,t_*)$. By integrating \eqref{eq:sheet-mono} over
$[t_*-\sigma,t_*-\sigma']$, we obtain
\[
\Theta'_{j;q,t_*}(\sigma')-\Theta'_{j;q,t_*}(\sigma)\le C_2'\sigma+C_2'\sigma^2\int_{t_*-\sigma}^{t_*}\!\!\int\Psi_j|H|^2\rho
\le C_2'\sigma\big(1+\sigma(C_\theta^2C(n)D_0+C(r)\sigma)\big)\le C_5'\sigma ,
\]
$C_5'$ depends on the same things because $\sigma\le\tau_r\le1$.
\end{proof}

\begin{lemma}[comparison lemmas for a sheet]\label{lem:sheet-compare}
With $j\in\{1,2\}$.
\begin{enumerate}[(a)]
\item (Fixed scale.) Suppose that $r_{\rm c}\le\min\{r_M,r/16\}$, $\Lambda\ge1$
are as in the hypotheses of Lemma~\LR{6.1} and $\sigma:=r_{\rm c}^2/\Lambda^2\le\tau_r$.
For $q\in\Upsilon_p^{-1}(\delta_{r_{\rm c}}\cB_1)\subset V_{r/16}$ and $T-r^2/2<t\le T$ let
$\tilde\Theta'_{j;q,t}(\sigma):=\int\Psi_j(\cdot,t-\sigma)\,\tilde\rho^\chi_{q,t}\,d\mu_{t-\sigma}$
where $\tilde\rho^\chi_{q,t}$ is the kernel from Section~\LR{6.1}.
Then the conclusion of Lemma~\LR{6.1} is true with $\Theta'_{j;q,t}(\sigma)$
and $\tilde\Theta'_{j;q,t}(\sigma)$ instead of $\Theta^\chi_{q,t}(\sigma)$ and
$\tilde\Theta_{q,t}(\sigma)$ (with the same constants). Moreover $(q,t)\mapsto\tilde\Theta'_{j;q,t}(\sigma)$
is continuous on $\Upsilon_p^{-1}(\delta_{r_{\rm c}}\cB_1)\times(T-r^2/2,T]$
and $\tilde\Theta'_{j;p,t}(\sigma)=\Theta'_{j;p,t}(\sigma)$.
\item (Change of cut-off.) Let $q\in V_{r/16}$, $T-r^2/2<t\le T$ and $0<\sigma\le\tau_r$.
\[
0\le\int_{\cN_j(t-\sigma)}\psi_q\,\rho^\chi_{q,t}\,d\mu_{t-\sigma}-\Theta'_{j;q,t}(\sigma)
\le\tau^{\rm cut}_r(\sigma):=\tail\Big(\frac r{192},\ \frac{\bb^2r^2}{48^2};\ \sigma\Big),
\]
Set $\bar\tau^{\rm cut}_r(\sigma):=\sup_{0<\sigma'\le\sigma}\tau^{\rm cut}_r(\sigma')\to0$ as
$\sigma\to0$. The same bound is true for $q=p$ and $\psi_p$.
\end{enumerate}
\end{lemma}
\begin{proof}
(a) Let $\sigma=r_{\rm c}^2/\Lambda^2$ and $\epsilon_1=2C^{\rm tr}r_{\rm c}^2\Lambda^2$.
In the same way as in Section~\LR{6.1}, the backward pullback of the model potentials
$(f,z)$ through $\ell_{\Upsilon_p(q)}^{-1}\circ\Upsilon_p$
produces the pair $\tilde f_q,\tilde z_q$.
Let also
$\tilde\rho_q=(4\pi\sigma)^{-n/2}\exp(-\tilde f_q/\sigma)$,
$\tilde v=(\tilde z_q-a_K(\sigma)\theta)/\sigma$,
$\tilde\rho^\chi_{q,t}=\tilde\rho_q\chi(\tilde v)$
(with the Gauss-like cutoff $\chi(v)=e^{-av^2}$);
the proof of Lemma~\LR{6.1} estimates the two kernels by comparing them on
$G=\Upsilon_p^{-1}(\delta_{r_{\rm c}}\cB_4)$ and shows that the set
$G_0=\{f_q<(r_{\rm c}/2)^2,\ |z_q|<\bb^2r_{\rm c}^2\}$ is a subset of $G$;
moreover, on this domain, one has
$\rho^\chi_{q,t}\le e^{\epsilon_1}\tilde\rho_q(\chi(\tilde v)+\epsilon_1/2)$.
The mass estimates provided by the proof of this lemma give the bound
$M_G:=\int_{F_{t-\sigma}^{-1}(G)}\tilde\rho_q\,d\mu_{t-\sigma}\le C_6D_0/2$.

Both kernels are applied against the same weight $\Psi_j(\cdot,t-\sigma)$ here.
On $F_{t-\sigma}^{-1}(G_0)$, we use the pointwise comparison combined with $0\le\Psi_j\le1$.
While on the complement, the sheet integral is estimated through the closed-flow tail in (\LR{6.5}),
because $\Psi_j\le\psi_q\circ F_{t-\sigma}$
(Lemma~\ref{lem:Psi}). These two estimates allow to combine the pieces as
\[
\Theta'_{j;q,t}(\sigma)\le e^{\epsilon_1}\tilde\Theta'_{j;q,t}(\sigma)
 +e^{\epsilon_1}(\epsilon_1/2)M_G+\tail(r_{\rm c}/2,\bb^2r_{\rm c}^2;\sigma).
\]
Clearly,
since $\epsilon_1\le1$, we may bound the middle part by
$C_6D_0\epsilon_1$. The tail is subject to the same
estimate that appears in Lemma~\LR{6.1} here.

The continuity claim readily follows since the integrand
$\Psi_j(x,t-\sigma)\,\tilde\rho^\chi_{q,t}(F_{t-\sigma}(x),\theta(x,t-\sigma))$
is a uniformly bounded and continuous function of $(x,q,t)$ for smooth $\Sigma$ and smooth in
times $t-\sigma<T$ and Lemma~\ref{lem:Psi}. Finally, at $q=p$ the two kernels coincide.

(b) The difference is given by the integral $\int_{\cN_j(t-\sigma)}(\psi_q-\psi')\rho^\chi_{q,t}\,d\mu_{t-\sigma}$.
Inside $F^{-1}(V_{r/4})$, the integrand is $\le0$, since $\psi'=1\ge\psi_q$ there.
Inside $F^{-1}(V\setminus V_{r/4})$, the integrand is at most $\psi_q\rho^\chi_{q,t}$, as $\psi_q=1$ on $V$.
Outside $F^{-1}(V)$, it vanishes, because $\cN_j(t-\sigma)\subset F_{t-\sigma}^{-1}(V)$ and $\psi'=0$ there.
By \eqref{eq:cutoff-sep}, each point of $V\setminus V_{r/4}$ has $f_q\ge(r/192)^2$ or $|z_q|\ge\bb^2r^2/48^2$.
Hence, using the tail estimate (\LR{6.5}) with $R=r/192$ and $Z=\bb^2r^2/48^2$,
we obtain a control of the part of $\Theta^\chi_{q,t}(\sigma)$ coming from
$V\setminus V_{r/4}$ by $\tau^{\rm cut}_r(\sigma)$.
The difference is non-negative because $\psi_q\ge\psi'$ on $V$.
That $\bar\tau^{\rm cut}_r(\sigma)\to0$ is seen using the formula for $\tail$:
both terms tend to $0$ as $\sigma\to0$, and they are bounded on $(0,\tau_r]$.
For $q=p$ the separation $\max\{|w_p|,\bb^{-1}|z_p|^{1/2}\}\ge r/4$ is immediate.
\end{proof}

\begin{proposition}[terminal regularity of a sheet]\label{prop:sheet-terminal}
Let $j\in\{1,2\}$. Assume that we have $\Theta'_j(p,T)<1+\eps$ (limit exists, see
Lemma~\ref{lem:sheet-mono}). For some $0<\varrho\le r/100$ and $\delta=\varrho^2$, we have one of the two: \begin{enumerate}[(a)]
\item Either $(p,T)\notin\overline{\cM_j}$, the sheet is disjoint from
$\overline{\cC_\varrho(p,T)}$ and $\Theta'_j(p,T)=0$.
\item Or $(p,T)\in\overline{\cM_j}$. The closed-cylinder graph of
Proposition~\ref{prop:local-terminal}(b) exists for $\cM_j$. The terminal sheet
$S_j$ for it goes through $p$, the slices converge smoothly to it on compact subsets of $V_\varrho$,
and $|B|$ is bounded there up to time $T$. We also have
$\Theta'_j(p,T)\ge1$ and the graph is covered once. Actually $\hat F$ is
injective in the whole $\cN_j$. \end{enumerate}
\end{proposition}
\begin{proof}
Section~\ref{subsec:terminal-input} scale choice $g=(1+\eps-\Theta'_j(p,T))/2$.
From Lemma~\ref{lem:sheet-mono} we get the first estimate. For the fixed-chart
comparison and cut-off change we use Lemma~\ref{lem:sheet-compare}(a),(b). For
$r_{\rm c}\le r/16$ and $\sigma_*\le\min\{\tau_r,T/2\}$. We thus have
$\rho_1\le r/16$ and $t>T-\rho_1^2\ge T-r^2/2$ in the comparison neighbourhood
as required. For this we get the bound
\begin{equation}\label{eq:Heps-sheet}
 \int_{\cN_j(t-\sigma)}\psi_q\rho^\chi_{q,t}\,d\mu_{t-\sigma}
 \le1+\eps-3g/4,\qquad 0<\sigma\le\sigma_* .
\end{equation}
Specifically $d\le r_1$ since $r_{\rm c}\le r_M$ and $\sigma_*\le\tau_r\le\tau_0$ so
$d^2<T$. Lemma~\ref{lem:sheets}(c) provides correct local truncations. For the
density bound we have \eqref{eq:Heps-sheet} checked. The cut-off $\psi'$ is
$\le\psi_p$ for $\cN_j$ from Lemma~\ref{lem:Psi}, both are equal to $1$ in
$V_{r/4}$ by our choice of cut-offs (see Section~\ref{subsec:sheet-terminal}).
For alternatives see Proposition~\ref{prop:local-terminal}. Injectivity over
the full angle sheet is from Lemma~\ref{lem:sheets}(b).
\end{proof}

\subsection{The two-sheet theorem}\label{subsec:two-sheets}

\begin{theorem}[two planes with different Legendrian angles]\label{thm:C}
Assume (S), (F), (P) and (T). Consider the two Legendrian angles $\bar\theta_1<\bar\theta_2$
and denote $\Delta=\bar\theta_2-\bar\theta_1$. Then $(p,T)$ is not a curvature singularity
of $F$. More precisely, with $r=r_{\rm g}$, $V$, the boxes $V_\varrho$, $\cU_{\rm g}$, $\cN_j$, $\cM_j$
as in Lemma~\ref{lem:sheets} and Section~\ref{subsec:sheet-terminal}:
\begin{enumerate}[(a)]
\item (Grouping.) Every flow point in $\cU_{\rm g}$ satisfies
$\min_j|\theta-\bar\theta_j|\le\Delta/8$; the flow in $\cU_{\rm g}$ is the disjoint union of
the two sheets $\cM_1,\cM_2$, the traces of the smooth local Legendrian flows $F|_{\cN_j}$
in $\cU_{\rm g}^-$, and $\hat F$ is injective on $\cN=\cN_1\sqcup\cN_2$.
\item (Terminal regularity.) For $j=1,2$ the sheet density $\Theta'_j(p,T)$ equals $1$,
and Proposition~\ref{prop:sheet-terminal}(b) holds for $\cM_j$: there is $\varrho>0$
(the same for $j=1,2$) such that $\cM_j\cap\overline{\cC_\varrho(p,T)}$ is a single embedded
Legendrian sheet, smooth up to the time $T$, whose slices $\cM_j(t)\cap V_\varrho$ converge
smoothly on compact subsets of $V_\varrho$, as $t\to T$, to $S_j\cap V_\varrho$, where $S_j$ is the
embedded Legendrian sheet through $p$ of Proposition~\ref{prop:sheet-terminal}(b). Moreover, $|B|$ is
bounded on
$\{(y,t)\in\cN_j:\ F_t(y)\in V_\varrho,\ T-\varrho^2\le t<T\}$, and the Legendrian angle of
$S_j$ at $p$ is $\bar\theta_j$.
\item (Unique tangent flow.) Let $P_j^*\subset\C^n$ be the image of $T_pS_j\subset\cD_p$
under the projection $d(\pi\circ\Upsilon_p)_p$, $\pi(w,z)=w$, a Lagrangian plane. Then
$P_1^*\cap P_2^*=\{0\}$, and for every sequence $\lambda_i\to\infty$ the rescalings
$F^{\lambda_i}$ at $(p,T)$ converge, smoothly on compact subsets of $\Hn\times(-\infty,0)$
together with their Legendrian angles, to the union of the lifted planes
$P_j^*\times\{4|s|\bar\theta_j\}$ with the constant angles $\bar\theta_j$, $j=1,2$. In
particular, every weak contact tangent flow at $(p,T)$ is $\cP(P_1^*,P_2^*)$, and
$\mathfrak P=\{(P_1^*,P_2^*)\}$.
\item (Terminal double point.) The sheets $S_1,S_2$ meet at $p$ with
$T_pS_1\cap T_pS_2=\{0\}$, so that $T_pS_1\oplus T_pS_2=\cD_p$: the limit of the flow at
$p$ is a transverse Legendrian double point. In the chart $\Upsilon_p$ there also exist
$\varrho'\in(0,\varrho]$, $\varrho''>0$, and $\delta'>0$ such that, for each $t\in[T-\delta',T]$
and with $\cM_j(T):=S_j$, the slice $\cM_j(t)\cap V_{\varrho'}$ equals the part in $V_{\varrho'}$ of
the Legendrian graph
\[
\big\{\big(a+v_j(a,t),\ \zeta_j(a,t)\big):\ a\in P_j^*,\ |a|<\varrho''\big\},\qquad
v_j(a,t)\in JP_j^*=(P_j^*)^\perp ,
\]
where the functions $v_j,\zeta_j$ are smooth in $(a,t)$ up to $t=T$, with vanishing values $v_j(0,T)=0$, $D_av_j(0,T)=0$, and
$\zeta_j(0,T)=0$.
\item (Reeb chord.) There is a number $t_0<T$ such that, for $t\in[t_0,T)$, the projections
$\pi\Upsilon_p$ of the two slices $\cM_j(t)\cap V_{\varrho'}$ have exactly one common point $w(t)$,
which depends smoothly on $t$ and converges to $0$ when $t\to T$. Also, the Reeb orbit
$\Upsilon_p^{-1}(\{w(t)\}\times\R)$ meets each $\cM_j(t)\cap V_{\varrho'}$ in exactly one point
$X_j(t)=F_t(y_j(t))$ with $y_j(t)\in\cN_j(t)$. The Reeb segment $\gamma_t$ running from
$X_1(t)$ to $X_2(t)$ is a Reeb chord of $F_t(\Sigma)$ whose $\eta$-action $A(t)$, given
by $F_t(y_2(t))=\mathrm{Fl}^\xi_{A(t)}(F_t(y_1(t)))$, is a smooth function on $[t_0,T)$, converges to $0$
for $t\to T$, and satisfies
\begin{equation}\label{eq:action}
A'(t)=2\big(\theta(y_1(t),t)-\theta(y_2(t),t)\big)\longrightarrow-2\Delta,\qquad
A(t)=2\Delta\,(T-t)+o(T-t)\qquad(t\to T).
\end{equation}
In particular, $A(t)>0$ for $t$ sufficiently close to $T$: the chord goes from the lower sheet, of
angle $\bar\theta_1$, to the upper one, of angle $\bar\theta_2$. (Here and in the proof, the notation
$a\in P_j^*$ stands for graph coordinates over $P_j^*$ and $y\in\Sigma$ for parameter points; note that the symbol $x$
is used only for the base coordinates of the chart of
Proposition~\ref{prop:sheet-terminal}(b).)
\end{enumerate}
\end{theorem}
\begin{proof}
\emph{(a)} is Lemma~\ref{lem:sheets}.

\emph{(b): The sheet densities.} Fix $j$, and let $k$ denote the other index. Choose
$\varpi_j\in C^2(\R)$ such that $0\le\varpi_j\le1$, $\varpi_j=1$ on
$[\bar\theta_j-\Delta/8,\bar\theta_j+\Delta/8]$, and $\varpi_j=0$ outside
$(\bar\theta_j-\Delta/4,\bar\theta_j+\Delta/4)$. By Lemma~\ref{lem:sheets}(a), for
$t\in(T-r^2,T)$ and $y\in\cN(t)$, we have $\varpi_j(\theta(y,t))=1$ when
$y\in\cN_j(t)$ and $\varpi_j(\theta(y,t))=0$ when $y\in\cN_k(t)$. Thus, for
$t\in[T-\tau_r,T)$ (the range $0<T-t\le\tau_r$ on which
\eqref{eq:sheet-density} defines $\Theta'_{j;p,T}(T-t)$),

\[
\int\psi_p\,\varpi_j(\theta)\,\rho^\chi_{p,T}\,d\mu_t-\Theta'_{j;p,T}(T-t)
=\int_{\Sigma\setminus\cN(t)}\psi_p\varpi_j(\theta)\rho^\chi_{p,T}\,d\mu_t
+\int_{\cN_j(t)}(\psi_p-\psi')\rho^\chi_{p,T}\,d\mu_t .
\]

The first integral is bounded above by the contribution to $\Theta^\chi_{p,T}(T-t)$ from outside
$V$, while the modulus of the second is bounded by the contribution from outside $V_{r/4}$
(since $\psi_p=\psi'=1$ on $V_{r/4}$). Both contributions tend to $0$ as $t\to T$, by
the tail estimate (\LR{6.5}). By \cite[Corollary~4.7]{PaperI}, applied to the functional
$\cL_{p,T}$ on $C^2(\R)$ recalled at the beginning of Section~\ref{sec:twoplanes}, the left-hand
integral converges to
$\cL_{p,T}(\varpi_j)=\sum_lm_l\varpi_j(\bar\theta_l)=\varpi_j(\bar\theta_j)=1$, since under
(P) the angle measure is $\delta_{\bar\theta_1}+\delta_{\bar\theta_2}$. Consequently,
$\Theta'_j(p,T)=1<1+\eps$, and Proposition~\ref{prop:sheet-terminal} applies. Case (a) of that
proposition is excluded because $\Theta'_j(p,T)\ne0$.

Taking $\varrho$ to be the smaller of the two radii $\varrho_1,\varrho_2$ supplied by
Proposition~\ref{prop:sheet-terminal} for $j=1,2$ yields (b), apart from the value of the angle
at $p$, which is established in (c). Indeed, each conclusion of
Proposition~\ref{prop:sheet-terminal}(b) remains valid upon reducing the radius to
$\varrho\le\varrho_j$. The closed cylinder $\overline{\cC_\varrho(p,T)}$ is contained in
$\overline{\cC_{\varrho_j}(p,T)}$, and hence lies in the same region of the same chart. The
graph representation is restricted to this cylinder, with the same functions, $T'$, and domain
$s<T'$. Also, $V_\varrho\subset V_{\varrho_j}$ and $T-\varrho^2\ge T-\varrho_j^2$.
Furthermore,
$\overline{\cC_\varrho(p,T)}\cap\{t<T\}
=\overline{V_\varrho}\times[T-\varrho^2,T)\subset
V\times(T-r^2,T)=\cU_{\rm g}^-$ for both radii, since $\varrho\le r/100$.

\emph{(c): graph representation over $P_j^*$.} By (b), around $(p,T)$ the set
$\cM_j\cup(S_j\times\{T\})$ is described, in the chart $\tilde U\Lambda_{Y_0,r_{\mathrm{adm}}}$ of
Proposition~\ref{prop:sheet-terminal}(b), as the graph of $(u,\zeta)$ over
$\{|x|<\frac12,\ -\frac14<s\le T'\}$. This describes an embedded $(n+1)$-manifold with boundary
$S_j\times\{T\}$, smooth up to the boundary, on which the time function has no critical
points. After a smooth continuation of $u,\zeta$ across $s=T'$, it is the restriction to $s\le T'$
of a smooth manifold without boundary. $S_j$ being Legendrian implies that $T_pS_j\subset\cD_p$,
and the projection $d(\pi\Upsilon_p)_p$ is injective on $\cD_p$ (Fact~\LR{2.1}(i)),
so $P_j^*$ is an $n$-plane. Furthermore, it is Lagrangian for $\omega_0$. Indeed, since $S_j$ is Legendrian, the
pull-back of $\eta$ to $S_j$ vanishes identically, and then so does the pull-back of
$d\eta$, i.e.\ $d\eta=0$ on $T_pS_j$. In our local chart, $\eta=\frac12dz+\beta_p$ with $\beta_p$ a
$1$-form in $w$ alone, which means that $d\eta=\pi^*d\beta_p$. Moreover, we have $d\beta_p=d\overline\beta=\omega_0$ at
$w=0$, because $|\partial(\beta_p-\overline\beta)|\le C|w|^2$ (Fact~\LR{2.1}(i)).
Consequently, $\omega_0$ vanishes on $d(\pi\Upsilon_p)_p(T_pS_j)=P_j^*$.

Let
$\mathrm{pr}_j\colon\C^n\to P_j^*$ be the
orthogonal projection and set $\Pi_j\colon(q',t)\mapsto(\mathrm{pr}_j\pi\Upsilon_p(q'),t)$
on the manifold under consideration. Then its differential at $(p,T)$ maps $T_pS_j$ isomorphically onto $P_j^*$
and the time direction to a vector with $t$-component $1$; therefore it is an isomorphism. Using the inverse function theorem in the extended manifold, one obtains $\varrho'$,
$\varrho''$, $\delta'$ and a smooth parametrization $(a,t)\mapsto(a+v_j(a,t),\zeta_j(a,t))$,
$a\in P_j^*$, $|a|<\varrho''$, $t\in[T-\delta',T]$, of a neighbourhood of $(p,T)$ in
$\cM_j\cup(S_j\times\{T\})$ containing $(V_{\varrho'}\times[T-\delta',T])\cap(\cM_j\cup S_j\times\{T\})$.
In this parametrization $v_j(a,t)\in(P_j^*)^\perp=JP_j^*$ (for a Lagrangian plane $P$, $P^\perp=JP$). The slice at
the time $t$ is the Legendrian graph over $P_j^*$ stated in (d). At $(0,T)$:
$v_j(0,T)=0$ and $\zeta_j(0,T)=0$ because $\Upsilon_p(p)=0$, and $D_av_j(0,T)=0$ because
$T_pS_j$ projects onto $P_j^*$. Therefore the statement of (d), except for the transversality, follows from the above.

\emph{Two Taylor bounds.} For $a\in P_j^*$ and $t\in[T-\delta',T]$, smoothness up to $t=T$ and the values at $(0,T)$ give
\begin{equation}\label{eq:v-taylor}
|v_j(a,t)|\le C\big((T-t)+|a|^2\big),\qquad |D_av_j(a,t)|\le C\big((T-t)+|a|\big).
\end{equation}

We have $d\zeta_j=-2\beta_p(dw)$ for $w=a+v_j$ along the slice, since it is Legendrian.
We have $\beta_p=\overline\beta+O(|w|^3)$, with $\overline\beta_w(W)=\frac12\omega_0(w,W)$ (Fact~\LR{2.1}(i)).
Since $P_j^*$ is Lagrangian, $\omega_0(a,e)=0$ for a unit vector $e\in P_j^*$.
Therefore
\[
D_a\zeta_j\cdot e=-\omega_0\big(a+v_j,\ e+D_av_j\,e\big)+O(|w|^3)
=-\omega_0(a,D_av_je)-\omega_0(v_j,e)-\omega_0(v_j,D_av_je)+O(|w|^3),
\]
and \eqref{eq:v-taylor} shows
\begin{equation}\label{eq:zeta-taylor}
|D_a\zeta_j(a,t)|\le C\big((T-t)+|a|^2\big),\qquad
|\zeta_j(a,t)-\zeta_j(0,t)|\le C|a|\big((T-t)+|a|^2\big).
\end{equation}

Now, we consider the height above $a=0$. At $t<T$, we let $\bar y_j(t)\in\cN_j(t)$ be the parameter point
for
$Y_j(t):=\Upsilon_p^{-1}(v_j(0,t),\zeta_j(0,t))$. The map $t\mapsto \bar y_j(t)$ is smooth because
$\hat F|_{\cN_j}$ is an embedding of $\cN_j$ onto $\cM_j$.
According to Fact~\LR{2.1}(ii), we have $\partial_tz_p=dz_p(H)-4\theta$ along the flow, and $dz_p(W)=-2\beta_p(W)$
for a horizontal $W$. Thus
\[
\frac{d}{dt}\zeta_j(0,t)=\frac{d}{dt}z_p\big(F_t(\bar y_j(t))\big)=-4\theta(\bar y_j(t),t)+dz_p(H)+dz_p\big(dF_t(\dot{\bar y}_j)\big),
\]
Since $|dz_p(H)|\le C|w||H|$ and $|dz_p(dF_t(\dot{\bar y}_j))|\le C|w||dF_t(\dot{\bar y}_j)|$ in $Y_j(t)$,
where $|w|=|v_j(0,t)|\le C(T-t)$,
we have
Let $\dd(Y_j(t),t)\ge(T-t)^{1/2}$. Then, according to Proposition~\ref{prop:curv-bound}(b),
we have $|H|\le\sqrt n|B|\le C(T-t)^{-1/2}$.
Additionally, $dF_t(\dot{\bar y}_j)=\dot Y_j-\partial_tF$. We have a bound
for $\dot Y_j$ (smoothness to $T$). We have $|\partial_tF|\le|H|+2C_\theta$.
Hence $|dF_t(\dot{\bar y}_j)|\le C(T-t)^{-1/2}$.
Therefore
\begin{equation}\label{eq:height-rate}
\frac{d}{dt}\zeta_j(0,t)=-4\theta(\bar y_j(t),t)+O\big((T-t)^{1/2}\big)\qquad(t\to T).
\end{equation}
For the angle $\theta$, we have smoothness up to $s=T'$ in the graph of Proposition~\ref{prop:sheet-terminal}(b).
And $Y_j(t)\to p$. Let $\theta_j^*$ be the value of the angle at $(p,T)$ or the Legendrian angle for $S_j$
at $p$. Then $\theta(\bar y_j(t),t)\to\theta_j^*$.
With $\zeta_j(0,T)=0$, we have
\begin{equation}\label{eq:height-zero}
\zeta_j(0,t)=4\theta_j^*(T-t)+o(T-t),\qquad \partial_t\zeta_j(0,T)=-4\theta_j^*\ \text{(one-sided)}.
\end{equation}
Also $|\theta_j^*-\bar\theta_j|\le\Delta/8$ as a limit of angles in points of $\cN_j$ (Lemma~\ref{lem:sheets}(a)).

\emph{Convergence of the rescaled sheets.} Fix arbitrary constants $\bar S>0$ and $R>0$ (the
fixed $S_0=4$ of the weak contact tangent flows plays no role in this setting), and consider rescalings as
$\lambda\to\infty$. For $\lambda$ large, $\lambda^2\ge\bar S/\min\{\delta',\tau_0,T\}$ and
$\lambda\varrho''\ge2R$. For $s\in[-\bar S,0]$ the time is taken to be $t:=T+\lambda^{-2}s$. Then
$t\in[T-\delta',T]$, $\tau:=T-t=\lambda^{-2}|s|\le\bar S\lambda^{-2}$, and for $s<0$ the
rescaling $F^\lambda_s$ is well defined. Within the rescaled
chart $\delta_\lambda\Upsilon_p$ the slice $\cM_j(t)\cap V_{\varrho'}$ (with $\cM_j(T)=S_j$) is the graph
\[
a'\longmapsto\big(a'+\lambda v_j(a'/\lambda,t),\ \lambda^2\zeta_j(a'/\lambda,t)\big),\qquad a'\in P_j^*,\ |a'|<\lambda\varrho'',
\]
intersected with the rescaled $V_{\varrho'}$, which exhausts $\Hn$. Denote
$\tilde v(a',s):=\lambda v_j(a'/\lambda,t)$ and $\tilde\zeta(a',s):=\lambda^2\zeta_j(a'/\lambda,t)$
for $|a'|\le R$ and $s\in[-\bar S,0]$. Then $|a'/\lambda|\le R/\lambda\le\varrho''/2$, and
$(a'/\lambda,t)\to(0,T)$ uniformly in such $(a',s)$. All derivatives of the smooth functions $v_j,\zeta_j$ are
bounded on the compact set $\{|a|\le\varrho''/2\}\times[T-\delta',T]$, by smoothness up to $t=T$.
From \eqref{eq:v-taylor} it follows that
\begin{gather*}
|\tilde v|\le C\lambda^{-1}(|s|+|a'|^2),\qquad
D_{a'}\tilde v=(D_av_j)(a'/\lambda,t)\to D_av_j(0,T)=0,\\
D^m_{a'}\tilde v=\lambda^{1-m}(D_a^mv_j)(a'/\lambda,t)\to0\ (m\ge2),\qquad
\partial_s\tilde v=\lambda^{-1}(\partial_tv_j)(a'/\lambda,t)\to0 .
\end{gather*}
With regard to the height, we express the remainder in \eqref{eq:height-zero} as
$\zeta_j(0,t)-4\theta_j^*(T-t)=\tau\,\epsilon_j(\tau)$ with $\epsilon_j(\tau)\to0$ as
$\tau\downarrow0$. Then
$\lambda^2|\tau\,\epsilon_j(\tau)|=|s|\,|\epsilon_j(\tau)|\le\bar S\sup_{0<\tau'\le\bar S\lambda^{-2}}|\epsilon_j(\tau')|\to0$
uniformly for $s\in[-\bar S,0]$. With \eqref{eq:zeta-taylor} this gives
\begin{gather*}
\tilde\zeta=4|s|\theta_j^*+o(1)+O\big(\lambda^{-1}|a'|(|s|+|a'|^2)\big),\qquad
D_{a'}\tilde\zeta=\lambda(D_a\zeta_j)(a'/\lambda,t)=O\big(\lambda^{-1}(|s|+|a'|^2)\big),\\
D^2_{a'}\tilde\zeta=(D_a^2\zeta_j)(a'/\lambda,t)\to D^2_a\zeta_j(0,T)=0,\qquad
D^m_{a'}\tilde\zeta=\lambda^{2-m}(D^m_a\zeta_j)(a'/\lambda,t)\to0\ (m\ge3),\\
\partial_s\tilde\zeta=(\partial_t\zeta_j)(a'/\lambda,t)\to\partial_t\zeta_j(0,T)=-4\theta_j^* ,
\end{gather*}
where $D^2_a\zeta_j(0,T)=0$ because $D_a\zeta_j(\cdot,T)=O(|a|^2)$ by
\eqref{eq:zeta-taylor}. For the mixed derivatives of the above expressions we have
$\partial_s^kD^m_{a'}\tilde v=\lambda^{1-m-2k}(\partial_t^kD^m_av_j)(a'/\lambda,t)$ and
$\partial_s^kD^m_{a'}\tilde\zeta=\lambda^{2-m-2k}(\partial_t^kD^m_a\zeta_j)(a'/\lambda,t)$. Since the
power of $\lambda$ here is negative, these terms also converge uniformly to $0$, with the exception of the terms with
$(m,k)\in\{(0,0),(1,0)\}$ for $\tilde v$ and $(m,k)\in\{(0,0),(1,0),(2,0),(0,1)\}$ for
$\tilde\zeta$, which are the cases displayed above. Likewise the Legendrian angle
$\theta(a'/\lambda,t)$ of the sheet at the graph point over $a'/\lambda$, which is smooth up to $T$,
converges to $\theta_j^*$, and its derivatives in $(a',s)$ carry negative powers
of $\lambda$ and tend to $0$. All these limits are uniform in $|a'|\le R$ and
$s\in[-\bar S,0]$, and no step uses a bound on $\bar S$. With the value at $s=0$ given by the rescaled terminal sheet $\delta_\lambda\Upsilon_p(S_j)$, the graph functions $(\tilde v,\tilde\zeta)$ converge to $(0,4|s|\theta_j^*)$ in $C^m(\{|a'|\le R\}\times[-\bar S,0])$ for every $m$, $R$ and $\bar S$. For $s<0$, these graphs are the rescaled slices of sheet $j$. They converge smoothly on compact subsets of $\Hn\times(-\infty,0)$ to $P_j^*\times\{4|s|\theta_j^*\}$, with Legendrian angle converging to $\theta_j^*$. By Fact~\LR{2.1}(iii), the rescaled structures converge to the model structure, whose metric on a horizontal plane is $g_0$.

\emph{Identification of the tangent flows and of the angles.} Let $\lambda_i\to\infty$
and fix $s<0$. For a compact set $\cK\subset\Hn$ and every sufficiently large $i$, the points of the rescaled flow
$F^{\lambda_i}_s$ in $\cK$ are the rescaled flow points of $\cU_{\rm g}$ at the time
$T+\lambda_i^{-2}s$ which lie in $\delta_{\lambda_i}\Upsilon_p(V_{\varrho'})$. In light of
Lemma~\ref{lem:sheets}(c), these points lie on the two rescaled sheets. Therefore, the convergence demonstrated above is
the smooth convergence of $F^{\lambda_i}$ on compact subsets of $\Hn\times(-\infty,0)$ to
the union of the lifted planes $P_j^*\times\{4|s|\theta_j^*\}$ with the angles $\theta_j^*$.
Thus the measures $\mu^{\lambda_i}_s$, $\fm^{\lambda_i}_s$ converge weakly to
$\sum_j\cH^n\llcorner P_j^*\times\delta_{4|s|\theta_j^*}$ and
$\sum_j(\cH^n\llcorner P_j^*\times\delta_{4|s|\theta_j^*})\otimes\delta_{\theta_j^*}$. Every
weak contact tangent flow at $(p,T)$ is the above limit, with each plane having vertex
density $1$. Then \cite[Corollary~4.7(b)]{PaperI} identifies its angle measure
$\delta_{\theta_1^*}+\delta_{\theta_2^*}$ with $\nu_{p,T}=\delta_{\bar\theta_1}+\delta_{\bar\theta_2}$.
The inequalities $|\theta_j^*-\bar\theta_j|\le\Delta/8<\Delta/2$ then imply that $\theta_j^*=\bar\theta_j$,
completing the proof of (b). Any weak contact tangent flow must be $\cP(P_1^*,P_2^*)$ in this case, so
$\mathfrak P=\{(P_1^*,P_2^*)\}$. Thus (T) yields $P_1^*\cap P_2^*=\{0\}$, proving (c).

\emph{(d).} The equality $T_pS_1\cap T_pS_2=\{0\}$ comes from $P_1^*\cap P_2^*=\{0\}$, since the projection
is injective on $\cD_p$. By dimension, $T_pS_1\oplus T_pS_2=\cD_p$. The graph
representation was obtained in the proof of (c).

\emph{(e).} In the chart in (d), $\cM_j(t)\cap V_{\varrho'}$ is the part of the graph of
the function $a\mapsto(G_j(a,t),\zeta_j(a,t))$ in $V_{\varrho'}$ over $\{a\in P_j^*:\ |a|<\varrho''\}$
with $G_j(a,t):=a+v_j(a,t)$. The functions $G_j(\cdot,t)$ are injective because
$\mathrm{pr}_jG_j(a,t)=a$.
Let
\[
\Xi(a_1,a_2,t):=G_1(a_1,t)-G_2(a_2,t)\in\C^n,\qquad a_j\in P_j^*,\ |a_j|<\varrho'',\ t\in[T-\delta',T],
\]
be smooth up to $t=T$ (smoothly extended to $t>T$) with $\Xi(0,0,T)=0$ and
$D_{(a_1,a_2)}\Xi(0,0,T)=(\iota_1,-\iota_2)\colon P_1^*\oplus P_2^*\to\C^n$ for inclusions
$\iota_j$. This differential is an isomorphism as $P_1^*\cap P_2^*=\{0\}$ with total dimension
$2n$. So, by implicit function theorem, there are $t_1<T$, neighbourhood $W$
in $P_1^*\times P_2^*$ of $(0,0)$ and smooth functions $a_1(t),a_2(t)$, $t\in[t_1,T]$,
with $a_j(T)=0$ such that $\Xi(a_1,a_2,t)=0$ for $(a_1,a_2)\in W$
is true if and only if $(a_1,a_2)=(a_1(t),a_2(t))$. With smaller $\varrho'$ we can have
$\{|a_1|<\varrho'\}\times\{|a_2|<\varrho'\}\subset W$ (still (d)), and we write
$w(t):=G_1(a_1(t),t)=G_2(a_2(t),t)$ and $X_j(t):=\Upsilon_p^{-1}(w(t),\zeta_j(a_j(t),t))$ as the
point in the graph $j$ over $a_j(t)$. We have $a_j(t)\to0$, $w(t)\to0$ and
$X_j(t)\to p$ as $t\to T$. So there exists $t_0\in[t_1,T)$ such that
$X_j(t)\in V_{\varrho'}$ for $t\in[t_0,T)$, $j=1,2$. Then the point $w(t)$ is in both
projected slices $\pi\Upsilon_p(\cM_j(t)\cap V_{\varrho'})$. And vice versa, a common point $w$ in
both projected slices has $w=G_1(a_1,t)=G_2(a_2,t)$ and points
$(G_j(a_j,t),\zeta_j(a_j,t))\in\Upsilon_p(V_{\varrho'})$ so that
$|a_j|=|\mathrm{pr}_jw|\le|w|<\varrho'$, therefore $(a_1,a_2)\in W$ and $w=w(t)$. So the Reeb
orbit $\Upsilon_p^{-1}(\{w(t)\}\times\R)$ (Fact~\LR{2.1}(i), $\xi=2\partial_z$) intersects $\cM_j(t)\cap V_{\varrho'}$ precisely at $X_j(t)$, by injectivity of $G_j(\cdot,t)$.
Let $y_j(t)\in\cN_j(t)$ be the parameter point with $X_j(t)=F_t(y_j(t))$. It depends smoothly on $t<T$
(because $\hat F|_{\cN_j}$ is an embedding on $\cM_j$). The vertical line segment $\gamma_t$ joining
$X_1(t)$ and $X_2(t)$ is a Reeb segment with end points on $F_t(\Sigma)$
(so it is a Reeb chord).
We have $F_t(y_2(t))=\mathrm{Fl}^\xi_{A(t)}(F_t(y_1(t)))$ and
\[
A(t)=\tfrac12\big(\zeta_2(a_2(t),t)-\zeta_1(a_1(t),t)\big),
\]
since the Reeb flow for time $A$ increases $z$ by $2A$. Hence $A$ is smooth on $[t_0,T)$ and continuous
on $[t_0,T]$ and we get $A(T)=\frac12(\zeta_2(0,T)-\zeta_1(0,T))=0$. Due to \cite[Corollary~4.8, (4.6)]{PaperI} at time instances $t\in[t_0,T)$,
$A'(t)=2(\theta(y_1(t),t)-\theta(y_2(t),t))$. As $t\to T$, $X_j(t)\to p$ in sheet $j$. Then, $\theta$ being continuous up to $T$ on that sheet, by (c), $\theta(y_j(t),t)\to\theta_j^*=\bar\theta_j$. It follows that $A'(t)\to2(\bar\theta_1-\bar\theta_2)=-2\Delta$. From the integration formula for $A'$
on time segment $(t,T]$, we infer
\[
A(t)=\int_t^T2\big(\theta(y_2(\tau),\tau)-\theta(y_1(\tau),\tau)\big)\,d\tau=2\Delta(T-t)+o(T-t),
\]
It is equality~\eqref{eq:action}. Especially $A(t)>0$ for $t$ near enough to $T$.

\emph{No curvature singularity.} By parts (a) and (b), all flow points belonging to \(V_\varrho\times [T-\varrho^2,T)\) lie in one of the sheets, on which \(|B|\) is bounded. Hence, \(\sup_{y\in F_t^{-1}(V_\varrho)} |B|(y,t)\) stays bounded, so that \(p\) is not a curvature singularity at time \(T\).
\end{proof}

\subsection{Type~I singularities}\label{subsec:Cprime}

\begin{corollary}[two-plane tangent flows at Type~I curvature singularities]\label{cor:Cprime}
Assume (S), (F) and the Type~I bound (I) of \cite[\S2.2]{PaperI}. Let also \(M\) be \(\eta\)-Einstein with the constant \(K\) of (F), as in Corollary~\LR{6.4}, and let \(p\) be a curvature singularity of \(F\) at \(T\). Then we have \(\Theta^\chi(p,T)\in\Z_{\ge2}\). Every weak contact tangent flow at \((p,T)\) is the limit of a subsequence of the rescalings as in \cite[Theorem~5.5]{PaperI}, and is the union of a finite number of lifted planes \(P_k\times\{4|s|\bar\theta'_k\}\), \(k=1,\dots,N'\), with multiplicities \(m'_k\in\N\). Here the index \(k\) labels the planes, and distinct planes may have the same Legendrian angle. The sum of all these multiplicities equals the density, \(\sum_{k=1}^{N'}m'_k=\Theta^\chi(p,T)\). In the notation of \eqref{eq:weak-form}, \(\bar\theta_1<\dots<\bar\theta_N\) are the distinct values among the \(\bar\theta'_k\). The cone \(\cC_j\) is the union of the planes \(P_k\) with \(\bar\theta'_k=\bar\theta_j\), counted with their multiplicities, and its vertex density is \(m_j=\sum_{k:\,\bar\theta'_k=\bar\theta_j}m'_k\). Exactly one of the following is true.
\begin{enumerate}[(i)]
\item \(\Theta^\chi(p,T)\ge3\).
\item \(\Theta^\chi(p,T)=2\) and \(\nu_{p,T}=2\delta_{\bar\theta}\). Here every weak contact tangent flow is formed by two planes with the same Legendrian angle \(\bar\theta\), at the same height \(4|s|\bar\theta\) (one plane of multiplicity two, or two distinct planes).
\item \(\Theta^\chi(p,T)=2\) and \(\nu_{p,T}=\delta_{\bar\theta_1}+\delta_{\bar\theta_2}\) with \(\bar\theta_1\ne\bar\theta_2\). Here every weak contact tangent flow is a two-plane configuration \(\cP(P_1',P_2')\) with these angles, and at least one of these tangent flows is not transverse, that is, its planes satisfy \(P_1'\cap P_2'\ne\{0\}\).
\end{enumerate}
In particular, the following cannot happen together: some weak contact tangent flow at \((p,T)\) consists of two multiplicity-one planes with different Legendrian angles, and every weak contact tangent flow at \((p,T)\) is transverse.
\end{corollary}
\begin{proof}
By Corollary~\LR{6.4}, $\Theta^\chi(p,T)$ is an integer $\ge2$, and for every sequence of scales a subsequence of the rescalings converges, as in \cite[Theorem~5.5]{PaperI}, to a finite union of lifted planes $P_k\times\{4|s|\bar\theta'_k\}$ with multiplicities $m'_k$ and
$\sum_km'_k=\Theta^\chi(p,T)$. For a sequence of scales defining a weak contact tangent flow, this further subsequence
has the same weak limit. Smooth convergence on compact sets implies that the limit
measure coincides with the measure of the union of planes. We group the planes according to their height, as in the proof of Corollary~\LR{6.4}.
Let $\bar\theta_1<\dots<\bar\theta_N$ be the distinct values of
$\bar\theta'_1,\dots,\bar\theta'_{N'}$. The measure of the limit for $s<0$ is
$\mu_s=\sum_km'_k\,\cH^n\llcorner(P_k\times\{4|s|\bar\theta'_k\})$. The heights $4|s|\bar\theta_j$ are distinct. Comparing with \eqref{eq:weak-form} height by height, we see that the angles in
\eqref{eq:weak-form} are these $\bar\theta_j$ and that
$\|\cC_j\|=\sum_{k:\,\bar\theta'_k=\bar\theta_j}m'_k\,\cH^n\llcorner P_k$. Since each $P_k$ is a linear
subspace, of density $1$ at the origin, the vertex density of $\cC_j$ is
$m_j=\sum_{k:\,\bar\theta'_k=\bar\theta_j}m'_k$ and $\sum_jm_j=\sum_km'_k$. The total multiplicity is $\Theta^\chi(p,T)$ by
\cite[Corollary~4.7]{PaperI} because the total mass of the angle measure
$\nu_{p,T}=\sum_jm_j\delta_{\bar\theta_j}$ is $\Theta^\chi(p,T)$. For $\Theta^\chi(p,T)=2$ we have either $\nu_{p,T}=2\delta_{\bar\theta}$ (this is (ii) by \eqref{eq:weak-form}: all planes $P_k$
have the same angle $\bar\theta$ and $\sum_km'_k=2$) or
$\nu_{p,T}=\delta_{\bar\theta_1}+\delta_{\bar\theta_2}$ with
$\bar\theta_1\ne\bar\theta_2$. In the latter case every weak contact tangent flow has precisely two cones, each of vertex density $1$. Hence it is a two-plane configuration
(\cite[Proposition~5.7(a)]{PaperI}, whose argument applies verbatim), so (P) holds. If all of them were transverse, then (T) would hold, and Theorem~\ref{thm:C} would contradict the assumption that $p$ is
a curvature singularity. This is (iii), and the three cases are mutually exclusive. As for the last sentence
in the corollary, if its first condition is true, then $\Theta^\chi(p,T)=2$ and $\nu_{p,T}=\delta_{\bar\theta_1}+\delta_{\bar\theta_2}$,
$\bar\theta_1\ne\bar\theta_2$ (\cite[Corollary~4.7]{PaperI}), hence (iii) is true, and some weak
contact tangent flow is not transverse.
\end{proof}

\begin{remark}\label{rem:C}
(1) When \(n=1\), any two distinct lines through the origin in \(\C\) are transverse. Thus, in case (iii) of Corollary~\ref{cor:Cprime}, some weak contact tangent flow consists of one line, taken at the two heights \(4|s|\bar\theta_1\) and \(4|s|\bar\theta_2\) with the two different angles.

(2) Theorem~\ref{thm:C} assumes only (S) and (F) on the flow, besides (P) and (T). The Type~I hypothesis and the \(\eta\)-Einstein condition are used in Corollary~\ref{cor:Cprime} only via Corollary~\LR{6.4} and \cite[Theorem~5.5]{PaperI}.

(3) The asymptotics \eqref{eq:action} of the action uses that the two sheets meet at one and the same point \(p\) of the contact manifold, hence \(A(T)=0\). The derivative formula in \cite[Corollary~4.8]{PaperI} alone determines the function \(A(\cdot)\) only up to an additive constant.

(4) Hypothesis (T) is used in two places. The first is Lemma~\ref{lem:other-plane}, where the uniform transversality constant \(c_T\) controls the density of the whole flow at the scale \(\delta\,\dd^2\) about a point of one sheet. The second is Theorem~\ref{thm:C}(c)--(e). Angle grouping and terminal regularity of each sheet use only the consequences of Proposition~\ref{prop:scale-density}. In Section~\ref{subsec:one-transverse}, hypothesis (T) is derived from the hypothesis (P$_\perp$) on a single tangent flow; see Theorem~\ref{thm:one-transverse}. This derivation uses Lemma~\ref{lem:bands}(a) and Corollary~\LR{2.16}, but none of Lemma~\ref{lem:other-plane}, Propositions~\ref{prop:scale-density}--\ref{prop:curv-bound} or Lemmas~\ref{lem:grouping}--\ref{lem:sheets}. Theorem~\ref{thm:C} is applied only after (T) has been derived.

(5) Theorem~\ref{thm:C} does not cover two transverse planes with the same Legendrian angle. See Remark~\ref{rem:one-transverse-lag}(1) for the corresponding Lagrangian situation and the literature on it.
\end{remark}

\subsection{One transverse tangent flow suffices}\label{subsec:one-transverse}

The hypothesis (T) of Theorem~\ref{thm:C} is concerned with all weak contact tangent flows at $(p,T)$. In this subsection, we show that it suffices to know one transverse tangent flow. From Sections~\ref{subsec:scale-density}--\ref{subsec:sheets}, this proof relies only on the model computation of Lemma~\ref{lem:gauss-plane} and the notation $\omega_E$ of Section~\ref{subsec:scale-density}. The argument requires neither Lemma~\ref{lem:other-plane}, nor Propositions~\ref{prop:scale-density} and~\ref{prop:curv-bound}, nor Lemmas~\ref{lem:grouping} and~\ref{lem:sheets}, which, in turn, require (T). Instead of the scale of the distance to $(p,T)$, we use the single scale of the given sequence.

At one rescaled time we split the flow in a fixed box into two parts, according to the height bands of Lemma~\ref{lem:bands}(a) near the time axis and the transversality of the two given planes in an annulus. The curvature bound in the annulus given by Corollary~\LR{2.16} prevents parameter points from entering the inner region from the outside, so that the two parts are local flows near $(p,T)$. Each part has density at most $1+\eps/2$ at $(p,T)$. Proposition~\ref{prop:piece-terminal} uses Proposition~\ref{prop:local-terminal} to prove that each part is either empty near $(p,T)$ (density $0$) or a sheet smooth up to the time $T$ (density at least $1$). The two densities add up to the density $\Theta^\chi(p,T)=2$ of the flow, and each is less than $2$, so neither is $0$. Hence both parts are sheets, and the rescalings of the two terminal sheets identify every tangent flow with the given one. Only then is Theorem~\ref{thm:C} used.

In all that follows in this subsection, conditions (S), (F) are assumed, together with the following one:
\begin{enumerate}
\item[(P$_\perp$)] there is a sequence $\lambda_i\to\infty$ along which the rescalings at
$(p,T)$ converge, for all $s\in[-4,0)$, to a two-plane configuration $\cP(P_1,P_2)$
(in the sense of \cite[Definition~4.1]{PaperI}, with $S_0=4$), where
$P_1\cap P_2=\{0\}$, both planes have multiplicity one, and the Legendrian angles satisfy
$\bar\theta_1<\bar\theta_2$.
\end{enumerate}
Then (P) holds true, while any weak contact tangent flow at $(p,T)$
is a two-plane configuration $\cP(P_1',P_2')$ with the same angles
(\cite[Proposition~5.7(a)]{PaperI}).
Furthermore, $\nu_{p,T}=\delta_{\bar\theta_1}+\delta_{\bar\theta_2}$ and $\Theta^\chi(p,T)=2$
(\cite[Corollary~4.7]{PaperI}).
Fix $\Delta:=\bar\theta_2-\bar\theta_1>0$.
Let $(\hat w,\hat z)$ be the coordinates of the rescaled chart $\delta_\lambda\Upsilon_p$, let
$s=\lambda^2(t-T)$ denote rescaled time, and denote by $F^\lambda_s$ the rescaled flow,
by $L_j(s):=P_j\times\{4|s|\bar\theta_j\}$ the lifted planes, and, for $\kappa>0$,
\[
W_\kappa:=\{|\hat w|<\kappa,\ |\hat z|<\bb^2\kappa^2\}=\delta_\kappa(W_1)\subset\Hn ;
\]
here $\kappa$ means merely the dilation radius of the box, used below
for $\kappa=\Kb$ and $\kappa=2\Kb$; it is different
from the constant $\kappa_\theta$ of (\LR{3.6}).
The box constant $\Kb$ below is unrelated to the constant $K$ of (F).
All limits $i\to\infty$ are taken along the sequence of (P$_\perp$), and ``$i$ large'' refers to it.

\emph{Constants.} The constants are chosen in the order below.
\begin{enumerate}[(1)]
\item Choose $\eps=\eps(n,a,\frac12,C_\theta)\in(0,\frac12]$ and $C\ge3$ as the constants in
Theorem~\LR{2.15} for $\alpha=\frac12$. Let $C'$ be the constant in Corollary~\LR{2.16}, and set
$\eps_0:=\eps/2$.
\item Choose $c_\perp\in(0,1]$ so that $\max_{j=1,2}\dist(w,P_j)\ge c_\perp|w|$ for every
$w\in\C^n$. Such a number exists as $P_1\cap P_2=\{0\}$ and the unit sphere is compact.
\item Choose $R\ge8$ so large that $e^{-c_\perp^2R^2/512}\le\eps_0/4$ and
$E_{\rm cut}(R)\le\eps_0/4$. Here $E_{\rm cut}(R)$ is defined in \eqref{eq:Ecut} below
and depends only on $n$, $a$, $c_\chi$, $D_0$, a fixed cut-off profile and $R$.
\item Set $C_{\rm b}:=2R^2$ and $\eps_{\rm b}:=\min\{1,\Delta/(2C_{\rm b})\}$. On the region
$\{|\hat w|^2\le C_{\rm b}|s|\}$, Lemma~\ref{lem:bands}(a) and the interval computation of
\cite[Proposition~5.7(b)]{PaperI} show that the two height bands at the rescaled time $s$
have half-width at most $\eps_{\rm b}C_{\rm b}|s|\le\Delta|s|/2$ and are disjoint.
\item Set $\eta:=\min\{c_\perp R/8,\ \Delta/8\}$.
\item Set $C_{\rm speed}:=6\sqrt n\,C'$ and $\Kb:=\max\{4R,\ R+C_{\rm speed}+1\}$.
\item Choose $i$ so large that $2\sqrt2\,\Kb/\lambda_i\le r_{\rm b}(\eps_{\rm b})$ (the radius
of Lemma~\ref{lem:bands}(a)), $4\lambda_i^{-2}\le\min\{\tau_0,T/2\}$,
$\lambda_i^{-1}<r_1$, $2\Kb/\lambda_i\le r_M$ and $i\ge i_0(\eta)$, where $i_0(\eta)$ is the index given by
Lemma~\ref{lem:close-planes} for $\eta':=\eta$ ($\eta$ from constant (5)), and so large that the
quantities called $o(1)$ in Lemmas~\ref{lem:annulus} and~\ref{lem:piece-density} are below
the thresholds stated there.
\end{enumerate}

\begin{lemma}[flow points near the two lifted planes]\label{lem:close-planes}
Given $\eta'>0$, there exists an $i_0$ so that
for all $i\geq i_0$, all $s\in[-1,-\frac12]$ and every flow point $(\hat{w},\hat{z})$ of $F^{\lambda_i}_s$ in $\overline{W_{2\Kb}}$,
the following holds:
\[
\dist\big((\hat w,\hat z),\ L_1(s)\cup L_2(s)\big)\le\eta' ,
\]
where the distance is the Euclidean one in the coordinates $(\hat{w}, \hat{z})\in\R^{2n+1}$.
\end{lemma}
\begin{proof}
The contrary assumption would imply the existence of $i_k\to\infty$, $s_k\in[-1,-\frac12]$ and flow points
$X_k=(\hat w_k,\hat z_k)$ of $F^{\lambda_{i_k}}_{s_k}$ in $\overline{W_{2\Kb}}$ at distance
$>\eta'$ from $L_1(s_k)\cup L_2(s_k)$. Extracting a subsequence, we may assume that
$s_k\to s_*\in[-1,-\frac12]$ and $X_k\to\hat X=(\hat w,\hat z)\in\overline{W_{2\Kb}}$, whence
$\dist(\hat X,L_1(s_*)\cup L_2(s_*))\ge\eta'$ by continuity. Let $c_{\rm cl},R_*,Z_*$ be the constants of
\cite[Lemma~3.8]{PaperI}, and let us fix $c_B\in(0,\frac18)$ so small that
\[
4R_*\sqrt{c_B}\,(1+\Kb)+Z_*c_B+4c_BC_\theta<\eta'/2 .
\]
Now take the points $q_k\in M$ with rescaled coordinates $X_k$, and let $t_k:=T+\lambda_{i_k}^{-2}s_k$
and $\sigma_k:=\lambda_{i_k}^{-2}(c_B+s_k-s_*)$. For $k$ large, we have
$\sigma_k\in(\frac12c_B\lambda_{i_k}^{-2},\frac32c_B\lambda_{i_k}^{-2})$ and
$\sigma_k\le\min\{\tau_0,t_k,1/(4C_5)\}$. The time at which the evaluation takes place,
$t_k-\sigma_k=T+\lambda_{i_k}^{-2}(s_*-c_B)$, corresponds to the \emph{fixed} rescaled time
$s_*-c_B\in[-\frac98,-\frac12)\subset[-4,0)$. Since $q_k$ lies on the flow at the time
$t_k$, by \cite[Lemma~3.8]{PaperI} we have that
$\mu_{t_k-\sigma_k}(F^{-1}_{t_k-\sigma_k}(\cQ_{\sigma_k}(q_k)))>c_{\rm cl}\sigma_k^{n/2}$.
We now can directly apply Lemma~\ref{lem:box-transfer} for the scales $\lambda_{i_k}$, the centres $q_k$,
whose rescaled coordinates $X_k$ converge to $\hat X$, the numbers $\sigma_k$, for which
$\lambda_{i_k}^2\sigma_k\to c_B$, and the fixed time $s=s_*-c_B$, at which the rescalings
converge weakly to the measure $\mu_{s_*-c_B}$ of $\cP(P_1,P_2)$. Since
$\lambda_{i_k}^n\sigma_k^{n/2}\to c_B^{n/2}$, it follows from the lemma that the closed model box
\[
\overline\cQ:=\ell_{\hat X}\{f\le R_*^2c_B,\ |z|\le Z_*c_B\}
\]
must satisfy the condition $\mu_{s_*-c_B}(\overline\cQ)\ge c_{\rm cl}c_B^{n/2}>0$.

But each point $\ell_{\hat X}(w',z')$ of $\overline\cQ$ has the horizontal coordinate
$\hat w+w'$, where $|w'|\le4R_*\sqrt{c_B}$. Its height differs from $\hat z+z'$, where
$|z'|\le Z_*c_B$, by at most $\frac12|\hat w||w'|\le4\Kb R_*\sqrt{c_B}$. This means that its distance
from $\hat X$ is at most $4R_*\sqrt{c_B}(1+\Kb)+Z_*c_B$. Moreover, the lifted planes at the time
$s_*-c_B$ are $P_j\times\{4(|s_*|+c_B)\bar\theta_j\}$, at vertical distance
$4c_B|\bar\theta_j|\le4c_BC_\theta$ from $L_j(s_*)$. Hence all points of $\overline\cQ$
are at distance $>\eta'/2$ from $L_1(s_*-c_B)\cup L_2(s_*-c_B)$. But the measure $\mu_{s_*-c_B}$ is
concentrated on these two lifted planes, by \eqref{eq:weak-form} for $\cP(P_1,P_2)$. Consequently,
$\mu_{s_*-c_B}(\overline\cQ)=0$, which contradicts the above conclusion.
\end{proof}

\pagebreak[4]
\begin{lemma}[the annulus]\label{lem:annulus}
The domain \(\hat\cU_{\rm ann}:=\{R/4<|\hat w|<2\Kb,\ |\hat z|<4\bb^2\Kb^2\}\times(-1,0)\)
is defined using the rescaled variables and we denote \(\cU_{\rm ann}\subset M\times(0,T)\) the corresponding set of physical variables. For any big enough \(i\), with \(\lambda=\lambda_i\), one has:
\begin{enumerate}[(a)]
\item The flow \(F\) restricted to the domain \(\cU_{\rm ann}\) is a fully smooth local Legendrian flow according to Remark~\LR{2.4}(1) and it verifies property \((\mathrm H^-_{\eps_0})\).
\item Each point from the flow, \(Y=(q,t)\in\cU_{\rm ann}\) such that \(R/2\le|\hat w(q)|\le\Kb\) verifies \(d_1^-(Y,\cU_{\rm ann})=\lambda^{-1}\sqrt{s_Y+1}\) where we put \(s_Y:=\lambda^2(t-T)\in(-1,0)\).
\item All the points above satisfy \(|B|(Y)\le C'\lambda(s_Y+1)^{-1/2}\).
\item Let \(x\in\Sigma\) and let \(J\subset(-1,0)\) be an interval of rescaled times during which \(F^\lambda_s(x)\) lies in \(\{R/2\le|\hat w|\le\Kb\}\cap\hat\cU_{\rm ann}\). Then
\(\int_J|\partial_s\hat w(F^\lambda_s(x))|\,ds\le C_{\rm speed}\).
\end{enumerate}
\end{lemma}
\begin{proof}
\emph{(a): the density at a centre in the annulus.} Let $Y=(q,t)$ be an arbitrary flow point in $\cU_{\rm ann}$, and let $0<\sigma\le\sigma':=\lambda^{-2}(s_Y+2)$. It is easy to notice that $\sigma'\le2\lambda^{-2}\le\min\{\tau_0,t\}$. Using \cite[Theorem~A(i)]{PaperI} at the centre $(q,t)$, one arrives at the estimate
\[
\Theta^\chi_{q,t}(\sigma)\le\Theta^\chi_{q,t}(\sigma')+\int_{t-\sigma'}^{t-\sigma}E\,dt',\qquad
E(t')=C_2\Big(1+\tau^2\int\psi_q|H|^2\rho_{q,t}\,d\mu_{t'}\Big),\quad\tau=t-t'\le2\lambda^{-2}.
\]
For the same centre \cite[Proposition~3.4]{PaperI} implies
$\frac{d}{dt'}\int\psi_q\theta^2\rho_{q,t}\,d\mu_{t'}\le-\int\psi_q|H|^2\rho_{q,t}\,d\mu_{t'}+C_H$.
Since $\int\psi_q\rho\,d\mu\le C(n)D_0$ (\cite[Lemma~2.5(f)]{PaperI}), one concludes that
\[
\int_{t-\sigma'}^{t}\!\!\int\psi_q|H|^2\rho_{q,t}\,d\mu_{t'}\,dt'\le
\int\psi_q\theta^2\rho_{q,t}\,d\mu_{t-\sigma'}+C_H\sigma'\le C_\theta^2C(n)D_0+2C_H\lambda^{-2},
\]
uniformly in the centre. As a result,
$\int_{t-\sigma'}^tE\le C_2\big(2\lambda^{-2}+4\lambda^{-4}(C_\theta^2C(n)D_0+2C_H\lambda^{-2})\big)=:e_1(\lambda)\to0$.

Next, the term $\Theta^\chi_{q,t}(\sigma')=\int\psi_q\rho^\chi_{q,t}\,d\mu_{T-2\lambda^{-2}}$ is the weighted integral introduced in \cite[Proposition~4.6]{PaperI}, applied to the flow $F$ (setting all $F^i:=F$), the centre $(q,t)$, the rescaling at $(p,T)$ by $\lambda$, the function $\varpi\equiv1$ and the fixed time $s=-2$. Here the rescaled centre $\hat y=(\hat w(q),\hat z(q))$ belongs to the compact closure of the spatial part of $\hat\cU_{\rm ann}$, the rescaled centre time is $s_Y$, and $s_Y-(-2)\in(1,2)$. From the uniformity in the centres claimed in that proposition and the weak convergence $\fm^{\lambda_i}_{-2}\to\fm_{-2}$ along the sequence of (P$_\perp$), one obtains that
$\Theta^\chi_{q,t}(\sigma')=\int\overline\rho^\chi_{\hat y,s_Y}\,d\fm_{-2}+o(1)$, uniformly in such centres.
It is the model Gaussian integral over $L_1(-2)\cup L_2(-2)$ at the scale $s_Y+2\in[1,2]$. By Lemma~\ref{lem:gauss-plane}, each lifted plane contributes to the integral at most $1$. At the same time, the contribution of the plane $P_k$ such that $\dist(\hat w(q),P_k)\ge c_\perp|\hat w(q)|\ge c_\perp R/4$ is at most
$e^{-d_{P_k}^2/(16\cdot2)}\le e^{-c_\perp^2R^2/512}\le\eps_0/4$.
In other words, we do not need to know which of the two planes is the distant one. Hence, for sufficiently large $i$ and uniformly in $Y$, we have
\[
\Theta^\chi_{q,t}(\sigma)\le1+\frac{\eps_0}4+o(1)+e_1(\lambda)\le1+\frac{\eps_0}2\qquad(0<\sigma\le\sigma').
\]
The density of the restriction of $F$ to $\cU_{\rm ann}$ at $Y$ is at most $\Theta^\chi_{q,t}(\sigma)$ (see Section~\LR{2.5}). Together with the inequality
$d_1^-(Y,\cU_{\rm ann})^2\le\lambda^{-2}(s_Y+1)\le\sigma'$, which holds
since the point $(q,T-\lambda^{-2})$ lies outside $\cU_{\rm ann}$, this yields $(\mathrm H^-_{\eps_0})$.

\emph{(b): past distance.} Consider $Y$ as in (b). As $Y\in\cU_{\rm ann}$, the rescaled point of $Y$ has $|\hat z(q)|<4\bb^2\Kb^2$, rescaled time $s_Y\in(-1,0)$, and $|\hat w(q)|\le\Kb$. Now, by the following Lemma~\ref{lem:split}(a) (whose proof only requires the Lemma~\ref{lem:bands}(a)), we have $|\hat z(q)|\le(4C_\theta+1)\Kb^2$. Let
$\rho:=\sqrt{s_Y+1}\in(0,1]$. Fix any $Z=(q',t')$ with $t'\le t$ and $\|Z-Y\|_Y<\lambda^{-1}\rho$. We claim that $Z\in\cU_{\rm ann}.$ \emph{Time:} We get $|t'-t|<\lambda^{-2}(s_Y+1)$, $t=T+\lambda^{-2}s_Y\quad \Rightarrow t'>T-\lambda^{-2}$, and $t'\le t<T.$ \emph{Space:} $|w_q(q')|<\lambda^{-1}$ and $|z_q(q')|<\bb^2\lambda^{-2}$. So $\lambda$-rescaled $q$ coordinates $(u,v):=(\lambda w_q(q'),\lambda^2z_q(q'))$ obey $|u|<1, |v|<\bb^2.$ Let $r':=2\Kb/\lambda\le r_M$. The $r'$ rescaled $p$ coordinates of $q$ are
$\hat y':=(\hat w(q)/(2\Kb),\hat z(q)/(4\Kb^2)), \quad|\hat y'_w|\le\frac12, \quad|\hat y'_z|\le(4C_\theta+1)/4<\bb^2.$ Then $q\in\Upsilon_p^{-1}(\delta_{r'}\cB_1).$
For $(p,q)$ and the $r'$ scale, Lemma~\LR{2.7}(b) yields $S:=\delta_{1/r'}\Upsilon_q\Upsilon_p^{-1}\delta_{r'}=\tilde U\ell_{\hat y'}^{-1}+E$ on $\cB_8$ with $\|E\|_{C^{k_0}(\cB_8)}\le C^{\rm tr}r'^2=:\epsilon_i\to0$. At $0$ we get the $r'$ rescaled $q$ coordinates of $p$ (as in the proof of Lemma~\LR{6.1}): $h':=S(0)=\tilde U(\hat y')^{-1}+E(0)$, i.e.,
$h'_w=-U\hat y'_w+O(\epsilon_i),$ $h'_z=-\hat y'_z+O(\epsilon_i).$ So $h'\in\cB_1\subset\cB_8$ for large $i$.
For $(q,p)$ and the $r'$ scale, Lemma~\LR{2.7}(b) yields
$S':=\delta_{1/r'}\Upsilon_p\Upsilon_q^{-1}\delta_{r'}=\tilde U'\ell_{h'}^{-1}+E'$ on $\cB_8$ with
$\|E'\|_{C^0(\cB_8)}\le\epsilon_i$. The $r'$ rescaled $q$ coordinates of $q'$ are
$(u',v')=(u/(2\Kb),v/(4\Kb^2))$, with $|u'|<\frac1{2\Kb}\le\frac18$ and $|v'|<\bb^2/(4\Kb^2)$.
Thus $(u',v')\in\cB_8$. The group law tells that
$\ell_{h'}^{-1}(u',v')=\big(u'-h'_w,\ v'-h'_z+\frac12\omega_E(h'_w,u')\big)$, where $\omega_E=2\omega_0$ as in
Section~\ref{subsec:scale-density} (one only needs modulus of the last term). Because $\tilde U'$ is an isometry on the horizontal and preserves $z$, the $r'$-rescaled $p$-coordinates $(\hat w', \hat z')$ of $q'$ satisfy
\[
\big||\hat w'|-|\hat y'_w|\big|\le|u'|+2\epsilon_i,\qquad
|\hat z'-\hat y'_z|\le|v'|+\tfrac12|h'_w||u'|+2\epsilon_i .
\]
Returning to the $\lambda$-rescaled $p$-coordinates (factors $2\Kb$ and $4\Kb^2$), and considering $|u|<1$, $|v|<\bb^2$, $|2\Kb h'_w|\le\Kb+2\Kb\epsilon_i$, and $|2\Kb u'|<1$, we find
\begin{gather*}
\frac R2-1-4\Kb\epsilon_i\le|\hat w(q')|\le\Kb+1+4\Kb\epsilon_i,\\
|\hat z(q')|\le(4C_\theta+1)\Kb^2+\bb^2+\frac\Kb2+(8\Kb^2+\Kb)\epsilon_i ,
\end{gather*}
The cross-term $\tfrac12|2\Kb h'_w|\,|u|$ gives us the bound of $\Kb/2 + \Kb \epsilon_i$, while the transition error has size $8\Kb^2\epsilon_i$. We get $(8\Kb^2+\Kb)\epsilon_i \le 9\Kb^2 \epsilon_i$, which occurs when $\Kb\ge1$. For some suitably chosen values of $i$ such that $4\Kb\epsilon_i\le\tfrac12$ and $9\Kb^2\epsilon_i\le1$, as well as $R\ge8$ and $\Kb\ge 4R$, we obtain the following bounds
\begin{gather*}
\frac R4<\frac R2-\frac32\le|\hat w(q')|\le\Kb+\frac32<2\Kb,\\
|\hat z(q')|\le(4C_\theta+1)\Kb^2+\bb^2+\frac\Kb2+1<4\bb^2\Kb^2 ,
\end{gather*}
The last bound follows from the fact that $4\bb^2\Kb^2-(4C_\theta+1)\Kb^2\ge3\bb^2\Kb^2>\bb^2+\Kb/2+1$ for any $\Kb\ge32$. 

All the points involved belong to $\cB_8$ in the sense that they admit $r'$-rescaled $p$-coordinates belonging to $\cB_8$. As result, they reside in the chart around $p$ where we can use our estimates in the transitions. Thus $q'$ belongs to the space part of $\cU_{\rm ann}$, and thus we find $Z \in \cU_{\rm ann}$.
We can conclude that $d^-(Y,\cU_{\rm ann})\ge\lambda^{-1}\rho$. Equality arises from the point $Z_0:=(q,T-\lambda^{-2})\notin\cU_{\rm ann}$, which satisfies $\|Z_0-Y\|_Y=\lambda^{-1}\rho$.
Finally, since $\lambda^{-1}<r_1$, we obtain $d_1^-=\min\{d^-,r_1\}=d^-$.

\emph{(c)} follows from Corollary~\LR{2.16}, applied to the restriction of $F$ to $\cU_{\rm ann}$ in light of (a) and (b).

\emph{(d): the speed.} In the contact normal chart, the Reeb field is $\xi=2\partial_z$ (Fact~\LR{2.1}(i)). In particular, $d\hat w(\partial_tF)=d\hat w(H)$, because the vertical velocity $-2\theta\xi$ has no horizontal component. The rescaled metric restricted to horizontal vectors is $\pi^*h_i$, where $h_i\to g_0=\frac14|dw|^2$ in $C^0$ on $\overline{W_{2\Kb}}$ (Fact~\LR{2.1}(iii)). So $|d\hat w(V)|\le2(1+o(1))|V|_{g_i}\le3|V|_{g_i}$ for large enough $i$. The rescaled mean curvature obeys $|\hat H|\le\sqrt n|\hat B|=\sqrt n\lambda^{-1}|B|$. By (c), for $s\in J$,
$|\partial_s\hat w(F^\lambda_s(x))|\le3\sqrt n\,C'(s+1)^{-1/2}$. Furthermore,
$\int_{-1}^03\sqrt nC'(s+1)^{-1/2}ds=6\sqrt nC'=C_{\rm speed}$.
\end{proof}

\begin{lemma}[splitting at one time; confinement]\label{lem:split}
For sufficiently large $i$, with $\lambda=\lambda_i$:
\begin{enumerate}[(a)]
\item (Height barrier.) Each of the flow points $(\hat w,\hat z)$ of $F^\lambda_s$, where $s\in[-1,0)$ and where $|\hat w|<2\Kb$ and $|\hat z|<4\bb^2\Kb^2$, satisfies
also
$|\hat z|\le(4C_\theta+1)\max\{|\hat w|^2,|s|\}$. In particular, none of the flow points considered in (a), that is, flow points of $F^\lambda_s$ with $s\in[-1,0)$, $|\hat w|<2\Kb$ and $|\hat z|<4\bb^2\Kb^2$, is in $\{|\hat w|\le\Kb,\ |\hat z|=\bb^2\Kb^2\}$ (this set lies in that region). Also, flow points of $F^\lambda_s$ for $s\in[-1,0)$, $|\hat w|\le\Kb$ and $|\hat z|<4\bb^2\Kb^2$ satisfy $|\hat z|\le(4C_\theta+1)\Kb^2$; whereas flow points of $F^\lambda_s$ with $s\in[-1,0)$ in $\hat V:=\{|\hat w|<R,\ |\hat z|<4\bb^2R^2\}$ (a subset of that region) satisfy $|\hat z|\le(4C_\theta+1)R^2<2\bb^2R^2$.
\item (Labels.) For $j=1,2$ and $s\in[-1,-\frac12]$ let
\begin{align*}
G_j(s):={}&\big\{(\hat w,\hat z)\in\overline{W_{\Kb}}:\ |\hat w|\le R,\ |\hat z-4|s|\bar\theta_j|\le\eps_{\rm b}C_{\rm b}|s|\big\}\\
&\cup\big\{(\hat w,\hat z)\in\overline{W_{\Kb}}:\ R/2\le|\hat w|\le\Kb,\ \dist((\hat w,\hat z),L_j(s))\le\eta\big\}.
\end{align*}
Then $G_1(s)\cap G_2(s)=\emptyset$, both of these sets are closed and each flow point of $F^\lambda_s$ belonging to $W_{\Kb}$ is either in $G_1(s)$ or in $G_2(s)$. Therefore the open set
$\cA:=\{x\in\Sigma:\ F^\lambda_{-1}(x)\in W_{\Kb}\}$ is represented as the disjoint union of the open sets
$A:=\cA\cap(F^\lambda_{-1})^{-1}(G_1(-1))$ and $B:=\cA\cap(F^\lambda_{-1})^{-1}(G_2(-1))$.
Set then $\ell(x):=1$ on $A$ and $\ell(x):=2$ on $B$.
\item (Confinement.) Suppose $x\in \Sigma$, and $s_2\in(-1,0)$ are such that $F^\lambda_{s_2}(x)\in\hat V$. Then $F^\lambda_{s'}(x)\in W_{\Kb}$ for all $s'\in[-1,s_2]$ and, in particular, $x\in \cA$.
\item (Label continuity.) Assume that $x\in \cA$ and $s'\in[-1,-\frac12]$ such that $F^\lambda_{s''}(x)\in W_{\Kb}$ for all $s''\in[-1,s']$. Then $F^\lambda_{s'}(x)\in G_{\ell(x)}(s')$.
\item (Two local flows.) Set 
$V:=\Upsilon_p^{-1}\delta_\lambda^{-1}\hat V$, $\cU^-:=V\times(T-\lambda^{-2},T)$,  
$\cN:=\{(x,t)\ :\ T-\lambda^{-2}<t<T,\ F_t(x)\in V\}$,
$\cN_A:=\cN\cap(A\times\R)$ and $\cN_B:=\cN\cap(B\times\R)$.
Then $\cN=\cN_A\sqcup\cN_B$, and
each of $\cN_A,\cN_B$ is open in $\Sigma\times\R$ and closed in
$\cN$. Also $(\Sigma,\cN_A,F|_{\cN_A})$ and $(\Sigma,\cN_B,F|_{\cN_B})$
are smooth local Legendrian flows in $\cU^-$ with upper end $T$
(Definition~\LR{2.3}),
whose traces $\cM_A,\cM_B$ are relatively closed in $\cU^-$, and $\cM\cap\cU^-=\cM_A\cup\cM_B$.
Injectivity of $\hat{F}$ on
$\cN$ is not asserted.
\end{enumerate}
\end{lemma}
\begin{proof}
\emph{(a)} For a flow point \(X\) with \(|\hat w|<2\Kb\), \(|\hat z|<4\bb^2\Kb^2\), and \(s\in[-1,0)\), we get
\(\dd(X)=\lambda^{-1}\max\{|\hat w|,|s|^{1/2},\bb_{\rm I}^{-1}|\hat z|^{1/2}\}\le\lambda^{-1}\max\{2\Kb,1,2\Kb\bb/\bb_{\rm I}\}\le2\sqrt2\Kb/\lambda\le r_{\rm b}(\eps_{\rm b})\),
where the last bound stems from constant~(7) and \(\bb/\bb_{\rm I}\le\sqrt2\). Hence, by Lemma~\ref{lem:bands}(a) we see \(|\hat z|\le(4C_\theta+1)\lambda^2\dd(X)^2\) and the vertical term cannot realize the maximum. This implies
\(\lambda^2\dd(X)^2=\max\{|\hat w|^2,|s|\}\).

Let us proceed to the consequences. Firstly notice that the regions
\(\{|\hat w|\le\Kb,\ |\hat z|=\bb^2\Kb^2\}\) and \(\hat V\)
lie in \(\{|\hat w|<2\Kb,\ |\hat z|<4\bb^2\Kb^2\}\). To see it, just notice \(\Kb\ge4R\) (constant~(6)). Then, if \(|\hat w|\le\Kb\) and \(s\in[-1,0)\), then \(\max\{|\hat w|^2,|s|\}\le\Kb^2\) because \(\Kb\ge1\). Similarly, for \(|\hat w|<R\) we will have
\(\max\{|\hat w|^2,|s|\}\le R^2\),
because \(R\ge8\). The required consequences immediately follow from
\((4C_\theta+1)\Kb^2<\bb^2\Kb^2\)
and
\((4C_\theta+1)R^2<(16C_\theta+8)R^2=2\bb^2R^2\).
Notice the bound on \(|\hat z|\) must be used in order to control the vertical term in \(\dd(X)\).

\emph{(b)}  \emph{Covering.} Let $X=(\hat w,\hat z)$ be a flow point of $F^\lambda_s$ in
$W_{\Kb}$ with $s\in[-1,-\frac12]$. If $|\hat w|\le R$, then
$|\hat w|^2\le R^2\le2R^2|s|=C_{\rm b}|s|$.
Lemma~\ref{lem:bands}(a) applies, by the argument in (a), since $X\in W_{\Kb}$ at a time
$s\in[-1,-\frac12]$.
Therefore, $X$ is in one of the two sets,
$\{|\hat z-4|s|\bar\theta_j|\le\eps_{\rm b}\lambda^2\dd(X)^2\}
\subset\{|\hat z-4|s|\bar\theta_j|\le\eps_{\rm b}C_{\rm b}|s|\}$,
which implies that $X\in G_1(s)\cup G_2(s)$.
If $R/2\le|\hat w|\le\Kb$, applying
Lemma~\ref{lem:close-planes} with $\eta':=\eta$ again implies $X\in G_1(s)\cup G_2(s)$.

\emph{Disjointness.}  Since the centres of the two band parts are at a distance $4|s|\Delta$
while each has half-width at most $\Delta|s|/2$, they are disjoint. The
two annular parts of $G_1(s)$ and $G_2(s)$ are disjoint as well.
If a point is within $\eta$ of both $L_1(s)$ and $L_2(s)$, then $\max_j\dist(\hat w,P_j)\le\eta$.
This implies that $c_\perp|\hat w|\le\eta\le c_\perp R/8$, so that $|\hat w|\le R/8<R/2$.
The band part of one $G_j$ set cannot meet the annular part of another set $G_k$, if $j\ne k$: A
common point should satisfy $|\hat z - 4|s|\bar\theta_j|\le\Delta|s|/2$ 
as well as $|\hat z - 4|s|\bar\theta_k|\le \eta\le\Delta/8\le\Delta|s|/4$,
because $|s|\ge\frac12$. Then we get
the contradiction $4|s|\Delta \le \frac34 \Delta|s|$. Closedness
is clear.

\emph{The decomposition.} The sets $(F^\lambda_{-1})^{-1}(G_j(-1))\cap \cA$,
for $j=1,2$, are disjoint, relatively closed in $\cA$ and cover $\cA$. Thus
both are also relatively open in $\cA$. Therefore
the sets $A$ and $B$, being relatively open in the open set $\cA\subset\Sigma$, are open in
$\Sigma$ itself.

\emph{(c)}  For each $s'\in[-1,0)$ we will say that $F^\lambda_{s'}(x)\notin W_{\Kb}$ if
the corresponding flow point, $F_{T+\lambda^{-2}s'}(x)$,
at time
$T+\lambda^{-2}s' \in[T-\lambda^{-2},T) \subset (0,T)$, does not lie in the open set $\Upsilon_{p}^{-1}\delta_\lambda^{-1}(W_{\Kb})$.
This includes the case
$F_{T+\lambda^{-2}s'}(x) \notin U_{p}$, that is, $x \notin \Sigma^\lambda_{s'}$,
in which $F^\lambda_{s'}(x)$ is not defined.

Suppose that $F^\lambda_{s_1}(x)\notin W_{\Kb}$ for some $s_1\in[-1,s_2)$, and let
$s^*:=\sup\{s'\in[s_1,s_2]:\ F^\lambda_{s'}(x)\notin W_{\Kb}\}$.
Since
$s'\mapsto F_{T+\lambda^{-2}s'}(x)$ is a continuous trajectory in $M$, the
supremum is attained. Since
$F^\lambda_{s_2}(x)\in\hat V\subset W_{\Kb}$ (since $\Kb\ge4R$), we have $s^*<s_2$ and
$F^\lambda_{s'}(x)\in W_{\Kb}$ for all $s'\in(s^*,s_2]$.
Since $\Kb/\lambda\le r_M/2<r_0$ (constant (7)) and
$\bb^2\Kb^2/\lambda^2\le\bb^2r_M^2/4<z_0$ (Definition~\LR{2.8}), we have
that $\Upsilon_p^{-1}\delta_\lambda^{-1}(\overline{W_{\Kb}})$ is a compact subset
of $U_p$.
Since $F_{T+\lambda^{-2}s'}(x)\in\Upsilon_p^{-1}\delta_\lambda^{-1}(\overline{W_{\Kb}})$ for all
$s'\in(s^*,s_2]$, also the limit, $F_{T+\lambda^{-2}s^*}(x)$, $s'\downarrow s^*$ belongs to
$\Upsilon_p^{-1}\delta_\lambda^{-1}(\overline{W_{\Kb}})$.
We conclude that $F^\lambda_{s^*}(x)$ is defined.
It belongs to $\overline{W_{\Kb}}\setminus W_{\Kb}=\partial W_{\Kb}$.
Either $|\hat w(s^*)|=\Kb$, or
$|\hat w(s^*)|\le\Kb$ and $|\hat z(s^*)|=\bb^2\Kb^2$.
We cannot have the latter, because of (a)
(first consequence, $s^*\in[-1,0)$).
Therefore $|\hat w(s^*)|=\Kb$. The point remains in $W_{\Kb}$ on $(s^*,s_2]$.
In $W_{\Kb}$ (a) (second consequence, $|\hat w|<\Kb$, $|\hat z|<\bb^2\Kb^2<4\bb^2\Kb^2$, $s'\in(s^*,s_2]\subset[-1,0)$)
we have $|\hat z|\le(4C_\theta+1)\Kb^2<4\bb^2\Kb^2$.

Set $s^{**}:=\inf\{s'\in(s^*,s_2]:\ |\hat w(s')|\le R\}$ (exists because
$|\hat w(s_2)|<R$). Because of $|\hat w(s^*)|=\Kb>R$ and continuity of the trajectory,
$s^{**}>s^*$, $|\hat w(s^{**})|=R$ and $|\hat w|>R$ on $(s^*,s^{**})$.
Set $J:=(s^*,s^{**}]$. We have $J\subset(-1,0)$ because
$s^*\ge s_1\ge-1$ and $s^{**}\le s_2<0$. (The use of the half-open interval ensures that the case
$s^*=-1$ is also covered. Namely, it does not include the time $-1$.)
For $s'\in J$ the point is in
$\{R\le|\hat w|\le\Kb,\ |\hat z|<4\bb^2\Kb^2\}\subset\{R/2\le|\hat w|\le\Kb\}\cap\hat\cU_{\rm ann}$.
This allows us to apply Lemma~\ref{lem:annulus}(d) for $J$ and to conclude that
$\int_J|\partial_s\hat w|\,ds\le C_{\rm speed}$ (the estimate
$|\partial_s\hat w|\le3\sqrt nC'(s+1)^{-1/2}$ used in the proof of this lemma is integrable
at $s=-1$). This implies, for any $a\in(s^*,s^{**})$, that
$|\hat w(a)-\hat w(s^{**})|\le\int_a^{s^{**}}|\partial_s\hat w|\,ds\le C_{\rm speed}$.
From this, letting $a\downarrow s^*$, and recalling the continuity of the trajectory at $s^*$
(used above), we get
$\Kb-R=|\hat w(s^*)|-|\hat w(s^{**})|\le|\hat w(s^*)-\hat w(s^{**})|\le C_{\rm speed}$.
But this contradicts $\Kb\ge R+C_{\rm speed}+1$.

\emph{(d)} Set $\Omega:=\{(x,s')\in\Sigma\times[-1,-\tfrac12]:\ F^\lambda_{s'}(x)\in W_{\Kb}\}$, an open subset of $\Sigma\times[-1,-\tfrac12]$. Using (b) at each time, we see that $\Omega$ is the disjoint union of the sets $\Omega_j:=\{(x,s')\in\Omega:\ F^\lambda_{s'}(x)\in G_j(s')\}$, $j=1,2$. Both $\Omega_j$ are relatively closed in $\Omega$, since the set $\{(y,s'):\ y\in G_j(s')\}$ is closed in $\Hn\times[-1,-\tfrac12]$ by the continuous dependence on $s'$ of the inequalities defining $G_j(s')$. Thus, both sets are relatively open, and therefore the geometric label is locally constant on $\Omega$. For $x$ as in the statement, the set $\{x\}\times[-1,s']\subset\Omega$ is connected. Consequently, the label is constant along it and equals its value at $s''=-1$, which is $\ell(x)$.

\emph{(e)} Due to (c), any $(x,t)\in\cN$ verifies $x\in\cA=A\sqcup B$. Thus, $\cN=\cN_A\sqcup\cN_B$, while the set $\cN_A=\cN\cap(A\times\R)$ is open in $\Sigma\times\R$ and closed in $\cN$, its complement in $\cN$ being the open set $\cN_B$. The map $\hat F\colon\cN\to\cU^-$ is proper. Indeed, a compact subset $\cK\subset\cU^-$ lies in $M\times[0,t_\cK]$ with $t_\cK<T$, and $\hat F^{-1}(\cK)$ is closed in the compact set $\Sigma\times[0,t_\cK]$. Therefore, its restriction to the closed subset $\cN_A$ is also proper. Moreover, the set $\cN_A$ is relatively open in $\Sigma\times(-\infty,T]$, and conditions (b), (c) of Definition~\LR{2.3} are satisfied since $F$ is a closed flow satisfying (F). The traces are relatively closed because of the properness.
\end{proof}

\emph{The cut-off and the piece densities.} Set $\psi_{\rm hor}\in C^\infty_c\bigl(\{|w|<\tfrac12\}\bigr)$
to be radial, with $0\le\psi_{\rm hor}\le1$, $\psi_{\rm hor}=1$ for $|w|\le\tfrac14$, and
$\psi_{\rm ver}\in C^\infty_c\bigl((-1,1)\bigr)$ with $0\le\psi_{\rm ver}\le1$, $\psi_{\rm ver}=1$ for
$-\tfrac12\le z\le\tfrac12$. (These are for all times fixed.) Set
$\hat Z\bigl(\hat w,\hat z\bigr):=\psi_{\rm hor}\bigl(\hat w/R\bigr)\,\psi_{\rm ver}\bigl(\hat z/(4\bb^2R^2)\bigr)$ and
$\hat\psi':=\hat Z^2$, i.e.\ $\hat\psi'\bigl(\hat w,\hat z\bigr)=\psi_{\rm hor}(\hat w/R)^2\,
\psi_{\rm ver}(\hat z/(4\bb^2R^2))^2$, and
$\psi':=\hat\psi'\circ\delta_\lambda\Upsilon_p$ (extended by 0), so $\{\psi'=1\}\supset
\{|w_p|\le r/4,\ |z_p|\le2\bb^2r^2\}$ and
$\spt\psi'\subset\{|w_p|<r/2,\ |z_p|<4\bb^2r^2\}$, $r:=R/\lambda$.
Set \begin{equation}\label{eq:Psi-piece}
\Psi_A(x,t):=\begin{cases}\psi'(F_t(x))&(x,t)\in\cN_A,\\0&\text{otherwise,}\end{cases}
\qquad(x,t)\in\Sigma\times(T-\lambda^{-2},T),
\end{equation}
(and similarly for $\Psi_B$.) Thus
$\Psi_A=Z_A^2$ where $Z_A:=\mathbf 1_{\cN_A}\cdot\hat Z\circ\delta_\lambda\Upsilon_p\circ F$
(and similarly for $Z_B$.) Lemma~\ref{lem:Psi}, applied to $\cN_j$ replaced by
$\cN_A$ (which is open in $\Sigma\times\R$, closed in $\cN$, Lemma~\ref{lem:split}(e)), and
$\spt\psi'$ a compact subset of $V$, gives $\Psi_A$ and $Z_A$ to be smooth in
$\Sigma\times(T-\lambda^{-2},T)$ and, on $\cN_A$, to have the derivatives of
$\psi'\circ F$ and $\hat Z\circ\delta_\lambda\Upsilon_p\circ F$ and, off $\cN_A$, to have
zero derivatives, all derivatives; and $\Psi_A+\Psi_B=\psi'\circ F$ on $\cN$.
By Lemma~\ref{lem:split}(a), (third consequence, flow points of $\cN$ at the rescaled times
$s\in(-1,0)$,) flow points in $\hat V$ have $|\hat z|\le(4C_\theta+1)R^2<2\bb^2R^2$, where
$\psi_{\rm ver}(\hat z/(4\bb^2R^2))=1$. So at flow points all $\hat z$-derivatives of
$\hat\psi'$ vanish and only the $\hat w$-derivatives of $\hat\psi'$
are used for the derivatives of $\Psi_A$ on $\cN_A$.

Given a centre $(q,t_*)$ with $V\subset U_q$ and $\sigma>0$ so that $t_*-\sigma\in(T-\lambda^{-2},T)$, set
\begin{equation}\label{eq:piece-density}
\Theta'_{A;q,t_*}(\sigma):=\int\Psi_A(\cdot,t_*-\sigma)\,\rho^\chi_{q,t_*}\,d\mu_{t_*-\sigma},
\end{equation}
and similarly one defines $\Theta'_{B;q,t_*}(\sigma)$ using $\Psi_B$. The integrand is supported only in the region $F_{t_*-\sigma}^{-1}(V)\subset F_{t_*-\sigma}^{-1}(U_q)$, where $\rho^\chi_{q,t_*}$ is defined. Similarly to the sheet densities \eqref{eq:sheet-density}, it is read as $0$ where $\Psi_A=0$. The condition $V\subset U_q$ is satisfied in the case $q=p$, as $V=\Upsilon_p^{-1}\delta_\lambda^{-1}\hat V\subset U_p$, and, for large enough $i$, for every $q$ satisfying $\|q-p\|_p<r/32$, by
Lemma~\ref{lem:piece-cutoff}(c) below. No other centres are used below.

\begin{lemma}[cut-off constants]\label{lem:piece-cutoff}
Let $C_\Gamma$ be a bound on the Christoffel symbols of the metric $g$ in
$M$'s charts $\Upsilon_p$ (throughout $g$ is the metric, $\overline\nabla$ the
Levi-Civita connection of $g$); $C_\Gamma$ is finite, $p$-independent, because of
$p$-independent bounds on coefficients of $g$ in $\Upsilon_p$ and the inverse of
$g$ and their derivatives (after the paragraph of Fact~\LR{2.1}). Let $i$ be
large enough that $r=R/\lambda_i\le1/C_\Gamma$.
\begin{enumerate}[(a)]
\item At $\cN_A$'s flow points,
$|(\partial_t-\Delta)\Psi_A|+|\nabla\Psi_A|^2/\Psi_A+16|\nabla Z_A|^2\le C_{\rm cut} r^{-2}$,
$C_{\rm cut}=C_{\rm cut}(n,\psi_{\rm hor})$, in
$F_t^{-1}\{r/4\le|w_p|\le r/2\}$ (their support).
\item $\psi'=1$ on $\{q':\ \|q'-p\|_p<r/4\}$, with
$\|q'-p\|_p=\max\{|w_p(q')|,\bb^{-1}|z_p(q')|^{1/2}\}$, thus $\|q'-p\|_p\ge r/4$
in supports of $\overline\nabla\psi'$, $\overline\nabla^2\psi'$ and
$\psi_q-\psi'$ for (c)'s centres.
\item For $q\in\Upsilon_p^{-1}(\delta_{r/32}\cB_1)$ (i.e.\ $\|q-p\|_p<r/32$),
assuming $5r/32\le r_\triangle$, $7r\le r_\triangle$, $7r\le r_0/2$, $49\bb^2r^2\le z_0/2$
(true for large $i$ by Definition~\LR{2.8}, constants (6),(7): $\Kb\ge4R$,
$2\Kb/\lambda_i\le r_M$ yields $r=R/\lambda_i\le r_M/8$; $r_\triangle=r_M\le r_0/64$,
$r_M^2\le z_0/(128\bb^2)$). $\|q'-q\|_q\ge r/48$ if $\|q'-p\|_p\ge r/4$; for
$q'\in U_q$ (coordinates $(w_q,z_q)=\Upsilon_q$ defined there) in particular
every $q'\in V$ (last assertion below):
\begin{equation}\label{eq:cutoff-sep-piece}
|w_q(q')|\ge\frac r{48}\qquad\text{or}\qquad|z_q(q')|\ge\frac{\bb^2r^2}{48^2};
\end{equation}
and $\psi_q=1$ in $V$ thus $0\le\Psi_A(\cdot,t)\le\psi_q\circ F_t$. $V\subset U_q$
($\psi_q$ vanishes out $U_q$).
\end{enumerate}
\end{lemma}
\begin{proof}
(a) On $\cN_A$, it holds that $(\partial_t-\Delta)\Psi_A=-2\theta\,\xi\psi'-\tr_\Sigma\overline\nabla^2\psi'$
by virtue of the cancellation of the terms $d\psi'(H)$. Furthermore, $|\nabla\Psi_A|^2/\Psi_A=4|\nabla Z_A|^2$, where the quotient
means $4|\nabla Z_A|^2$ at points where $\Psi_A=0$. Since $Z_A=\hat Z\circ\delta_\lambda\Upsilon_p\circ F$
on $\cN_A$ and $\hat Z$ is a function of $\hat w/R$, the first-order $w$-derivatives of $Z_A$ are
$O(C(\psi_{\rm hor})\lambda/R)=O(C(\psi_{\rm hor})/r)$. At flow points
$\xi\psi'=2\partial_z\psi'=0$. Moreover, the first-order and the second-order $w$-derivatives of $\psi'$
are $O(C(\psi_{\rm hor})/r)$ and $O(C(\psi_{\rm hor})/r^2)$, respectively. The connection terms in
$\overline\nabla^2\psi'$ are $O(C_\Gamma C(\psi_{\rm hor})/r)\le O(C(\psi_{\rm hor})/r^2)$ when $r\le1/C_\Gamma$.
The claim about the support is exactly that for the support of $\psi_{\rm hor}'$. (b) The requirement $\|q'-p\|_p<r/4$ implies that $|w_p(q')|<r/4$
and $|z_p(q')|<\bb^2(r/4)^2<2\bb^2r^2$, where $\psi'=1$. (c) Assume $\|q'-q\|_q<r/48$.
Then Lemma~\LR{2.6} applies with $p$ playing the role of the base point, since
$3(\|q-p\|_p+\|q'-q\|_q)<3(r/32+r/48)=5r/32\le r_\triangle$, and we obtain
$\|q'-p\|_p<5r/32<r/4$, a contradiction. Therefore, $\|q'-q\|_q\ge r/48$, which for $q'\in U_q$ is
\eqref{eq:cutoff-sep-piece}. Finally, for $q'\in V$ we have $\|q'-p\|_p<2r$. Using \eqref{eq:reverse-centre}, $\|p-q\|_q\le2\|q-p\|_p<r/16$. Thus, applying Lemma~\LR{2.6}
with the base point $q$ (right-hand side $3(r/16+2r)<7r\le r_\triangle$), we get
$\|q'-q\|_q<7r$. Hence $|w_q(q')|<7r\le r_0/2$ and $|z_q(q')|<49\bb^2r^2\le z_0/2$, where
$\psi_q=1$ by the definition of $\zeta_*$ and $\psi_q=(\zeta_*\circ\Upsilon_q)^2$ in the
paragraph following Fact~\LR{2.1}.
\end{proof}

\begin{lemma}[the density of a piece at $(p,T)$]\label{lem:piece-density} Put
\begin{equation}\label{eq:Ecut}
E_{\rm cut}(R):=2C_{\rm cut}(1+C_Y)D_0\,2^{-n}(4\pi)^{-n/2}\int_0^{1/(2R^2)}u^{-n/2}e^{-1/(256u)}\,du ,
\end{equation}
where $C_Y:=256a/(e\,c_\chi)$ is the constant of the Young inequality for the cut-off part of the remainder $R_5$ in the proof of (a) below. It depends only on $a$ and $c_\chi$, not on $\lambda$, and $E_{\rm cut}(R)\to0$ as $R\to\infty$. For $i$ large:
\begin{enumerate}[(a)] 
\item the limits $\Theta'_A(p,T):=\lim_{\sigma\to0}\Theta'_{A;p,T}(\sigma)$ and $\Theta'_B(p,T)$ both exist, and
\[
\Theta'_A(p,T)\le\Theta'_{A;p,T}(\lambda^{-2}/2)+E_{\rm cut}(R)+C_{\rm bg}\lambda^{-2},
\]
where $C_{\rm bg}$ depends on the data of Fact~\LR{2.2} and of (\LR{6.2})--(\LR{6.5}), and also on $C_\theta$, $D_0$ and $C_{\rm cut}$, but not on $i$ (nor on $R\ge8$);
\item $\limsup_{i\to\infty}\Theta'_{A;p,T}(\lambda_i^{-2}/2)\le1$, and the same is true for $B$; therefore $\Theta'_A(p,T),\Theta'_B(p,T)\le1+\eps_0/2$ for $i$ large;
\item $\Theta'_A(p,T)+\Theta'_B(p,T)=\Theta^\chi(p,T)=2$.
\end{enumerate}
\end{lemma}
\begin{proof}
\emph{(a)} We follow the proof of Lemma~\ref{lem:sheet-mono}, where the
centre is set to $(p,T)$ and $t\in[T-\lambda^{-2}/2,T)$, but our estimates of the cut-off terms differ from those given there. Let us denote $\tau:=T-t$,
$\Psi:=\Psi_A(\cdot,t)$ and $\rho=\rho_{p,T}$. The identity and the estimates for
the terms $R_1,R_2,R_3$ are identical to those from the proof cited above:
$|R_1|+|R_3|\le C$ and
$R_2\le\frac{c_\chi}8\int\Psi\chi|\cS|^2\rho+C\tau^2\int\Psi|H|^2\rho+C\tau D_0$. The cut-off
terms $R_4$ and the cut-off part of $R_5$ are supported on the set $F_t^{-1}\{r/4\le|w_p|\le r/2\}$
(Lemma~\ref{lem:piece-cutoff}(a)). On that set $\rho_{p,T}\le(4\pi\tau)^{-n/2}e^{-r^2/(256\tau)}$.
Moreover, by (\LR{6.1}), $\mu_t(F_t^{-1}\{|w_p|<r/2\})\le D_0(r/2)^n$. Using
Lemma~\ref{lem:piece-cutoff}(a) and the fact that $\chi\le1$, we have
$|R_4|\le C_{\rm cut} r^{-2}\int_{F_t^{-1}\{r/4\le|w_p|\le r/2\}}\rho\,d\mu_t$. For the term
$R_5=-2\int\chi'(v)\langle\nabla\Psi_A,\nabla v\rangle\rho$ we use $|\nabla v|=4|\cS+e_u|$,
$\cS=\cS_p$ (see the formula $\nabla u=4\tau\Phi(\cS_p+e_u)$ in the proof of
\cite[Proposition~3.5]{PaperI}, $\Phi$ being an isometry on horizontal vectors), and
$|\nabla\Psi_A|=2Z_A|\nabla Z_A|$. Therefore,
$|R_5|\le16\int Z_A|\nabla Z_A||\chi'||\cS+e_u|\rho$. By applying Young's inequality
$16xy\le\frac{c_\chi}{16}x^2+\frac{1024}{c_\chi}y^2$ with $x=Z_A\sqrt\chi\,|\cS+e_u|$ and
$y=|\chi'||\nabla Z_A|/\sqrt\chi$, and taking into account that $|\cS+e_u|^2\le2(|\cS|^2+|e_u|^2)$,
$\chi'^2/\chi=4a^2v^2e^{-av^2}\le4a/e$ and $16|\nabla Z_A|^2\le C_{\rm cut} r^{-2}$
(Lemma~\ref{lem:piece-cutoff}(a)), we get
\[
|R_5|\le\frac{c_\chi}8\int\Psi_A\chi(|\cS|^2+|e_u|^2)\rho
+C_YC_{\rm cut} r^{-2}\int_{F_t^{-1}\{r/4\le|w_p|\le r/2\}}\rho\,d\mu_t,\qquad C_Y=\frac{256a}{e\,c_\chi},
\]
since $\nabla Z_A$ is supported only on $F_t^{-1}\{r/4\le|w_p|\le r/2\}$. From the above estimates for
$\rho_{p,T}$ and for the area we get
\begin{gather*}
|R_4|+|R_5|\le\frac{c_\chi}8\int\Psi\chi(|\cS|^2+|e_u|^2)\rho+e(\tau),\\
e(\tau):=C_{\rm cut}(1+C_Y)D_02^{-n}r^{n-2}(4\pi\tau)^{-n/2}e^{-r^2/(256\tau)} .
\end{gather*}
Collecting terms,
\begin{equation}\label{eq:piece-mono}
\frac{d}{dt}\int\Psi_A\rho^\chi_{p,T}\,d\mu_t\le-\frac34\int\Psi_AD^\chi\rho\,d\mu_t
+C\Big(1+\tau^2\int\Psi_A|H|^2\rho\,d\mu_t\Big)+e(\tau).
\end{equation}
\emph{The energy.} We differentiate $\int\Psi_A\theta^2\rho\,d\mu_t$ as we did in the proof of
\cite[Proposition~3.4]{PaperI}. In this case,
\[
(\partial_t-\Delta)(\Psi_A\theta^2)=\theta^2(\partial_t-\Delta)\Psi_A+\Psi_A\big(2(K+2)\theta^2-2|H|^2\big)-4\theta\langle\nabla\Psi_A,\nabla\theta\rangle
\]
by (F) and $|\nabla\theta|=|H|$. Also, because $\Psi_A=Z_A^2$, we get for the cross term the bound
\[
4|\theta|\,|\nabla\Psi_A|\,|\nabla\theta|=2\,(Z_A|H|)(4|\theta||\nabla Z_A|)\le\Psi_A|H|^2+16\theta^2|\nabla Z_A|^2 .
\]
The term $(\partial_t+\Delta-|H|^2)\rho=(-|\cS_p|^2+e_\rho)\rho\le e_\rho\rho$ gives rise only to a bounded
contribution, and the same is true of the term $2(K+2)\int\Psi_A\theta^2\rho$ (\cite[Lemma~2.5(e),(f)]{PaperI}). The
cut-off terms $\theta^2(\partial_t-\Delta)\Psi_A$ and $16\theta^2|\nabla Z_A|^2$ have the upper bound
$C_\theta^2C_{\rm cut} r^{-2}$ on the same support, so their integrals are at most
$C_\theta^2e(\tau)$. Hence
\begin{equation}\label{eq:piece-energy}
\frac{d}{dt}\int\Psi_A\theta^2\rho\,d\mu_t\le-\int\Psi_A|H|^2\rho\,d\mu_t+C+C_\theta^2e(\tau),
\end{equation}
and integrating over $[T-\lambda^{-2}/2,T)$ and applying
$\int\Psi_A\rho\le\int_{F^{-1}(U_p)}\rho\le C(n)D_0$ yields
\[
\int_{T-\lambda^{-2}/2}^{T}\!\!\int\Psi_A|H|^2\rho\,d\mu_t\,dt\le C_\theta^2C(n)D_0+\frac C2\lambda^{-2}+C_\theta^2\int_0^{\lambda^{-2}/2}e(\tau)\,d\tau .
\]
\emph{The change of variable.} We set $\tau=r^2u$, with
$\lambda^{-2}/2=r^2/(2R^2)$. Then $2\int_0^{\lambda^{-2}/2}e(\tau)\,d\tau=E_{\rm cut}(R)$; this is independent of $\lambda$.
Moreover, $E_{\rm cut}(R)\to0$ as $R\to\infty$, because $u^{-n/2}e^{-1/(256u)}\le C(n)e^{-1/(512u)}$.
Therefore, for sufficiently large $i$, the energy is at most
$\cE:=C_\theta^2C(n)D_0+1+C_\theta^2E_{\rm cut}(8)$,
a constant independent of $i$ and of $R\ge8$ ($E_{\rm cut}$ being decreasing in $R$).
\emph{Integration of \eqref{eq:piece-mono}.} Now we integrate
over the interval $[T-\lambda^{-2}/2,T-\sigma']$ and let $\sigma'\to0$. Inasmuch
as the right-hand side is integrable, the limit
$\Theta'_A(p,T)$ exists as in
Lemma~\ref{lem:sheet-mono}, and
\[
\Theta'_A(p,T)\le\Theta'_{A;p,T}(\lambda^{-2}/2)+\frac C2\lambda^{-2}+\frac C4\lambda^{-4}\cE+E_{\rm cut}(R)/2 ,
\]
which proves (a) with $C_{\rm bg}:=C/2+C\cE/4$ (the factor $2$ in \eqref{eq:Ecut} leaves room
for the term $e(\tau)$ in both \eqref{eq:piece-mono} and \eqref{eq:piece-energy}).

\emph{(b)} Let $t_{1/2}:=T-\lambda^{-2}/2$ be the time corresponding to the rescaled time $-\frac12$. From
Lemma~\ref{lem:split}(c),(d) we deduce that a parameter point $x$ with $F^\lambda_{-1/2}(x)\in\spt\hat\psi'\subset\hat V$
is in $\cN_A(t_{1/2})$ if and only if $\ell(x)=1$. In turn, that happens if and only if
$F^\lambda_{-1/2}(x)\in G_1(-\frac12)$; since $|\hat w|<R/2\le R$, this means that
$|\hat z-2\bar\theta_1|\le\eps_{\rm b}C_{\rm b}/2\le\Delta/4$. Let $g_1\in C_c(\R)$ be a bump function with
$0\le g_1\le1$, $g_1=1$ on $[2\bar\theta_1-\Delta/4,2\bar\theta_1+\Delta/4]$ and $g_1=0$
outside $(2\bar\theta_1-\Delta/2,2\bar\theta_1+\Delta/2)$. Because the separation between the centres of the two bands at the time
$-\frac12$ equals $2\Delta$, we must have $g_1(\hat z)=0$ on the second band
$|\hat z-2\bar\theta_2|\le\Delta/4$. Hence we obtain
$\Psi_A(\cdot,t_{1/2})=\big(\hat\psi'\,g_1(\hat z)\big)\circ F^\lambda_{-1/2}$ on $\Sigma$.
Define the rescaled kernel
\[
\hat\rho^\chi_i(\hat w,\hat z,\theta):=\lambda^{-n}\rho^\chi_{p,T}\big((\delta_\lambda\Upsilon_p)^{-1}(\hat w,\hat z),\theta\big)\Big|_{\tau=\lambda^{-2}/2}
\]
on $\delta_\lambda\Upsilon_p(U_p)\times[-C_\theta,C_\theta]$. Note that since $\mu^\lambda_{-1/2}=\lambda^n\mu_{t_{1/2}}$
on the set $\Sigma^\lambda_{-1/2}$ (\cite[Definition~4.1]{PaperI}) and $\theta^\lambda_{-1/2}=\theta(\cdot,t_{1/2})$, we have
\[
\Theta'_{A;p,T}(\lambda^{-2}/2)=\int\hat\psi'(\hat w,\hat z)\,g_1(\hat z)\,\hat\rho^\chi_i(\hat w,\hat z,\theta)\,d\fm^\lambda_{-1/2}(\hat w,\hat z,\theta),
\]
a test of the joint measure against a function with compact support in $(\hat w,\hat z)$.
Explicitly, $\lambda^{-n}\rho_{p,T}=(2\pi)^{-n/2}e^{-2\lambda^2f_p}$ and
$v=\big(\lambda^2z_p-\lambda^2a_K(\lambda^{-2}/2)\theta\big)/(1/2)$. Here
$\lambda^2f_p=|\hat w|^2/16$ and $\lambda^2z_p=\hat z$ hold identically, since $f_p=|w|^2/16$
and $z_p=z$ in $U_p$ (Fact~\LR{2.1}(ii)) and $(\hat w,\hat z)=(\lambda w,\lambda^2z)$.
From the formula for $a_K$ in Section~\LR{2.1} we know that
$\lambda^2a_K(\lambda^{-2}/2)=2$ if $K=-2$, and otherwise
\[
\lambda^2a_K(\lambda^{-2}/2)=\frac{2\big(e^{(K+2)\lambda^{-2}/2}-1\big)}{(K+2)\lambda^{-2}/2}\longrightarrow2
\qquad(\lambda\to\infty),
\]
which is the limit $\hat a(s)\to4$ of Fact~\LR{2.2}(ii) at $|s|=\frac12$. This leads to
$|v-(2\hat z-4\theta)|=2|\theta|\,|2-\lambda^2a_K(\lambda^{-2}/2)|\le2C_\theta|2-\lambda^2a_K(\lambda^{-2}/2)|\to0$
for $|\theta|\le C_\theta$. Since $\chi(v)=e^{-av^2}$ is globally Lipschitz,
$\hat\rho^\chi_i\to\overline\rho^\chi_{(0,0),0}(\hat w,\hat z,\theta)=(2\pi)^{-n/2}e^{-|\hat w|^2/8}\chi(2\hat z-4\theta)$
uniformly on $\spt\hat\psi'\times[-C_\theta,C_\theta]$, the model kernel at the rescaled scale
$\frac12$. The integrands converge uniformly with a common compact support to the
continuous function $\hat\psi'g_1\overline\rho^\chi$. By the weak convergence
$\fm^{\lambda_i}_{-1/2}\to\fm_{-1/2}=\sum_j(\cH^n\llcorner P_j\times\delta_{2\bar\theta_j})\otimes\delta_{\bar\theta_j}$
and the uniform local mass bound \cite[Proposition~4.2(a)]{PaperI}, we have
\[
\lim_i\Theta'_{A;p,T}(\lambda_i^{-2}/2)=\int_{P_1}\hat\psi'(\hat w,2\bar\theta_1)\,\overline\rho^\chi_{(0,0),0}(\hat w,2\bar\theta_1,\bar\theta_1)\,d\cH^n(\hat w)\le\int_{P_1\times\{2\bar\theta_1\}}\overline\rho^\chi_{(0,0),0}=1,
\]
where the band-$2$ term vanishes. The last equality follows from Lemma~\ref{lem:gauss-plane} (applied with
$w_0=0$, $h=0$, $\sigma=\frac12$, $Z=2\bar\theta_1=4\sigma\bar\theta_1$
and $\bar\theta=\bar\theta_1$, so that $d_P=q_P=\ell_P=0$).
The inequality is in general strict; only the bound is used. Now (a) and constant (3) yield
$\Theta'_A(p,T)\le1+\eps_0/4+C_{\rm bg}\lambda^{-2}+o(1)\le1+\eps_0/2$ for
$i$ large.

\emph{(c)} We have $\Theta'_{A;p,T}(\sigma)+\Theta'_{B;p,T}(\sigma)=\int_{\cN(T-\sigma)}\psi'\rho^\chi_{p,T}\,d\mu_{T-\sigma}$.
The difference between this sum and
$\Theta^\chi_{p,T}(\sigma)=\int\psi_p\rho^\chi_{p,T}d\mu_{T-\sigma}$ equals
$\int(\psi_p-\psi'\mathbf 1_{\cN(T-\sigma)})\rho^\chi_{p,T}d\mu$. This difference is concentrated in the union of
$\{|w_p|\ge r/4\}$ and $\{|z_p|\ge2\bb^2r^2\}$. In other words, outside $\{\psi'=1\}$
a point satisfies either $|w_p|\ge r/4$ or $|z_p|\ge2\bb^2r^2$, and outside $V$ it
satisfies either $|w_p|\ge r$ or $|z_p|\ge4\bb^2r^2$. Because $f_p=|w_p|^2/16$,
the horizontal part satisfies $f_p\ge(r/16)^2$. Thus, the difference is bounded by
the tail (\LR{6.5}) with $R_{\rm tail}=r/16$ and $Z=2\bb^2r^2$, which for fixed $i$ converges to $0$
as $\sigma\to0$. Hence, both limits add up to $\Theta^\chi(p,T)=2$.
\end{proof}

\begin{lemma}[monotonicity and comparison for a piece]\label{lem:piece-mono}
Let us fix $i$ large, set $\lambda=\lambda_i$, $h:=\lambda^{-2}$ and $r=R/\lambda$, and let
$\tau'_r:=\min\{\tau_r,h/8\}$ with $\tau_r$ from \eqref{eq:tau-r}. A centre $(q,t_*)$ is called
\emph{admissible} if $q\in\Upsilon_p^{-1}(\delta_{r/32}\cB_1)$ and $t_*\in(T-h/4,T]$. So, for
$0<\sigma\le\tau'_r$, we have $t_*-\sigma\in(T-3h/8,T)$, where $\Psi_A$ is defined, and
$\Theta'_{A;q,t_*}(\sigma)\le\Theta^\chi_{q,t_*}(\sigma)$ (Lemma~\ref{lem:piece-cutoff}(c)).
\begin{enumerate}[(a)]
\item There exist constants $C_2',C_5'$, depending on $r$, $h$, $\psi_{\rm hor},\psi_{\rm ver}$ and the data of
(\LR{6.3}), such that for every admissible centre and $t\in[t_*-\tau'_r,t_*)$
the inequality \eqref{eq:sheet-mono} holds with $\Psi_A$ in place of $\Psi_j$. Consequently,
$\Theta'_A(q,t_*):=\lim_{\sigma\to0}\Theta'_{A;q,t_*}(\sigma)$ does exist, and
$\Theta'_{A;q,t_*}(\sigma')\le\Theta'_{A;q,t_*}(\sigma)+C_5'\sigma$ for $0<\sigma'\le\sigma\le\tau'_r$.
\item Let now $r_{\rm c}\le\min\{r_M,r/32\}$ and $\Lambda\ge1$ be subject to the conditions of
Lemma~\LR{6.1}, with $\sigma_*:=r_{\rm c}^2/\Lambda^2\le\tau'_r$. For
$q\in\Upsilon_p^{-1}(\delta_{r_{\rm c}}\cB_1)$ and $t\in(T-h/4,T]$ put
$\tilde\Theta'_{A;q,t}(\sigma_*):=\int\Psi_A(\cdot,t-\sigma_*)\tilde\rho^\chi_{q,t}\,d\mu_{t-\sigma_*}$,
with the kernel constructed in Section~\LR{6.1}. Then Lemma~\LR{6.1} yields an analogous conclusion, where
$\Theta'_{A;q,t}(\sigma_*)$ and $\tilde\Theta'_{A;q,t}(\sigma_*)$ replace $\Theta^\chi_{q,t}(\sigma_*)$ and
$\tilde\Theta_{q,t}(\sigma_*)$, with the same constants. Moreover, $(q,t)\mapsto\tilde\Theta'_{A;q,t}(\sigma_*)$
is continuous on $\Upsilon_p^{-1}(\delta_{r_{\rm c}}\cB_1)\times(T-h/4,T]$. Besides,
$\tilde\Theta'_{A;p,t}(\sigma_*)=\Theta'_{A;p,t}(\sigma_*)$.
\item Finally, for admissible centres and $0<\sigma\le\tau'_r$,
\[
0\le\int_{\cN_A(t_*-\sigma)}\psi_q\rho^\chi_{q,t_*}\,d\mu_{t_*-\sigma}-\Theta'_{A;q,t_*}(\sigma)\le
\tau^{\rm cut}_r(\sigma):=\tail\Big(\frac r{192},\ \frac{\bb^2r^2}{48^2};\ \sigma\Big),
\]
and $\bar\tau^{\rm cut}_r(\sigma):=\sup_{0<\sigma'\le\sigma}\tau^{\rm cut}_r(\sigma')\to0$ as $\sigma\to0$.
\end{enumerate}
The same is true with respect to $B$.
\end{lemma}
\begin{proof}
(a) This is a consequence of the proof of Lemma~\ref{lem:sheet-mono}, replacing $\Psi_j$ with $\Psi_A$ and the separation \eqref{eq:cutoff-sep} with \eqref{eq:cutoff-sep-piece}. Such separation occurs on the supports of $\overline\nabla\psi'$ and $\overline\nabla^2\psi'$ by Lemma~\ref{lem:piece-cutoff}(b),(c). At those points, the kernel enjoys the same decay as established in that proof: in the former case $\rho\le(4\pi\tau)^{-n/2}e^{-r^2/(16\cdot48^2\tau)}$; in the latter, $|v|\ge\bb^2r^2/(2\cdot48^2\tau)$ for $\tau\le\tau_r$ per \eqref{eq:tau-r}. The bounds $|(\partial_t-\Delta)\Psi_A|+|\nabla\Psi_A|^2/\Psi_A\le C(r)$ and the area bound $\mu_0(\Sigma)$ are admissible since $i$ is fixed. The $\theta^2$-identity, needed to derive the integrability, is obtained as in the derivation of \eqref{eq:piece-energy}, with the same support.

(b) This is a consequence of the proof of Lemma~\ref{lem:sheet-compare}(a) by replacing $\Psi_j$ with $\Psi_A$ as well as employing the current $r_{\rm c}$ and $\sigma_*$, with the sets $G$ and $G_0$ defined as there. Inside $G_0$, the same kernel comparison and bound on the mass follow, due to $0\le\Psi_A\le1$. On its complement, Lemma~\ref{lem:piece-cutoff}(c) gives $\Psi_A\le\psi_q\circ F$; therefore, the closed-flow tail in (\LR{6.5}) also provides the appropriate bound. As for the continuity, the integrand $\Psi_A(x,t-\sigma_*)\tilde\rho^\chi_{q,t}(F_{t-\sigma_*}(x),\theta(x,t-\sigma_*))$ is bounded and continuous in $(x,q,t)$. This comes from the smoothness of $\Psi_A$ on $\Sigma\times(T-h,T)$, from $t-\sigma_*\in(T-3h/8,T)$, and from $\Sigma$ being compact.

(c) The difference is $\int_{\cN_A(t_*-\sigma)}(\psi_q-\psi')\rho^\chi_{q,t_*}\,d\mu$. On $\{\psi'=1\}$, the corresponding integrand is $\le0$. On $V\setminus\{\psi'=1\}$ it is bounded by $\psi_q\rho^\chi_{q,t_*}$ ($\psi_q=1$ on $V$), and on this set, by Lemma~\ref{lem:piece-cutoff}(b), we obtain $\|q'-p\|_p\ge r/4$. Hence, by virtue of \eqref{eq:cutoff-sep-piece}, either $f_q\ge(r/48)^2/16=(r/192)^2$ or $|z_q|\ge\bb^2r^2/48^2$. Therefore, by using the tail estimate (\LR{6.5}), we conclude that this part contributes at most $\tau^{\rm cut}_r(\sigma)$ to the integral. Outside $V$, the integrand vanishes, since $\cN_A(t_*-\sigma)\subset F^{-1}(V)$ and $\psi'=0$ there. The difference is non-negative since $\psi_q\ge\psi'$ on $V$. Finally, $\bar\tau^{\rm cut}_r(\sigma)\to0$ exactly as in Lemma~\ref{lem:sheet-compare}(b).
\end{proof}

\begin{proposition}[terminal regularity of a piece]\label{prop:piece-terminal}
Now take $i$ large, and let $\lambda=\lambda_i$, $h=\lambda^{-2}$ and $r=R/\lambda$.
When $\Theta'_A(p,T)<1+\eps$, there is $0<\varrho\le r/100$ with $\varrho^2<h/16$ and
\[
 \overline{\cC_\varrho(p,T)}\cap\{t<T\}
 =\overline{V_\varrho}\times[T-\varrho^2,T)
 \subset V\times(T-h/16,T)\subset\cU^-
\]
such that one of the two options listed below is valid.
\begin{enumerate}[(a)]
\item $(p,T)\notin\overline{\cM_A}$, the piece is absent from the closed cylinder
$\overline{\cC_\varrho(p,T)}$, and $\Theta'_A(p,T)=0$.
\item $(p,T)\in\overline{\cM_A}$, and $\cM_A$ has the closed-cylinder graph
as specified by Proposition~\ref{prop:local-terminal}(b). Its terminal sheet $S_A$ passes
through $p$, the slices converge smoothly and locally in $V_\varrho$, and
$|B|$ is bounded up to $T$ there. Also, $\Theta'_A(p,T)\ge1$, and $\hat F$
is injective on $\cN_A\cap\hat F^{-1}(\overline{\cC_\varrho(p,T)})$.
\end{enumerate}
The same holds for $B$ when $\Theta'_B(p,T)<1+\eps$.
\end{proposition}
\begin{proof}
Fix splitting scales \(\lambda_i\) and apply the arguments from Section~\ref{subsec:terminal-input} with \(g_A=(1+\eps-\Theta'_A(p,T))/2\). These are, respectively, Lemma~\ref{lem:piece-mono}(a), (b), and (c). Fix \(r_{\rm c}\le r/32\) and \(\sigma_*\le\min\{\tau'_r,T/2\}\). Then, since \(\rho_1\le r/32\) and \(\rho_1^2\le\tau'_r\le h/8\), all centres used there satisfy the conditions, and \(t-\sigma\in(T-3h/8,T)\) whenever \(0<\sigma\le\sigma_*\). Then on \(V_{\rho_1}\times(T-\rho_1^2,T]\),
\begin{equation}\label{eq:Heps-piece}
 \int_{\cN_A(t-\sigma)}\psi_q\rho^\chi_{q,t}\,d\mu_{t-\sigma}
 \le1+\eps-3g_A/4,\qquad 0<\sigma\le\sigma_* .
\end{equation}
Here we have \(d\le r_1\) since \(r_{\rm c}\le r_M\) and \(\sigma_*\le\tau_0\). In addition, \(d^2\le\sigma_*/2\le h/16\), so that the preterminal segment of the set \(\cC_d(p,T)\) is contained in \(\cU^-\). By Lemma~\ref{lem:split}(e) we get the local flow for \(\cU^-\). The truncations at $t_k\uparrow T$, restricted to $\cC_d(p,T)$, are proper local flows by Remark~\LR{2.4}(2),(3), and each satisfies $(\mathrm H_\eps)$ by \eqref{eq:Heps-piece}. On the piece, the cut-off $\psi'$ is at most $\psi_p$ and equals it in $V_{r/4}$ (Lemma~\ref{lem:piece-cutoff}(b),(c)). Apply the Proposition~\ref{prop:local-terminal}. Condition \(\varrho<d/100\) ensures the closed lower boundary is strictly above the plane \(T-h/16\). Also, its conclusion concerning the injectivity holds throughout the preterminal section of this cylinder. For \(B\), use the own margin \((1+\eps-\Theta'_B(p,T))/2\) there.
\end{proof}

\begin{lemma}[rescaling of a terminal sheet]\label{lem:sheet-rescale}
Let \(q\in M\) be arbitrary, let \(\varrho>0\), and put
\(V_\varrho(q):=\Upsilon_q^{-1}\{|w|<\varrho,\ |z|<\bb^2\varrho^2\}\). We assume that
the triple \((\tilde\Sigma,\tilde\cN,\tilde F)\) is a smooth local Legendrian flow with upper end \(T\)
in an open set \(\tilde\cU\subset M\times\R\) which contains the open box
\(V_\varrho(q)\times(T-\varrho^2,T)\). We further assume that the trace \(\tilde\cM\) has the closed-cylinder
representation of Proposition~\ref{prop:local-terminal}(b) at \((q,T)\) with the radius
\(\varrho\) (with \(q\) in place of \(p\)). That means the following. There are \(Y_0\in\tilde\cM\), a
radius \(r_{\mathrm{adm}}>0\) and a chart \(\tilde U\Lambda_{Y_0,r_{\mathrm{adm}}}\) in which
\(\overline{\cC_\varrho(q,T)}\) lies in \(\{|x|<\frac14,|y|<2,|z|<\bb^2\}\times(-\frac1{16},\frac1{16})\).
Moreover, there are functions \(u,\theta,\zeta\) defined on
\(Q=\{|x|<\frac12,|s|<\frac14,s\le T'\}\), \(T'=(T-t(Y_0))/r_{\mathrm{adm}}^2\), smooth
up to \(s=T'\) (one-sided), such that \(\tilde\cM\cap\overline{\cC_\varrho(q,T)}\)
is the part lying in \(\overline{\cC_\varrho(q,T)}\) of the Legendrian graph of \(u\) over
\(Q\cap\{s<T'\}\), with height \(\zeta\) and Legendrian angle \(\theta\).

The time-\(T'\) slice \(S:=\{(x,u(x,T'),\zeta(x,T'))\}\) (in the chart) of this graph, called the terminal sheet,
is an embedded Legendrian sheet, which is not part of
\(\tilde\cM\). We assume that it passes through the point \(q\). Let \((\Sigma',\cN',F')\) be the restriction of
\(\tilde F\) to the open box \(V_\varrho(q)\times(T-\varrho^2,T)\); by Remark~\LR{2.4}(3),
this is a smooth local Legendrian flow there with upper end \(T\). Its trace
\(\cM'=\tilde\cM\cap(V_\varrho(q)\times(T-\varrho^2,T))\) is the part of that graph in the open box.
Finally, we assume that \(\hat F'\) is injective and that
\(|B|\) is bounded on \(\cN'\).

Let \(P^*\subset\C^n\) be the
image of \(T_qS\subset\cD_q\) under \(d(\pi\circ\Upsilon_q)_q\); this is a Lagrangian plane,
as in the proof of Theorem~\ref{thm:C}(c). Let \(\theta^*\) be the Legendrian angle of
\(S\) at \(q\).

Then for every \(\lambda\to\infty\) the rescalings
\(\delta_\lambda\circ\Upsilon_q\circ F'_{T+\lambda^{-2}s}\)
of \(F'\) at \((q,T)\), which are defined for \(s<0\) only, converge to the lifted plane
\(P^*\times\{4|s|\theta^*\}\), in \(C^m\) on compact subsets of \(\Hn\times(-\infty,0)\) for every \(m\), together with their
Legendrian angles, whose limit is the constant \(\theta^*\). More precisely, there is \(\varrho'\in(0,\varrho]\) such that, for all \(\bar S,R>0\) and \(\lambda\) large, the rescaled slices of \(F'\) at the times \(s\in[-\bar S,0)\) are, inside the rescaled box \(\delta_\lambda\Upsilon_q(V_{\varrho'}(q))\) (which exhausts \(\Hn\)), parts of the graphs over \(P^*\) of functions \((\tilde v,\tilde\zeta)(\cdot,s)\). At \(s=0\), we take as value the rescaled terminal sheet \(\delta_\lambda\Upsilon_q(S)\), which is not a slice of \(F'\). Then \(\tilde v\to 0\) and \(\tilde \zeta\to 4|s|\theta^*\) in \(C^m(\{a'\in P^*:|a'|\le R\}\times[-\bar S,0])\) for every \(m\), and the angles converge to \(\theta^*\). This lemma concerns only the local flows \(\tilde F\) and \(F'\). It does not use the standing hypothesis (P\(_\perp\)) of this subsection, nor (P) or (T).
\end{lemma}
\begin{proof}
We go along the computation in the proof of Theorem~\ref{thm:C}(c), from the paragraph
\emph{(c): graph representation over $P_j^*$} to the paragraph \emph{Convergence of the
rescaled sheets}, applying it at the point $q$, in the chart $\Upsilon_q$, to the sheet
$\cM'=\hat F'(\cN')$. The following modifications and omissions must be made. Nothing else in those
paragraphs depends on the setup of Section~\ref{subsec:sheet-terminal}.
\begin{enumerate}[(1)]
\item The initial use of Theorem~\ref{thm:C}(b) and of the chart of
Proposition~\ref{prop:sheet-terminal}(b) is substituted by the hypothesis: the closed-cylinder
representation of the trace $\tilde\cM$ of the larger flow, whose functions are smooth up to
the upper end $s=T'$, with the graph over $Q\cap\{s<T'\}$. We compare the flow $F'$ with this representation
only on their common domain, the open box at the times $t<T$: the points of the graph over
$Q\cap\{s<T'\}$ close enough to $(q,T)$ belong to the open box and hence form the trace $\cM'$ there.
Finally, we append separately the terminal sheet $S\times\{T\}$, the time-$T'$ slice. So near $(q,T)$ the
set $\cM'\cup(S\times\{T\})$ is the graph of $(u,\zeta)$ over $\{s\le T'\}$. This is an embedded
$(n+1)$-manifold with boundary $S\times\{T\}$, smooth up to the boundary, on which the time
function has no critical points. Since $S$ is Legendrian, we conclude that the plane $P^*$ is Lagrangian by the argument of (c).
We apply then the inverse function theorem to obtain the graph $(v,\zeta)$ over $P^*$ near
$(q,T)$, on some $\{|a|<\varrho''\}\times[T-\delta',T]$. In the box $V_{\varrho'}(q)$ it coincides with
the slice of $\cM'$ for $t<T$ and with $S$ for $t=T$. This smoothness up to $T$ gives the Taylor bounds
\eqref{eq:v-taylor}--\eqref{eq:zeta-taylor}, as there.
\item By the same hypothesis, the angle is smooth up to the upper end on this graph, so
$\theta^*$ is its value at $(q,T)$.
\item The parameter point $\bar y(t)$ of the point of $\cM'(t)$ over $a=0$ is smooth in $t$.
This follows because $\hat F'$ is proper (Definition~\LR{2.3}(a), for the restriction of
$\tilde F$ to the open box, Remark~\LR{2.4}(3)) and an injective immersion, hence
an embedding onto $\cM'$. Lemma~\ref{lem:sheets} is not used.
\item In \eqref{eq:height-rate} the bounds $|H|\le C(T-t)^{-1/2}$ and
$|dF_t(\dot{\bar y})|\le C(T-t)^{-1/2}$
(which come there from Proposition~\ref{prop:curv-bound}(b)) are replaced by
$|H|\le\sqrt n\sup|B|$ and $|dF_t(\dot{\bar y})|\le|\dot Y|+|H|+2C_\theta$.
Both right-hand sides are bounded according to the hypothesis. Since $|v(0,t)|\le C(T-t)$,
in \eqref{eq:height-rate} we obtain the error $O(T-t)$, so that
$\frac{d}{dt}\zeta(0,t)=-4\theta(\bar y(t),t)+O(T-t)$ and
$\zeta(0,t)=4\theta^*(T-t)+o(T-t)$, as in \eqref{eq:height-zero}.
\item Now $\theta^*$ stands for the angle of $S$ at $q$. The rescaling argument involves this angle directly and requires no
comparison with the labels from \textup{(T)} in
Lemma~\ref{lem:sheets}(a).
\end{enumerate}
The paragraph \emph{Convergence of the rescaled sheets} can then be used in its original form
with $q$ in place of $p$, for every $\bar S>0$ and $R>0$. It gives
the stated convergence of the graph functions, with the value at $s=0$ given by
$\delta_\lambda\Upsilon_q(S)$, and therefore of the rescalings of $F'$ for $s<0$ and of
their angles.
These arguments involve only the hypotheses of the lemma, the flow equation (\LR{2.1}) and the chart identities in Fact~\LR{2.1}. They use
none of (P), (P$_\perp$), (T),
Lemmas~\ref{lem:other-plane}, \ref{lem:grouping}, \ref{lem:sheets} or
Propositions~\ref{prop:scale-density}, \ref{prop:curv-bound}.
\end{proof}

\begin{theorem}[one transverse tangent flow suffices]\label{thm:one-transverse}
Assume (S), (F) and (P$_\perp$). Then (T) holds: every weak contact tangent flow at $(p,T)$ is $\cP(P_1,P_2)$, hence $\mathfrak P=\{(P_1,P_2)\}$ and the tangent flow is unique. Therefore all conclusions (a)--(e) of Theorem~\ref{thm:C} follow at $(p,T)$; in particular, $p$ is not a curvature singularity of $F$ at $T$.
\end{theorem}
\begin{proof}
\emph{Step 1: the two pieces.} Fix $i$ sufficiently large, as required in constant (7), and such that
Lemmas~\ref{lem:annulus}, \ref{lem:split}, \ref{lem:piece-cutoff} and~\ref{lem:piece-density}
apply. Let $\lambda=\lambda_i$. By Lemma~\ref{lem:split}(e), $\cN=\cN_A\sqcup\cN_B$, and
the two pieces are smooth local Legendrian flows in $\cU^-$ with upper end $T$.

\emph{Step 2: densities.} By Lemma~\ref{lem:piece-density}(b),(c),
$\Theta'_A(p,T),\Theta'_B(p,T)\le1+\eps_0/2<1+\eps$ and $\Theta'_A(p,T)+\Theta'_B(p,T)=2$.

\emph{Step 3: both pieces are sheets.} Applying Proposition~\ref{prop:piece-terminal} to $A$
and to $B$, each density is either $0$ or at least $1$. The sum of the densities is $2$ and each one is
at most $1+\eps_0/2<2$; then neither is $0$. Accordingly, both pieces are in case (b), with
$\Theta'_A(p,T)=\Theta'_B(p,T)=1$. Let $\varrho$ be the smaller of the two radii. Denote by $S_A,S_B$ the
terminal sheets through $p$, and let $\theta_A^*,\theta_B^*$ be their Legendrian angles at $p$.

\emph{Step 4: all flow points near $(p,T)$ lie on the two sheets.} By
Lemma~\ref{lem:split}(e), $\cM\cap\cU^-=\cM_A\cup\cM_B$. Moreover, from
Proposition~\ref{prop:piece-terminal}(b), each $\cM_X\cap\overline{\cC_\varrho(p,T)}$,
$X\in\{A,B\}$, is a single sheet with bounded $|B|$. Then
$\sup\{|B|(x,t):F_t(x)\in V_\varrho\}$ stays bounded as $t\to T$, and $p$ is not a curvature
singularity.

\emph{Step 5: unordered tangent configuration.} Set for $X\in\{A,B\}$
$P_X^*\subset\C^n$ to be the projection of $T_pS_X$ and let $\varrho_X\ge\varrho$ be the radius
of Proposition~\ref{prop:piece-terminal} for $X$. Now use
Lemma~\ref{lem:sheet-rescale} with $q=p$, $V_\varrho(p)=V_\varrho$, bigger flow
$\tilde F:=F|_{\cN_X}$ being a smooth local Legendrian flow in $\tilde\cU:=\cU^-$ with $T$ as
the upper end (Lemma~\ref{lem:split}(e)) and its restriction $F'$ to the open box $V_\varrho\times(T-\varrho^2,T)$.
The box is contained in $\cU^-$ because $\overline{\cC_{\varrho_X}(p,T)}\cap\{t<T\}\subset\cU^-$
by Proposition~\ref{prop:piece-terminal} and $\varrho\le\varrho_X$. So $F'$ is a smooth local
Legendrian flow on it (Remark~\LR{2.4}(3)). The closed-cylinder representation of
$\cM_X$ at $(p,T)$ with the radius $\varrho_X$ from
Proposition~\ref{prop:piece-terminal}(b) intersected by
$\overline{\cC_\varrho(p,T)}\subset\overline{\cC_{\varrho_X}(p,T)}$ is our required representation
with the radius $\varrho$ in Lemma~\ref{lem:sheet-rescale} with the same chart, functions and
$T'$ (take the graph over $Q\cap\{s<T'\}$). The terminal sheet is $S_X$ which goes through $p$
and is not in $\cM_X$. Now $V_\varrho\times(T-\varrho^2,T)\subset\overline{\cC_{\varrho_X}(p,T)}$
so the map $\hat F'$ is injective and $|B|$ is bounded on $F'$ parameter domain by
Proposition~\ref{prop:piece-terminal}(b) for the radius $\varrho_X$. So for any
$\lambda'\to\infty$ the rescaled sheet $X$ converges to $P_X^*\times\{4|s|\theta_X^*\}$ smoothly
on compact sets in $\Hn\times(-\infty,0)$ with the constant angle $\theta_X^*$. And by
Step~4 for compact $\cK\subset\Hn$ and large $\lambda'$ the rescaled points of the two sheets are
the points of $F^{\lambda'}_s$ in $\cK$. So for any weak contact tangent flow at $(p,T)$ we have
the joint measures
\[
\fm_s=\sum_{X\in\{A,B\}}\big(\cH^n\llcorner P_X^*\times\delta_{4|s|\theta_X^*}\big)\otimes\delta_{\theta_X^*}\qquad(s<0),
\]
with an unordered configuration of two multiplicity-one lifted planes.

\emph{Step 6: identification with the given sequence; (T).} From
\cite[Corollary~4.7(b)]{PaperI}, we see that this tangent flow has angle measure
$\delta_{\theta_A^*}+\delta_{\theta_B^*}$, each plane having vertex density $1$. This measure equals
$\nu_{p,T}=\delta_{\bar\theta_1}+\delta_{\bar\theta_2}$, which yields the
identity $\{\theta_A^*,\theta_B^*\}=\{\bar\theta_1,\bar\theta_2\}$, with
$\theta_A^*\ne\theta_B^*$. As for the sequence of (P$_\perp$), its limit is
$\cP(P_1,P_2)$, whose joint measures are
$\sum_j(\cH^n\llcorner P_j\times\delta_{4|s|\bar\theta_j})\otimes\delta_{\bar\theta_j}$. From
Step~5, those are also the measures displayed there. Testing with
$\gamma(x)\varpi(\theta)$, where $\varpi$ is supported near $\bar\theta_j$, implies that
the plane of angle $\bar\theta_j$ in the unordered pair is actually $P_j$. Renaming
$A,B$ such that $\theta_A^*=\bar\theta_1$, one gets that
$(P_A^*,\theta_A^*)=(P_1,\bar\theta_1)$ and $(P_B^*,\theta_B^*)=(P_2,\bar\theta_2)$,
which means in particular that $P_A^*\cap P_B^*=P_1\cap P_2=\{0\}$. In conclusion, every weak contact tangent flow
at $(p,T)$ equals $\cP(P_1,P_2)$, and $\mathfrak P=\{(P_1,P_2)\}$, proving (T).

\emph{Step 7: Theorem~\ref{thm:C}.} The hypotheses (S), (F), (P), (T)
of Theorem~\ref{thm:C} are now seen to be fulfilled at $(p,T)$. Hence its conclusions (a)--(e)
follow. In Steps~1--6 we have used none of (T),
Lemma~\ref{lem:other-plane}, Propositions~\ref{prop:scale-density}
and~\ref{prop:curv-bound}, Lemma~\ref{lem:grouping} or Lemma~\ref{lem:sheets}.
\end{proof}

\begin{corollary}[Type~I curvature singularities with two angles]\label{cor:typeI-transverse}
In the setting of Corollary~\ref{cor:Cprime}, in case (iii) every weak contact tangent flow at $(p,T)$ is a two-plane configuration $\cP(P_1', P_2')$ with $P_1' \cap P_2' \ne\{0\}$.
\end{corollary}
\begin{proof}
In case (iii) each weak contact tangent flow is some $\cP(P_1',P_2')$ with the angles $\bar\theta_1\ne\bar\theta_2$ and multiplicity-one planes. If one of them had $P_1'\cap P_2'=\{0\}$, then (P$_\perp$) would hold at $(p,T)$. It would then follow from Theorem~\ref{thm:one-transverse} that $p$ is not a curvature singularity, contradicting the hypothesis of Corollary~\ref{cor:Cprime}.
\end{proof}

\subsection{Height bands at an arbitrary terminal point}\label{subsec:bands-general}

The height bands in Lemma~\ref{lem:bands}(a) have been derived subject to the two-plane hypothesis (P). Hypothesis (P) enters the proof of \cite[Proposition~5.7(b)]{PaperI} only in order to guarantee that the limits of the rescalings are carried by finitely many height layers. This is true at every terminal point by \cite[Theorem~4.5(v)]{PaperI}, with the angle set of \cite[Corollary~4.7]{PaperI}. We record the general statement and its consequence for the local components of the rescaled flow. The results of this subsection use only (S), (F) and the structure theory of \cite{PaperI}; neither Theorem~\LR{2.15} nor Theorem~\LR{6.2} is required. Throughout, $p\in M$ is a point, and $\nu_{p,T}=\sum_{j=1}^Nm_j\delta_{\bar\theta_j}$ is the angle measure of \cite[Corollary~4.7]{PaperI}, with $\bar\theta_1<\ldots<\bar\theta_N$, $N\geq0$ and $m_j\ge1$ real. So $\Theta^\chi(p,T)= \nu_{p,T}(\R)$, and $\Theta^\chi(p,T)=0$ if and only if $N=0$. We also put $\gamma:=\min_{j\ne k}|\bar\theta_j-\bar\theta_k|$ when $N\ge2$. Assertions involving $\gamma$ are void when~$N\le1$.

\begin{lemma}[height bands at an arbitrary terminal point]\label{lem:bands-general}
Assume (S) and (F), and let $\dd$ be as in \eqref{eq:dd}. \begin{enumerate}[(a)]
\item If $N=0$, there is $r_\emptyset>0$ such that every flow point $X=(q,t)$
with $t<T$ has $\dd(X)> r_\emptyset$, i.e.\ $F_t(\Sigma)\cap\Upsilon_p^{-1}\{|w|\le r_\emptyset,\ |z|\le\bb_{\rm I}^2r_\emptyset^2\}=\emptyset$
for $t\in[T-r_\emptyset^2,T)$.
\item If $N\ge1$, for every $\eps\in(0,1]$ there is $r_{\rm b}(\eps)>0$ such that
all flow points $X=(q,t)$ with $t<T$ and $\dd(X)\le r_{\rm b}(\eps)$ satisfy
\begin{equation}\label{eq:bands-general}
\min_{1\le j\le N}\big|z_p(q)-4(T-t)\bar\theta_j\big|\le\eps\,\dd(X)^2 .
\end{equation}
So $|z_p(q)|\le(4C_\theta+1)\dd(X)^2<\bb_{\rm I}^2\dd(X)^2$. Thus for such points
$\dd(X)=\max\{|w_p(q)|,(T-t)^{1/2}\}$. If $N\ge2$, the $N$ bands
$\{|z_p-4(T-t)\bar\theta_j|\le\eps\,\dd^2\}$ are pairwise disjoint where
$\eps\,\dd^2<2(T-t)\gamma$, and there no flow point lies between them.
\end{enumerate}
Now with (P) (b) equals Lemma~\ref{lem:bands}(a), $N=2$.
\end{lemma}
\begin{proof}
\emph{(b).} Suppose that the assertion does not hold for some $\eps\in(0,1]$. Then
there exist flow points $q_k=F_{t_k}(x_k)$ such that $r_k:=\dd(q_k,t_k)\to0$,
$\min_j|z_p(q_k)-4(T-t_k)\bar\theta_j|>\eps r_k^2$. Rescale at $(p,T)$ as follows: $\lambda_k:=r_k^{-1}$. Rescaled
points $\hat q_k=(\hat w_k,\hat z_k):=\delta_{\lambda_k}\Upsilon_p(q_k)$ and
times $\hat s_k:=-(T-t_k)r_k^{-2}\in[-1,0)$ satisfy $\max\{|\hat w_k|,|\hat s_k|^{1/2},\bb_{\rm I}^{-1}|\hat z_k|^{1/2}\}=1$
and $\min_j|\hat z_k-4|\hat s_k|\bar\theta_j|>\eps$. Being points in a compact
set, there exists a subsequence such that $(\hat q_k,\hat s_k)\to(\hat q,\hat s)$, where
$\hat q=(\hat w,\hat z)$, $|\hat w|\le1$, $\hat s\in[-1,0]$, and $\min_j|\hat z-4|\hat s|\bar\theta_j|\ge\eps$.
From \cite[Proposition~4.2(c)]{PaperI} (with $S_0=4$), there exists a subsequence such
that the rescalings for all $s\in[-S_0,0)=[-4,0)$ converge to a weak contact
tangent flow $(\mu_s,\fm_s)$ at $(p,T)$. By \cite[Theorem~4.5(v)]{PaperI}, for all
$s\in[-S_0,0)$ we have $\mu_s=\sum_{j'}\|\cC_{j'}\|\times\delta_{4|s|\bar\theta'_{j'}}$. Here
$\bar\theta'_{j'}$ are the angles of this tangent flow. By
\cite[Corollary~4.7]{PaperI}, the set $\{\bar\theta'_{j'}\}$ coincides with
$\{\bar\theta_1,\dots,\bar\theta_N\}$. Thus, $\mu_s$ is supported by
$\bigcup_{j=1}^N\spt\cC_j\times\{4|s|\bar\theta_j\}$. We do not use any properties of the cones $\cC_j$
below.

With the constants $c_{\rm cl},R_*,Z_*$ of \cite[Lemma~3.8]{PaperI} take $c_B\in(0,\frac18)$ so that
$2(R_*\sqrt{c_B}+Z_*c_B)+4c_BC_\theta<\eps/2$. The evaluation time
$\hat s-c_B$ is in $[-\frac98,0)\subset[-S_0,0)$. Then $|\hat s_k-\hat s|<c_B/2$ for large $k$, which implies that
$\sigma_k:=r_k^2(c_B+\hat s_k-\hat s)\in(\frac12c_Br_k^2,\frac32c_Br_k^2)$ is positive. It holds
$\sigma_k\le\min\{\tau_0,t_k,1/(4C_5)\}$ and $t_k-\sigma_k=T+r_k^2(\hat s-c_B)>0$ is the
\emph{fixed} rescaled time $\hat s-c_B$. As $q_k$ is in the flow at time $t_k$, the
contrapositive of \cite[Lemma~3.8]{PaperI} yields
$\mu_{t_k-\sigma_k}(F^{-1}_{t_k-\sigma_k}(\cQ_{\sigma_k}(q_k)))>c_{\rm cl}\sigma_k^{n/2}$. Also
$\lambda_k^n\sigma_k^{n/2}\to c_B^{n/2}$. We apply Lemma~\ref{lem:box-transfer} to the scales
$\lambda_k$, to the centres $q_k$ having rescaled coordinates $\hat q_k$ tending to $\hat q$, to the
numbers $\sigma_k$, where $\lambda_k^2\sigma_k=\sigma_k/r_k^2\to c_B$, and finally to the time $s=\hat s-c_B$.
The lemma shows that the closed model
box $\overline\cQ:=\ell_{\hat q}\{f\le R_*^2c_B,\ |z|\le Z_*c_B\}$ satisfies
$\mu_{\hat s-c_B}(\overline\cQ)\ge\limsup_k\lambda_k^n\mu_{t_k-\sigma_k}(F^{-1}_{t_k-\sigma_k}(\cQ_{\sigma_k}(q_k)))\ge c_{\rm cl}c_B^{n/2}>0$.

However, for any point $\ell_{\hat q}(w',z')$ in $\overline\cQ$ by the group law we have
$|w'|\le4R_*\sqrt{c_B}$, $|z'|\le Z_*c_B$ and height
$\hat z+z'+\frac12(\hat b\cdot x'-\hat a\cdot y')$ where $\hat w=\hat a+i\hat b$ and $w'=x'+iy'$.
The difference between this height and $\hat z$ is at most $\eps_h:=2(R_*\sqrt{c_B}+Z_*c_B)$
because $|\hat w|\le1$. The heights carried by $\mu_{\hat s-c_B}$ are $4(|\hat s|+c_B)\bar\theta_j$
which are at most $4c_BC_\theta$ away from $4|\hat s|\bar\theta_j$. That is, for any point in
$\overline\cQ$ its height is at distance $\ge\eps-\eps_h-4c_BC_\theta>\eps/2$ from any carried
height. Therefore, $\mu_{\hat s-c_B}(\overline\cQ)=0$, which is a contradiction.

The inequality $|z_p(q)|\le(4C_\theta+1)\dd^2$ is based on \eqref{eq:bands-general}, along with $T-t\le\dd^2$, $|\bar\theta_j|\le C_\theta$, and $\eps\le1$. Given that $4C_\theta+1<\bb_{\rm I}^2$, the vertical part cannot provide the maximum value in the definition of $\dd$; otherwise, $|z_p|=\bb_{\rm I}^2\dd^2$. The half-width of the bands is $\eps\dd^2$ and the centres are separated by a distance no less than $4(T-t)\gamma$. Thus, the bands are disjoint where $2\eps\dd^2<4(T-t)\gamma$, and by \eqref{eq:bands-general} all the flow points in that region are inside one of the bands.

\emph{(a).} In the case $N=0$, all weak contact tangent flows at $(p,T)$ are zero. In fact, the angle set is empty by \cite[Corollary~4.7]{PaperI}, hence $\mu_s=0$ for any $s$ by \cite[Theorem~4.5(v)]{PaperI}. Assume the existence of flow points $X_k$ with $\dd(X_k)\to0$. According to the first and the clearing-out paragraphs in the proof of (b), with any $c_B\in(0,\frac18)$, we would have $\mu_{\hat s-c_B}(\overline\cQ)>0$ for the limit flow, a contradiction. This implies the existence of $r_\emptyset>0$ for which $\dd(X)>r_\emptyset$ for each flow point, which is the stated emptiness.
\end{proof}

\begin{theorem}[one height and one Legendrian angle on each local component]\label{thm:single-angle}
Suppose (S) and (F), and suppose $p\in M$ where $N\ge1$. Let $\lambda_i\to\infty$ be any sequence, and let $F^i_s$, $\theta^i_s$, and $\mu$ denote the rescalings at $(p,T)$ according to \cite[Definition~4.1]{PaperI} with $\mu$ the area measure associated with $F^i_s$ in the rescaled metric. Let $W\subset \Hn$ be any bounded open set, and assume $s_0<0$. Then there exists a sequence $\epsilon_i\to 0$ for which, for all large enough $i$, the following is satisfied:
\begin{enumerate}[(a)]
\item For each connected component $\cD$ of the open set $(F^i_{s_0})^{-1}(W)\subset\Sigma$, there exists some index $j(\cD)\in\{1,\dots,N\}$ with the property that
$\sup_{\cD}|z\circ F^i_{s_0}-4|s_0|\bar\theta_{j(\cD)}|\le\epsilon_i$. If $N\ge2$, then the intervals
$[4|s_0|\bar\theta_j-\epsilon_i,4|s_0|\bar\theta_j+\epsilon_i]$
are pairwise disjoint;
\item For every $\eta>0$ we have
$\lim_{i\to\infty}\mu\big(\{x\in(F^i_{s_0})^{-1}(W):\ |\theta^i_{s_0}(x)-\bar\theta_{j(\cD(x))}|>\eta\}\big)=0$,
with $\cD(x)$ denoting the component containing the point $x$;
\item Suppose $\cD_i\subset(F^i_{s_0})^{-1}(W)$ are non-empty Borel and connected sets (such as components, or open connected subsets of components). Then along a subsequence $j(\cD_i)=:j$ is constant. On this subsequence, the following statements hold:
$\lim_{i\to\infty}\sup_{\cD_i}|z\circ F^i_{s_0}-4|s_0|\bar\theta_j|=0$,
$\theta^i_{s_0}\to\bar\theta_j$ in $\mu$-measure on $\cD_i$, and furthermore, for all $\varpi\in C(\R)$ and $\varphi\in C_c(W)$, it holds that
$\int_{\cD_i}\varpi(\theta^i_{s_0})\,\varphi\circ F^i_{s_0}\,d\mu-\varpi(\bar\theta_j)\int_{\cD_i}\varphi\circ F^i_{s_0}\,d\mu\to0$.
\end{enumerate}
No good time, Type~I hypothesis, almost calibration, rationality, or orientability is assumed, and $n\ge1$ is arbitrary. Statements (a) and (b) hold along the full sequence.
When $N=0$, for sufficiently large $i$ we have
$(F^i_{s_0})^{-1}(W)=\emptyset$
(Lemma~\ref{lem:bands-general}(a)).
\end{theorem}
\begin{proof}
\emph{Step 1: Flow points live in bands.} For each sufficiently large $i$, the set $W$ sits inside the rescaled chart. Consider $x\in(F^i_{s_0})^{-1}(W)$. Introduce the flow point $X=(F_{t_i}(x),t_i)$, where $t_i=T+\lambda_i^{-2}s_0$. The rescaled coordinates $(\hat w,\hat z)=F^i_{s_0}(x)\in W$ obey $w_p=\hat w/\lambda_i$,
$z_p=\hat z/\lambda_i^2$ and $T-t_i=|s_0|/\lambda_i^2$. Hence, $\dd(X)\le D/\lambda_i$, where
$D:=\sup_{(\hat w,\hat z)\in W}\max\{|\hat w|,|s_0|^{1/2},\bb_{\rm I}^{-1}|\hat z|^{1/2}\}<\infty$.
Consider any sequence $\eps'_i\downarrow0$ that is chosen so slowly that $D/\lambda_i\le r_{\rm b}(\eps'_i)$ for each $i$ big enough. Let $\epsilon_i:=D^2\eps'_i$. From Lemma~\ref{lem:bands-general}(b), for every such $x$ it follows that
$\min_j|\hat z-4|s_0|\bar\theta_j|\le\eps'_i\lambda_i^2\dd(X)^2\le\epsilon_i$.

\emph{Step 2: Bands are disjoint intervals.} If $N\ge2$, then the bands
$I_j:=[4|s_0|\bar\theta_j-\epsilon_i,4|s_0|\bar\theta_j+\epsilon_i]$ are pairwise
disjoint for every $i$ with $\epsilon_i<2|s_0|\gamma$.

\emph{Step 3: one band per component.} On a component $\cD$ the continuous function
$z\circ F^i_{s_0}$ takes values in $\bigcup_jI_j$. The preimages of the finitely many disjoint
closed intervals are disjoint, relatively closed and cover $\cD$, so exactly one of them is
$\cD$. This defines $j(\cD)$ and proves (a).

\emph{Step 4: the angle.} For $\eta>0$ and $\delta\in(0,2|s_0|\gamma)$ (and any $\delta>0$ if $N=1$), let us look at the compact set
\[
A_\delta:=\big\{(y,\theta)\in\overline W\times[-C_\theta,C_\theta]:\ \exists j\ \text{with}\ |z(y)-4|s_0|\bar\theta_j|\le\delta\ \text{and}\ |\theta-\bar\theta_j|\ge\eta\big\}.
\]
For sufficiently large $i$, $\epsilon_i\le\delta$, and property (a) guarantees that every $x$ in the set in (b) satisfies $(F^i_{s_0}(x),\theta^i_{s_0}(x))\in A_\delta$. Consequently, the measure appearing in (b) is majorized by $\fm^i_{s_0}(A_\delta)$. Assuming that $\limsup_i\fm^i_{s_0}(A_\delta)>0$, and passing to an appropriately chosen subsequence (so that the above holds true along that sequence), we can, by \cite[Proposition~4.2(c)]{PaperI}, applied for the interval $[-S_1,0)$ with a fixed $S_1>|s_0|$ (an explicitly indicated interval, per the convention stated before Proposition~4.2 at the beginning of this section), pass further to a subsequence for which $\fm^i_{s_0}\to\fm_{s_0}$ weakly. Since $A_\delta$ is compact, it means in particular that $\fm_{s_0}(A_\delta)\ge\limsup\fm^i_{s_0}(A_\delta)>0$. However, from
\cite[Theorem~4.5(v)]{PaperI} and \cite[Corollary~4.7]{PaperI},
$\fm_{s_0}=\sum_j(\|\cC_j\|\times\delta_{4|s_0|\bar\theta_j})\otimes\delta_{\bar\theta_j}$, with the angles of $\nu_{p,T}$. It means therefore that, for
$\fm_{s_0}$-almost every $(y,\theta)$, there is some $j$ such that $z(y)=4|s_0|\bar\theta_j$ and
$\theta=\bar\theta_j$. No such pair belongs to $A_\delta$: if
$|4|s_0|\bar\theta_j-4|s_0|\bar\theta_{j'}|\le\delta<2|s_0|\gamma$, then $j'=j$, and then $|\theta-\bar\theta_{j'}|=0<\eta$. But thus,
$\fm_{s_0}(A_\delta)=0$, yielding a contradiction. This settles (b).

\emph{Step 5: (c).} Each connected $\cD_i$ lies in one component and hence has a label in $\{1,\dots,N\}$; pass to a subsequence on which this label is a fixed $j$. The height bound of (c) is provided by (a). Furthermore, convergence in measure
asserted in (c) is obtained from (b) upon restricting to the Borel set $\cD_i$. For the integral, we use
convergence in measure on $\cD_i\cap(F^i_{s_0})^{-1}(\spt\varphi)$, whose $\mu$-measure is bounded uniformly in $i$ by
\cite[Proposition~4.2(a)]{PaperI}, in addition to the uniform continuity of $\varpi$ on $[-C_\theta,C_\theta]$
and the boundedness of $\varphi$.
\end{proof}

\begin{remark}\label{rem:single-angle}
(1) If $n=1$ then Theorem~\ref{thm:single-angle}(c) with $W=B_{2R}$ covers (i), (ii)
of \cite[Theorem~5.9(b)]{PaperI} and extends them to all dimensions and all times $s_0<0$.
The component of $\Sigma_i\cap(F^i_{s_0})^{-1}(B_{2R})$ considered there, $\Sigma_i$ being open,
is a connected open (hence Borel) subset of $(F^i_{s_0})^{-1}(B_{2R})$. It
carries the label of the component of the latter that it is in. The limit
height is one of the finitely many values $4|s_0|\bar\theta_j$, and $|\bar\theta_j|\le C_\theta$ holds with no length condition like in
\cite[Theorem~5.9(b)(ii)]{PaperI}. Part (iii) of \cite[Theorem~5.9(b)]{PaperI}, that the limit of a component intersecting a smaller ball does not vanish,
is not covered by Theorem~\ref{thm:single-angle}, which does not say anything about the mass
of a component. (2) The Legendrian angle is not a geometric phase (\cite[Remark~2.1, Example~2.2]{PaperI}). If $\Sigma$ is orientable then \cite[Theorem~4.5(vi)]{PaperI} expresses each cone $\cC_j$ of a weak contact tangent flow \eqref{eq:weak-form},
regarded as a varifold, as a finite sum of special Lagrangian cones with pairwise different geometric phases.
It does not claim there is only one phase. In contrast, Theorem~\ref{thm:single-angle}
(with no orientability condition) claims a single height and a single Legendrian angle, not
a single calibration.
\end{remark}
\section{Lagrangian mean curvature flow in \texorpdfstring{$\C^n$}{complex Euclidean space} through the Legendrian lift}\label{sec:lagrangian}

Here we transfer the results of Section~\LR{6} and Section~\ref{sec:twoplanes} to the Lagrangian mean curvature flow of closed rational zero-Maslov Lagrangians in $\C^n$, via a lift to a Legendrian flow in a compact quotient of the Heisenberg group. The lift is the classical one, and we need to check three of its properties. First, it satisfies (S) and (F) with the normalizations of~\cite{PaperI} (see Lemma~\ref{lem:lift}). Further, the terminal densities of the lifted flow at the points of a fibre sum up to no more than the Gaussian density of the Lagrangian flow (see Lemma~\ref{lem:fibre-density}). Moreover, the projected cone measures of a weak contact tangent flow at a fibre point are controlled, angle by angle, by the corresponding measures of the Lagrangian tangent flow along the same sequence of scales (see Lemma~\ref{lem:tangent-compare}). In the two-plane case we also apply the decomposition in Lemma~\ref{lem:two-plane-decomp}.

This section proceeds in two directions, both utilizing the construction of the lift (Lemma~\ref{lem:lift}) and the densities on a fibre (Lemma~\ref{lem:fibre-density}).

In the first one we consider two transverse planes. Suppose that one Lagrangian tangent flow at a point of the final time consists of two transverse multiplicity-one planes with distinct real-valued angles. We then see that near this point the flow consists of two embedded sheets which converge smoothly to transverse sheets, with a bound on the curvature (Corollary~\ref{cor:one-transverse-lag}). Theorem~\ref{thm:lagB} first addresses the case in which every Lagrangian tangent flow at the point is of this kind.

The other direction poses no condition on the structure of the tangent flows. At each fixed negative rescaled time, the Lagrangian angle on every local component of the rescaled flow is near one of finitely many values outside a set of vanishing rescaled area (see Theorem~\ref{thm:single-angle-lag}). The limits at good times, the conditions under which these limits are non-zero, and the inputs of the proof are considered in Section~\ref{subsec:single-angle-lag}. This approach does not utilize Theorem~\LR{6.2} and Theorem~\ref{thm:C}.

\subsection{Setting}\label{subsec:lag-setting}

\emph{Coordinates}. Equip $\C^n$ with the coordinates $\zeta=(\zeta_1,\dots,\zeta_n)$ such that $\zeta_j=\xi_j+i\upsilon_j$, Euclidean metric $|d\zeta|^2$, standard complex structure $J$, Kähler form $\omega=\sum_j d\xi_j\wedge d\upsilon_j$, holomorphic volume form $\Omega=d\zeta_1\wedge\dots\wedge d\zeta_n$, and the Liouville form
\begin{equation}\label{eq:liouville}
\lambda:=\sum_j(\xi_j\,d\upsilon_j-\upsilon_j\,d\xi_j),\qquad d\lambda=2\omega,\qquad
\lambda(V)=\langle J\zeta,V\rangle\ \text{at }\zeta .
\end{equation}
This coordinate system corresponds to the Heisenberg model space with metric $g_0$, complex structure $J_0$, and holomorphic volume form $\Omega_0$ from \cite[\S2.1]{PaperI}, under the coordinate transform $\zeta_j=(x_j-iy_j)/2$ introduced there. In these coordinates, one has $g_0=\frac14\sum_j(dx_j^2+dy_j^2)=|d\zeta|^2$, the functions $\zeta_j$ are $J_0$-holomorphic and $\Omega_0=d\zeta_1\wedge\dots\wedge d\zeta_n$. Therefore this identification is an isometry which carries $J_0$ to $J$ and $\Omega_0$ to $\Omega$. In these coordinates, the horizontal part of the model structure reads
\begin{equation}\label{eq:betabar-zeta}
\overline\beta=-\tfrac14\sum_j(y_j\,dx_j-x_j\,dy_j)=-\lambda,\qquad
\overline\eta=\tfrac12dz-\lambda,\qquad d\overline\eta=\omega_0=-2\omega ,
\end{equation}
since now $x_j=2\xi_j$ and $y_j=-2\upsilon_j$. The horizontal potential of a centre $\hat y=(\zeta_0,h)$ is $f_{\hat y}=\frac1{16}|w-w_0|^2=\frac14|\zeta-\zeta_0|^2$. This way,
$(4\pi\tau)^{-n/2}e^{-f_{\hat y}/\tau}= (4\pi\tau)^{-n/2}e^{-|\zeta-\zeta_0|^2/(4\tau)}$
is Huisken's backward Gaussian for an $n$-dimensional flow in $\C^n$, centred spatially at the point $\zeta_0$.

Since $\overline\eta$ vanishes on Legendrian tangent spaces and $\overline g=g_0+\overline\eta\otimes\overline\eta$, the projection of a Legendrian immersion to $\C^n$ is an isometric immersion. Hence the area measure of the Legendrian immersion with respect to $\overline g$ is that of its projection with respect to the Euclidean metric in the coordinates $\zeta$. Therefore its area is the $\cH^n$-measure of the projected set counted with multiplicity, and the $\cH^n$-measure of that set itself when the projection is injective.

The Lagrangian condition for $L\subset\C^n$ is $\omega|_L=0$, equivalently that $\overline\beta|_L$ (hence $\lambda|_L$) is closed.

\emph{The flow.} Given a closed $n$-manifold $\Sigma$ and a smooth family of Lagrangian immersions
$\phi\colon\Sigma\times[0,T)\to\C^n$,
$T<\infty$, moving by
mean curvature, $\partial_t\phi=H$, where $H$ is the mean curvature vector of $L_t:=\phi_t(\Sigma)$,
we suppose that
\begin{enumerate}
\item[(Z)] (zero-Maslov class)
there exists a smooth function $\vartheta\colon\Sigma\times[0,T)\to\R$,
the \emph{Lagrangian angle}, satisfying $\phi_t^*\Omega=e^{i\vartheta}\,\mathrm{vol}_{L_t}$,
with the chosen orientation of $\Sigma$.
This gives $H=J\nabla\vartheta$ and $(\partial_t-\Delta)\vartheta=0$ \cite[\S2, \S6]{nev07}.
\item[(R)] (rational) we have $(\phi_0^*\lambda)(H_1(\Sigma;\Z))=p\,\Z$ for some $p\ge0$ where
the periods of the closed form $\phi_0^*\lambda$ are computed over the homology of
the parameter manifold, since we have an immersed flow. (The case $p=0$ corresponding
to $\phi_0^*\lambda$ being exact is called \emph{exact}.)
\end{enumerate}
Due to (Z) and the maximum principle, $C_\theta:=\sup_{\Sigma\times[0,T)}|\vartheta|=\max|\vartheta(\cdot,0)|<\infty$.
Using $\frac{d}{dt}|\phi|^2=\Delta|\phi|^2-2n$, the flow is contained in a fixed closed ball,
$L_t\subset\overline{B_{R_0}(0)}$, $R_0:=\max|\phi_0|$.
The periods are conserved, $(\phi_t^*\lambda)(H_1(\Sigma;\Z))=p\Z$
for all $t$
(\cite[\S6]{nev07}: $\frac{d}{dt}\phi_t^*\lambda=d(\lambda(H)-2\vartheta)$ is exact).
There exists a smooth family of functions
\begin{equation}\label{eq:primitive}
\beta\colon\Sigma\times[0,T)\to\R/p\Z\qquad\text{with}\qquad d\beta_t=\phi_t^*\lambda,\qquad
\partial_t\beta=\Delta\beta-2\vartheta
\end{equation}
(\cite[Proposition~6.1]{nev07},
but in this reference the group of periods $p\Z$ is given as $2\pi$ times the integer multiples
of a real rationality constant which is distinct from the weight parameter $a$ of
Section~\LR{2.1}).
(In the exact case these functions take real values.) Using \cite[Lemma~6.2]{nev07} we have
$\Delta\beta=\lambda(H)$,
hence
\begin{equation}\label{eq:primitive-rate}
\partial_t\beta=\lambda(H)-2\vartheta .
\end{equation}
(In the exact case we have bounded $|\beta|$: $\partial_t\beta-\Delta\beta=-2\vartheta$ and
maximum principle on the closed $\Sigma$ implies $\sup|\beta_t|\le\sup|\beta_0|+2C_\theta t$.)
We set
\begin{equation}\label{eq:c0}
c_0:=2p\ \ (p>0),\qquad c_0:=4\sup|\beta_0|+8C_\theta T+1\ \ (p=0),
\end{equation}
so that in the exact case $2\beta$ takes values in $(-c_0/2,c_0/2)$ and is determined by its class in $\R/c_0\Z$.

\emph{Curvature singularities and tangent flows.} Let $B_\phi$ be the second
fundamental form of $L_t$. Then a point $(x_0,T)$ with $x_0\in\C^n$ is a
\emph{curvature singularity} of the flow if, for every neighbourhood $U$ of
$x_0$, the quantity $\sup\{|B_\phi|(x,t):\phi_t(x)\in U\}$ is unbounded as $t\to T$. The \emph{Gaussian density} of the flow at $(x_0,T)$
is defined by
\begin{equation}\label{eq:gauss-density}
\Theta_L(x_0,T):=\lim_{t\to T}\int_{L_t}(4\pi(T-t))^{-n/2}e^{-|\zeta-x_0|^2/(4(T-t))}\,d\cH^n ,
\end{equation}
which exists by Huisken's monotonicity formula \cite{hu90}. (The
integral over the immersed $L_t$ counts multiplicity.)

At $(x_0,T)$ the \emph{rescalings} for $\lambda_i\to\infty$ are given by
$L^i_s:=\lambda_i(L_{T+\lambda_i^{-2}s}-x_0)$ for $s<0$. The Lagrangian angles
are $\vartheta_{i,s}:=\vartheta(\cdot,T+\lambda_i^{-2}s)$. Neves gave a structure theorem
for the limits of rescalings \cite[Theorem~A]{nev07}, \cite[Theorem~4.1]{nev11}
(as statement at a singular point). We apply it at an arbitrary terminal point
and for closed immersed flows (multiplicity on the parameter manifold). The
proof of the following proposition follows Neves' argument.

\begin{proposition}[{cf.\ \cite[Theorem~A]{nev07}, \cite[Theorem~4.1]{nev11}}]\label{fact:neves}
Assume the flow satisfies (Z), and consider $x_0\in\C^n$ and $\lambda_i\to\infty$. There exists then an integer
$N_{\rm Lag}\ge0$ together with real numbers $\bar\theta^{\rm Lag}_1,\dots,\bar\theta^{\rm Lag}_{N_{\rm Lag}}$
(the \emph{Lagrangian angle labels}) and integral special Lagrangian cones
$\mu_1,\dots,\mu_{N_{\rm Lag}}$ (Radon measures on $\C^n$, i.e., weights of integral stationary
cones calibrated by $\mathrm{Re}(e^{-i\bar\theta^{\rm Lag}_j}\Omega)$), with multiplicities
$m_j\in\N$, such that, passing to a subsequence, for every $s<0$, every
$\varphi\in C^\infty_c(\C^n)$ and every $f\in C^2(\R)$,
\begin{equation}\label{eq:neves-limit}
\lim_{i\to\infty}\int_{L^i_s}f(\vartheta_{i,s})\,\varphi\,d\cH^n=\sum_{j=1}^{N_{\rm Lag}}m_j\,f(\bar\theta^{\rm Lag}_j)\,\mu_j(\varphi),
\end{equation}
where the integral over $L^i_s$ is taken on the parameter manifold $\Sigma$, with the area
measure of the immersion $\lambda_i(\phi_{T+\lambda_i^{-2}s}-x_0)$. The set
$\{\bar\theta^{\rm Lag}_1,\dots,\bar\theta^{\rm Lag}_{N_{\rm Lag}}\}$ does not depend on the
sequence of rescalings. If $N_{\rm Lag}=0$ the limit is zero.
\end{proposition}

The superscript in $\bar\theta^{\rm Lag}_j$ indicates that these labels should not be confused with the Legendrian angles $\bar\theta_j$ of weak contact tangent flows (Section~\ref{sec:twoplanes}).

\begin{proof}
The theorem is given for a single point by Neves. Following his proof \cite[pp.~465--473]{nev07}
(and outline in \cite[\S4]{nev11}) we explain how it extends to an arbitrary terminal point and
for immersed flows. All integrals over $L^i_s$ are taken over the parameter manifold $\Sigma$ with the
area measure $\mu:=\lambda_i^n\mu_{t_i}$ of the immersion $\iota_i:=\lambda_i(\phi_{t_i}-x_0)$,
where $t_i:=T+\lambda_i^{-2}s$. The angle $\vartheta_{i,s}:=\vartheta(\cdot,t_i)$ is a function on $\Sigma$,
so sheets with the same image point are counted separately. The mean curvature vector of $\iota_i$ is
denoted $H$. The position vector in $\C^n$ is denoted $x$ and $x^\perp$ denotes the component of
$x$ perpendicular to the immersion. The backward Gaussian centred around the origin in space-time of
Huisken, denoted
\[
\rho(x,s):=(4\pi(-s))^{-n/2}e^{-|x|^2/(4(-s))}\qquad(x\in\C^n,\ s<0)
\]
in this proof, appears in rescaled flow variables. The kernel of
\eqref{eq:gauss-density} is $\lambda_i^n\rho(x,s)$ when $x=\lambda_i(\zeta-x_0)$ and $t=T+\lambda_i^{-2}s$.
Hence, the integral over $L_t$ is $\int_{L^i_s}\rho(\cdot,s)\,d\cH^n$. The kernel here should be
contrasted with the weighted contact kernels $\rho^\chi_{q,T}$ for the lifted flow (Section~\LR{2.1}
and Section~\ref{subsec:lift}).

\emph{Step 1: area bound and energy.} The total mass $M_0:=\mu_0(\Sigma)=\cH^n(L_0)$
(area, multiple counting of the initial immersion) controls $\mu_t(\Sigma)=\cH^n(L_t)$.
The local area bound is given by Huisken's monotonicity formula \begin{equation}\label{eq:area-mcf}
\cH^n(L_t\cap B_r(\zeta_0))\le e^{1/4}M_0\,(T/2)^{-n/2}\,r^n\qquad(\zeta_0\in\C^n,\ r>0,\ T/2\le t<T),
\end{equation}
multiple counting, e.g., the proof of \cite[Lemma~B.1]{nev07}. Indeed, the kernel of the
centre $(\zeta_0,t+r^2)$
$(4\pi r^2)^{-n/2}e^{-|\zeta-\zeta_0|^2/(4r^2)}$ is
at least $e^{-1/4}(4\pi r^2)^{-n/2}$ at the time $t$ over $B_r(\zeta_0)$. Its integral over $L_t$
is bounded by its integral over $L_0$ which is bounded by $(4\pi(t+r^2))^{-n/2}M_0$. We have
$\cH^n(L_t\cap B_r(\zeta_0))\le e^{1/4}M_0(r^2/(t+r^2))^{n/2}\le e^{1/4}M_0t^{-n/2}r^n$.
Rescaled one has $\cH^n(L^i_s\cap B_R(0))\le D_LR^n$ with $D_L:=e^{1/4}M_0(T/2)^{-n/2}$ for
all $R>0$ provided $T+\lambda_i^{-2}s\ge T/2$.

Huisken's formula concerns immersed flows of the closed manifold $\Sigma$, also with the weight being a function on $\Sigma\times[0,T)$ instead of being a function on the image itself. In our codimension, \eqref{eq:huisken} together with its weighted form, as well as the implications regarding the weights $\vartheta^2$ and $(\vartheta-y)^{2q}$ used below, are derived in the proof of Lemma~\ref{lem:lift}(d).
For the centre $(x_0,T)$ the integrals over $\Sigma$ of the kernel of \eqref{eq:gauss-density} and of $\vartheta^2$ times this kernel are non-negative and non-increasing in $t$. As a result their limits as $t\to T$ exist and are finite. In consequence, for any interval $[s_-,s_+]\subset(-\infty,0)$
the amounts by which they decrease over $[T+\lambda_i^{-2}s_-,T+\lambda_i^{-2}s_+]$ converge to $0$ as $i\to\infty$.
In the rescaled variables, the first amount reads
$\int_{s_-}^{s_+}\int_{L^i_s}|H-x^\perp/(2s)|^2\rho\,d\cH^n\,ds$,
and the second is at least equal to
$2\int_{s_-}^{s_+}\int_{L^i_s}|H|^2\rho\,d\cH^n\,ds$. Since
$|x^\perp/s|^2\le8\big(|H|^2+|H-x^\perp/(2s)|^2\big)$,
\begin{equation}\label{eq:neves-energy}
\lim_{i\to\infty}\int_{s_-}^{s_+}\int_{L^i_s}\big(|H|^2+|x^\perp/s|^2\big)\,\rho\,d\cH^n\,ds=0
\qquad\text{for every }[s_-,s_+]\subset(-\infty,0);
\end{equation}
on each such interval it is equivalent to the displayed formula (3) in the sketch of proof of \cite[Theorem~4.1]{nev11},
which involves $|x^\perp|^2$ rather than $|x^\perp/s|^2$. For the equivalence one needs to observe that
$|s_-|^{-2}\le|s|^{-2}\le|s_+|^{-2}$ for $s\in[s_-,s_+]$.
Since $\rho$ is bounded below on $B_R(0)\times J$, one can also conclude that
$E_i(R,J):=\int_J\int_{L^i_s\cap B_R(0)}|H|^2\,d\cH^n\,ds\to0$ for every $R>0$ and every compact
interval $J\subset(-\infty,0)$.

\emph{Step 2: good times and compactness.} Take $[s_-,s_+]:=[-2,-1]$.
For $i$ large there are, according to \eqref{eq:neves-energy},
times $s_i\in[s_-,s_+]$ where the integral
$\int_{L^i_s}(|H|^2+|x^\perp/s|^2)\rho\,d\cH^n$ is bounded by its average on $[s_-,s_+]$, so that it
goes to $0$ for $s=s_i$. On the set $B_{4R}(0)\times[s_-,s_+]$ the kernel is
$\rho\ge(8\pi)^{-n/2}e^{-4R^2}$. Also we have $|x^\perp|^2\le4|x^\perp/s|^2$. Thus
for all $R>0$ the same times $s_i$ work.

\begin{equation}\label{eq:good-times}
\int_{L^i_{s_i}\cap B_{4R}(0)}\big(|H|^2+|x^\perp|^2\big)\,d\cH^n\longrightarrow0 .
\end{equation}
Consider $R>0$. Denote by $\iota_i$ the immersion at time $s_i$. Let
$\vartheta_i:=\vartheta_{i,s_i}$ and $L^i:=\iota_i^{-1}(B_{4R}(0))$, a non-empty open subset
of $\Sigma$ (with no boundary). The immersion $\iota_i\colon L^i\to B_{4R}(0)$ is proper
as $\Sigma$ is compact. It is oriented due to (Z). It carries a geometric phase $\vartheta_i$
with respect to $\Omega$. It is a real-valued function, $|\vartheta_i|\le C_\theta$.
The area of $L^i$ is bounded by $4^nD_LR^n$. Also
$\int_{L^i}|H|^2\,d\mu\to0$ due to \eqref{eq:good-times}.
Identify $\C^n$ as a leaf space of our model (Section~\ref{subsec:lag-setting}).
For the coordinates $\zeta$ the Euclidean metric is $g_0$ and $\Omega_0=\Omega$, $|\Omega|_{g_0}=1$.
Applying \cite[Proposition~A.1]{PaperI} with $h_i=h_0=g_0$ and replacing the constant
$D_0$ by the constant $\max\{4^nD_L,C_\theta\}$ and real lifts $\vartheta_i$ of the phases,
we obtain finitely many, up to subsequence, distinct real numbers $\bar\theta_1,\dots,\bar\theta_{N_R}$
and integral currents $\cT_1,\dots,\cT_{N_R}$ in $B_R(0)$ with $\partial\cT_j=0$ in $B_R(0)$
and calibrated by $\mathrm{Re}(e^{-i\bar\theta_j}\Omega)$ and such that
\begin{equation}\label{eq:neves-A1}
\lim_{i\to\infty}\int_{L^i}\varpi(\vartheta_i)\,\gamma\circ\iota_i\,d\mu=\sum_{j=1}^{N_R}\varpi(\bar\theta_j)\int\gamma\,d\|\cT_j\|
\qquad(\gamma\in C_c(B_R(0)),\ \varpi\in C(\R)),
\end{equation}
for some $N_R$ bounded by a constant depending only on $n,D_L,C_\theta$.
In the proof of \cite[Proposition~A.1]{PaperI} the masses are calculated on the parameter manifold.
Near calibration of the pieces whose phases lie in a short interval prevents cancellation between sheets through a common image point. The injectivity of $\iota_i$ is not used here.

For $R=1,2,\dots$, extract successive subsequences and take a diagonal subsequence. If $R<R'$
phases and currents for radius $R$ are the phases and currents for $R'$ having non-zero currents in
$B_R(0)$ restricted to $B_R(0)$. Indeed, left and right hand side of \eqref{eq:neves-A1} give the
limit of $(\iota_i,\vartheta_i)_\#(\mu\llcorner L^i)$ measures on $B_R(0)\times\R$ and then for each
phase the mass measure on $B_R(0)$ of the corresponding current. The mass measure
and the comass-one calibration determine the current. (The mass measure determines the rectifiable set, the
multiplicity and approximate tangent planes. And the orientation is given by the one for which the
form is equal to one.) The collection of phases grows as $R$ and its cardinality is bounded,
so there is a finite collection $\{\bar\theta^{\rm Lag}_1,\dots,\bar\theta^{\rm Lag}_{N_{\rm
Lag}}\}$. Currents glue together into integral currents $\cT_j$ in $\C^n$ with $\partial\cT_j=0$ and
are calibrated by $\mathrm{Re}(e^{-i\bar\theta^{\rm Lag}_j}\Omega)$ which satisfy \eqref{eq:neves-A1}
for any $\gamma\in C_c(\C^n)$ and $\varpi\in C(\R)$ (with the integral on the left taken over $\Sigma$).

\emph{Step 3: cones.} At the times $s_i$ the push-forward varifolds $V_i$ of $\iota_i$ (push-forwards
of $\mu$ and tangent planes, counting preimages with multiplicity) are locally of bounded mass with
$\|\delta V_i\|(B_{4R}(0))\le\mu(L^i)^{1/2}\big(\int_{L^i}|H|^2\,d\mu\big)^{1/2}\to0$ for all
$R>0$. By Allard's compactness theorem \cite[42.7, 42.8]{si83}, there is a further subsequence
converging to a stationary integral varifold $V$ in $\C^n$. By \eqref{eq:neves-A1}
$\|V\|=\sum_j\|\cT_j\|$ with $\varpi\equiv1$. The function $(x,S)\mapsto|P_{S^\perp}x|^2$,
$P_{S^\perp}$ the orthogonal projection on $S^\perp$, is continuous on the Grassmann bundle. We have
$\int\gamma(x)|P_{S^\perp}x|^2\,dV(x,S)=\lim_i\int_{L^i_{s_i}}\gamma\,|x^\perp|^2\,d\cH^n=0$ for
$0\le\gamma\in C_c(\C^n)$ by \eqref{eq:good-times}. Hence $x\in S$ for $V$-a.e.\ $(x,S)$. Each
$|\cT_j|$ is a stationary integral varifold: $\cT_j$ is calibrated with $\partial\cT_j=0$. For
$\|\cT_j\|\le\|V\|$ the approximate tangent planes of $\cT_j$ coincide with those of $V$
a.e.\ (with respect to $\|\cT_j\|$), so that the position vector is tangent a.e.\ also for $|\cT_j|$. As
in the proof of \cite[19.3]{si83} using the monotonicity identity \cite[17.5]{si83} this means that
the stationary integral varifold is a \emph{cone}: it is invariant under the homotheties
$x\mapsto\lambda x$, $\lambda>0$. So $\|\cT_j\|$ is the weight of a non-zero integral stationary
cone calibrated by $\mathrm{Re}(e^{-i\bar\theta^{\rm Lag}_j}\Omega)$. We write
$\|\cT_j\|=m_j\mu_j$ with $m_j\in\N$ and $\mu_j$ the weight of an integral cone (for example
$m_j=1$ and $\mu_j=\|\cT_j\|$). (Only the $m_j\mu_j$ occur in the statement and the further
development of this section.) At times $s_i$ \eqref{eq:neves-A1} is \eqref{eq:neves-limit}.

\emph{Step 4: arbitrary negative times.} Assume $s<0$, take $\varphi\in C^\infty_c(\C^n)$ with support
in $B_R(0)$ and $f\in C^2(\R)$, and put
$I_i(\sigma):=\int_{L^i_\sigma}f(\vartheta_{i,\sigma})\,\varphi\,d\cH^n$.
Since $\partial_\sigma\iota_i=H$, $\partial_\sigma\,d\mu=-|H|^2\,d\mu$,
$(\partial_\sigma-\Delta)\vartheta=0$ and $|\nabla\vartheta|=|H|$
hold, integrating by parts over $\Sigma$ with $\vartheta=\vartheta_{i,\sigma}$,
we get
\[
I_i'(\sigma)=\int_{L^i_\sigma}\Big(-f''(\vartheta)|H|^2\varphi-f'(\vartheta)\big\langle\nabla\vartheta,\nabla(\varphi\circ\iota_i)\big\rangle+f(\vartheta)\langle D\varphi,H\rangle-f(\vartheta)\,\varphi\,|H|^2\Big)\,d\cH^n .
\]
The interval $J:=[\min\{s_-,s\},\max\{s_+,s\}]$ includes $s$ and all $s_i$.
By the Cauchy--Schwarz inequality and the area bound it follows that
$|I_i(s)-I_i(s_i)|\le C\big(E_i(R,J)+E_i(R,J)^{1/2}\big)$,
where $C$ depends only on $f$ (on $[-C_\theta,C_\theta]$),
$\varphi$, $D_L$, $R$ and $J$.
Therefore, $\lim_iI_i(s)=\lim_iI_i(s_i)$, along the same subsequence for every $s<0$. This proves
\eqref{eq:neves-limit}.

\emph{Step 5: the angle set.} For $y\in\R$ and an integer $q\ge0$, the integral of
$(\vartheta-y)^{2q}$ against the kernel of \eqref{eq:gauss-density} over $L_t$ is non-negative and
non-increasing as a function of $t$ (Step~1). Hence there exists a limit $A_q(y)$ as $t\to T$.
Then it follows from the scale invariance that
$A_q(y)=\lim_i\int_{L^i_s}(\vartheta_{i,s}-y)^{2q}\rho(\cdot,s)\,d\cH^n$ for any sequence
$\lambda_i\to\infty$ and any $s<0$. Along the subsequence of the proposition, applying
\eqref{eq:neves-limit} with $f(\theta)=(\theta-y)^{2q}$ and $\varphi=\gamma_R\,\rho(\cdot,s)$, where
$\gamma_R\in C^\infty_c(B_{2R}(0))$, $0\le\gamma_R\le1$ and $\gamma_R=1$ on $B_R(0)$, we use that by the area
bound
\[
\int_{L^i_s\setminus B_R(0)}\rho(\cdot,s)\,d\cH^n\le\sum_{k\ge0}(4\pi|s|)^{-n/2}e^{-4^kR^2/(4|s|)}D_L(2^{k+1}R)^n ,
\]
which tends to $0$ as $R\to\infty$, uniformly in $i$. In the same way, the limit measure $\sum_jm_j\mu_j$
satisfies the same area bound and hence the same estimate. Since $|\vartheta-y|\le C_\theta+|y|$, one finds,
by letting first $i\to\infty$ and subsequently $R\to\infty$,
\[
A_q(y)=\sum_jm_jc_j\,(\bar\theta^{\rm Lag}_j-y)^{2q},\qquad c_j:=\int\rho(\cdot,s)\,d\mu_j=\int\rho(\cdot,-1)\,d\mu_j>0 ;
\]
note that $c_j$ does not depend on $s$ as $\mu_j$ is a cone, and it is positive because $\mu_j\ne0$.
Expanding in $y$, we see that the functions $A_q$, $q\ge0$, determine all moments
$\sum_jm_jc_j(\bar\theta^{\rm Lag}_j)^l$, $l\ge0$, of the finite measure
$\sum_jm_jc_j\delta_{\bar\theta^{\rm Lag}_j}$ on $[-C_\theta,C_\theta]$. Hence, using the Weierstrass
approximation theorem, one can find uniquely this measure and its support, which is the angle set.
Thus the angle set does not depend on the sequence. It is empty along one sequence if and only if
$A_0\equiv\Theta_L(x_0,T)$ vanishes, that is, if and only if it is empty along every sequence. The cones $\mu_j$
themselves may depend on the sequence.

We remark that neither the primitive $\beta$ nor the condition (R) is used for this part (they are used in \cite{nev07} only
for the finer structure theorem). The curvature at $x_0$ and the
injectivity of $\phi_t$ do not enter either, and the limit may be zero ($N_{\rm Lag}=0$).
\end{proof}

As $|\vartheta|\le C_\theta$ and measures $\cH^n\llcorner L^i_s$ have locally bounded mass
uniformly for $i$ by \eqref{eq:area-mcf}, limit \eqref{eq:neves-limit} is the weak
convergence on $\C^n\times[-C_\theta,C_\theta]$ of \emph{joint measures}
\begin{gather*}
\mathfrak n^i_s:=\big(\lambda_i(\phi_{t_i}-x_0),\ \vartheta(\cdot,t_i)\big)_\#\big(\lambda_i^n\mu_{t_i}\big),\qquad
t_i:=T+\lambda_i^{-2}s,\\
\int\Phi\,d\mathfrak n^i_s=\int_\Sigma\Phi\big(\lambda_i(\phi_{t_i}(x)-x_0),\vartheta(x,t_i)\big)\,\lambda_i^n\,d\mu_{t_i}(x),
\end{gather*}
from parameter manifold (sheets of immersed $L^i_s$ for different angles through a
self-intersection point may have different angles; $\vartheta_{i,s}$ is not a function
on $L^i_s$) to
\begin{equation}\label{eq:joint-lag}
\mathfrak n_s:=\sum_jm_j\,\mu_j\otimes\delta_{\bar\theta^{\rm Lag}_j}\qquad(s<0).
\end{equation}
$\mathfrak n^i_s$ has as first marginal multiplicity counted $\cH^n\llcorner L^i_s$ as in \eqref{eq:neves-limit}, i.e.
$\mathfrak n^i_s(\cK'\times[-C_\theta,C_\theta])=\cH^n(L^i_s\cap\cK')$
for Borel $\cK'\subset\C^n$.
Weak convergence follows as follows.
Let $\Phi\in C_c(\C^n\times[-C_\theta,C_\theta])$ be spatially supported in compact set
$\cK$ (reserve letter $K$ for constant from (F)).
Pick $\chi_{\cK}\in C^\infty_c(\C^n)$
$\chi_{\cK}=1$ on $\cK$, supported in compact $\cK'$.
By the Stone--Weierstrass theorem we can approximate
$\Phi$ uniformly on $\cK'\times[-C_\theta,C_\theta]$ by finite sums $\Phi'$ of products $\varphi(\zeta)f(\theta)$ with $\varphi\in C^\infty_c(\C^n)$, $f\in C^2(\R)$. Thus, $\chi_{\cK}\Phi'$ (sum of the same kind)
approximates $\Phi$ uniformly on $\C^n\times[-C_\theta,C_\theta]$
with spatial support on $\cK'$ and the error in integration is at most
$\|\Phi-\chi_{\cK}\Phi'\|_\infty\sup_i\mathfrak n^i_s(\cK'\times[-C_\theta,C_\theta])=\|\Phi-\chi_{\cK}\Phi'\|_\infty\sup_i\cH^n(L^i_s\cap\cK')$
which is small by \eqref{eq:area-mcf}.

We denote
$(\mathfrak n_s)_{s<0}$ as the \emph{Lagrangian tangent flow} for the subsequence. The
cones, multiplicities and angles are as in Proposition~\ref{fact:neves}. Measures $\sum_jm_j\mu_j$
are $s$ independent.

\subsection{The lift}\label{subsec:lift}

Given $L>0$ and $c_0>0$ with
\begin{equation}\label{eq:lattice}
L^2=2m\,c_0\quad\text{for some }m\in\N,\qquad
\Gamma_L:=\{(a,b,c):\ a,b\in L\Z^n,\ c\in c_0\Z\}\subset\Hn
\end{equation}
in the coordinates $(x,y,z)$ of \cite[\S2.1]{PaperI}, $\Gamma_L$ is a subgroup of
$\Hn$, since the group law
$\ell_{(a,b,c)}\ell_{(a',b',c')}=\ell_{(a+a',\,b+b',\,c+c'+\frac12(b\cdot a'-a\cdot b'))}$
has vertical part in $c_0\Z$ since $\frac12(b\cdot a'-a\cdot b')\in\frac12L^2\Z=mc_0\Z$.
Then $\Gamma_L$ is a discrete and cocompact subgroup, and $N:=\Gamma_L\backslash\Hn$ is
a compact Sasakian manifold with left-invariant structure
$(\overline\eta,\overline\xi,\overline\Phi,\overline g)$ as in \cite[Example~2.2]{PaperI}
(in that example we have $L=1$ and $c_0=\frac12$). The projection
$(w,z)\mapsto w$ gives rise to a fibration $\pi\colon N\to\C^n/\Lambda_L$ over the
torus for the lattice $\Lambda_L=L\Z^{2n}$ (in the coordinates $(x,y)$), with the fibres
being the circles $\pi^{-1}([w_0])\cong\R/c_0\Z$, orbits of the Reeb field
$\overline\xi=2\partial_z$. For $q\in N$ we choose a representative $(w_0,\mathfrak z_q)\in\Hn$,
that is, $q=[(w_0,\mathfrak z_q)]$. For a fixed $w_0$, the real number
$\mathfrak z_q$, the \emph{fibre constant} of $q$, is determined modulo $c_0$. When we only
need the class, we also use $\mathfrak z_q$ for its class in $\R/c_0\Z$. The \emph{contact
normal chart} for $q$ is
\[
\Upsilon_q\colon U_q\to\{|w|<r_0,\ |z|<z_0^\circ\},\qquad \Upsilon_q([g]):=\ell_{(w_0,\mathfrak z_q)}^{-1}(g),
\]
where $0<r_0\le1<L/2$ and $z_0^\circ\le c_0/2$. The box maps injectively into $N$:
two of its points can differ by an element $(a,b,c)\in\Gamma_L$ only if
$|(a,b)|<2r_0<L$ (hence $a=b=0$), and in that case also $|c|<2z_0^\circ\le c_0$
(hence $c=0$). The horizontal part of $\Upsilon_q$ is the local inverse of the quotient map
$\C^n\to\C^n/\Lambda_L$ on $\{|w-w_0|<r_0\}$ (where this map is injective because $2r_0<L$), followed by
the translation $w\mapsto w-w_0$. It maps a class
$[w]\in\pi(U_q)$ with $|w-w_0|<r_0$ to $w-w_0$. Hence the horizontal part of $\Upsilon_q^{-1}$
is $w\mapsto[w_0+w]$ on $\{|w|<r_0\}$. Let us, as in Section~\LR{2.1}, use
$w_q$ and $z_q$ for the coordinate functions for the chart of $q$; thus
$z_q(\cdot)$ is a function on $U_q$ valued in $(-z_0^\circ,z_0^\circ)$, while the
fibre constant $\mathfrak z_q$ is a number. $\Upsilon_q$ fulfils
\cite[Lemma~2.3(i)--(iv)]{PaperI} exactly (with $h_q=g_0$ and $\beta_q=\overline\beta$) due
to the left-invariance of the structure.
That is, the local identities described in \cite[Lemma~2.5]{PaperI} are exact in these charts ($h_q=g_0$, $\beta_q=\overline\beta$), and the kernels $\rho^\chi_{q,t}$ mentioned in Section~\LR{2.1} are the model kernels represented in the chart of $q$.

\emph{Section~\LR{6} and Section~\ref{sec:twoplanes} chart scales and constants.}
The scales $r_0,z^\circ_0$ are bounded only by the lattice and by $c_0$. On $N$ they take the place of the scales $r_0,z_0$ used in Section~\LR{2}: Fact~\LR{2.1}, the cut-off~$\zeta_*$ and the constant~$\tau_0$ in~(\LR{6.2}), along with Definition~\LR{2.8}, must be applied with $z_0:=z_0^\circ$. In our case $K=-2$, so
$\tau_0=\min\{1,\ z_0^\circ/(32C_\theta+1)\}$.
The projected area ratio bound (\LR{6.1}) for the lifted flow, with its constant~$D_0$, is established in Lemma~\ref{lem:lift}(d) below directly from Huisken's monotonicity formula. It is not taken from \cite[Lemma~2.4]{PaperI}, whose proof first reduces $r_0$ and $z_0$ to scales which are not available here.

Given (\LR{6.1}), the inputs of Fact~\LR{2.2} and of (\LR{6.2})--(\LR{6.5}) for the lifted flow are \cite[Lemma~2.3(i)--(iv)]{PaperI}, which holds exactly in the considered charts, the identities of \cite[Lemma~2.5]{PaperI} without error terms, the cut-off function $\zeta_*$ on $\{|w|<r_0,|z|<z_0^\circ\}$ and (\LR{6.1}). Also the proofs of \cite[Propositions~3.2 and~3.5, Lemmas~3.6, 3.7 and~3.11]{PaperI} use the charts only through these inputs and through the chart box itself. There is no application of scales smaller than~$r_0,z_0$. For \cite[Proposition~3.5, Lemmas~3.6 and~3.7]{PaperI} this is mentioned specifically at the beginning of~\cite[\S3.2]{PaperI}; \cite[Proposition~3.2]{PaperI} is a calculation in the model, while \cite[Lemma~3.11]{PaperI} is a scaling identity.

Similarly, Fact~\LR{2.1}(iii) is applicable on~$N$: the rescaled structure equals the model structure, and the transitions $\delta_\lambda\Upsilon_q\Upsilon_p^{-1}\delta_\lambda^{-1}=\ell_{\hat y}^{-1}$ are exact left translations (so $U=I$, no error term). They are defined on the stated boxes for $\lambda$ large because $r_0,z_0^\circ$ are fixed. As a consequence, the constants~$\tau_0$, $C_5$ appearing in (\LR{6.2}) and (\LR{6.4}), as well as~$D_0$ in~(\LR{6.1}), depend only on~$n$, $a$, $C_\theta$, $T$, the scales $r_0$, $z_0^\circ$ and the initial immersion~$\phi_0$. Section~\LR{6} uses $D_0$ only through (\LR{6.1}) and (\LR{6.3})--(\LR{6.5}). The initial immersion contributes through the constant~$\Lambda_0$ of Lemma~\ref{lem:lift}(d) and through the total mass $M_0=\mu_0(\Sigma)$; the total mass enters $C_2$, and hence~$C_5$, through the cut-off remainders in the proof of \cite[Proposition~3.5]{PaperI}.

Other results in \cite{PaperI} for $N$. Other than the results used for Fact~\LR{2.2} and
(\LR{6.2})--(\LR{6.5}), the following are used in Section~\LR{6} and
Sections~\ref{sec:twoplanes}--\ref{sec:lagrangian} of the present paper: for the lifted flow
\cite[Proposition~3.4, Lemma~3.8, Definition~4.1, Propositions~4.2--4.4 and~4.6,
Theorem~4.5, Corollaries~4.7 and~4.8, Proposition~5.7 and Theorem~A(i)]{PaperI}, and in
Corollary~\LR{6.4} and Corollary~\ref{cor:Cprime} only, the Type~I results
\cite[Lemma~5.1, Propositions~5.2 and~5.4, Corollary~5.3 and Theorem~5.5]{PaperI}. Only the
proofs of \cite[Lemmas~2.3 and~2.4]{PaperI} involve choosing or reducing the scales
$r_0,z_0$ in \cite{PaperI}. The proofs of all the listed results except
\cite[Proposition~5.4]{PaperI} use the charts only through \cite[Lemma~2.3(i)--(iv)]{PaperI} with its
uniform bounds, the identities of \cite[Lemma~2.5]{PaperI}, the transitions of \cite[Lemma~2.7]{PaperI},
the cut-off $\zeta_*$, the bound (D) for radii up to $r_0$ (rescaled: up to
$\lambda r_0$), all heights in the chart included, the constant $\tau_0$ and the results of
\cite[Section~3]{PaperI}. On $N$ all of these hold with the scales
$r_0,z_0^\circ$, as recorded above, with (\LR{6.1}) at every
centre $q\in N$ by Lemma~\ref{lem:lift}(d). In particular, the tail estimate \cite[Lemma~3.7]{PaperI} at the
moving centres of \cite[Proposition~4.6]{PaperI} uses (\LR{6.1}) at these centres, and
the limit statements (the weak contact tangent flows, their structure and the angle measure)
concern compact subsets of $\Hn$, which lie in the rescaled windows
$\{|w|<\lambda r_0,\ |z|<\lambda^2z_0^\circ\}$ for large $\lambda$.

\cite[Lemma~5.1]{PaperI} additionally requires only the Type~I hypothesis (I) and the bound $|\theta|\le C_\theta$ together with a ball of fixed radius about $p$ in $U_p$. \cite[Proposition~5.4]{PaperI} involves (I), \cite[Lemma~4.8 or Lemma~4.17, and Lemma~4.9]{ChangWuZhang2026ContactBlowup}, and the fact that the chart at $p$ is a chart as in \cite[Lemma~4.1]{ChangWuZhang2026ContactBlowup}, which on $N$ holds with zero error terms. $N$ is here compact, regular, and $\eta$-Einstein with $K=-2$. The derivative bounds hold on the whole closed manifold $\Sigma$ using the maximum principle \cite[Lemma~4.17]{ChangWuZhang2026ContactBlowup}, or the projected flow \cite[Lemma~4.8]{ChangWuZhang2026ContactBlowup}, both independent of the chart.
The area bound on compact subsets of $\Hn$ is (\LR{6.1}), rescaled; it is valid in the whole window and at all heights, and serves as a replacement of the area bound of \cite[Lemma~4.17]{ChangWuZhang2026ContactBlowup}, which is stated there on smaller inner boxes.
In turn, the compactness argument of \cite[Lemma~4.9]{ChangWuZhang2026ContactBlowup} makes use exclusively of these bounds, the flow equation and the structures, which are here the model structure.
By part~(b) of the lemma below, $|B_F|=|B_\phi|$, and thus (I) for the lifted flow corresponds to the Type~I bound for $\phi$. Hence every result of Section~\LR{6} and Section~\ref{sec:twoplanes} applies to the lifted flow under its respective hypotheses. The results used in the present section do not involve a Type~I hypothesis (Remark~\ref{rem:lift}(3)).

\begin{lemma}[the Legendrian lift]\label{lem:lift} Assume the flow $(L_t)$ satisfies (Z) and (R). Assume
$c_0$ is defined by \eqref{eq:c0}. Assume
$L\ge8R_0+8$ with \eqref{eq:lattice} and chart radius $r_0\le1$. Set $z:=2\beta$. Assume that $z$ is a smooth map $\Sigma\times[0,T)\to\R/c_0\Z$.
Assume \[
F\colon\Sigma\times[0,T)\to N,\qquad F(x,t):=\big[(\phi_t(x),\,z(x,t))\big],
\] where $x$ is a point of $\Sigma$ and $\phi_t(x)$ is a point in $\C^n$ described by its
horizontal model coordinates $w$ (Section~\ref{subsec:lag-setting}). We have:
\begin{enumerate}[(a)] \item $F$ is a smooth normally parametrized family of Legendrian immersions of the
closed manifold $\Sigma$ into the compact Sasakian manifold $N$ and with
$\theta:=\vartheta$ it satisfies (F) from \cite[\S2.2]{PaperI} for $K=-2$. So $H_F=\overline\Phi\nabla\theta$, $\partial_tF=H_F-2\theta\overline\xi$, $(\partial_t-\Delta)\theta=0$. Hence lifted flow satisfies (S), (F). The constant $C_\theta=\sup|\vartheta|$. So the results from Section~\LR{6}, Section~\ref{sec:twoplanes} are applicable to the lifted flow each of them under its hypotheses in the charts with respective constants as defined before lemma.
\item $\pi\circ F_t=[\phi_t]$. $F_t$ has the horizontal lift of $\phi_t$'s second
fundamental form. $|B_F|=|B_\phi|$ pointwise on $\Sigma\times[0,T)$. The $F_t$'s
area measure (for $\overline g$) is equal to $\phi_t$'s area measure (for
Euclidean metric) $\mu_t$. Especially if $x_0\in\overline{B_{R_0}(0)}$, then
$(x_0,T)$ is a curvature singularity for $(L_t)$ iff some point in the fibre
$\pi^{-1}([x_0])$ is a curvature singularity for $F$ at $T$ (see Section~\LR{6}). (Recall that any class of $\C^n/\Lambda_L$ has (not necessarily unique) representative in the closed cube $\{|\xi_j|,|\upsilon_j|\le L/4\}$. If $x_0\notin\overline{B_{R_0}(0)}$ there is no such claim of correspondence.)
\item The flow $L_t\subset\overline{B_{R_0}(0)}$ and its $2$-neighbourhood is inside the
fundamental domain $\{|\xi_j|,|\upsilon_j|<L/4\}$ of $\Lambda_L$ (in
$\zeta$-coordinates). If $x_0\in\overline{B_{R_0+1}(0)}$ has model coordinates $w_0$, the chart of a point $q$
in the fibre over $x_0$ has base $\{|w-w_0|<r_0\}$, which is the Euclidean ball
$B_{r_0/2}(x_0)\subset B_{R_0+2}(0)$ in the coordinates $\zeta$, since $|w|=2|\zeta|$. In this chart
the rescalings of $F$ at $(q,T)$ project into the rescalings $L^i_s$ (with the projection
to part of $L^i_s$ whose lifts have height in the window of the chart $q$).
\item (Bounds on areas.) There is a (depending on $n$ and $\phi_0$ only) $D_*\,$ such that
$\cH^n(L_t\cap B_R(\zeta_0))\le D_*R^n$, for any $\zeta_0\in\C^n$, any $R>0$,
any $t\in[0,T)$, taking into account the multiplicity.  Hence for the lifted flow the area
ratio bound (projected) (\LR{6.1}) is valid with $D_0:=2^{-n}D_*$:
$\mu_t\big(F_t^{-1}(\Upsilon_q^{-1}\{|w|<r_{\rm h}\})\big)\le D_0r_{\rm h}^n$ for any $q\in N$,
$0<r_{\rm h}\le r_0$, $t\in[0,T)$, for any charts windows $z_0^\circ$.
\end{enumerate}
\end{lemma}
\begin{proof}
(a) \emph{Legendrian.} The tangent vectors of $F_t$ are $dF_t(e)=(d\phi_t(e),\ dz(e))$ with
$dz=2d\beta=2\phi_t^*\lambda$ according to \eqref{eq:primitive}, hence by \eqref{eq:betabar-zeta}
$\overline\eta(dF_t(e))=\frac12dz(e)+\overline\beta(d\phi_t(e))=\lambda(d\phi_te)-\lambda(d\phi_te)=0$.
Thus $F_t$ is Legendrian. It is an immersion because $\phi_t$ is one, and it depends on $(x,t)$ smoothly.
(In fact, according to Section~\LR{2.1}, a lift of $\phi_t$ into $\Hn$ itself exists only when $\phi_t^*\overline\beta=-\phi_t^*\lambda$
is exact. Here (R) provides the primitive $\beta$ modulo $p$, so
$z=2\beta$ is indeed well defined modulo $c_0=2p$ when $p>0$ and real-valued when $p=0$, and the
lifting to the quotient $N$ is indeed possible.)
On the other hand, the tangent vectors of the lifted immersion coincide with the horizontal lifts $(d\phi_te)^h$ of those of $\phi_t$, where
the horizontal lift of $V\in T\C^n$ at a point over it is $V^h=(V,2\lambda(V))$ (the
unique vector projecting to $V$ with $\overline\eta(V^h)=0$). Since
$\overline g(U^h,W^h)=g_0(U,W)=\langle U,W\rangle$, the induced metrics of $F_t$ and
$\phi_t$ coincide.

\emph{Velocity.} According to \eqref{eq:primitive-rate}, $\partial_tz=2\lambda(H)-4\vartheta$, so
\[
\partial_tF=\big(H,\ 2\lambda(H)-4\vartheta\big)=H^h-4\vartheta\,\partial_z=H^h-2\vartheta\,\overline\xi .
\]
By \cite[Lemma~2.3]{ChangWuZhang2026ContactBlowup} the mean curvature vector of the
Legendrian lift equals the horizontal lift of the mean curvature vector of the projection,
$H_F=H^h$. Indeed, the Levi-Civita connection of $\overline g$ satisfies
$\overline\nabla_{U^h}W^h=(\nabla^{g_0}_UW)^h-\frac12d\overline\eta(U,W)\overline\xi$, and
the second term here vanishes, since $d\overline\eta(U,W)=\omega_0(U,W)=0$ for $U,W$ tangent to the Lagrangian $L_t$. So the
second fundamental form of $F_t$ is the horizontal lift of $B_\phi$, which also gives
$|B_F|=|B_\phi|$ in (b). Hence $\partial_tF=H_F-2\theta\overline\xi$ with
$\theta=\vartheta$. This velocity is normal: $H_F$ is normal, and $\overline\xi$ is
$\overline g$-orthogonal to all horizontal vectors, in particular to $dF_t(T\Sigma)$.

\emph{The angle.} On horizontal lifts $\overline\Phi$ acts as $J_0$ \cite[\S2.1]{PaperI},
i.e.\ as $J$ in the coordinates $\zeta$, and $\nabla\theta$ along $F_t$ is the horizontal
lift of $\nabla\vartheta$ along $\phi_t$ (same induced metric, same function). So
$\overline\Phi\nabla\theta=(J\nabla\vartheta)^h=H^h=H_F$ by (Z). Since the induced Laplacians
coincide, $(\partial_t-\Delta)\theta=(\partial_t-\Delta)\vartheta=0=(K+2)\theta$ with
$K=-2$.

(b) On account of the construction, $\pi\circ F_t=[\phi_t]$; the claims about $B$ and the area measure were proved in (a). Let us consider curvature singularities. Take a point $q$ in the fibre over $x_0$ which is a curvature singularity of $F$. Then there are parameter points $x_k\in\Sigma$ and times $t_k\to T$ so that $F_{t_k}(x_k)\to q$ and $|B_F|(x_k,t_k)\to\infty$. Their images satisfy $\phi_{t_k}(x_k)\to x_0$ in $\C^n$, and also $|B_\phi|(x_k,t_k)\to\infty$. Indeed, as $\pi\circ F_t=[\phi_t]$ and $\pi$ is continuous, we obtain that $[\phi_{t_k}(x_k)]\to[x_0]$ in the torus $\C^n/\Lambda_L$. Both $\phi_{t_k}(x_k)$ and $x_0$ belong to $\overline{B_{R_0}(0)}$, which by (c), proved hereinafter separately from (b), lies in the open cube $\{|\xi_j|,|\upsilon_j|<L/4\}$. The quotient map is one-to-one on this cube; indeed, any two of its points differ in each coordinate by less than $L/2$, whereas $\Lambda_L=(L/2)\Z^{2n}$ in the coordinates $\zeta$. At the same time, the quotient map is open, thus defining a homeomorphism of this cube onto an open subset of the torus. We thus arrive at $\phi_{t_k}(x_k)\to x_0$.

On the other hand, if $(x_0,T)$ is a curvature singularity of $(L_t)$, then Lemma~\ref{lem:fibre}(b), proved hereinafter, gives such a point $q$; its proof uses only the equality $|B_F|=|B_\phi|$, obtained in (a), and Theorem~\LR{6.2}, not the present converse.

(c) We use in what follows the coordinates $\zeta$, thus $|\phi_t|\le R_0$ and the fundamental domain $\{|\xi_j|,|\upsilon_j|<L/4\}$ contains $B_{2R_0+2}(0)$. The chart of $q=[(w_0,\mathfrak z_q)]$, with $w_0$ the coordinates of $x_0$, has horizontal part $w\mapsto w-w_0$ on $\{|w-w_0|<r_0\}$. In the coordinates $\zeta$ this set is $B_{r_0/2}(x_0)\subset B_{R_0+2}(0)$, and it lies in the fundamental domain. This means that the base of the chart is this Euclidean ball. The rescaled chart $\delta_{\lambda_i}\Upsilon_q$ has horizontal part $w\mapsto\lambda_i(w-w_0)$, that is to say, the rescaling $\zeta\mapsto\lambda_i(\zeta-x_0)$ in the coordinates $\zeta$.

(d) \emph{Gaussian area bound for the initial immersion.} As $\Sigma$ is compact and $\phi_0$ is
an immersion, $\Sigma$ can be covered by a finite number of open sets $W_1,\dots,W_A$ on
which each $\phi_0|_{W_\alpha}$ is an embedding onto the graph $\{a+u_\alpha(a):\ a\in\Omega_\alpha\}$
of a smooth map $u_\alpha\colon\Omega_\alpha\to P_\alpha^\perp$, where $\Omega_\alpha$
is an open subset of an $n$-plane $P_\alpha\subset\C^n$, with $|Du_\alpha|\le1$. Namely, at
a point $x$, put $P_\alpha=d\phi_0(T_x\Sigma)$ and use the inverse function theorem for
the orthogonal projection of $\phi_0$ to the plane $P_\alpha$, whose differential at $x$ is an
isomorphism. Next, the neighbourhood can be made sufficiently small so that $|Du_\alpha|\le1$. On $W_\alpha$, we have that
the area element satisfies
$d\mu_0=\det(I+Du_\alpha^{\mathsf T}Du_\alpha)^{1/2}\,da\le2^{n/2}\,da$, and
$|\phi_0-\zeta_0|\ge|a-a_0|$, where
$a_0$ is the orthogonal projection of $\zeta_0$ to $P_\alpha$. In view of this, for any
$\zeta_0\in\C^n$ and any $s>0$,
\[
\int_\Sigma(4\pi s)^{-n/2}e^{-|\phi_0-\zeta_0|^2/(4s)}\,d\mu_0
\le\sum_{\alpha=1}^A2^{n/2}\int_{P_\alpha}(4\pi s)^{-n/2}e^{-|a-a_0|^2/(4s)}\,da=A\,2^{n/2},
\]
and
\[
\Lambda_0:=\sup_{\zeta_0\in\C^n,\ s>0}\int_\Sigma(4\pi s)^{-n/2}e^{-|\phi_0-\zeta_0|^2/(4s)}\,d\mu_0\le A\,2^{n/2}<\infty ;
\]
the constant $\Lambda_0$ depends only on the immersion $\phi_0$, and the integral counts multiplicity.

\emph{The Huisken monotonicity formula.}
Fix $\zeta_0\in\C^n$ and $s_0>0$; for $t\in[0,\min\{s_0,T\})$ let $\tau:=s_0-t$ and let
$\rho(\zeta,t):=(4\pi\tau)^{-n/2}e^{-|\zeta-\zeta_0|^2/(4\tau)}$.
In the course of the rest of the proof $\rho$ denotes this backward Gaussian with the centre
$(\zeta_0,s_0)$. Then
\begin{equation}\label{eq:huisken}
\frac{d}{dt}\int_\Sigma\rho(\phi_t,t)\,d\mu_t
=-\int_\Sigma\Big|H+\frac{(\phi_t-\zeta_0)^\perp}{2\tau}\Big|^2\rho(\phi_t,t)\,d\mu_t\le0 ,
\end{equation}
with $(\cdot)^\perp$ the component orthogonal to $L_t$.
This is the monotonicity formula stated in \cite[Theorem~3.1, p.~288]{hu90} for hypersurfaces,
also valid for an arbitrary centre by \cite[Remark~(i), p.~289]{hu90}. For the immersed $n$-dimensional
flow in $\R^{2n}$ we obtain it as follows. Let $D$ be the symbol for the Euclidean
derivative. We have that
$\partial_t\rho=\rho\big(\frac n{2\tau}-\frac{|\zeta-\zeta_0|^2}{4\tau^2}\big)$,
$D\rho=-\rho\,\frac{\zeta-\zeta_0}{2\tau}$ and
$D^2\rho=\rho\big(\frac{(\zeta-\zeta_0)\otimes(\zeta-\zeta_0)}{4\tau^2}-\frac{I}{2\tau}\big)$.
Thus, on $L_t$, with $(\cdot)^{\top}$ the tangential component, we have
\[
\Delta_{L_t}(\rho\circ\phi_t)=\tr_{TL_t}D^2\rho+\langle D\rho,H\rangle
=\rho\Big(\frac{|(\zeta-\zeta_0)^{\top}|^2}{4\tau^2}-\frac n{2\tau}-\frac{\langle\zeta-\zeta_0,H\rangle}{2\tau}\Big),
\]
the integral of which over the closed manifold $\Sigma$
vanishes. Hence, because $\partial_t\phi=H$ and
$\partial_t\,d\mu_t=-|H|^2\,d\mu_t$, we have
\begin{multline*}
\frac{d}{dt}\int_\Sigma\rho(\phi_t,t)\,d\mu_t=\int_\Sigma\big(\partial_t\rho+\langle D\rho,H\rangle-|H|^2\rho\big)\,d\mu_t\\
=\int_\Sigma\rho\Big(-\frac{|(\zeta-\zeta_0)^\perp|^2}{4\tau^2}-\frac{\langle(\zeta-\zeta_0)^\perp,H\rangle}{\tau}-|H|^2\Big)d\mu_t ,
\end{multline*}
after adding the vanishing integral of $\Delta_{L_t}(\rho\circ\phi_t)$ and using that $H$ is
normal; this is \eqref{eq:huisken}. The centre time $s_0$ may exceed $T$: only the flow on
$[0,t]$ enters.

\emph{Weighted version.} Below is a version of \eqref{eq:huisken} which we do not need here for the area bounds, but which appears in Section~\ref{subsec:lag-setting} and in Section~\ref{subsec:single-angle-lag}. Let $f$ be a smooth function on $\Sigma\times[0,\min\{s_0,T\})$, possibly not a function on the image $L_t$, and let $\rho(\phi_t,t)$ again be abbreviated to $\rho$. The calculation before shows, prior to integration, the following identity pointwise on $\Sigma$:
\[
\partial_t\rho+\langle D\rho,H\rangle-|H|^2\rho
=-\Delta_{L_t}(\rho\circ\phi_t)-\Big|H+\frac{(\phi_t-\zeta_0)^\perp}{2\tau}\Big|^2\rho ,
\]
and using Green's formula for the closed manifold $\Sigma$ yields
$\int_\Sigma f\,\Delta_{L_t}(\rho\circ\phi_t)\,d\mu_t=\int_\Sigma\rho\,\Delta_{L_t}f\,d\mu_t$.
From this identity, with $\partial_tf$ the derivative at a fixed point of $\Sigma$, we obtain the following relation:
\begin{multline*}
\frac{d}{dt}\int_\Sigma f\rho\,d\mu_t
=\int_\Sigma\big((\partial_tf)\rho+f(\partial_t\rho+\langle D\rho,H\rangle-|H|^2\rho)\big)\,d\mu_t\\
=\int_\Sigma\big((\partial_t-\Delta_{L_t})f\big)\rho\,d\mu_t
-\int_\Sigma f\,\Big|H+\frac{(\phi_t-\zeta_0)^\perp}{2\tau}\Big|^2\rho\,d\mu_t ,
\end{multline*}
which is exactly \eqref{eq:huisken} in the case when $f\equiv1$. There is no boundary term in this identity, sheets of $L_t$ passing through a common point being treated as individual sheets. Using condition (Z), $(\partial_t-\Delta_{L_t})\vartheta=0$ and $|\nabla\vartheta|=|H|$. Hence $(\partial_t-\Delta_{L_t})\vartheta^2=-2|H|^2$ and, for $y\in\R$ and integers $q\ge1$, $(\partial_t-\Delta_{L_t})(\vartheta-y)^{2q}=-2q(2q-1)(\vartheta-y)^{2q-2}|H|^2\le0$. In particular, this implies
\[
\frac{d}{dt}\int_\Sigma\vartheta^2\rho\,d\mu_t\le-2\int_\Sigma|H|^2\rho\,d\mu_t ,\qquad
\frac{d}{dt}\int_\Sigma(\vartheta-y)^{2q}\rho\,d\mu_t\le0 .
\]
The last two paragraphs require merely that $\phi$ be a mean curvature flow of immersions of the closed manifold $\Sigma$ and, for the weights formed with $\vartheta$, that (Z) hold true.

\emph{Area bound.} Fix $t\in[0,T)$, a point $\zeta_0\in\C^n$ and $R>0$ and set $s_0:=t+R^2$ so that $\tau=R^2$ at the time $t$. Applying \eqref{eq:huisken} on $[0,t]$ and using the definition of $\Lambda_0$, with $s=s_0$,
\[
\int_\Sigma\rho(\phi_t,t)\,d\mu_t\le\int_\Sigma\rho(\phi_0,0)\,d\mu_0\le\Lambda_0 ,
\]
while $\rho(\phi_t,t)\ge e^{-1/4}(4\pi R^2)^{-n/2}$ on $\phi_t^{-1}(B_R(\zeta_0))$. Therefore
\[
\cH^n(L_t\cap B_R(\zeta_0))=\mu_t\big(\phi_t^{-1}(B_R(\zeta_0))\big)\le e^{1/4}(4\pi)^{n/2}\Lambda_0\,R^n=:D_*R^n ,
\]
where the left side is counted with multiplicity due to the area formula, and the inequality holds for all $\zeta_0$, $R>0$ and $t\in[0,T)$, including $t=0$; $D_*$ depends only on $n$ and $\phi_0$.

\emph{Bound (\LR{6.1}) of the lifted flow.} Put $q=[(w_0,\mathfrak z_q)]\in N$, $0<r_{\rm h}\le
r_0\le1$ and $t\in[0,T)$. The group law says that points of $\Upsilon_q^{-1}\{|w|<r_{\rm h}\}$
have representatives with horizontal component $w_0+w$ and $|w|<r_{\rm h}$. Therefore their
projection on the torus is $[B_{r_{\rm h}/2}(x_0)]$ $(|w|=2|\zeta|)$ when $x_0\in\C^n$ is the
point of model coordinates $w_0$. For $F_t(x)\in\Upsilon_q^{-1}\{|w|<r_{\rm h}\}$ it holds
that $[\phi_t(x)]\in[B_{r_{\rm h}/2}(x_0)]$, \emph{i.e.}, $\phi_t(x)\in
B_{r_{\rm h}/2}(x_0)+\gamma$ for a $\gamma$ in the lattice $\Lambda_L=(L/2)\Z^{2n}$ (coordinates
$\zeta$). In fact there can be only one $\gamma$: if $B_{r_{\rm h}/2}(x_0)+\gamma$ and
$B_{r_{\rm h}/2}(x_0)+\gamma'$ intersect $\overline{B_{R_0}(0)}\supset L_t$ it holds
$|\gamma-\gamma'|\le2R_0+r_{\rm h}\le2R_0+1<L/2$ whence $\gamma=\gamma'$. Consequently by (b)
and the above-proved area bound we have
\[
\mu_t\big(F_t^{-1}(\Upsilon_q^{-1}\{|w|<r_{\rm h}\})\big)
\le\mu_t\big(\phi_t^{-1}(B_{r_{\rm h}/2}(x_0+\gamma))\big)\le D_*(r_{\rm h}/2)^n ,
\]
that is (\LR{6.1}) for $D_0:=2^{-n}D_*$ for any $q\in N$, $0<r_{\rm h}\le r_0$ and $t\in[0,T)$
independent of window $z_0^\circ$. We are using $\mu_t$ for the parameter measure and no
embeddedness of the flow.
\end{proof}

\begin{remark}\label{rem:lift}
(1) $\beta_0$ defines the lift modulo a locally constant function on $\Sigma$, hence, up to a vertical translation of $N$ on each connected component of $\Sigma$. For $p>0$ the value of $p$ fixes $c_0$, while for $p=0$ the choice in \eqref{eq:c0} is specified in terms of $\beta_0$, $C_\theta$ and $T$. The numbers $m$ and $L$ are auxiliary.
(2) The function $z=2\beta$ is circle-valued when $p>0$. If $p=0$ then it is real-valued, with $|2\beta|\le c_0/2-\frac12$; see \eqref{eq:c0}. Therefore, for two parameter points $(x,t),(x',t')\in\Sigma\times[0,T)$, $2\beta(x,t)\equiv2\beta(x',t')\pmod{c_0}$ yields $2\beta(x,t)=2\beta(x',t')$, since their difference belongs to $c_0\Z$ but its absolute value is at most $c_0-1<c_0$.
(3) Neither the hypotheses (I) nor the $\eta$-Einstein condition is used in this section: Theorem~\LR{6.2} and Theorem~\ref{thm:C} only make use of hypotheses (S) and (F) along the flow, together with their hypotheses at the point under consideration ($\Theta^\chi(q,T)<1+\eps$ at the point $q\in N$ for Theorem~\LR{6.2}, and (P) and (T) for Theorem~\ref{thm:C}). ($N$ is in fact $\eta$-Einstein with $K=-2$, with flat transverse metric.)
\end{remark}

With compatible local real representatives, at the fibre point of height zero over $x_0=0$
we have $z-4(T-t)\theta = 2(\beta + 2(t-T)\vartheta)$.
By \eqref{eq:primitive} and the angle evolution, the expression in
parentheses solves the heat equation. This is the combination that is used
by Neves in the definition of cosine just before 
\cite[Corollary~6.3]{nev07}.
For a generic fibre point, see the proof of Lemma~\ref{lem:fibre-density}(b).

\subsection{Densities on a fibre}\label{subsec:fibre-density}

For the rest of the section, $(L_t)$ satisfies (Z) and (R), and $F$ is the lifted flow of Lemma~\ref{lem:lift} in $N$, with its charts, kernels, and densities as in Section~\LR{6} and Section~\ref{sec:twoplanes}. The point $x_0\in \overline{B_{R_0}(0)}$ has the coordinates $w_0$. We identify the fibre $\pi^{-1}(x_0)$ with $\R/c_0\Z$ through the fibre constants, $q=[(w_0,\mathfrak z_q)]$ with $\mathfrak z_q\in \R/c_0\Z$ (Section~\ref{subsec:lift}), while $z_q(\cdot)$ denotes the height function of the chart of $q$. Let
$\eps=\eps(n,a,\tfrac12,C_\theta)\in(0,\tfrac12]$
be the constant of Theorem~\LR{6.2} and define
\begin{equation}\label{eq:S}
S(x_0):=\{q\in\pi^{-1}(x_0):\ \Theta^\chi(q,T)\ge1+\eps\}.
\end{equation}

\begin{lemma}[densities on a fibre]\label{lem:fibre-density}
\leavevmode
\begin{enumerate}[(a)]
\item (Independence of the cut-off.) Let $q\in\pi^{-1}(x_0)$, and let $\psi'$ be a smooth function on $N$ such that $0\le\psi'\le1$, its support is contained in $U_q$, and it is $1$ on a neighbourhood of $q$. Then $\lim_{\sigma\to0}\int\psi'\rho^\chi_{q,T}\,d\mu_{T-\sigma}$ exists and equals $\Theta^\chi(q,T)$.
\item (Summation.) For distinct points $q_1,\dots,q_{N_{\mathrm{fib}}}$ of the fibre (throughout this section $N_{\mathrm{fib}}$ denotes a number of fibre points, whereas $K$ is the constant of (F)),
$\sum_{k=1}^{N_{\mathrm{fib}}}\Theta^\chi(q_k,T)\le\Theta_L(x_0,T)$. In particular, $S(x_0)$ is finite,
and $\# S(x_0)\le\Theta_L(x_0,T)/(1+\eps)$.
\item (The Gaussian density of the tangent flow.) Along every subsequence for which Proposition~\ref{fact:neves} holds, $\Theta_L(x_0,T)=\sum_j m_j\int\rho_0\,d\mu_j$ with $\rho_0(\zeta):=(4\pi)^{-n/2} e^{-|\zeta|^2/4}$, and
$\int\rho_0 \, d\mu_j$ is the density of the cone $\mu_j$ at its vertex. If
$\sum_j m_j\mu_j=\cH^n \llcorner P_1 +\cH^n \llcorner P_2$ for two $n$-planes,
then $\Theta_L(x_0,T)=2$.
\item (Regular fibres.) Suppose $S(x_0)=\emptyset$. Then the set $Q_2:=\{q\in \pi^{-1}(x_0):\ \Theta^\chi(q,T)\ge1\}$
is finite. Also, $\Theta^\chi(q,T)=1$ for every $q\in Q_2$.
Furthermore, every $q \in \pi^{-1}(x_0)\setminus Q_2$ has a neighbourhood
which the lifted flow does not enter for $t$ close to $T$,
and $\Theta_L(x_0,T)=\#Q_2$.
\end{enumerate}
\end{lemma}
\begin{proof}
(a) Pick \(R,Z>0\) small enough so that the values of both \(\psi'\) and \(\psi_q\) are \(1\) in the set \(\Upsilon_q^{-1}\{f_q<R^2,\ |z_q|<Z\}\). The term \((\psi'-\psi_q)\rho^\chi_{q,T}\) is \(0\) in this set and its support is located inside \(U_q\) since the definition applies only there. On the part of \(U_q\) that is not in this domain either \(f_q\ge R^2\) so that \(e^{-f_q/\sigma}\le e^{-R^2/\sigma}\), or \(|z_q|\ge Z\). For the second alternative under condition \(\sigma\le Z/(8(1+C_\theta))\) the quantity \(|v|=|z_q-4\sigma\theta|/\sigma\ge Z/(2\sigma)\), (now \(K=-2\) and \(a_K(\sigma)=4\sigma\)), whence \(\chi(v)\le e^{-aZ^2/(4\sigma^2)}\). Also, \(|\psi'-\psi_q|\le1\) and \(\mu_{T-\sigma}(\Sigma)\le\mu_0(\Sigma)\),
\[
\Big|\int(\psi'-\psi_q)\rho^\chi_{q,T}\,d\mu_{T-\sigma}\Big|
\le(4\pi\sigma)^{-n/2}\mu_0(\Sigma)\big(e^{-R^2/\sigma}+e^{-aZ^2/(4\sigma^2)}\big)\longrightarrow0
\qquad(\sigma\to0).
\]
Since \(\Theta^\chi_{q,T}(\sigma)=\int\psi_q\rho^\chi_{q,T}\,d\mu_{T-\sigma}\) tends to \(\Theta^\chi(q,T)\) as \(\sigma\downarrow0\) (see (\LR{6.3})), the claim follows.

(b) Let $q_k=[(w_0,\mathfrak z_{q_k})]$ for different fibre constants
$\mathfrak z_{q_k}\in\R/c_0\Z$. Let
\[
\delta:=\min\Big\{\tfrac12\min_{k\ne l}\dist_{\R/c_0\Z}(\mathfrak z_{q_k},\mathfrak z_{q_l}),\ \tfrac12z^\circ_0\Big\}>0
\qquad(\delta:=\tfrac12z^\circ_0\ \text{if }N_{\mathrm{fib}}=1).
\]
In the $q_k$ chart, using the group law and real representatives of the fibre constants
$\mathfrak z_{q_k}$ we have
\begin{gather*}
\Upsilon_{q_k}([(w,z)])=\big(w-w_0,\ z-\mathfrak z_{q_k}-\ell_0(w)\big),\\
\ell_0(w):=\omega_0(w,w_0),\qquad\omega_0=d\overline\eta=\tfrac12\sum_jdx_j\wedge dy_j ,
\end{gather*}
for the (real) representative $(w,z)\in\Hn$ of the point such that the RHS is in the chart
box (the left translations in Section~\LR{2.1} according to the form of \eqref{eq:betabar-zeta}
$\omega_0$ are $\ell_{(w',c)}(w,z)=(w+w',\ z+c+\omega_0(w,w'))$ and
$\ell_{(w_0,\mathfrak z_{q_k})}^{-1}=\ell_{(-w_0,-\mathfrak z_{q_k})}$). Thus
$f_{q_k}=\frac1{16}|w-w_0|^2$ and the chart height is $z_{q_k}=z-\mathfrak z_{q_k}-\ell_0(w)$, or
$z_{q_k}\equiv z-\mathfrak z_{q_k}-\ell_0(w)\pmod{c_0}$ for any representative $(w,z)$ of the
point for $|w-w_0|<r_0$, and any real representative of $\mathfrak z_{q_k}$. Note that two such
representatives of the point differ by a central element $(0,0,c)$, $c\in c_0\Z$ as their
horizontal parts differ by a vector in $L\Z^{2n}$ of length $<2r_0<L$. The linear function
$\ell_0$ does not depend on $k$. Let $(w,z)$ be such a representative for a lifted point $F_t(x)\in
U_{q_k}$ with $x\in\Sigma$ where $w$ are the model coordinates of $\phi_t(x)$ and $z$ is a real
representative of $2\beta(x,t)$. Then $(w,z)$ is a representative of $F_t(x)$ by the definition
of the lift and $|w-w_0|<r_0$ since $\phi_t(x)$ and the base $B_{r_0/2}(x_0)$ of the chart are in the
cube $\{|\xi_j|,|\upsilon_j|<L/4\}$ where the quotient by $\Lambda_L$ is injective
(Lemma~\ref{lem:lift}(c) and proof of Lemma~\ref{lem:lift}(b)). Thus, for $F_t(x)\in
U_{q_k}$, we have
\[
z_{q_k}(F_t(x))\equiv2\beta(x,t)-\mathfrak z_{q_k}-\ell_0(\phi_t(x))\pmod{c_0},\qquad
f_{q_k}(F_t(x))=\tfrac14|\phi_t(x)-x_0|^2 ,
\]
where we evaluate $\ell_0$ at the model coordinates of $\phi_t(x)$.

Next, let $\psi_{\rm ver}\in C^\infty_c((-\delta,\delta))$ satisfy
$0\le\psi_{\rm ver}\le1$, $\psi_{\rm ver}=1$ on $[-\delta/2,\delta/2]$, and extend
$\psi_{\rm ver}$ $c_0$-periodically to a function on $\R/c_0\Z$ (we have $\delta\le c_0/4$).
Similarly, let $\psi_{\rm hor}\in C^\infty_c([0,r_0/2))$ satisfy $0\le\psi_{\rm hor}\le1$, $\psi_{\rm hor}=1$ on
$[0,r_0/4]$. Define
\[
\psi'_k:=\psi_{\rm hor}(|w-w_0|)^2\,\psi_{\rm ver}\big(z-\mathfrak z_{q_k}-\ell_0(w)\big)^2 ,
\]
on $U_{q_k}$ via the chart $\Upsilon_{q_k}$ (the support of this function, for
$|w-w_0|<r_0/2$ and $|z_{q_k}|<\delta\le z^\circ_0/2$, is contained in the box of
the chart, so it is injected into $N$); extend it to $N$ by 0. This function is smooth
(the horizontal part is supported on the chart base, with compact support); and it is equal
to $1$ in a neighbourhood of $q_k$. The supports of these functions are
mutually disjoint: if a point from the support of $\psi'_k$ and the support of
$\psi'_l$ had a representative $(w,z)$ (with $|w-w_0|<r_0/2$) then the values
$z-\mathfrak z_{q_k}-\ell_0(w)$ and $z-\mathfrak z_{q_l}-\ell_0(w)$ would
be both within $\delta$ from $c_0\Z$. So, we would get
$\dist_{\R/c_0\Z}(\mathfrak z_{q_k},\mathfrak z_{q_l})<2\delta$,
which contradicts the choice of $\delta$. Thus, we have $\sum_k\psi'_k\le1$ on
$N$.
As $\chi\le1$ and $f_{q_k}$ is independent of $k$, we find
\[
\sum_k\int\psi'_k\rho^\chi_{q_k,T}\,d\mu_{T-\sigma}
\le\int_\Sigma(4\pi\sigma)^{-n/2}e^{-|w-w_0|^2/(16\sigma)}\,d\mu_{T-\sigma}
=\int_{L_{T-\sigma}}(4\pi\sigma)^{-n/2}e^{-|\zeta-x_0|^2/(4\sigma)}\,d\cH^n ,
\]
where $w$ is the model coordinate of $\phi_{T-\sigma}$, by Lemma~\ref{lem:lift}(b) and
$\frac1{16}|w-w_0|^2=\frac14|\zeta-x_0|^2$. We get the summation inequality by passing
to $\sigma\to0$ and using (a) on the left and \eqref{eq:gauss-density} on the right. We get
the estimate for $\#S(x_0)$ by using this inequality for a finite subset of $S(x_0)$.

(c) Under rescaling by $\lambda_i$ about $x_0$, Euclidean $n$-dimensional area scales by $\lambda_i^n$, so
\[
\int_{L_{T-\lambda_i^{-2}}}(4\pi\lambda_i^{-2})^{-n/2}e^{-\lambda_i^2|\zeta-x_0|^2/4}\,d\cH^n
=\int_{L^i_{-1}}\rho_0\,d\cH^n ,
\]
the LHS converges to $\Theta_L(x_0,T)$. Lemma~\ref{lem:lift}(d)
\[
\cH^n(L^i_{-1}\cap B_R(0))=\lambda_i^n\,\cH^n\big(L_{T-\lambda_i^{-2}}\cap B_{R/\lambda_i}(x_0)\big)\le D_*R^n
\qquad(R>0),
\]
Thus for all $i$ and for all $R\ge1$:
\[
\int_{L^i_{-1}\setminus B_R}\rho_0\,d\cH^n\le\sum_{k\ge0}(4\pi)^{-n/2}e^{-4^kR^2/4}D_*(2^{k+1}R)^n=:\epsilon(R)\longrightarrow0
\qquad(R\to\infty).
\]
Using a cut-off $\eta_R\in C^\infty_c(B_{2R})$ with $0\le\eta_R\le1$, $\eta_R=1$ on
$B_R$, Proposition~\ref{fact:neves} applied to $f\equiv1$ shows
$\int_{L^i_{-1}}\rho_0\eta_R\,d\cH^n\to\sum_jm_j\mu_j(\rho_0\eta_R)$. The tails of $\cH^n\llcorner L^i_{-1}$ and of the total limit measure $\nu:=\sum_jm_j\mu_j$
are $\le\epsilon(R)$. The latter because $\nu(B_\rho)\le\liminf_i\cH^n(L^i_{-1}\cap B_\rho)\le D_*\rho^n$ for all $\rho>0$
(weak convergence), and we can thus use dyadic sum for $\nu$. So
$\Theta_L(x_0,T)=\sum_jm_j\int\rho_0\,d\mu_j$.

For a cone $\mu$ with apex $0$ and density $\Theta(\mu,0)$ at the apex we have $\mu(B_r)=\Theta(\mu,0)\,\omega_nr^n$. Hence in the Euclidean coordinates $\zeta$ and with the kernel $\rho_0$ (the scale $\sigma=1$)
\begin{align*}
\int\rho_0\,d\mu&=\int_0^\infty(4\pi)^{-n/2}e^{-r^2/4}\,d(\mu(B_r))\\
&=\Theta(\mu,0)\,(4\pi)^{-n/2}\int_0^\infty e^{-r^2/4}\,n\omega_nr^{n-1}\,dr\\
&=\Theta(\mu,0)\,(4\pi)^{-n/2}\int_{\R^n}e^{-|y|^2/4}\,dy=\Theta(\mu,0),
\end{align*}
because $\int_\R e^{-t^2/4}\,dt=\sqrt{4\pi}$. For two planes the number is thus $2$.

(d) \emph{Step 1: the two types of fibre points.}
Since $\Theta^\chi(q,T)<1+\eps$, we have Lemma~\ref{lem:fibre}(a) available for every point $q\in\pi^{-1}(x_0)$. Either $q$ has some neighbourhood $W_q$ so that $F_t(\Sigma)\cap W_q=\emptyset$ when $t\in[T-\delta_q,T)$, and thus $\Theta^\chi(q,T)=0$
by Lemma~\ref{lem:fibre}(a), equivalently by Theorem~\LR{6.2}(a) (first kind),
or there exist $V_q$, $\delta_q$ for which
the lifted flow in $V_q\times[T-\delta_q,T)$ consists of exactly one embedded Legendrian sheet passing through $q$, smooth up
to $T$ and covered exactly once by $F$ (the map $\hat F$ being injective on
$\hat F^{-1}(V_q\times[T-\delta_q,T))$, Lemma~\ref{lem:fibre}(a)), and
thus $\Theta^\chi(q,T)\ge1$ (second kind). We conclude that $Q_2$ corresponds to all points of the second kind.

\emph{Step 2. $\Theta^\chi(q,T)=1$ on $Q_2$.} For $q\in Q_2$, set $V_q,\delta_q$ as in
Lemma~\ref{lem:fibre}(a) (that is, the box $V_q=V_{\varrho_q}(q)$ and time
$\delta_q=\varrho_q^2$ for Theorem~\LR{6.2} at $(q,T)$). We apply
Lemma~\ref{lem:sheet-rescale} for $q$ with radius $\varrho_q$. The larger flow $\tilde F$ of
this lemma is just the lifted flow $F$, viewed as a smooth local Legendrian flow
$(\Sigma,\Sigma\times(0,T),F)$ in $\tilde\cU:=N\times(0,T)$ (as in Remark~\LR{2.4}(1)). We
can choose for the upper end $T$ in Definition~\LR{2.3} (because there is no flow point
with $t=T$). It has trace $\cM$ and domain $\tilde\cU$ contains the open box
$V_q\times(T-\delta_q,T)$. The flow $F'$ in the lemma is $F$ restricted to $\hat F^{-1}(V_q\times(T-\delta_q,T))$ as a smooth
local Legendrian flow in $V_q\times(T-\delta_q,T)$ with upper end $T$. This is proper by
Remark~\LR{2.4}(3). We have the hypotheses for the lemma. By Lemma~\ref{lem:fibre}(a)
(for a point of second kind, this is Theorem~\LR{6.2}(b) for the lifted flow at $(q,T)$),
the trace of $F$ in
$\overline{\cC_{\varrho_q}(q,T)}$ consists of one embedded Legendrian sheet smooth up to $T$ in the
sense of Theorem~\LR{6.2}(b) (the graph representation is on $Q\cap\{s<T'\}$, because the
flow is only defined for $t<T$. The terminal sheet $S$ is the separate sheet given by the
terminal values of the graph functions) with $S$ through $q$. Also, for
$\{(x,t):F_t(x)\in V_q,\ T-\delta_q\le t<T\}$ we have $|B_F|$ bounded, $\hat F$ is injective on
$\hat F^{-1}(V_q\times[T-\delta_q,T))$, and the trace of $F'$ is the portion of this
sheet in the open box.

Lemma~\ref{lem:sheet-rescale} is local and does not use (P$_\perp$) or (T). It states that the rescalings of $F'$ at $(q,T)$ by any
$\lambda\to\infty$ converge, smoothly on compact subsets of $\Hn\times(-\infty,0)$ together
with their angles, to a unique lifted plane, namely $P\times\{4|s|\bar\theta\}$, with the constant
angle $\bar\theta$; here $P$ is the projected tangent plane of the terminal sheet $S$ at
$q$ and $\bar\theta$ its Legendrian angle at $q$. More precisely, there exists
$\varrho'\in(0,\varrho_q]$ such that, for any $\bar S,R>0$ and for $\lambda$ large enough, the rescaled
slices of $F'$ at the times $s\in[-\bar S,0)$ are, inside the rescaled box
$\delta_\lambda\Upsilon_q(V_{\varrho'}(q))$, parts of the graphs over $P$ of functions
$(\tilde v,\tilde\zeta)(\cdot,s)$ which, with the rescaled terminal sheet
$\delta_\lambda\Upsilon_q(S)$ (not a slice of $F'$) as their value at $s=0$, converge to
$(0,4|s|\bar\theta)$ in $C^m(\{|a'|\le R\}\times[-\bar S,0])$ for every $m$, together with
the angles. Moreover, for $\lambda$ large the rescaled flow in a compact subset of $\Hn\times(-\infty,0)$ is the
rescaling of this single sheet, covered once, because the flow in $V_q\times[T-\delta_q,T)$
is the sheet. Each weak contact tangent flow at $(q,T)$, which involves only
times $s<0$, will therefore be equal to the said plane with multiplicity one. Hence $\Theta^\chi(q,T)=1$ by applying \cite[Corollary~4.7]{PaperI} with
$\varpi\equiv1$.

\emph{Step 3: finiteness of $Q_2$ and final cover.} From (b) and Step~2 we know that any $N_{\mathrm{fib}}$ different points on
$Q_2$ have $N_{\mathrm{fib}}\le\Theta_L(x_0,T)$. Thus $Q_2=\{q_1,\dots,q_{N_{\mathrm{fib}}}\}$ is finite with
$N_{\mathrm{fib}}\le\Theta_L(x_0,T)$ and the list is complete. Note that for every $i$ we have that
the graph construction in item~(1) of the proof of Lemma~\ref{lem:sheet-rescale} at $q_i$
(like in Step~2; the input is the closed-cylinder representation of Theorem~\LR{6.2}(b) for the
sheet in $V_{q_i}$, with functions smooth up to the upper end given by Lemma~\ref{lem:fibre}(a))
gives the following: the projection of the terminal tangent space of the sheet at $q_i$ is a
Lagrangian plane $P_i\subset\C^n$. There exist $\varrho'_i\in(0,\varrho_{q_i}]$, $\varrho''_i>0$ and
$\delta'_i\in(0,\delta_{q_i}]$ such that by the inverse function theorem (with the parameter $t$) we have
the lifted graph $(v_i,\zeta_i)$ over $P_i$ with height function $\zeta_i$ on the domain
$\{|a|<\varrho''_i\}\times[T-\delta'_i,T]$, in the norm $|w|$ of the chart of $q_i$ (the
construction of the proof of
Theorem~\ref{thm:C}(c)). And this lifted graph is in the box
$V_{\varrho'_i}(q_i):=\Upsilon_{q_i}^{-1}\{|w|<\varrho'_i,\ |z|<\bb^2\varrho_i'^2\}$
the slice of the sheet for $t<T$ and the terminal sheet for $t=T$.

From now on (and in the proof of
Theorem~\ref{thm:lagB}) we view the planes as subspaces of $\C^n$. We
consider also the graph variable $a$ and the values of the graph functions $v_i$ as vectors
of $\C^n$ in the Euclidean norm of the coordinates $\zeta$. The horizontal coordinates $w-w_0$
of the chart are
$2$ times an orthogonal transformation of $\zeta-x_0$ ($x_j=2\xi_j$, $y_j=-2\upsilon_j$).
So
$|w-w_0|=2|\zeta-x_0|$. Therefore we have the same orthogonality with both norms.
The chart norm ball $\{|a|<\varrho''_i\}$ is the ball $\{|a|<\varrho''_i/2\}$
of the Euclidean norm. If we have an estimate $|v|\le C((T-t)+|a|^2)$ in
the chart norm
(like \eqref{eq:v-taylor}) then in the Euclidean norm we have
$|v|\le\frac C2(T-t)+2C|a|^2\le2C((T-t)+|a|^2)$. By our
convention the projection of the lifted graph in the coordinates centred at $x_0$ is
the single graph
\[
\{x_0+a+v_i(a,t):\ a\in P_i,\ |a|<\varrho''_i/2\},\qquad v_i(a,t)\in P_i^\perp,
\]
with $v_i$ smooth on $\{|a|<\varrho''_i/2\}\times[T-\delta'_i,T]$, $v_i(0,T)=0$ and
$D_av_i(0,T)=0$,
so that we have $|v_i(a,t)|\le C_i((T-t)+|a|^2)$ there.

We decrease the radii $\varrho'_i$ in such a way that the boxes $V_{\varrho'_i}(q_i)$ are pairwise disjoint; recall that the $q_i$ are distinct points of the fibre over $x_0$. In the box $V_{\varrho'_i}(q_i)$, we can use the restricted graph representation. We now replace $V_{q_i}$ by $V_{\varrho'_i}(q_i)$ and $\delta_{q_i}$ by $\delta'_i$. The properties of Lemma~\ref{lem:fibre}(a) persist on the smaller box and the shorter time interval, so Steps~1 and~2 remain valid with the new values of $V_{q_i}$ and $\delta_{q_i}$. Furthermore, every point of the $i$-th sheet lying in $V_{q_i}\times[T-\delta_{q_i},T)$ is one of the graph points above, with time parameter from the same interval.

The compact set $\pi^{-1}(x_0)\setminus\bigcup_{i=1}^{N_{\mathrm{fib}}}V_{q_i}$ consists of points of the first kind and is covered by finitely many of their neighbourhoods, which we denote by $W_{q'_1},\ldots,W_{q'_{N'_{\mathrm{fib}}}}$. The image under $\pi$ of the compact set
$N\setminus(\bigcup_iV_{q_i}\cup\bigcup_lW_{q'_l})$ is closed and misses $x_0$. Using now the tube lemma, we get $r_{\rm cov}\in(0,r_0/2]$ so that
$\pi^{-1}(B_{r_{\rm cov}}(x_0))\subset\bigcup_iV_{q_i}\cup\bigcup_lW_{q'_l}$.
We take $\delta:=\min_{i,l}\{\delta_{q_i},\delta_{q'_l}\}$, with $\delta_{q_i}=\delta'_i$. Hence for all $0<\sigma<\delta$ any $x\in\Sigma$ with $|\phi_{T-\sigma}(x)-x_0|<r_{\rm cov}$ satisfies $F_{T-\sigma}(x)\in\bigcup_iV_{q_i}$, because the first-kind neighbourhoods $W_{q'_l}$ contain no flow points at that time. Moreover, the boxes $V_{q_i}$ are pairwise disjoint, and $T-\sigma\in(T-\delta'_i,T)$ for every $i$.

\emph{Step 4: the Gaussian density.} We denote by $\rho_{x_0, T}$ the kernel of \eqref{eq:gauss-density}. Then for $0<\sigma<\delta$ we have
\begin{multline*}
\int_{L_{T-\sigma}}\rho_{x_0,T}\,d\cH^n=\int_\Sigma\rho_{x_0,T}\circ\phi_{T-\sigma}\,d\mu_{T-\sigma}
=\sum_{i=1}^{N_{\mathrm{fib}}}\int_{A_i}\rho_{x_0,T}\circ\phi_{T-\sigma}\,d\mu_{T-\sigma}\\
+\int_{\{x\in\Sigma:\ |\phi_{T-\sigma}(x)-x_0|\ge r_{\rm cov}\}}\rho_{x_0,T}\circ\phi_{T-\sigma}\,d\mu_{T-\sigma} ,
\end{multline*}
\[
A_i:=\{x\in\Sigma:\ F_{T-\sigma}(x)\in V_{q_i},\ |\phi_{T-\sigma}(x)-x_0|<r_{\rm cov}\},
\]
using domains partitioned by the results of step 3. Finally, the last term is bounded above by
\[
(4\pi\sigma)^{-n/2}e^{-r_{\rm cov}^2/(4\sigma)}\mu_{T-\sigma}(\Sigma)\le(4\pi\sigma)^{-n/2}e^{-r_{\rm cov}^2/(4\sigma)}\cH^n(L_0)\longrightarrow0 ,
\]
with $\mu_{T-\sigma}(\Sigma)\leq\mu_0(\Sigma)$.

The domain of the $i$-th term is the domain $A_i$ of the parameter of the sheet through $q_i$ over $B_{r_{\rm cov}}(x_0)$ (covered only once) and hence the $i$-th term is
the Gaussian integral $\int\rho_{x_0,T}\,d\cH^n$ over $\Pi_i(\sigma):=\phi_{T-\sigma}(A_i)$ (a subset of the graph of $v_i(\cdot,T-\sigma)$ as per Step~3) which we study on the Euclidean graph. The orthogonality between $a$ and $v_i(a,t)$ implies that the
graph point with $|a+v_i(a,t)|<R\sqrt\sigma$ satisfies $|a|<R\sqrt\sigma$. Hence $\Pi_i(\sigma)\cap B_{R\sqrt\sigma}(x_0)$ is the part of the graph over $\{|a|<R\sqrt\sigma\}$ in
$B_{R\sqrt\sigma}(x_0)$ (for small $\sigma$ all these graph points are in $V_{q_i}$ and over
$B_{r_{\rm cov}}(x_0)$ - the lifted sheet is smooth up to $T$ through $q_i$). The parabolic rescaling $\zeta\mapsto(\zeta-x_0)/\sqrt\sigma$ maps the kernel to $\rho_0$ and the graph to
the graph of $\tilde v_\sigma(a'):=\sigma^{-1/2}v_i(\sqrt\sigma\,a',T-\sigma)$ over
$\{|a'|<\varrho''_i/(2\sqrt\sigma)\}$, and $\tilde v_\sigma$ satisfies
\begin{gather*}
|\tilde v_\sigma(a')|\le C_i\sqrt\sigma\,(1+|a'|^2),\qquad
D_{a'}\tilde v_\sigma(a')=(D_av_i)(\sqrt\sigma a',T-\sigma)\to D_av_i(0,T)=0,\\
D^k_{a'}\tilde v_\sigma=\sigma^{(k-1)/2}(D^k_av_i)(\sqrt\sigma a',T-\sigma)\to0\qquad(k\ge2),
\end{gather*}
uniformly locally when $\sigma\to0$. So the projected rescaled sheet converges smoothly
to $P_i$ (on compact subsets of $\C^n$). As the sheet is covered once the area measure
converges weakly to $\cH^n\llcorner P_i$ and hence for every $R$ we have
$\int_{\Pi_i(\sigma)\cap B_{R\sqrt\sigma}(x_0)}\rho_{x_0,T}\,d\cH^n\to\int_{P_i\cap B_R}\rho_0\,d\cH^n$.
The contribution of $\Pi_i(\sigma)$ outside $B_{R\sqrt\sigma}(x_0)$ is bounded by $\epsilon(R)$
(by Lemma~\ref{lem:lift}(d) for the area bound of $\Pi_i(\sigma)\subset L_{T-\sigma}$ and
dyadic sum of (c)). We obtain that when $\sigma\to0$ and then $R\to\infty$ the $i$-th term
tends to $\int\rho_0\,d(\cH^n\llcorner P_i)=1$ and so $\Theta_L(x_0,T)=N_{\mathrm{fib}}=\#Q_2$.
\end{proof}

\subsection{Comparison of the tangent flows}\label{subsec:tangent-compare}

\begin{lemma}[contact tangent flows are dominated by the Lagrangian one]\label{lem:tangent-compare}
Take a sequence $\lambda_i\to+\infty$ satisfying Proposition~\ref{fact:neves} at $x_0$, with the following Lagrangian tangent flow:
$
\mathfrak n_s
=
\sum_{j}m_{j}\mu_{j}\otimes\delta_{\bar\theta^{\rm Lag}_{j}}$.
For $q\in\pi^{-1}(x_0)$, we consider now a weak contact tangent flow of $F$ at $(q,T)$ along a subsequence of $(\lambda_i)$,
$(\mu_{s},\fm_{s})_{s\in[-S_{0},0)}$, written as in \eqref{eq:weak-form} with cones $\cC_k$ and angles $\bar\theta_k$, in the chart of $q$; note that the horizontal coordinates here are
the coordinates $\zeta-x_{0}$ by Lemma~\ref{lem:lift}(c).
Then, as Radon measures on $\C^n$,
\begin{equation}\label{eq:domination}
\|\cC_k\|\le\sum_{j:\ \bar\theta^{\rm Lag}_j=\bar\theta_k}m_j\,\mu_j\qquad\text{for every }k ;
\end{equation}
in particular, every angle $\bar\theta_{k}$ of a non-zero cone is one of the Lagrangian angles $\bar\theta_j^{\rm Lag}$, and moreover $\sum_k\|\cC_k\|\le\sum_{j} m_{j}\mu_{j}$.
\end{lemma}
\begin{proof}
Let \(t_i:=T+\lambda_i^{-2}s\). In the rescaled chart \(\delta_{\lambda_i}\Upsilon_q\), the rescaled flow \(F^i_s\) is defined on \(\Sigma^i_s=F_{t_i}^{-1}(U_q)\subset\Sigma\); its horizontal component is \(\lambda_i(\phi_{t_i}-x_0)\) (see Lemma~\ref{lem:lift}(c)); its measure is \(\lambda_i^n\mu_{t_i}=\lambda_i^n\cH^n\) of \(\phi_{t_i}\) (see Lemma~\ref{lem:lift}(b)), and its Legendrian angle is \(\vartheta_{i,s}\). Let \(\gamma\in C^\infty_c(\C^n)\) and \(f\in C^2(\R)\) be arbitrary non-negative functions, and let \(\eta_R(z):=\eta(z/R)\), where \(\eta\in C^\infty_c(\R)\) has values in the unit interval and is equal to \(1\) on the interval \([-1,1]\). Then
\[
\int\gamma(\pi x)\,\eta_R(z)\,f(\theta)\,d\fm^i_s
=\int_{\Sigma^i_s}\gamma\big(\lambda_i(\phi_{t_i}-x_0)\big)\,\eta_R(z^i)\,f(\vartheta_{i,s})\,\lambda_i^n\,d\mu_{t_i}
\le\int_{L^i_s}\gamma\,f(\vartheta_{i,s})\,d\cH^n ,
\]
where we denote by \(z^i\) the height after rescaling. This inequality holds since the integrand is non-negative, and we drop the factor \(\eta_R\le1\) and enlarge \(\Sigma^i_s\) to \(\Sigma\). Now, Proposition~\ref{fact:neves} implies that the right side tends along the subsequence to \(\sum_jm_jf(\bar\theta^{\rm Lag}_j)\mu_j(\gamma)\). The function \((x,\theta)\mapsto\gamma(\pi x)\eta_R(z)f(\theta)\) is continuous and, after multiplying \(f\) by a cut-off which is \(1\) on \([-C_\theta,C_\theta]\), compactly supported in \(\Hn\times\R\); this changes nothing, because all measures involved are carried by \(|\theta|\le C_\theta\). Consequently, the left side converges to \(\int\gamma(\pi x)\eta_R(z)f(\theta)\,d\fm_s\).
By \eqref{eq:weak-form}, that is \cite[Theorem~4.5(v)]{PaperI}, which holds for every \(s\), with angles \(\bar\theta_k\in[-C_\theta,C_\theta]\) \cite[Theorem~4.5(iv)]{PaperI}, the measure \(\fm_s\) is carried by \(\{|z|\le4|s|C_\theta\}\). So for \(R>4|s|C_\theta\) the factor \(\eta_R\) equals \(1\) on its support, and
\[
\int\gamma(\pi x)\,f(\theta)\,d\fm_s\le\sum_jm_jf(\bar\theta^{\rm Lag}_j)\,\mu_j(\gamma).
\]
By \eqref{eq:weak-form} the left side is \(\sum_kf(\bar\theta_k)\|\cC_k\|(\gamma)\), since the projection of \(\cC_k\times\{4|s|\bar\theta_k\}\) is \(\cC_k\). We can now fix \(k\) and pick \(f\in C^\infty_c(\R)\) with \(0\le f\le1\), \(f(\bar\theta_k)=1\) and \(f=0\) at every other element of the finite set \(\{\bar\theta_{k'}\}_{k'}\cup\{\bar\theta^{\rm Lag}_j\}_j\) to get the estimate
\(\|\cC_k\|(\gamma)\le\sum_{j:\bar\theta^{\rm Lag}_j=\bar\theta_k}m_j\mu_j(\gamma)\)
for all non-negative \(\gamma\in C^\infty_c(\C^n)\), which is \eqref{eq:domination}. If \(\bar\theta_k\) is not a Lagrangian angle, then the right side of \eqref{eq:domination} is zero, and the assertion on the angles follows. Finally, all of the angles $\bar\theta_k$ occurring in \eqref{eq:weak-form} are different from one another (\cite[Theorem~4.5(iv)]{PaperI}; recall that $\bar\theta_1<\ldots<\bar\theta_N$); this means that $\{j:\bar\theta^{\rm Lag}_j=\bar\theta_k\}\cap\{j:\bar\theta^{\rm Lag}_j=\bar\theta_{\tilde k}\}=\emptyset$ for $k\neq\tilde k$; thus, by summing \eqref{eq:domination} over the different indices $k$, we get $\sum_k\|\cC_k\|\le\sum_jm_j\mu_j$.
\end{proof}

\subsection{Two planes dominate only planes}\label{subsec:two-plane-decomp}

Let \(v(P)\) stand for the multiplicity-one varifold of an \(n\)-plane \(P\subset\C^n=\R^{2n}\), with weight \(\cH^n\llcorner P\). The first variation of a varifold \(V\) is \(\delta V(X)=\int\operatorname{div}_SX\,dV(x,S)\), and \(V\) is said to be stationary in an open set \(U\) if \(\delta V(X)=0\) for any \(X\in C^1_c(U;\R^{2n})\) (see \cite[\S39]{si83}).

\begin{lemma}[decomposition under two planes]\label{lem:two-plane-decomp}
Suppose that $P_1,P_2\subset\C^n$ are $n$-planes through $0$. Let $V$ be a non-zero stationary
integral $n$-varifold in $\C^n$ with $\|V\|\le\cH^n\llcorner P_1+\cH^n\llcorner P_2$. Then
\begin{gather*}
V=k_1\,v(P_1)+k_2\,v(P_2)\quad\text{with }k_1,k_2\in\{0,1\}\quad\text{if }P_1\ne P_2,\\
V=k\,v(P_1)\quad\text{with }k\in\{1,2\}\quad\text{if }P_1=P_2 .
\end{gather*}
The cone property and the Lagrangian condition are not needed.
\end{lemma}
\begin{proof}
We apply the constancy theorem \cite[Theorem~41.1]{si83} which states that, if $V$ is stationary
on the open set $U$, and $\spt\|V\|\cap U\subset M$ for a connected $n$-dimensional
$C^2$ submanifold $M$ of $U$, then there exists a constant $\theta_0\ge0$ such that
$V\llcorner U=\theta_0\,v(M)$. For an integral varifold, $\theta_0$ is an integer. We find from
the mass bound that $\spt\|V\|\subset P_1\cup P_2$ and that $\|V\|(A)\le\cH^n(A\cap P_1)+
\cH^n(A\cap P_2)$.

\emph{Case $P_1=P_2=:P$.} Then, by the constancy theorem with $U=\C^n$, $M=P$ we get that
$V=k\,v(P)$ where $k\in\N$. We have $k\ge1$ because $V\ne0$. The mass bound implies $k\le2$.

\emph{Case $\dim(P_1\cap P_2)\le n-2$.} (In particular $P_1\cap P_2=\{0\}$ for
$n\ge2$.) The set $U_1:=\C^n\setminus P_2$ is open, $V\llcorner U_1$ is stationary in
$U_1$, and $\spt\|V\|\cap U_1\subset P_1\setminus P_2=:M_1$, which is a connected $n$-dimensional
submanifold of $U_1$ because $P_1\cap P_2$ is a linear subspace of $P_1\cong\R^n$ of codimension
at least $2$ and the complement of $P_1\cap P_2$ in $P_1$ is connected. Therefore $V\llcorner
U_1=k_1v(M_1)$. Similarly $V\llcorner(\C^n\setminus P_1)=k_2v(P_2\setminus P_1)$. We have
$\cH^n(P_1\cap P_2)=0$. So by the mass bound we have $\|V\|(P_1\cap P_2)=0$, and therefore
$V=V\llcorner(P_1\setminus P_2)+V\llcorner(P_2\setminus P_1)=k_1v(P_1)+k_2v(P_2)$. The mass bound on $P_1\setminus P_2$, respectively $P_2\setminus P_1$,
gives $k_i\le1$.

\emph{Case $\dim(P_1\cap P_2)=n-1$} ($n\ge2$; for $n=1$, this corresponds to $P_1\ne P_2$, with $P_1\cap P_2=\{0\}$). Let $\ell:=P_1\cap P_2$. For each $i$, there are precisely two components of $P_i\setminus\ell$, i.e., the open half-planes $P_i^\pm=\ell\oplus\R_{>0}(\pm\nu_i)$, where $\nu_i\in P_i\cap\ell^\perp$ is a unit vector, the outward unit conormal of $P_i^-$ along $\ell$. The vectors $\nu_1,\nu_2$ cannot be linearly dependent, since
$P_i=\ell\oplus\R\nu_i$ and
$P_1\ne P_2$. The open set $U_1^+:=\C^n\setminus(P_2\cup\overline{P_1^-})$ has $P_1^+$ as a subset and intersects $\spt\|V\|$ only in $P_1^+$, which is a connected $n$-submanifold of $U_1^+$.
By the constancy theorem, $V\llcorner U_1^+=k_1^+v(P_1^+)$ and,
likewise, $V\llcorner U_1^-=k_1^-v(P_1^-)$ and
$V\llcorner U_2^\pm=k_2^\pm v(P_2^\pm)$ for integers $k_i^\pm\in\{0,1\}$
(due to the mass bound). As $\cH^n(\ell)=0$, we have $\|V\|(\ell)=0$, and thus we find
$V=\sum_{i,\pm}k_i^\pm v(P_i^\pm)$. Using the divergence theorem
for $X\in C^1_c(\C^n;\R^{2n})$ on a flat half-plane $P_i^\pm$, whose
mean curvature vanishes (thus $\operatorname{div}_{P_i}X=\operatorname{div}_{P_i}X^{T}$, where $X^T$ is the tangential part), one deduces that
\[
\int_{P_i^\pm}\operatorname{div}_{P_i}X\,d\cH^n=\mp\int_\ell\langle X,\nu_i\rangle\,d\cH^{n-1}
\]
(the outward unit conormal of $P_i^+$ along $\ell$ is $-\nu_i$, and that of $P_i^-$ is $\nu_i$).
The stationarity of $V$ in $\C^n$ then results in
\[
0=\delta V(X)=\sum_{i=1,2}(k_i^--k_i^+)\int_\ell\langle X,\nu_i\rangle\,d\cH^{n-1}
\qquad\text{for all }X .
\]
On taking $X=\psi\,e$, where $\psi\in C^\infty_c(\C^n)$ is such that
$\int_\ell\psi\,d\cH^{n-1}\ne0$ and $e$ is a constant vector, we obtain that
$\sum_i(k_i^--k_i^+)\langle e,\nu_i\rangle=0$ for all $e$; equivalently,
$(k_1^--k_1^+)\nu_1+(k_2^--k_2^+)\nu_2=0$. But $\nu_1,\nu_2$ being linearly independent,
$k_i^+=k_i^-$; we denote this number by $k_i$. Then
$V=k_1v(P_1)+k_2v(P_2)$ with $k_i\in\{0,1\}$. For the case
$n=1$ the half-planes are the rays $\pm\R_{>0}\nu_i$,
$\ell=\{0\}$, and $\cH^0$ is just the counting measure.
It works in the same way for these rays too.
\end{proof}

\subsection{Fibre points}\label{subsec:fibre-points}

\begin{lemma}[fibre points]\label{lem:fibre}
Consider $x_0\in\overline{B_{R_0}(0)}$.
\begin{enumerate}[(a)]
\item Assume $q\in\pi^{-1}(x_0)$ and $\Theta^\chi(q,T)<1+\eps$. Applying Theorem~\LR{6.2} at the point $(q,T)$, we deduce the existence of a neighbourhood $V_q$ of $q$ and $\delta_q>0$ for which one of the cases below takes place: either $F_t(\Sigma)\cap V_q=\emptyset$ for all $t\in[T-\delta_q,T)$ and $\Theta^\chi(q,T)=0$, or the lifted flow in $V_q\times[T-\delta_q,T)$ is a single embedded Legendrian sheet, smooth up to $T$, converging smoothly on compact subsets of $V_q$ to an embedded Legendrian sheet through $q$. In the second case, $|B_F|$ is bounded on the set $\{(x,t):F_t(x)\in V_q,\ T-\delta_q\le t<T\}$ and $\Theta^\chi(q,T)\ge1$, while $\hat F$ is injective on $\hat F^{-1}(V_q\times[T-\delta_q,T))$, so the sheet is covered exactly once by $F$ (the last clause of Theorem~\LR{6.2}(b)). In particular, $\Theta^\chi(q,T)\in\{0\}\cup[1,1+\eps)$, and $\Theta^\chi(q,T)=0$ implies the first case.
\item If $(x_0,T)$ is a curvature singularity of $(L_t)$, then $S(x_0)\ne\emptyset$. If $(x_k,t_k)$ satisfy $t_k\to T$, $\phi_{t_k}(x_k)\to x_0$, and $|B_\phi|(x_k,t_k)\to\infty$, then the lifted points $F_{t_k}(x_k)$ have accumulation points in $\pi^{-1}(x_0)$, and every such accumulation point belongs to $S(x_0)$.
\item If $S(x_0)=\emptyset$, then $(x_0,T)$ is not a curvature singularity of $(L_t)$. In this case there are $r'\in(0,r_0/2]$ and $\delta>0$ such that $|B_\phi|$ is bounded on the set $\{(x,t):\ \phi_t(x)\in B_{r'}(x_0),\ T-\delta\le t<T\}$.
\end{enumerate}
\end{lemma}
\begin{proof}
(a) We apply Theorem~\LR{6.2} to the lifted flow (Lemma~\ref{lem:lift}(a)), with $V_q=V$ and $\delta_q=\delta$ as in that theorem; its case~(a) gives us the first alternative, including $\Theta^\chi(q,T)=0$, and its case~(b) is the second one, including $\Theta^\chi(q,T)\ge1$
and the injectivity of $\hat F$ on $\hat F^{-1}(V_q\times[T-\delta_q,T))$.

(b) For $k$ sufficiently large the points $F_{t_k}(x_k)$ belong to the compact set $\pi^{-1}(\overline{B_1(x_0)})$, hence a subsequence will converge to some point $q_*$, and $\pi(q_*)=\lim\phi_{t_k}(x_k)=x_0$. Any neighbourhood of $q_*$ includes the points $F_{t_k}(x_k)$ for all large $k$, where $|B_F|=|B_\phi|\to\infty$ (from the identity of Lemma~\ref{lem:lift}(b), which holds as proven for Lemma~\ref{lem:lift}(a)). So $q_*$ is a curvature singularity of $F$ at $T$. By Theorem~\LR{6.2} in that case we have $\Theta^\chi(q_*,T)\ge1+\eps$, i.e.\ $q_*\in S(x_0)$.

(c) For each $q$ of the fibre there exist by (a) $V_q$ and $\delta_q$ for which $|B_F|$ is bounded on
$\{F_t(x)\in V_q,\ T-\delta_q\le t<T\}$. This is trivial in the empty case.
Since the fibre is compact, a finite covering can be constructed: some
$V_{q_1},\dots,V_{q_{N_{\mathrm{fib}}}}$ cover the whole fibre. Then the tube lemma says that for some
$r'\in(0,r_0/2]$ we have $\pi^{-1}(B_{r'}(x_0))\subset\bigcup_iV_{q_i}$. Then we put
$\delta:=\min_i\delta_{q_i}$. If $\phi_t(x)\in B_{r'}(x_0)$ and $T-\delta\le t<T$, we see that
$F_t(x)\in V_{q_i}$ for some $i$, so $|B_\phi|(x,t)=|B_F|(x,t)$ is bounded by the maximum
of the $N_{\mathrm{fib}}$ bounds.
\end{proof}

\subsection{The Lagrangian theorems}\label{subsec:lag-theorems}

In the following theorem, $\eps=\eps(n,a,\tfrac12,C_\theta)$ is the threshold of Theorem~\LR{6.2}, independent of the quotient $N$.

\begin{theorem}[fibre structure at a terminal point]\label{thm:lagA}
Let $(L_t)_{0\le t<T}$ be a Lagrangian mean curvature flow of a closed Lagrangian in $\C^n$ satisfying conditions (Z) and (R). Denote by $F$ its Legendrian lift (Lemma~\ref{lem:lift}). Suppose $\eps$ is the constant in Theorem~\LR{6.2} corresponding to $N$ and $C_\theta$, and let
$x_0\in\overline{B_{R_0}(0)}$, with $S(x_0)$ defined by \eqref{eq:S}. Then:
\begin{enumerate}[(1)]
\item $S(x_0)$ is finite, and $\#S(x_0)\le\Theta_L(x_0,T)/(1+\eps)$;
\item for all $q\in\pi^{-1}(x_0)\setminus S(x_0)$ there is a neighbourhood $V_q$ and some $\delta_q>0$ such that the lifted flow in $V_q\times[T-\delta_q,T)$ is either empty or it consists solely of a single embedded Legendrian sheet, smooth up to $T$, converging smoothly to a sheet through $q$, and with bounded $|B|$;
\item provided that $(x_0,T)$ is a curvature singularity of $(L_t)$, $S(x_0)\ne\emptyset$, and every accumulation point in the fibre of any curvature blow-up sequence is contained in $S(x_0)$;
\item if $S(x_0)=\emptyset$, then $(x_0,T)$ cannot be a curvature singularity of $(L_t)$.
\end{enumerate}
For $x_0\notin\overline{B_{R_0}(0)}$ the flow is a positive distance away from $x_0$. Consequently
$\Theta_L(x_0,T)=0$, so $(x_0,T)$ cannot be a curvature singularity. The class $[x_0]$ has a representative (which need not be unique) that is found in the closed cube $\{|\xi_j|,|\upsilon_j|\le L/4\}$,
and (1)--(4) are asserted about points of $\overline{B_{R_0}(0)}$ only.
\end{theorem}
\begin{proof}
(1) is obtained from Lemma~\ref{lem:fibre-density}(b), while (2) follows from Lemma~\ref{lem:fibre}(a), and (3) and (4) follow from Lemma~\ref{lem:fibre}(b) and (c), respectively.
\end{proof}

A point of \(S(x_0)\) need not be a curvature singularity of \(F\): two smooth Legendrian sheets through the same point \(q\) at the time \(T\), as in Theorem~\ref{thm:C}, give \(\Theta^\chi (q,T)=2\) with bounded curvature.

\begin{corollary}[two-plane Lagrangian tangent flows]\label{cor:lagAprime}
Suppose we are in the setup of Theorem~\ref{thm:lagA}, that $(x_0,T)$ is a curvature
singularity of $(L_t)$ and that along some sequence $\lambda_i\to\infty$ the Lagrangian
tangent flow (see Proposition~\ref{fact:neves}) is
\begin{equation}\label{eq:two-plane-lag}
\mathfrak n_s=(\cH^n\llcorner P_1)\otimes\delta_{\bar\theta^{\rm Lag}_1}+(\cH^n\llcorner P_2)\otimes\delta_{\bar\theta^{\rm Lag}_2}\qquad(s<0),
\end{equation}
with Lagrangian $n$-planes $P_1,P_2$ (that do not need to be different) and real angles
$\bar\theta^{\rm Lag}_1,\bar\theta^{\rm Lag}_2$ (that do not need to be different either), each plane with multiplicity one. Then:
\begin{enumerate}[(1)]
\item the set $S(x_0)=\{q_0\}$ only consists of one point, and $\Theta^\chi(q_0,T)=2$. All other
points in the fibre have $\Theta^\chi=0$ and a neighbourhood that the lifted flow does not
enter for $t$ sufficiently close to $T$;
\item every weak contact tangent flow at $(q_0,T)$ along a subsequence of $(\lambda_i)$
is the two-plane configuration $\cP(P_1,P_2)$ with the angles $\bar\theta^{\rm Lag}_1,\bar\theta^{\rm Lag}_2$
(the plane $P_j$ carries the angle $\bar\theta^{\rm Lag}_j$) provided $\bar\theta^{\rm Lag}_1\ne\bar\theta^{\rm Lag}_2$. Otherwise, provided $\bar\theta^{\rm Lag}_1=\bar\theta^{\rm Lag}_2=:\bar\theta$, it is the
single lifted cone $(\cH^n\llcorner P_1+\cH^n\llcorner P_2)\times\delta_{4|s|\bar\theta}$ with
the angle being $\bar\theta$;
\item (common limit of the primitive) for every $s<0$, $R>0$ and $\eta>0$, let
$t_i:=T+\lambda_i^{-2}s$. Then
\[
\lim_{i\to\infty}\lambda_i^n\,\mu_{t_i}(E_i)=0,\qquad
E_i:=\{x\in\Sigma:\ |\phi_{t_i}(x)-x_0|<R/\lambda_i,\ \dist_{\R/c_0\Z}(2\beta(x,t_i),\mathfrak z_{q_0})\ge\eta\},
\]
where $\mu_{t_i}$ means the area measure of $\phi_{t_i}$, $\mathfrak z_{q_0}\in\R/c_0\Z$ being the
fibre constant of $q_0$. So $\beta$ approaches $\frac12\mathfrak z_{q_0}$ in $\R/p\Z$ in rescaled parameter measure on the
indicated ball. (In the exact case $2\beta$ is
real-valued and it must hold $|2\beta|\le c_0/2-\frac12$, Remark~\ref{rem:lift}(2). Letting
$r\in(-c_0/2,c_0/2]$ represent $\mathfrak z_{q_0}$, we must have
$|2\beta-r|\le c_0-\frac12$. So $\dist_{\R/c_0\Z}(2\beta,\mathfrak z_{q_0})<\frac14$ implies
$|2\beta-r|<\frac14$, and thus the real values $2\beta$ approach $r$.) There is no conclusion drawn here concerning
a Reeb chord or an action: even though there are two limit planes, in general this does not imply that there are two sheets or an intersection point.
\end{enumerate}
\end{corollary}
\begin{proof}
\emph{Step 1: densities at points in the fibre.} Suppose that $q\in\pi^{-1}(x_0)$, and that $(\mu_s,\fm_s)$ is a weak contact tangent flow at $(q,T)$ along some subsequence of $(\lambda_i)$, with cones $\cC_k$ and angles $\bar\theta_k$. Then every $\cC_k$ is a non-zero stationary integral cone (\cite[Theorem~4.5]{PaperI}) by Lemma~\ref{lem:tangent-compare} and \eqref{eq:two-plane-lag}, with $\|\cC_k\|\le\cH^n\llcorner P_1+\cH^n\llcorner P_2$. Thus $\cC_k=a_kv(P_1)+b_kv(P_2)$ with $a_k,b_k\in\{0,1\}$ according to Lemma~\ref{lem:two-plane-decomp}. (When $P_1=P_2$, we have $\cC_k=a_kv(P_1)$ for some $a_k\in\{1,2\}$, and we put $b_k:=0$.) In either case, the vertex density equals $m_k=a_k+b_k$. Moreover, the summation of \eqref{eq:domination} over $k$ implies $\sum_k\|\cC_k\|\le\cH^n\llcorner P_1+\cH^n\llcorner P_2$. Indeed, the angles $\bar\theta_k$ are pairwise distinct by \eqref{eq:weak-form}, so this is the final part of Lemma~\ref{lem:tangent-compare}. Therefore, if $P_1\ne P_2$ then, since the two measures are mutually singular, we must have $\sum_ka_k\le1$ and $\sum_kb_k\le1$; whereas for $P_1=P_2$, we get $\sum_ka_k\le2$. Using \cite[Corollary~4.7]{PaperI} with $\varpi\equiv1$, we get $\Theta^\chi(q,T)=\sum_km_k\in\{0,1,2\}$. On the other hand, by Lemma~\ref{lem:fibre-density}(b),(c), $\sum_{q}\Theta^\chi(q,T)\le\Theta_L(x_0,T)=2$ holds over any finite set of fibre points.

\emph{Step 2: proof of (1).} In accordance with Lemma~\ref{lem:fibre}(b), there is $q_0\in S(x_0)$. Since we also know that $\Theta^\chi(q_0,T)\ge1+\eps>1$, Step~1 tells us that $\Theta^\chi(q_0,T)=2$. Thus the sum bound forces every other fibre point $q$ to satisfy $\Theta^\chi(q,T)=0$. It means none of these other fibre points belongs to $S(x_0)$; consequently, by Lemma~\ref{lem:fibre}(a), each has a neighbourhood which the flow does not enter for $t$ close to $T$.

\emph{Step 3: (2).} At $q_0$ we have $\sum_km_k=2$. If $P_1\ne P_2$, then
$\sum_ka_k\le1$ and $\sum_kb_k\le1$. This implies either two cones, $\cC_1=v(P_1)$ and
$\cC_2=v(P_2)$ (up to order), of two different angles (note that distinct cones of
\eqref{eq:weak-form} bear distinct angles by \cite[Theorem~4.5(iv)]{PaperI}), or one cone $\cC_1=v(P_1)+v(P_2)$ with one angle
$\bar\theta_1$. In the first case \eqref{eq:domination} for $\cC_1=v(P_1)$ reads
$\cH^n\llcorner P_1\le\sum_{j:\bar\theta^{\rm Lag}_j=\bar\theta_1}\cH^n\llcorner P_j$. This implies that $\bar\theta_1=\bar\theta^{\rm Lag}_1$,
and the same applies to the other cone, $\bar\theta_2=\bar\theta^{\rm Lag}_2$. The latter leads to distinct angles $\bar\theta^{\rm Lag}_1\ne\bar\theta^{\rm Lag}_2$, and
the weak contact tangent flow is $\cP(P_1,P_2)$ with the Lagrangian angles. In the
second case \eqref{eq:domination} reads
$\cH^n\llcorner P_1+\cH^n\llcorner P_2\le\sum_{j:\bar\theta^{\rm Lag}_j=\bar\theta_1}\cH^n\llcorner P_j$,
and this leads to $\bar\theta^{\rm Lag}_1=\bar\theta^{\rm Lag}_2=\bar\theta_1$. Thus the first case takes place
exactly when $\bar\theta^{\rm Lag}_1\ne\bar\theta^{\rm Lag}_2$ and the second exactly when
$\bar\theta^{\rm Lag}_1=\bar\theta^{\rm Lag}_2$, as claimed. If $P_1=P_2=:P$, the same reasoning with
$\cC_k=a_kv(P)$, $\sum_ka_k=2$, gives either two cones $v(P)$, $v(P)$ (distinct cones of
\eqref{eq:weak-form} bearing distinct angles) with the two
different angles $\bar\theta^{\rm Lag}_1\ne\bar\theta^{\rm Lag}_2$ (the configuration $\cP(P,P)$: the same
plane at the two heights $4|s|\bar\theta^{\rm Lag}_j$), or one cone $2v(P)$ with
$\bar\theta^{\rm Lag}_1=\bar\theta^{\rm Lag}_2$.

\emph{Step 4: (3) for $s\in[-S_0,0)$.} Now we have $S_0=4$, so $[-S_0,0)$ corresponds to the time interval of the weak contact tangent flows (Section~\ref{sec:twoplanes}). Fixing such an $s$ together with $R>0$ and $\eta>0$, and taking a subsequence along which the weak contact tangent flow at $(q_0,T)$ exists, it will be sufficient to prove the limit along every such subsequence. Fixing $Z>4|s|C_\theta$ we then consider the box $Q:=\{|w|<2R,\ |z|<Z\}$ in our rescaled chart $\delta_{\lambda_i}\Upsilon_{q_0}$ (the ball $B_R$ has the doubled radius $2R$ in the coordinates $w$, since $|w|=2|\zeta|$). It then follows from (2) that the limit measure $\mu_s$ is concentrated on the two lifted planes at the heights $4|s|\bar\theta^{\rm Lag}_j$, which lie in $\{|z|<Z\}$, and that $\mu_s(\partial Q)=0$. Hence
$\mu^{\lambda_i}_s(Q)\to\mu_s(Q)=\cH^n(P_1\cap B_R)+\cH^n(P_2\cap B_R)$
(where the horizontal coordinates of the chart are $\lambda_i(\zeta-x_0)$). In addition, applying Proposition~\ref{fact:neves} with the constant function $f\equiv1$ (not forgetting that $\partial B_R$ is a null set for the limit), we obtain that
$\lambda_i^n\cH^n(L_{t_i}\cap B_{R/\lambda_i}(x_0))=\cH^n\llcorner L^i_s(B_R)\to\cH^n(P_1\cap B_R)+\cH^n(P_2\cap B_R)$.
The first quantity is the $\lambda_i^n\mu_{t_i}$-measure of the set of those $x\in\Sigma$ with
$|\phi_{t_i}(x)-x_0|<R/\lambda_i$ and with $F_{t_i}(x)\in\Upsilon_{q_0}^{-1}\{|z_{q_0}|<Z\lambda_i^{-2}\}$,
the second that of the set with $|\phi_{t_i}(x)-x_0|<R/\lambda_i$ alone. Their difference
tends to $0$.

Fix a real representative of the fibre constant $\mathfrak z_{q_0}$. Suppose that $x$ is such that $F_{t_i}(x)$ is in the chart of $q_0$.
The chart height $r:=z_{q_0}(F_{t_i}(x))\in(-z_0^\circ,z_0^\circ)$ satisfies
$r\equiv2\beta(x,t_i)-\mathfrak z_{q_0}-\ell_0(\phi_{t_i}(x))\pmod{c_0}$,
by the chart formula in the proof of Lemma~\ref{lem:fibre-density}(b). Since $\ell_0$ is linear with $\ell_0(w_0)=0$ and $|w-w_0|<2R/\lambda_i$, we have
$|\ell_0(\phi_{t_i}(x))|=|\ell_0(w-w_0)|\le\frac12|w_0||w-w_0|\le|w_0|\,R/\lambda_i$
when $|\phi_{t_i}(x)-x_0|<R/\lambda_i$. In $\R/c_0\Z$ by the triangle inequality
\[
\dist_{\R/c_0\Z}(r,0)=\dist_{\R/c_0\Z}\big(2\beta(x,t_i)-\ell_0(\phi_{t_i}(x)),\ \mathfrak z_{q_0}\big)
\ge\dist_{\R/c_0\Z}\big(2\beta(x,t_i),\mathfrak z_{q_0}\big)-|\ell_0(\phi_{t_i}(x))| ,
\]
and $|r|\ge\dist_{\R/c_0\Z}(r,0)$ for the real number $r$. This implies that, for $i$ with
$|w_0|R/\lambda_i\le\eta/2$ and $Z\lambda_i^{-2}<\eta/2$, any $x$ satisfying
$|\phi_{t_i}(x)-x_0|<R/\lambda_i$ and $\dist_{\R/c_0\Z}(2\beta(x,t_i),\mathfrak z_{q_0})\ge\eta$
is either in the exterior of the chart of $q_0$ or satisfies
$|z_{q_0}(F_{t_i}(x))|\ge\eta-\eta/2=\eta/2>Z\lambda_i^{-2}$.
So, in both cases, such a point is in the difference of the two sets.
This concludes the proof of~(3) for $s\in[-S_0,0)$.

\emph{Step 5: (3) for every $s<0$.} We now take any $s<0$ and choose $\lambda'_i:=\lambda_i|s|^{-1/2}\to\infty$.
Then $\lambda'_i(L_{T+\lambda_i'^{-2}s'}-x_0)=|s|^{-1/2}L^i_{|s|s'}$. The Lagrangian tangent flow along $(\lambda'_i)$ coincides with that along $(\lambda_i)$ at time $|s|s'$, scaled by $|s|^{-1/2}$. It clearly remains \eqref{eq:two-plane-lag}, with the same planes and angles, because planes are scaling invariant. Hence the hypotheses of the corollary hold along every subsequence of $(\lambda'_i)$,
and by~(1) we have $S(x_0)=\{q_0\}$, independently of the sequence.
Consider now an arbitrary subsequence of $(\lambda_i)$, and apply Step~4 to the corresponding subsequence of $(\lambda'_i)$, at the time $s'=-1\in[-S_0,0)$,
with its parameter $R$ (the radius in the coordinates $\zeta$ which defines $E_i$) replaced
by $R_s:=R|s|^{-1/2}$ and still with the same $\eta$.
Thus this provides a further subsequence along which
$\lambda_i'^n\mu_{t_i}(E_i)\to0$. Here $T+\lambda_i'^{-2}s'=T+\lambda_i^{-2}s=t_i$ and
$R_s/\lambda'_i=R/\lambda_i$, so the set of Step~4 is the same set $E_i$. Since
$\lambda_i^n\mu_{t_i}(E_i)=|s|^{n/2}\lambda_i'^n\mu_{t_i}(E_i)\ge0$, every subsequence has a further
subsequence along which $\lambda_i^n\mu_{t_i}(E_i)\to0$, so the limit in (3) holds along
$(\lambda_i)$.
\end{proof}

\begin{theorem}[transverse two-plane tangent flows]\label{thm:lagB}
In the setting of Theorem~\ref{thm:lagA}, suppose that
\begin{enumerate}
\item[(T$_L$)] every Lagrangian tangent flow at $(x_0,T)$, i.e.\ every limit
\eqref{eq:joint-lag} of Proposition~\ref{fact:neves} along any sequence $\lambda_i\to\infty$,
has the form \eqref{eq:two-plane-lag} with $P_1\cap P_2=\{0\}$ and $\bar\theta^{\rm Lag}_1\ne\bar\theta^{\rm Lag}_2$.
\end{enumerate}
(By Proposition~\ref{fact:neves} the angles $\bar\theta^{\rm Lag}_1<\bar\theta^{\rm Lag}_2$ are the same for all sequences, but the planes may depend on the sequence.) Then $(x_0,T)$ is not a
curvature singularity of $(L_t)$. There exist $r>0$, $\delta>0$ so that for $t\in[T-\delta,T)$ we have that $L_t\cap B_r(x_0)$ is exactly two embedded
Lagrangian sheets $L^{(1)}_t,L^{(2)}_t$ (as projections of lifted sheets of
Theorem~\LR{6.2} or Theorem~\ref{thm:C}) which smoothly (on compact subsets in $B_r(x_0)$) tend, as
$t\to T$, to embedded Lagrangian sheets $S^{(1)},S^{(2)}\subset B_r(x_0)$ through $x_0$ for
which $T_{x_0}S^{(1)}\cap T_{x_0}S^{(2)}=\{0\}$, and with Lagrangian angles
$\bar\theta^{\rm Lag}_1,\bar\theta^{\rm Lag}_2$ at $x_0$. The Lagrangian tangent flows at
$(x_0,T)$ are all of the form \eqref{eq:two-plane-lag} where $P_j=T_{x_0}S^{(j)}$.
Further, exactly one of the following holds:
\begin{enumerate}[(i)]
\item $S(x_0)=\{q_0\}$; the sheets can be lifted to sheets through the same point $q_0$ of the
fibre, and Theorem~\ref{thm:C} applies to the lifted flow at $(q_0,T)$.
\item $S(x_0)=\emptyset$; the sheets can be lifted to sheets through two different points
$q_1\ne q_2$ of the fibre, both with $\Theta^\chi(q_j,T)=1$, and every other point of the fibre has a neighbourhood which the lifted flow does not enter for $t$ close to $T$.
\end{enumerate}
\end{theorem}
\begin{proof}
\emph{Step~1: the fibre.} Consider $q\in\pi^{-1}(x_0)$ and any sequence $\lambda_i\to\infty$. Passing to a subsequence where Proposition~\ref{fact:neves} is true, and then to a subsequence where there is a weak contact tangent flow at $(q,T)$: according to (T$_L$) the Lagrangian tangent flow is as in \eqref{eq:two-plane-lag}, where we have transverse planes $P_1,P_2$ and $\bar\theta^{\rm Lag}_1\ne\bar\theta^{\rm Lag}_2$. By Step~1 in the proof of Corollary~\ref{cor:lagAprime}, using only Lemmas~\ref{lem:tangent-compare} and~\ref{lem:two-plane-decomp} plus the densities we have $\Theta^\chi(q,T)\in\{0,1,2\}$. By Lemma~\ref{lem:fibre-density}(b),(c) we have
$\sum_q\Theta^\chi(q,T)\le\Theta_L(x_0,T)=2$. So $S(x_0)$ is either empty or is a point $\{q_0\}$ where $\Theta^\chi(q_0,T)=2$. (A point in $S(x_0)$ has density $\ge1+\eps>1$.)

\emph{Step~2. $S(x_0)=\{q_0\}$ case.} Every other fibre point has density $0$ and has a neighbourhood which the lifted flow does not enter for $t$ sufficiently close to $T$ (Lemma~\ref{lem:fibre}(a)). For any weak contact tangent flow at $(q_0,T)$, we can take a sequence $\lambda_i$ along which it occurs. If we pass to a subsequence where Proposition~\ref{fact:neves} is true then it is unchanged. And by Step~3 in the proof of Corollary~\ref{cor:lagAprime}, where we use only
$\Theta^\chi(q_0,T)=2$ plus Lemmas~\ref{lem:tangent-compare} and~\ref{lem:two-plane-decomp}, this flow is $\cP(P_1,P_2)$, where $P_1,P_2$ are the planes corresponding to the Lagrangian tangent flow on this subsequence. With angles $\bar\theta^{\rm Lag}_1\ne\bar\theta^{\rm Lag}_2$. Since (T$_L$) holds, $P_1\cap P_2=\{0\}$. So the lifted flow is (P) and (T) at $(q_0,T)$, so Theorem~\ref{thm:C} applies. So $(q_0,T)$ is not a curvature singularity of $F$. Near $q_0$ we have two sheets $\cM_1,\cM_2$ in the lifted flow, smooth to $T$, passing through $q_0$. The projected transverse tangent planes at $q_0$ are $P_1^*,P_2^*$. They have Legendrian angles $\bar\theta^{\rm Lag}_j$ at $q_0$.

By Theorem~\ref{thm:C}(d), in the chart of $q_0$, with the horizontal coordinates
$\zeta-x_0$, and for $t\in[T-\delta',T]$, the slice $\cM_j(t)\cap V_{\varrho'}$ consists of the part in
$V_{\varrho'}$ of the Legendrian graph of $a\mapsto(a+v_j(a,t),\zeta_j(a,t))$ over
$\{a\in P_j^*:\ |a|<\varrho''/2\}$, where $v_j(a,t)\in(P_j^*)^\perp$. In the latter, $\zeta_j$ is the height
function of Theorem~\ref{thm:C}(d), not a coordinate of $\zeta$, and, as usual, $a$ and $v_j$ are measured
in the Euclidean norm, by the convention of Step~3 of the proof of
Lemma~\ref{lem:fibre-density}(d). In other terms, the domain $\{|a|<\varrho''\}$ of
Theorem~\ref{thm:C}(d), defined relative to the norm $|w|$ of the chart, equals the ball of radius
$\varrho''/2$. The functions $v_j,\zeta_j$ are smooth up to
$T$, $v_j(0,T)=0$, $D_av_j(0,T)=0$ (proved in the proof of Theorem~\ref{thm:C}(c)) and
$\zeta_j(0,T)=0$; furthermore, $|v_j(a,t)|\le C((T-t)+|a|^2)$ for $j=1,2$, with a constant $C\ge1$,
due to~\eqref{eq:v-taylor} and the same convention. The projection of the above defined graph to
$\C^n$ is $\{x_0+a+v_j(a,t)\}$.

Choose $r_2\in(0,\varrho''/2]$ and $\delta_2\in(0,\delta']$ so
small that the points of the graph over $\{|a|<r_2\}$ lie inside $V_{\varrho'}$ for $t\in[T-\delta_2,T]$. One uses
the bound on $v_j$ and the continuity of $\zeta_j$. Then for all such times $t$ the set
$L^{(j)}_t:=\pi(\cM_j(t)\cap V_{\varrho'})\cap B_{r_2}(x_0)$ coincides with the part in $B_{r_2}(x_0)$ of the
embedded Lagrangian graph $\{x_0+a+v_j(a,t):\ |a|<r_2\}$ over $P_j^*$. To see it, use the orthogonal decomposition: a point of
$\cM_j(t)\cap V_{\varrho'}$ projecting into $B_{r_2}(x_0)$ is a graph point with
$|a|\le|a+v_j(a,t)|=|\pi F-x_0|<r_2$. Inversely, the graph points
with $|a|<r_2$ do lie in $V_{\varrho'}$. Hence, as $t\to T$, these embedded graphs smoothly approach the
projection $S^{(j)}$ of the terminal sheet. It is an embedded
Lagrangian sheet through $x_0$, with $T_{x_0}S^{(j)}=P_j^*$ and with Lagrangian angle
$\bar\theta^{\rm Lag}_j$ at $x_0$ by Theorem~\ref{thm:C}(b). Since every other point of the fibre has
a neighbourhood which the flow does not enter near $T$, one applies the covering argument of
Lemma~\ref{lem:fibre}(c) to $V_{\varrho'}$ and those
neighbourhoods with the following consequence: there are $r\in(0,r_2]$ and $\delta\in(0,\delta_2]$ so that $\pi^{-1}(B_r(x_0))$
is contained in $V_{\varrho'}$ together with the empty neighbourhoods. Therefore, for $t\in[T-\delta,T)$, we have
$L_t\cap B_r(x_0)=(L^{(1)}_t\cup L^{(2)}_t)\cap B_r(x_0)$. In this regard, $|B_\phi|=|B_F|$ stays bounded throughout this range; therefore, $(x_0,T)$ is not a curvature singularity.

According to Theorem~\ref{thm:C}(c), every weak contact tangent flow at $(q_0,T)$ is precisely equal to $\cP(P_1^*,P_2^*)$. If now we take a Lagrangian tangent flow $\mathfrak n_s=\sum_jm_j\mu_j\otimes\delta_{\bar\theta^{\rm Lag}_j}$ along some sequence,
then along a further subsequence the weak contact tangent flow at $(q_0,T)$ exists and is equal to $\cP(P_1^*,P_2^*)$. Also, due to \eqref{eq:domination},
$\cH^n\llcorner P_1^*+\cH^n\llcorner P_2^*\le\sum_jm_j\mu_j$,
with $\cH^n\llcorner P_j^*\le\sum_{j':\bar\theta^{\rm Lag}_{j'}=\bar\theta_j}m_{j'}\mu_{j'}$ for the angle $\bar\theta_j$ of $P_j^*$.
Both sides have the Gaussian integral $\int\rho_0\,d(\cdot)=2$
(see Lemma~\ref{lem:fibre-density}(c)), and therefore the two measures coincide since $\rho_0>0$. According to (T$_L$), the right side consists of two transverse planes having different angles
$\bar\theta^{\rm Lag}_1\ne\bar\theta^{\rm Lag}_2$, so that the angle-wise domination implies the equality
$\mu_j=\cH^n\llcorner P_j^*$, with $P_j^*$ carrying $\bar\theta^{\rm Lag}_j$. Hence every Lagrangian
tangent flow is \eqref{eq:two-plane-lag} with $P_j=P_j^*$. This is the case (i).

\emph{Step 3: the case $S(x_0)=\emptyset$.} The fibre points have density $0$ or $1$.
According to Lemma~\ref{lem:fibre}(a) each has a neighbourhood which the lifted flow
does not enter near $T$, or through which a single embedded sheet passes, smooth up to $T$.
According to Lemma~\ref{lem:fibre}(c) $(x_0,T)$ is not a curvature singularity.
According to Lemma~\ref{lem:fibre-density}(d) (which holds as $S(x_0)=\emptyset$) the set $Q_2$ of
fibre points through which a sheet passes is finite, and $\#Q_2=\Theta_L(x_0,T)=2$
(Lemma~\ref{lem:fibre-density}(c)). We denote its points by $q_1,q_2$
and the sheets through them by $\cM_1,\cM_2$. $F$ covers them each exactly once
(Lemma~\ref{lem:fibre}(a)). The terminal sheets through $q_j$ are denoted by $S_j$. We denote the
neighbourhoods and times of Step~3 of the proof of Lemma~\ref{lem:fibre-density}(d) by
$V_{q_j}=V_{\varrho'_j}(q_j)$ and $\delta_{q_j}=\delta'_j$ (with shrinking as done there),
such that in $V_{q_j}\times[T-\delta_{q_j},T)$ the sheet $\cM_j$ is formed by graph points.
That is, in the coordinates centred at $x_0$ we denote the projection of the terminal tangent space of $\cM_j$ at
$q_j$ by $P_j$. Then on the domain $\{a\in P_j:\ |a|<\varrho''_j/2\}\times[T-\delta_{q_j},T]$
(with the Euclidean norm, as in that Step~3) the lifted graph $(a+v_j(a,t),\zeta_j(a,t))$
(as in item~(1) of the proof of Lemma~\ref{lem:sheet-rescale} at $q_j$) is, in the box $V_{q_j}$,
the slice of $\cM_j$ for $t<T$ and the terminal sheet $S_j$ for $t=T$. Here $v_j(a,t)\in P_j^\perp$, the functions
$v_j,\zeta_j$ are smooth up to $T$, $v_j(0,T)=0$, $D_av_j(0,T)=0$ and $\zeta_j(0,T)=0$. Hence
we have $|v_j(a,t)|\le C((T-t)+|a|^2)$ for $j=1,2$ with a constant $C\ge1$.

The radius and the time have to be specified in the present case. Select $r_2\in(0,\min_j\varrho''_j/2]$ and $\delta_2\in(0,\min_j\delta_{q_j}]$ so small that, for $j=1,2$, all lifted graph points over $\{|a|<r_2\}$ are in the open set $V_{q_j}$ for $t\in[T-\delta_2,T]$. Such a choice is possible by the bound for $v_j$, the continuity of $\zeta_j$, and since the lifted point over $a=0$ at $t=T$ is $q_j\in V_{q_j}$. For $t\in[T-\delta_2,T)$, introduce
$L^{(j)}_t:=\pi(\cM_j(t)\cap V_{q_j})\cap B_{r_2}(x_0)$.
Then, in fact, this set constitutes the portion in $B_{r_2}(x_0)$ of the embedded Lagrangian graph
$\{x_0+a+v_j(a,t):\ |a|<r_2\}$
over $P_j$. Indeed, all the points of $\cM_j(t)\cap V_{q_j}$ are graph points, and if the projection of such a point lies in $B_{r_2}(x_0)$, then
we have $|a|\le|a+v_j(a,t)|=|\pi F-x_0|<r_2$ by orthogonality.
Conversely, every graph point with $|a|<r_2$ is in $V_{q_j}$ and on $\cM_j(t)$; if its projection is in $B_{r_2}(x_0)$, then it belongs to $L^{(j)}_t$.
Applying similarly, as in Step~2, the covering argument of Lemma~\ref{lem:fibre}(c) to the covering of the fibre by $V_{q_1},V_{q_2}$ and the empty neighbourhoods of the other fibre points, we get $r\in(0,r_2]$ and $\delta\in(0,\delta_2]$ such that
$\pi^{-1}(B_r(x_0))$ is contained in $V_{q_1}\cup V_{q_2}$ together with the empty neighbourhoods, which implies the identity
$L_t\cap B_r(x_0)=(L^{(1)}_t\cup L^{(2)}_t)\cap B_r(x_0)$ for $t\in[T-\delta,T)$. The projections $L^{(j)}_t$ of both sheets each converge smoothly to the
projection $S^{(j)}$ of the terminal sheet through $q_j$, which is, after reducing $r$ further, an embedded Lagrangian sheet through $x_0$. Indeed, the terminal sheet
is an embedded Legendrian sheet, and its projection near $q_j$ is an immersion which is
injective near $x_0$.

The rescalings of a smooth sheet through $x_0$ converge to the tangent plane of this sheet, as in Lemma~\ref{lem:fibre-density}(d).
Hence, any Lagrangian tangent flow at $(x_0,T)$ is $\cH^n\llcorner T_{x_0}S^{(1)}+\cH^n\llcorner T_{x_0}S^{(2)}$, with the angles
$\vartheta^*_1,\vartheta^*_2$ of the sheets $S^{(1)},S^{(2)}$ at $x_0$. These angles do not
depend on the sequence. By (T$_L$) the two tangent planes are transverse, in particular
they are not equal (so the two sheets are distinct sheets through $x_0$, not two lifts of one sheet).

The task now becomes determining this numbering. For a sequence such that the assumptions of
Proposition~\ref{fact:neves} hold, one gets that Lagrangian tangent flow equals
$\sum_j(\cH^n\llcorner T_{x_0}S^{(j)})\otimes\delta_{\vartheta^*_j}$,
and, by condition~{\sc(T$_L$)}, also
$\sum_j(\cH^n\llcorner P'_j)\otimes\delta_{\bar\theta^{\rm Lag}_j}$, $P'_1\cap P'_2=\{0\}$
and $\bar\theta^{\rm Lag}_1<\bar\theta^{\rm Lag}_2$. We will try both formulas against
$\varphi(\zeta)f(\theta)$,
with a function $\varphi$ of class $C^\infty_c(\C^n)$ and $\varphi\ge0$, $\varphi(0)>0$, thus
$\int\varphi\,d(\cH^n\llcorner P)>0$
whenever $P$ is an $n$-dimensional subspace of $\C^n$ containing $0$, as well as $f\in C^2(\R)$
non-negative, with $f(y)>0$, and supported in a neighbourhood of a point $y$
which contains no other point of the set
$\{\vartheta^*_1,\vartheta^*_2,\bar\theta^{\rm Lag}_1,\bar\theta^{\rm Lag}_2\}$. Then the first
form equals to zero exactly when $y\notin\{\vartheta^*_1,\vartheta^*_2\}$, but the second one when
$y\notin\{\bar\theta^{\rm Lag}_1,\bar\theta^{\rm Lag}_2\}$. Hence
the sets equal and comprise precisely two elements. Renumber $q_1,q_2$ and all corresponding sheet, chart and graph labels so that
$\vartheta^*_j=\bar\theta^{\rm Lag}_j$. This numbering is independent of the sequence. Choosing
$f$ to be concentrated in $\bar\theta^{\rm Lag}_j$, and arbitrary smooth compactly supported $\varphi$
gives
$\cH^n\llcorner T_{x_0}S^{(j)}=\cH^n\llcorner P'_j$, hence
$T_{x_0}S^{(j)}=P'_j$. Consequently,
$S^{(j)}$ makes an angle $\bar\theta^{\rm Lag}_j$ in $x_0$. Any Lagrangian tangent flow equals to 
the expression \eqref{eq:two-plane-lag} with
$P_j=T_{x_0}S^{(j)}$, and by {\sc (T$_L$)} these planes are transverse.
The former description belongs to case (ii), while two types cannot occur simultaneously, by
Step~1.

In both of these two, the sets $L^{(j)}_t$ and $S^{(j)}$ have been constructed within the larger ball $B_{r_2}(x_0)$. Therefore in what remains, the notation refers to these sets when restricted within the ball $B_r(x_0)$. These restricted sets are precisely those referred to as the sheets in the description. Thus $L_t\cap B_r(x_0)=L^{(1)}_t\cup L^{(2)}_t$ on $[T-\delta,T)$ and $S^{(j)}\subseteq B_r(x_0)$. We now scale down the range in which $t$ varies with respect to the new radius of the ball. Letting now $C\ge1$ be the constant obtained either in Step 2 or Step 3 according as which step is used, we notice that $\vert v_j(0,t)\vert \le C(T-t)$ for $j=1,2$ and $t\in[T-\delta_2,T]$, and hence we choose the new value of $\delta$ in the form $\min\{ \delta, r/(2C)\}$. As we continue shrinking $r$, we do the same with $\delta$. With the identity $L_t\cap B_r(x_0)=L^{(1)}_t\cup L^{(2)}_t$ and the boundedness of $B_\phi$, as well as statements related to the limits, tangent planes and the tangent flows, these are all invariant as we shorten the time-interval.

Each restricted subset $L^{(j)}_t$ is an open patch of an embedded graph over $\{|a|<r_2\}$ and as such is an embedded Lagrangian graph, hence a (embedded) Lagrangian sheet. In each case, it is non-empty for every $t\in[T-\delta,T)$. That is true because for $\delta\leq \delta_2$, as we choose the $r_2$ and $\delta_2$, the lifting point on this graph for $a=0$ belongs to $V_{\varrho'}$ or $V_{q_j}$ and lies thus on the surface $\cM_j(t)$. It follows from our inequality of $\vert v_j(0,t)\vert \leq C(T-t)\leq C\delta\leq r/2$ that the projection $x_0+ v_j(0,t)$ stays in $B_{r}(x_0)$ as required; i.e., belongs to the sheet. This shows that the intersection set $L_t\cap B_r(x_0)$ consists of two distinct sheets $L^{(1)}_t$ and $L^{(2)}_t$ whenever $t\in[T-\delta,T)$. Convergence of $L^{(j)}_t$ to $S^{(j)}$ follows from that of $v_j(\cdot, t)$.
\end{proof}

\begin{corollary}[the signed difference of the primitives]\label{cor:primitive}
We work in the situation of Theorem~\ref{thm:lagB}. For $t\in[t_0,T)$, where $t_0<T$ is sufficiently close to $T$, we denote by $x(t)\in B_r(x_0)$ the unique point of $L^{(1)}_t\cap L^{(2)}_t$ near $x_0$. It exists and is unique by the implicit function theorem, in view of the transversality of the sheets at $x_0$ at the time $T$ (as in the proof of Theorem~\ref{thm:C}(e)), and it is smooth in $t$ with $x(t)\to x_0$.
Let $y_j(t)\in\Sigma$ be the parameter point of $x(t)$ on the sheet $L^{(j)}_t$. We put
\[
A_\beta(t):=\beta(y_1(t),t)-\beta(y_2(t),t)\in\R/p\Z\qquad(\text{real-valued in the exact case}).
\]
Then $A_\beta$ is smooth on $[t_0,T)$ and converges to a limit $A_\beta(T)$ in $\R/p\Z$ as $t\to T$.
Choose a real representative $\bar A$ of $A_\beta(T)$, and let $\tilde A_\beta\colon[t_0,T]\to\R$ be the lift of $A_\beta$ to a continuous real function such that $\tilde A_\beta(T)=\bar A$
(if $p>0$; in the exact case simply take $\tilde A_\beta:=A_\beta$ and $\bar A=A_\beta(T)$).
Then we have that
\begin{equation}\label{eq:primitive-action}
\begin{gathered}
\tilde A_\beta'(t)=-2\big(\vartheta(y_1(t),t)-\vartheta(y_2(t),t)\big)\longrightarrow-2(\bar\theta^{\rm Lag}_1-\bar\theta^{\rm Lag}_2),\\
\tilde A_\beta(t)=\bar A+2(T-t)(\bar\theta^{\rm Lag}_1-\bar\theta^{\rm Lag}_2)+o(T-t)\qquad(t\to T).
\end{gathered}
\end{equation}
The terminal value equals $A_\beta(T)=\frac12(\mathfrak z_{X_1}-\mathfrak z_{X_2})$,
where $X_j\in\pi^{-1}(x_0)$ is the terminal point of the lifted sheet $j$ over $x_0$, and $\mathfrak z_{X_j}\in\R/c_0\Z$ is its fibre constant
(for $p>0$, $c_0=2p$ and half the difference of two classes modulo $c_0$ is a class modulo $p$; in the exact case the real values $2\beta$ are determined by their
classes, Remark~\ref{rem:lift}(2), and the difference is that of these real values). Thus $A_\beta(T)=0$ in $\R/p\Z$ if
and only if $X_1=X_2$, i.e.\ in case (i) of Theorem~\ref{thm:lagB}. Taking now $\bar A=0$ in this case, we see that $|\tilde A_\beta(t)|=2(T-t)|\bar\theta^{\rm Lag}_1-\bar\theta^{\rm Lag}_2|+o(T-t)$
coincides with the $\eta$-action of the Reeb chord of Theorem~\ref{thm:C}(e).
In case (ii), we have $A_\beta(T)\ne0$, and no Reeb
chord between the two lifted sheets collapses at the time $T$.
\end{corollary}
\begin{proof}
For each of the two sheets, $y_j(t)$ has smooth dependence on $t$, since $\phi_t$ restricted to the parameter domain of the sheet is an embedding onto $L^{(j)}_t$. Differentiation of $x(t)=\phi_t(y_j(t))$ leads to $\dot x=H+d\phi_t(\dot y_j)$ at $(y_j(t),t)$. By using \eqref{eq:primitive-rate} and $d\beta_t=\phi_t^*\lambda$ we have
\[
\frac{d}{dt}\beta(y_j(t),t)=\partial_t\beta+d\beta_t(\dot y_j)=\lambda(H)-2\vartheta+\lambda\big(d\phi_t(\dot y_j)\big)
=\lambda(\dot x(t))-2\vartheta(y_j(t),t),
\]
where in both summands $\lambda$ is evaluated at $x(t)$.
By subtracting from each other those two equalities the term $\lambda(\dot x)$ is cancelled and we receive the formula for $A_\beta'$.
As $t\to T$, the lifted points $F_t(y_j(t))$, over the points $x(t)\to x_0$ on the lifted sheet $j$, tend to its terminal point $X_j$ over $x_0$, since the lifted sheets are smooth up to $T$. As we know (see Theorem~\ref{thm:lagB}), the angle $\theta=\vartheta$ is continuous up to $T$ on each lifted space-time sheet as well, with the value $\bar\theta^{\rm Lag}_j$ at $X_j$. That is why
$\vartheta(y_j(t),t)\to\bar\theta^{\rm Lag}_j$,
and thus
$A'_\beta(t)\to-2(\bar\theta^{\rm Lag}_1-\bar\theta^{\rm Lag}_2)$.
It should be mentioned that the derivative of the circle-valued $A_\beta$ is understood here as the derivative of any continuous real lift. Hence
$A_\beta$ extends continuously to $T$, and integrating $\tilde A_\beta'$ from $t$ to $T$
gives the asymptotics.

Finally
$A_\beta(t)=\frac12\big(z(y_1(t),t)-z(y_2(t),t)\big)$
with $z=2\beta$ ($z(y,t)\in\R/c_0\Z$ is the vertical coordinate of the lifted point
$F_t(y)$ represented by $(\phi_t(y),z(y,t))$).
As $t\to T$, the lifted points $F_t(y_j(t))=[(x(t),z(y_j(t),t))]$ converge to $X_j=[(w_0,\mathfrak z_{X_j})]$,
the terminal point of the $j$-th sheet in the lift over $x_0$. Height of $F_t(y_j(t))$ in $X_j$ chart is $\equiv z(y_j(t),t)-\mathfrak z_{X_j}-\ell_0(x(t))\pmod{c_0}$
(chart formula in the proof of
Lemma~\ref{lem:fibre-density}(b) for model coordinates of $x(t)$) and it is tending to
$0$, while $\ell_0(x(t))\to\ell_0(w_0)=0$. Therefore $z(y_j(t),t)\to\mathfrak z_{X_j}$
in $\R/c_0\Z$. $A_\beta(T)=\frac12(\mathfrak z_{X_1}-\mathfrak z_{X_2})$
(in exact case and real representatives in $(-c_0/2,c_0/2]$ to which real $2\beta$ converge
since $|2\beta|\le c_0/2-\frac12$).
$X_j$ are in the same fibre $\pi^{-1}(x_0)\cong\R/c_0\Z$, thus
$A_\beta(T)=0$ in $\R/p\Z$ if and only if $\mathfrak z_{X_1}=\mathfrak z_{X_2}$
in $\R/c_0\Z$ i.e.\ $X_1=X_2$. In case (i) both terminal points are $q_0$. In case (ii)
they are $q_1\ne q_2$.
In case (i), Theorem~\ref{thm:C}(e) identifies the action as
$A=\frac12(\zeta_2-\zeta_1)$, half the height difference of the two lifted points above the
same projected point, i.e.\ $-A_\beta$ (up to the order of sheets).
\end{proof}

\begin{remark}\label{rem:lag}
(1) It is assumed in Theorem~\ref{thm:lagB} that \emph{every} Lagrangian tangent flow at the point $(x_0,T)$ is a pair of transverse multiplicity-one planes with distinct angles. Such angles are real-valued labels (Proposition~\ref{fact:neves}), not phases modulo $2\pi$. For $n=2$ and zero-Maslov rational initial data, \cite[Corollary~4.3]{nev11} excludes the possibility that at a singularity \emph{some} blow-up has this form (a pair of transverse multiplicity-one planes with distinct Lagrangian angles). Corollary~\ref{cor:one-transverse-lag} below weakens the hypothesis of Theorem~\ref{thm:lagB} in such a way that only one tangent flow must have this form. The comparison with the two-dimensional case is made in Remark~\ref{rem:one-transverse-lag}.

(2) Theorem~\ref{thm:lagB} does not state that the two sheets lift to the same point of the fibre. By Corollary~\ref{cor:primitive}, this means that $A_\beta(T)=0$, which is not decided by the hypotheses (Z), (R), (T$_L$). In case (ii), if the parameter domains of the two sheets lie inside different connected components of $\Sigma$, we may add constants to $\beta$ on these two components such that their difference is not in $p\Z$ (or just any two different constants for $p=0$); this changes $A_\beta(T)$ without changing the flow. When both sheets are parametrized by the same component, $A_\beta(T)$ is independent of the choice of $\beta$, since $\beta$ is determined only up to a locally constant function on $\Sigma$, see Remark~\ref{rem:lift}(1). So the terminal constant in \eqref{eq:primitive-action} is part of the statement.

(3) The curvature singularity is a hypothesis in Corollary~\ref{cor:lagAprime}, and the common limit of the primitive in (3) there is a statement about the mass distribution of the rescaled flow under that hypothesis. The existence of this common limit is not a consequence of Theorem~\ref{thm:lagB}. The proof of that theorem uses Steps~1 and~3 of the proof of Corollary~\ref{cor:lagAprime} but not its part (3): in case (ii) the terminal values of the primitive on the two sheets differ, $A_\beta(T)=\frac12(\mathfrak z_{X_1}-\mathfrak z_{X_2})\ne0$ (Corollary~\ref{cor:primitive}).
(4)
Up until now, our arguments have made use of the following results from Section~\LR{6} and Section~\ref{sec:twoplanes}: Theorem~\LR{6.2}, including the injectivity clause
in Theorem~\LR{6.2}(b), through Lemma~\ref{lem:fibre}; Lemma~\ref{lem:sheet-rescale}
(the local form, without (P$_\perp$) or (T), of the graph construction and rescaling computation in the proof of
Theorem~\ref{thm:C}(c)), in Steps~2 and~3 of the proof of Lemma~\ref{lem:fibre-density}(d) and hence in Step~3 of the proof of Theorem~\ref{thm:lagB}; Theorem~\ref{thm:C} in Step~2 of
that proof; and Theorem~\ref{thm:C}(e) with its proof in Corollary~\ref{cor:primitive}.
Neither (I) nor the $\eta$-Einstein condition is needed here.
\end{remark}

\subsection{One transverse Lagrangian tangent flow suffices}\label{subsec:one-transverse-lag}

\begin{corollary}[one transverse Lagrangian tangent flow suffices]\label{cor:one-transverse-lag}
In the context of Theorem~\ref{thm:lagA},
we make the following hypothesis:
\begin{enumerate}
\item[(T$_L^\perp$)] for some sequence $\lambda_i\to\infty$, the Lagrangian tangent flow
at $(x_0,T)$ has the form~\eqref{eq:two-plane-lag}, where
$P_1\cap P_2=\{0\}$, $\bar\theta^{\rm Lag}_1\ne\bar\theta^{\rm Lag}_2$, and each plane has
multiplicity equal to one.
\end{enumerate}
Then (T$_L$) holds; hence, all conclusions of Theorem~\ref{thm:lagB} and Corollary~\ref{cor:primitive}
hold at $(x_0,T)$. In particular, $(x_0,T)$ is not a curvature singularity of $(L_t)$, and
every Lagrangian tangent flow at $(x_0,T)$ is~\eqref{eq:two-plane-lag} with the planes $P_j=T_{x_0}S^{(j)}$ of Theorem~\ref{thm:lagB}.
\end{corollary}
\begin{proof}
\emph{Step 1. The fibre along the specified sequence.} Consider the sequence $(\lambda_i)$ of (T$_L^\perp$). Proposition~\ref{fact:neves} is true along this sequence with
$\mathfrak n_s=\sum_{j=1}^2(\cH^n\llcorner P_j)\otimes\delta_{\bar\theta^{\rm Lag}_j}$. By
Lemma~\ref{lem:fibre-density}(c) $\Theta_L(x_0,T)=2$. For each $q\in\pi^{-1}(x_0)$, take a subsequence
of $(\lambda_i)$ along which a weak contact tangent flow of $F$ at $(q,T)$ exists
(\cite[Proposition~4.2(c)]{PaperI}). Then Step~1 of the proof of
Corollary~\ref{cor:lagAprime}, using only Lemma~\ref{lem:tangent-compare} along this
subsequence, Lemma~\ref{lem:two-plane-decomp} and \cite[Corollary~4.7]{PaperI}, shows
$\Theta^\chi(q,T)\in\{0,1,2\}$. By Lemma~\ref{lem:fibre-density}(b), $\sum_q\Theta^\chi(q,T)\le2$
on finite sets of fibre points. So either $S(x_0)=\emptyset$ or $S(x_0)=\{q_0\}$ where
$\Theta^\chi(q_0,T)=2$. In the latter case, all other points in the fibre have density $0$ and
a neighbourhood that is not penetrated by the lifted flow near $T$ (Lemma~\ref{lem:fibre}(a)).
The hypothesis on curvature singularity in Corollary~\ref{cor:lagAprime} was used only to prove
$S(x_0)\ne\emptyset$ there. It is not needed here.

\emph{Step 2: $S(x_0)=\{q_0\}$.} There is a weak contact tangent flow at $(q_0,T)$ along some further subsequence of $(\lambda_i)$. Step~3 in the proof of Corollary~\ref{cor:lagAprime}
where only $\Theta^\chi(q_0,T)=2$ and Lemma~\ref{lem:tangent-compare},
Lemma~\ref{lem:two-plane-decomp} are used implies that this weak contact tangent
flow is $\cP(P_1,P_2)$ with $\bar\theta^{\rm Lag}_1\ne\bar\theta^{\rm Lag}_2$ and
plane $P_j$ carries the angle $\bar\theta^{\rm Lag}_j$. Since $P_1\cap P_2=\{0\}$ it implies the lifted
flow is (P$_\perp$) at $(q_0,T)$ with $S_0=4$ (due to the diagonal argument after proof of
\cite[Theorem~4.5]{PaperI} (the limit is not changed)). By Theorem~\ref{thm:one-transverse} we get (T) at $(q_0,T)$ and the conclusions of
Theorem~\ref{thm:C} two sheets $\cM_1,\cM_2$ at $q_0$ (smooth up to $T$) with
transverse projected tangent planes $P_1^*,P_2^*$ and the Legendrian angles $\bar\theta^{\rm Lag}_j$
satisfying any weak contact tangent flow at $(q_0,T)$ is $\cP(P_1^*,P_2^*)$. So the conclusions of Theorem~\ref{thm:C} at $(q_0,T)$ are given by Theorem~\ref{thm:one-transverse} and is derived from (T$_L$) by Step~2 in the proof of Theorem~\ref{thm:lagB}.

Let us now establish (T$_L$) directly. For some sequence let
$\mathfrak n'_s=\sum_jm'_j\mu'_j\otimes\delta_{\bar\theta'_j}$ be a Lagrangian tangent flow.
For some further subsequence we know there is a weak contact tangent flow at $(q_0,T)$. This
flow is $\cP(P_1^*,P_2^*)$. Now by \eqref{eq:domination} we have $\cH^n\llcorner P_j^*\le\sum_{j':\bar\theta'_{j'}=\bar\theta^{\rm Lag}_j}m'_{j'}\mu'_{j'}$ for $j=1,2$.
Summing up for $j$ and taking Gaussian integrals, we see that the lhs has total $2$
(Lemma~\ref{lem:fibre-density}(c) for two planes) and the rhs at most
$\sum_{j'}m'_{j'}\int\rho_0\,d\mu'_{j'}=\Theta_L(x_0,T)=2$ (the two sets of indices are
disjoint since $\bar\theta^{\rm Lag}_1\ne\bar\theta^{\rm Lag}_2$ thus no $j'$ is double
counted). As $\rho_0>0$ everything is an equality. All the angles $\bar\theta'_{j'}\notin\{\bar\theta^{\rm Lag}_1,\bar\theta^{\rm Lag}_2\}$ are mass-free. We have
$\sum_{j':\bar\theta'_{j'}=\bar\theta^{\rm Lag}_j}m'_{j'}\mu'_{j'}=\cH^n\llcorner P_j^*$.
So $\mathfrak n'_s=\sum_j(\cH^n\llcorner P_j^*)\otimes\delta_{\bar\theta^{\rm Lag}_j}$. It consists of two
transverse multiplicity-one planes with distinct angles. This is (T$_L$).

\emph{Step 3: $S(x_0)=\emptyset$.} By Lemma~\ref{lem:fibre}(c) we see that $(x_0,T)$ is not a
curvature singularity. By Lemma~\ref{lem:fibre-density}(d) we find $Q_2=\{q_1,q_2\}$
with two sheets each covered once. Using the proof of Theorem~\ref{thm:lagB}
Step~3 except for use of (T$_L$) we see that all the Lagrangian tangent flows are
$\mathfrak n''_s=\sum_j(\cH^n\llcorner T_{x_0}S^{(j)})\otimes\delta_{\vartheta_j}$
where tangent planes and angles $\vartheta_j$ of the sheets at $x_0$ form an unordered
pair. This is equal to $\sum_j(\cH^n\llcorner P_j)\otimes\delta_{\bar\theta^{\rm Lag}_j}$ along
the chain of (T$_L^\perp$). By comparing angle marginals and what each angle carries we
find $\{\vartheta_1,\vartheta_2\}=\{\bar\theta^{\rm Lag}_1,\bar\theta^{\rm Lag}_2\}$ and
$\{T_{x_0}S^{(1)},T_{x_0}S^{(2)}\}=\{P_1,P_2\}$. So all the Lagrangian tangent flows have
transverse two planes with different angles. This is (T$_L$).

\emph{Step 4.} We have now (T$_L$) so Theorem~\ref{thm:lagB} and
Corollary~\ref{cor:primitive} come into play.
\end{proof}

\begin{remark}\label{rem:one-transverse-lag}
(1) For $n=2$ and closed zero-Maslov rational flows, Corollary~\ref{cor:one-transverse-lag} contains the result of \cite[Corollary~4.3]{nev11}, stating that at a singularity no zero-Maslov rational flow in $\C^2$ admits a blow-up limit consisting of two multiplicity-one planes $P_1,P_2$ with $P_1\cap P_2=\{0\}$ and different Lagrangian angles $\bar\theta_1\ne\bar\theta_2$ (all three conditions being stated there explicitly). Our hypothesis (T$_L^\perp$) describes the existence of one such blow-up limit, and our conclusion that $(x_0,T)$ is not a curvature singularity is accompanied by the structure of Theorem~\ref{thm:lagB}. The setting of Neves also admits non-compact initial data satisfying the hypotheses of \cite[\S2]{nev11}, but these cases are not considered here. Conversely, Corollary~\ref{cor:one-transverse-lag} works in every dimension and does not assume that the flow is almost calibrated. In the sketched proof of \cite[Corollary~4.3]{nev11}, the two sheets are separated with the help of \cite[Theorem~4.2]{nev11}, which for $n>2$ assumes the almost-calibrated condition. In our treatment the separation stems from the height of the lift at one scale together with a curvature bound in an annulus (Section~\ref{subsec:one-transverse}). Neither of these statements rules out two transverse planes having the same Lagrangian angle: such tangent flows do appear at singularities in non-compact settings \cite[Theorem~4.1]{nev07}. For $n\ge3$, Stolarski and Su constructed non-compact, exact, almost-calibrated flows in $\C^n$ which form a finite-time Type~II singularity. For $G=SO(n)$, these flows admit a unique tangent flow of two transverse multiplicity-one special Lagrangian planes of the same phase, with an $SO(n)$-invariant Lawlor neck as Type~II blow-up limit \cite[Theorem~1.1, Remark~1 and \S2.2]{StSu26}. A version for compact immersed zero-Maslov flows is stated in \cite[Remark~3]{StSu26} and outlined in \cite[Remark~9]{StSu26}. We refer to it as an outlined construction, and leave aside the question of whether the hypothesis of distinct angles is sharp in the class of closed rational flows considered here.
(2) The hypotheses (T$_L^\perp$) and (T$_L$) deal with real-valued Lagrangian angles, as was pointed out in Remark~\ref{rem:lag}(1), and they give no control on the terminal value $A_\beta(T)$ of Corollary~\ref{cor:primitive}, as in Remark~\ref{rem:lag}(2).
\end{remark}

\subsection{Local components of the Lagrangian flow}\label{subsec:single-angle-lag}

Theorem~\ref{thm:single-angle-lag} ends the second path described at the beginning of this section. Its proof makes use throughout of (Z), (R) and the lift of Lemma~\ref{lem:lift}, and of the following inputs in its steps.

Part~(1), establishing labels, heights and primitives with the angle concentration on each component, invokes Lemma~\ref{lem:fibre-density}(a),(b), Lemma~\ref{lem:fibre-bands}, Lemma~\ref{lem:bands-general} and Theorem~\ref{thm:single-angle}. There is also a uniform form of part~(1), valid in every dimension: the angle is close to its label at every point of a space-time region of the rescaled flows, and a Gaussian weighted integral of $|H|^2$ over the part of the rescaled flows in a fixed ball goes to zero, uniformly in the centre of the Gaussian and in its terminal time in a given window of negative times. This form makes use also of the height bands at each point of space-time and of the weighted form of \eqref{eq:huisken} from the proof of Lemma~\ref{lem:lift}(d).

Part~(2), identifying the angle labels, involves Proposition~\ref{fact:neves}, \cite[Corollary~4.7]{PaperI} and Lemma~\ref{lem:tangent-compare}, and, for the primitive in the exact case, Remark~\ref{rem:lift}(2). In part~(3) the good times are chosen with the energy estimate \eqref{eq:neves-energy}, established in the proof of Proposition~\ref{fact:neves} (compare \cite[Lemma~5.4]{nev07}). At a good time the limit of a component is a calibrated integer multiplicity current. It is obtained from the single-angle concentration of Theorem~\ref{thm:single-angle-lag}(2), the varifold limit \cite[42.7, 42.8]{si83} and the compactness theorem for integer multiplicity currents \cite[27.3]{si83}. This limit may vanish.

In part~(4) we prove, in every dimension $n\ge1$, that the limit is non-zero for components meeting a fixed inner ball, with density at least $1$ at the origin. When $n=1$, the proof uses the length of the component at a good time. When $n\ge2$, it uses the uniform concentration of part~(1), a calibration form with constant coefficients and the isoperimetric inequality \cite[30.1]{si83}, and it gives a lower bound for the rescaled area of the component along the full sequence. A different proof is obtained for $n=2$ at good times, using the Sobolev inequality of Lemma~\ref{lem:param-sobolev}.

For all of them, $x_0\in\overline{B_{R_0}(0)}$ with model coordinates $w_0$, the fibre
$\pi^{-1}(x_0)$ is identified with $\R/c_0\Z$ using the fibre constants
$\mathfrak z_q$, $q=[(w_0,\mathfrak z_q)]$ (Section~\ref{subsec:fibre-density}), and for $q$ in the fibre $\nu_{q,T}=\sum_{j=1}^{N_q}m_j(q)\delta_{\bar\theta_j(q)}$ is the angle measure
of \cite[Corollary~4.7]{PaperI} for the lifted flow at $(q,T)$.

\begin{lemma}[fibre points by the height bands]\label{lem:fibre-bands}
\leavevmode
\begin{enumerate}[(a)]
\item If $q\in\pi^{-1}(x_0)$ then $\Theta^\chi(q,T)=\nu_{q,T}(\R)\in\{0\}\cup[1,\infty)$.
\item If $\Theta^\chi(q,T)=0$ then there exists $\rho_q\in(0,r_0)$ such that $\bb_{\rm I}^2\rho_q^2<z_0^\circ$
and $\rho_q^2\le T/2$ and such that $F_t(\Sigma)\cap\Upsilon_q^{-1}\{|w|<\rho_q,\ |z|<\bb_{\rm I}^2\rho_q^2\}=\emptyset$
for all $t\in[T-\rho_q^2,T)$.
\item The set $Q(x_0):=\{q\in\pi^{-1}(x_0):\ \Theta^\chi(q,T)>0\}$ is finite with $\#Q(x_0)\le\Theta_L(x_0,T)$.
\item (Uniform clustering) If $Q(x_0)=\emptyset$ then there exists $r_{\rm fib}\in(0,1]$ and $\delta\in(0,T/2]$
so that no $x\in\Sigma$ exists with $|\phi_t(x)-x_0|<r_{\rm fib}$ for $t\in[T-\delta,T)$.
If $Q(x_0)=\{q_1,\dots,q_{N_{\mathrm{fib}}}\}$ with $N_{\mathrm{fib}}\ge1$, then choose $\rho\in(0,r_0)$ such that $\bb_{\rm I}^2\rho^2<z_0^\circ$,
$\rho^2\le T/2$, $\rho\le\min_kr_{\rm b}(1;q_k)$ (the radius from Lemma~\ref{lem:bands-general}(b)
at $q_k$ with $\eps=1$) and $2\bb_{\rm I}^2\rho^2<\min_{k\ne l}\dist_{\R/c_0\Z}(\mathfrak z_{q_k},\mathfrak z_{q_l})$
(no condition if $N_{\mathrm{fib}}=1$). Define $U_k:=\Upsilon_{q_k}^{-1}\{|w|<\rho,\ |z|<\bb_{\rm I}^2\rho^2\}$.
Then $U_k$ are pairwise disjoint, and there exists $r_{\rm fib}\in(0,1]$ and $\delta\in(0,\min\{\rho^2,T/2\}]$
such that for all $t\in[T-\delta,T)$ and all $x\in\Sigma$ with $|\phi_t(x)-x_0|<r_{\rm fib}$ the following holds:
\[
F_t(x)\in U_k\ \text{for exactly one }k,\qquad
\dd_{q_k}(F_t(x),t)=\max\{2|\phi_t(x)-x_0|,\ (T-t)^{1/2}\}\le\rho .
\]
\end{enumerate}
\end{lemma}
\begin{proof}
(a) $\Theta^\chi(q,T)=\lim_{\sigma\to0}\int\psi_q\rho^\chi_{q,T}\,d\mu_{T-\sigma}=\cL_{q,T}(1)$ via
\cite[Corollary~4.7(a)]{PaperI} ($\varpi\equiv1$).
This equals $\sum_jm_j(q)=\nu_{q,T}(\R)$ (\cite[Corollary~4.7(b)]{PaperI}), where
each $m_j(q)\ge1$.

(b) $\Theta^\chi(q,T)=0$ implies $N_q=0$ via (a). Lemma~\ref{lem:bands-general}(a) for the
lifted flow at $(q,T)$ implies the existence of $r_\emptyset>0$ and for all flow points
$\dd_q(X)>r_\emptyset$.
Hence choose $\rho_q\le r_\emptyset$ suitably small.
A flow point $F_t(x)$ inside the box with $t\in[T-\rho_q^2,T)$ would have $\dd_q\le\rho_q\le r_\emptyset$, contradicting $\dd_q(X)>r_\emptyset$.

(c) Lemma~\ref{lem:fibre-density}(b) implies $\sum_k\Theta^\chi(q_k,T)\le\Theta_L(x_0,T)$,
for $q_1,\dots,q_{N_{\mathrm{fib}}}\in Q(x_0)$ distinct, where each term $\ge1$ by (a).

(d) \emph{Disjointness.} The chart formula used in the proof of
Lemma~\ref{lem:fibre-density}(b) yields $\Upsilon_{q_k}([(w,z)])=(w-w_0,\
z-\mathfrak z_{q_k}-\ell_0(w))$ (taking real reps of fibre constants, and reps
with $|w-w_0|<r_0$, as
there), and the linear function $\ell_0$ is the same for all $k$. From this it follows that any point in $U_k\cap U_l$
would imply $\dist_{\R/c_0\Z}(\mathfrak z_{q_k},\mathfrak z_{q_l})<2\bb_{\rm I}^2\rho^2$. \emph{The cover.} For any
$q'\in\pi^{-1}(x_0)\setminus\bigcup_kU_k$ we have $\Theta^\chi(q',T)=0$. It follows from (b) that there is an open box
$W_{q'}$ where the flow does not go for $t\in[T-\rho_{q'}^2,T)$. For finitely many
$W_{q'_1},\dots,W_{q'_M}$ we can cover the compact set $\pi^{-1}(x_0)\setminus\bigcup_kU_k$ (may be $M=0$). Set
$\cO:=\bigcup_kU_k\cup\bigcup_lW_{q'_l}$ and
$\delta:=\min\{\rho^2,\rho_{q'_1}^2,\dots,\rho_{q'_M}^2\}\le T/2$. If $Q(x_0)=\emptyset$ we use instead
$\cO:=\bigcup_lW_{q'_l}$ and $\delta:=\min_l\rho_{q'_l}^2$. \emph{The tube.} $N\setminus\cO$ is compact, so
$\pi(N\setminus\cO)$ is closed and misses $[x_0]$. The Euclidean balls $B_r(x_0)$ ($r\le1$) are in the
fundamental domain of Lemma~\ref{lem:lift}(c) and inject in the torus. So we can find $r_{\rm fib}\in(0,1]$
such that $\pi^{-1}(B_{r_{\rm fib}}(x_0))\subset\cO$. \emph{Conclusion.} For $t\in[T-\delta,T)$ with $|\phi_t(x)-x_0|<r_{\rm fib}$
we get $F_t(x)\in\cO$. And for all $l$ we get $F_t(x)\notin W_{q'_l}$. If $Q(x_0)=\emptyset$ there is no such $x$.
But if $Q(x_0)\ne\emptyset$, there is exactly one $k$ with $F_t(x)\in U_k$. For the coordinates of $F_t(x)$ in the
chart of $q_k$ we then get $|w_{q_k}(F_t(x))|=|w-w_0|=2|\phi_t(x)-x_0|<\rho$ (Lemma~\ref{lem:lift}(c)),
$|z_{q_k}(F_t(x))|<\bb_{\rm I}^2\rho^2$ (because $F_t(x)\in U_k$) and $(T-t)^{1/2}\le\sqrt\delta\le\rho$. Thus $\dd_{q_k}\le\rho\le r_{\rm b}(1;q_k)$ and from Lemma~\ref{lem:bands-general}(b) with $\eps=1$ we know that the vertical component is not maximizing.
\end{proof}

\emph{Rescaled primitive.} Let $q=[(w_0,\mathfrak z_q)]$ be a fixed point in the fibre. Assume that a real representative $\mathfrak z_q$ of its fibre constant is fixed. We take the chart of $q$. Then, the height of a lifted point is $z_q(F_t(x))\in(-z_0^\circ,z_0^\circ)$ with $z_q(F_t(x))\equiv2\beta(x,t)-\mathfrak z_q-\ell_0(\phi_t(x))\pmod{c_0}$, where $\ell_0(w)=\omega_0(w,w_0)$ (proof of Lemma~\ref{lem:fibre-density}(b)). In the coordinates of Section~\ref{subsec:lag-setting}, by \eqref{eq:betabar-zeta} we get $\omega_0=-2\omega=-2\sum_jd\xi_j\wedge d\upsilon_j$. So for $\zeta=\xi+i\upsilon$ and $x_0=\xi_0+i\upsilon_0$ we get $\frac12\ell_0=\xi_0\cdot\upsilon-\upsilon_0\cdot\xi=\langle Jx_0,\zeta\rangle$, and $d(\beta-\frac12\ell_0\circ\phi_t)=\phi_t^*(\lambda-d\langle Jx_0,\zeta\rangle)$ is the pull-back of the Liouville form for the coordinates centred at $x_0$. The rescaling operation $\zeta\mapsto\lambda_i(\zeta-x_0)$ scales the Liouville form by $\lambda_i^2$. So for a parameter set where the lifted points are in the chart of $q$,
\begin{equation}\label{eq:rescaled-primitive}
b_i:=\tfrac{\lambda_i^2}2\,z_q\circ F_{t_i}=\lambda_i^2\Big(\tilde\beta(\cdot,t_i)-\frac{\mathfrak z_q}2-\frac{\ell_0(\phi_{t_i})}2\Big),\qquad
\tilde\beta:=\tfrac12\big(z_q(F)+\mathfrak z_q+\ell_0(\phi)\big),
\end{equation}
is a real-valued primitive of the pull-back of the Liouville form under the rescaled immersion $\lambda_i(\phi_{t_i}-x_0)$ with the normalization by the fibre point $q$, over this parameter set. Here $\tilde\beta$ is real-valued and continuous on the parameter set and $2\tilde\beta\equiv2\beta\pmod{c_0}$ (by the formula of the chart). So in the exact case, when $2\beta$ is real-valued, $2\tilde\beta-2\beta$ is a locally constant function with values in $c_0\Z$. And for $p>0$, when $c_0=2p$, $2\tilde\beta$ is a continuous real lift of the circle-valued function $2\beta$, and $\tilde\beta$ is a real lift of $\beta\in\R/p\Z$ (in both cases $d\tilde\beta(\cdot,t)=d\beta_t=\phi_t^*\lambda$, as used in the primitive property). The function $\tilde\beta$ depends on the choice of $\mathfrak z_q$ (if we change $\mathfrak z_q$ to $\mathfrak z_q+c_0$ then neither $q$ nor the chart nor $z_q(F)$ changes, and $c_0/2$ is added to $\tilde\beta$), whereas $b_i$ does not. In the exact case
there is a separate comparison of $2\beta$ and $\mathfrak z_q$ as real numbers in Theorem~\ref{thm:single-angle-lag}(2), with a fixed bounded representative. The linear term $\frac12\ell_0(\phi)$ is $O(|w_0|R/\lambda_i)$ on $\{|\phi-x_0|<4R/\lambda_i\}$, and after multiplication by $\lambda_i^2$ it is $O(\lambda_i)$. Thus we leave it in the formula for $b_i$.

\begin{lemma}[Sobolev inequality for the parameter area of an immersion]\label{lem:param-sobolev}
Let $\Sigma$ be a closed $n$-manifold, $n\ge2$, and let $\Phi\colon\Sigma\to\R^N$ be a smooth immersion
with induced metric $g$, area measure $\mu$ (the parameter area, which counts multiplicity in the
image) and mean curvature vector $H$. Then there exists $c(n)$, depending only on
$n$, such that for every non-negative $u\in C^1(\Sigma)$
\[
\Big(\int_\Sigma u^{n/(n-1)}\,d\mu\Big)^{(n-1)/n}\le c(n)\int_\Sigma\big(|\nabla u|+u|H|\big)\,d\mu .
\]
Consequently, for every open $A\subset\Sigma$ of finite perimeter,
$\mu(A)^{(n-1)/n}\le c(n)\big(\mathrm{Per}(A)+\int_A|H|\,d\mu\big)$, with the parameter perimeter.
\end{lemma}
\begin{proof}
We fix a smooth embedding \(e\colon\Sigma\to\mathbb{R}^M\). Consider
\(\Psi_\eps:=(\Phi,\eps e)\colon\Sigma\to\mathbb{R}^{N+M}\), which is an embedding inducing metric
\(g_\eps=g+\eps^2e^*g_{\mathrm{euc}}\to g\) in \(C^\infty\), with mean curvature vector
\(H_\eps=\Delta_{g_\eps}\Psi_\eps=(\Delta_{g_\eps}\Phi,\eps\Delta_{g_\eps}e)\to(H,0)\)
in \(C^0\) as \(\eps\to0\). The \(n\)-varifold \(\Psi_\eps(\Sigma)\subset\mathbb{R}^{N+M}\) of density \(1\) has
generalized mean curvature \(H_\eps\). Given \(u\), we extend the function
\(u\circ\Psi_\eps^{-1}\) on \(\Psi_\eps(\Sigma)\) to some non-negative
function \(h\in C^1_c(\mathbb{R}^{N+M})\), using a tubular neighbourhood and a cut-off;
its tangential gradient is \(d\Psi_\eps(\nabla^{g_\eps}u)\).
The Michael--Simon inequality in the form \cite[Theorem~18.6]{si83}, whose constant depends only on \(n\) and not on the codimension, gives
\((\int_\Sigma u^{n/(n-1)}d\mu_\eps)^{(n-1)/n}\le c(n)\int_\Sigma(|\nabla^{g_\eps}u|_{g_\eps}+u|H_\eps|)\,d\mu_\eps\)
for each \(\eps>0\). Taking \(\eps\to0\) gives the desired estimate on \(\Sigma\).
For a set \(A\) of finite perimeter, we approximate the characteristic function \(\mathbf 1_A\) by functions
\(u_k\in C^1(\Sigma)\) in such a way that \(0\le u_k\le1\),
\(u_k\to\mathbf1_A\) a.e.\ and
\(\int|\nabla u_k|\,d\mu\to\mathrm{Per}(A)\).
Using dominated convergence, we have that
\(\int u_k^{n/(n-1)}d\mu\to\mu(A)\)
and
\(\int u_k|H|\,d\mu\to\int_A|H|\,d\mu\).
\end{proof}

\begin{theorem}[one Lagrangian angle on each local component]\label{thm:single-angle-lag}
Suppose $(L_t)_{0\le t<T}$ is a mean curvature flow of closed Lagrangian immersions
$\phi_t\colon\Sigma\to\C^n$, $n\ge1$, fulfilling (Z) and (R), whose lift is $F$
(Lemma~\ref{lem:lift}). Let $x_0\in\overline{B_{R_0}(0)}$, and let $Q(x_0)=\{q_1,\dots,q_{N_{\mathrm{fib}}}\}$,
$r_{\rm fib}$ and $\delta$ be as in Lemma~\ref{lem:fibre-bands}(d); if $N_{\mathrm{fib}}\ge1$, let
also $\rho$ and $U_k$ be as described there, and denote the angles of $\nu_{q_k,T}$ by
$\bar\theta_1(q_k)<\dots<\bar\theta_{N_k}(q_k)$. Let further $\lambda_i\to\infty$,
$R>0$, $s_0<0$, $t_i:=T+\lambda_i^{-2}s_0$, $L^i_{s_0}=\lambda_i(L_{t_i}-x_0)$ with the angles
$\vartheta(\cdot,t_i)$, and $A_i:=\phi_{t_i}^{-1}(B_{4R/\lambda_i}(x_0))$, the parameter set of
$L^i_{s_0}\cap B_{4R}$. Take $i$ so large that $4R/\lambda_i<r_{\rm fib}$ and $\lambda_i^{-2}|s_0|\le\delta$.
\begin{enumerate}[(1)]
\item (Labels, height, primitive.) If $N_{\mathrm{fib}}=0$ then $A_i=\emptyset$. If $N_{\mathrm{fib}}\ge1$, there are
$\epsilon_i\to0$, independent of the components, such that every connected component
$\Sigma_i$ of $A_i$ has indices $k=k(\Sigma_i)\le N_{\mathrm{fib}}$ and $j=j(\Sigma_i)\le N_k$ with
$F_{t_i}(\Sigma_i)\subset U_k$ and, with $b_i$ as in \eqref{eq:rescaled-primitive} for $q=q_k$,
$\sup_{\Sigma_i}|b_i-2|s_0|\bar\theta_j(q_k)|\le\epsilon_i$; and for every $\eta>0$,
$\lambda_i^n\mu_{t_i}(E_i(\eta))\to0$, where
$E_i(\eta):=\{x\in A_i:\ |\vartheta(x,t_i)-\bar\theta_{j(\Sigma_i(x))}(q_{k(\Sigma_i(x))})|>\eta\}$ and
$\Sigma_i(x)$ is the component of $A_i$ containing $x$. If $N_{\mathrm{fib}}\ge1$, then moreover,
along the full sequence,
\[
\lim_{i\to\infty}\sup_{x\in A_i}\big|\vartheta(x,t_i)-\bar\theta_{j(\Sigma_i(x))}(q_{k(\Sigma_i(x))})\big|=0 .
\]
More generally, put $X_i(x,s):=\lambda_i(\phi_{T+\lambda_i^{-2}s}(x)-x_0)$, let $\mu_{i,s}$ and $H_i$
be the area measure and the mean curvature vector of the immersion $X_i(\cdot,s)$, and put
$\rho_{y,b}(\zeta,s):=(4\pi(b-s))^{-n/2}e^{-|\zeta-y|^2/(4(b-s))}$ for $y\in\C^n$ and $s<b$. Let
$s_a<b_-\le b_+<0$ and $R_1>0$. For large $i$, $s\in[b_-,b_+]$ and $|X_i(x,s)|<R_1$ there are a unique
$k\le N_{\mathrm{fib}}$ with $F_{T+\lambda_i^{-2}s}(x)\in U_k$ and a unique $j\le N_k$ minimizing
$|\lambda_i^2z_{q_k}(F_{T+\lambda_i^{-2}s}(x))-4|s|\bar\theta_j(q_k)|$. With
$\Theta_i(x,s):=\bar\theta_j(q_k)$,
\[
\lim_{i\to\infty}\sup\big\{|\vartheta_{i,s}(x)-\Theta_i(x,s)|:\ s\in[b_-,b_+],\ |X_i(x,s)|<R_1\big\}=0
\]
and
\[
\lim_{i\to\infty}\sup_{b\in[b_-,b_+],\ y\in\C^n}\int_{s_a}^b\int_{\{|X_i(\cdot,s)|<R_1\}}\rho_{y,b}(X_i(\cdot,s),s)\,|H_i|^2\,d\mu_{i,s}\,ds=0 .
\]
In the two uniform angle limits above, the supremum of the non-negative errors over an
empty set is taken to be $0$.
\item (Fixed label.) For a sequence of components $\Sigma_i$ of $A_i$, take a subsequence on which $(k,j)$ is fixed. Then $\bar\theta:=\bar\theta_j(q_k)$ belongs to the angle set of Proposition~\ref{fact:neves};
$\vartheta(\cdot,t_i)\to\bar\theta$ in $\lambda_i^n\mu_{t_i}$-measure
on $\Sigma_i$;
$b_i\to2|s_0|\bar\theta$ uniformly
on $\Sigma_i$;
and
$2\beta(\cdot,t_i)\to\mathfrak z_{q_k}$ in $\R/c_0\Z$ uniformly
on $\Sigma_i$
(in the exact setting as real numbers, to the representative $\mathfrak z_{q_k}\in(-c_0/2,c_0/2]$).
\item (Good times.) In addition, suppose that along the sequence
$\int_{A_i}(|H|^2+|x^\perp|^2)\,\lambda_i^n\,d\mu_{t_i}\to0$,
where $H$ and the normal part $x^\perp$
of the position vector are computed for
$L^i_{s_0}$
(this holds for a.e.\ $s_0<0$ along a subsequence of any given sequence, see Step~(i) of the proof).
Then there is a further subsequence such that
there is an integer multiplicity rectifiable
$n$-current $\mathbf L$ in $B_{2R}$, which can be zero,
with $\partial \mathbf L=0$ in $B_{2R}$, which is calibrated by
$\mathrm{Re}(e^{-i\bar\theta}\Omega)$, and
dilation invariant in the sense that $(D_\lambda)_\#\mathbf L=\mathbf L$
in $B_{2\lambda R}$ for $0<\lambda\le1$,
$D_\lambda(\zeta)=\lambda\zeta$
(equivalently,
the restriction to $B_{2R}$ of a special Lagrangian cone current
in $\C^n$ with vertex $0$),
and for any $f\in C(\R)$ and
$\varphi\in C_c(B_{2R})$
\[
\lim_{i\to\infty}\int_{\Sigma_i}f(\vartheta(\cdot,t_i))\,\varphi\big(\lambda_i(\phi_{t_i}-x_0)\big)\,\lambda_i^n\,d\mu_{t_i}=f(\bar\theta)\,\|\mathbf L\|(\varphi).
\]
\item (Non-vanishing in every dimension.) Let $\Sigma_i$ be
components of $A_i$ such that they meet
$\phi_{t_i}^{-1}(B_{R/\lambda_i}(x_0))$
for all large $i$.
Then, provided $n\ge2$, without requiring the hypothesis of (3) and for the
full sequence,
\[
\lambda_i^n\mu_{t_i}\big(\Sigma_i\cap\phi_{t_i}^{-1}\big(\overline{B_{3R/(2\lambda_i)}(x_0)}\big)\big)\ge c_nR^n
\qquad\text{for all large }i,
\]
with $c_n>0$ depending only on $n$.
In case $n=1$, this holds with
$c_1:=\frac12$ assuming the hypothesis of
(3). Then, with the hypotheses of (3), for every $n\ge1$ we have $\mathbf L\ne0$ and
$\|\mathbf L\|(B_r)\ge\omega_nr^n$ for $0<r\le2R$,
where $\omega_n$ is the volume
of the unit ball in $\R^n$.
\end{enumerate}
No almost-calibrated condition enters, and from Section~\LR{6}
and Section~\ref{sec:twoplanes} only
Lemma~\ref{lem:bands-general} and Theorem~\ref{thm:single-angle}
are applied here.
\end{theorem}
\begin{proof}
(1) Step 1: Component is in single box. For $x\in A_i$, Lemma~\ref{lem:fibre-bands}(d) shows that
$F_{t_i}(x)$ lies in exactly one $U_k$. If $N_{\mathrm{fib}}=0$ then there is no such $x$. Because the sets
$F_{t_i}^{-1}(U_k)\cap A_i$ are open, pairwise disjoint and cover $A_i$, every component $\Sigma_i$ is contained in
exactly one of these, and this defines $k(\Sigma_i)$.

Step 2. Band. For $x\in A_i\cap F_{t_i}^{-1}(U_k)$ we have $\dd_{q_k}(X)=
\max\{2|\phi_{t_i}(x)-x_0|,(T-t_i)^{1/2}\}\le D_R/\lambda_i$, $D_R:=\max\{8R,\sqrt{|s_0|}\}$, by
Lemma~\ref{lem:fibre-bands}(d). We may choose $\eps'_i\downarrow0$ sufficiently slowly that
$D_R/\lambda_i\le r_{\rm b}(\eps'_i;q_k)$ for any $k\le N_{\mathrm{fib}}$ and large $i$. Set
$\epsilon_i:=D_R^2\eps'_i$. By Lemma~\ref{lem:bands-general}(b) applied at $(q_k,T)$, with
$\hat z:=\lambda_i^2z_{q_k}(F_{t_i}(x))=2b_i(x)$ and $\lambda_i^2(T-t_i)=|s_0|$, we have
$\min_j|\hat z(x)-4|s_0|\bar\theta_j(q_k)|\le\epsilon_i$ in $A_i\cap F_{t_i}^{-1}(U_k)$. For $i$ such that
$\epsilon_i<2|s_0|\gamma(q_k)$ for any $N_k\ge2$, we get pairwise disjoint intervals
$I_{k,j}:=[4|s_0|\bar\theta_j(q_k)-\epsilon_i,4|s_0|\bar\theta_j(q_k)+\epsilon_i]$. The continuous function
$\hat z$ takes values in $\bigcup_jI_{k,j}$ for a component $\Sigma_i\subset F_{t_i}^{-1}(U_k)$ and hence in
a single $I_{k,j}$. This determines $j(\Sigma_i)$ and gives $\sup_{\Sigma_i}|b_i-2|s_0|\bar\theta_j(q_k)|\le\epsilon_i/2$.
$b_i$ is real valued since $z_{q_k}(F)\in(-z_0^\circ,z_0^\circ)$ in $U_k$.

\emph{Step 3: angle.} Let $k$ be fixed and consider Theorem~\ref{thm:single-angle} applied to
the lifted flow at $(q_k,T)$, using $\lambda_i$ again (parts (a),(b) of which are valid for the
entire sequence), $s_0$ and $W_k:=\{(\hat w,\hat z):\ |\hat w|<8R+1,\ |\hat z|<4|s_0|C_\theta+1\}$
in the rescaled chart $\delta_{\lambda_i}\Upsilon_{q_k}$. For $x\in A_i\cap F_{t_i}^{-1}(U_k)$ we have
the rescaled coordinates $|\hat w|=2\lambda_i|\phi_{t_i}(x)-x_0|<8R$. Step~2 gives
$|\hat z|\le4|s_0|C_\theta+\epsilon_i<4|s_0|C_\theta+1$ for large $i$. This implies
$A_i\cap F_{t_i}^{-1}(U_k)\subset(F^{i,k}_{s_0})^{-1}(W_k)$, where $F^{i,k}_{s_0}$ is the rescaling
of $F$ at $(q_k,T)$. The Legendrian angle of $F^{i,k}_{s_0}$ is $\vartheta(\cdot,t_i)$, its area
measure is $\lambda_i^n\mu_{t_i}$ (Lemma~\ref{lem:lift}(a),(b)). A component $\Sigma_i\subset
F_{t_i}^{-1}(U_k)$ of $A_i$ is a connected subset of $(F^{i,k}_{s_0})^{-1}(W_k)$ and hence contained in
a component $\cD$ of it. The indices match. Step~2 gives $|\hat z(x)-4|s_0|\bar\theta_{j(\Sigma_i)}(q_k)|\le\epsilon_i$
for each $x\in\Sigma_i$. Theorem~\ref{thm:single-angle}(a) implies $|\hat z(x)-4|s_0|\bar\theta_{j(\cD)}(q_k)|\le\epsilon^{\rm
L}_i$ for each $x\in\cD$, where $\epsilon^{\rm L}_i\to0$ is the sequence from that theorem. If
$j(\cD)\ne j(\Sigma_i)$ then we would have $4|s_0|\gamma(q_k)\le\epsilon_i+\epsilon^{\rm L}_i$, which is impossible for large
$i$ (in case $N_k=1$ there is nothing to prove). This implies that the intersection of $E_i(\eta)$ and
$F_{t_i}^{-1}(U_k)$ is contained in the set of Theorem~\ref{thm:single-angle}(b) for $W_k$, where the
$\lambda_i^n\mu_{t_i}$ measure converges to $0$. Summing over the $N_{\mathrm{fib}}$ indices $k$
gives $\lambda_i^n\mu_{t_i}(E_i(\eta))\to0$.

\emph{Step 4: uniform angle concentration and weighted dissipation.} First suppose $N_{\mathrm{fib}}=0$ and let
$s_a<b_+<0$ be given. Let $R_1>0$. The set $\{|X_i(\cdot,s)|<R_1\}$ is empty for all $i$ with
$R_1/\lambda_i<r_{\rm fib}$ and $\lambda_i^{-2}|s_a|\le\delta$ for all $s\in[s_a,b_+]$ by Lemma~\ref{lem:fibre-bands}(d).
Thus we trivially have the uniform angle concentration and weighted dissipation
in (1). We assume $N_{\mathrm{fib}}\ge1$ from now on. Let $s_a<b_-\le b_+<0$ be given. Let $R_1>0$ and $\Lambda_1\ge R_1$ be given. Set
$D_{\Lambda_1,s_a}:=\max\{6\Lambda_1,\sqrt{|s_a|}\}$. Let $i$ be so large that $3\Lambda_1/\lambda_i<r_{\rm fib}$. Let
$\lambda_i^{-2}|s_a|\le\delta$. Let $T+\lambda_i^{-2}s_a\ge0$. Set
\[
\cO_i:=\{(x,s)\in\Sigma\times[s_a,b_+]:\ |X_i(x,s)|<3\Lambda_1\},
\]
be an open subset of $\Sigma\times[s_a,b_+]$. \emph{The labels.} By Lemma~\ref{lem:fibre-bands}(d)
there is exactly one $k=k(x,s)$ such that $F_{T+\lambda_i^{-2}s}(x)\in U_k$ for $(x,s)\in\cO_i$. The flow
point $(F_{T+\lambda_i^{-2}s}(x),T+\lambda_i^{-2}s)$ satisfies $\dd_{q_k}\le D_{\Lambda_1,s_a}/\lambda_i$. The
sets $\{k(x,s)=k\}$ are open and pairwise disjoint. Therefore $k$ is locally constant on $\cO_i$.
We choose $\eps'_i\downarrow0$ as in Step~2 such that $D_{\Lambda_1,s_a}/\lambda_i\le r_{\rm b}(\eps'_i;q_k)$
for all $k\le N_{\mathrm{fib}}$ and $i$ large. Set $\epsilon_i:=D_{\Lambda_1,s_a}^2\eps'_i$.
Lemma~\ref{lem:bands-general}(b) is true at all flow points. Set $Z_{i,k}(x,s):=\lambda_i^2z_{q_k}(F_{T+\lambda_i^{-2}s}(x))$
with $k=k(x,s)$. Then
\[
\min_j\big|Z_{i,k}(x,s)-4|s|\bar\theta_j(q_k)\big|\le\epsilon_i\qquad\text{on }\cO_i .
\]
Let $i$ be so large that $2\epsilon_i<4|b_+|\gamma(q_k)$ if $N_k\ge2$. The continuous function $Z_{i,k}/(4|s|)$ is
defined on the open set $\{k(x,s)=k\}$. It takes values in the union of pairwise disjoint closed intervals
$[\bar\theta_j(q_k)-\epsilon_i/(4|b_+|),\bar\theta_j(q_k)+\epsilon_i/(4|b_+|)]$ with $j\le N_k$ since
$|s|\ge|b_+|$. Thus the minimization of $j=j(x,s)$ is unique and locally constant over $\cO_i$, and
$\Theta_i(x,s):=\bar\theta_{j(x,s)}(q_{k(x,s)})$ is also unique, locally constant over
$\cO_i$, for large $i$ and independent of $\Lambda_1$. Replacing $(s_0,R)$
by $(s_1,\Lambda_1)$ in Steps 1 and 2 at a fixed time $s_1\in [s_a,b_+]$ produces component labels over
$\{|X_i(\cdot,s_1)|<4\Lambda_1\}$. For each $x$, $Z_{i,k}(x,s_1)$ is within a distance tending to $0$
uniformly in $x$ of $4|s_1|$ times the angle of the label of its component.
If this angle differed from $\Theta_i(x,s_1)$, the sum of the two errors would be at least $4|s_1|\gamma(q_k)$. Thus, for large $i$, the component labels and $\Theta_i(\cdot,s_1)$ agree on $\{|X_i(\cdot,s_1)|<3\Lambda_1\}$.

\emph{The weight.} On $\cO_i$, set $u_i:=\vartheta_{i,s}-\Theta_i$.
Since $\Theta_i$ is locally constant, relation (Z) implies, in the rescaled variables
and with $\nabla$, $\Delta$ corresponding to $X_i(\cdot,s)$, that
$(\partial_s-\Delta)u_i=0$ and $|\nabla u_i|=|H_i|$, so
$(\partial_s-\Delta)u_i^2=-2|H_i|^2$.
In addition, $|u_i|\le2C_\theta$, because
the angles $\bar\theta_j(q_k)$ belong to $[-C_\theta,C_\theta]$.
Choose $\eta_{\Lambda_1}\in C^\infty_c(B_{2\Lambda_1})$ with the properties
$0\le\eta_{\Lambda_1}\le1$, $\eta_{\Lambda_1}=1$ on $B_{\Lambda_1}$, $|D\eta_{\Lambda_1}|\le C_0/\Lambda_1$ and
$|D^2\eta_{\Lambda_1}|\le C_0/\Lambda_1^2$, with an absolute constant $C_0$. Let $\eta:=\eta_{\Lambda_1}\circ X_i$,
let $f_i:=\eta^2u_i^2$ on $\cO_i$ and let $f_i:=0$ on the rest of $\Sigma\times[s_a,b_+]$. Since $\eta$ equals zero
on a neighbourhood of the complement of $\cO_i$, the function $f_i$ will be smooth and non-negative and, what is important, there
will be no jumping of the labels. Every product containing
$u_i^2$ below, namely the error term in the evolution inequality for $f_i$ and the integrand of the initial term,
will also be zero-extended outside $\cO_i$. We see that both
the annulus $\{\Lambda_1\le|X_i|\le2\Lambda_1\}$ and
the set $\{|X_i(\cdot,s_a)|<2\Lambda_1\}$ of the initial term
lie in $\{|X_i|\le2\Lambda_1\}$, strictly within $\cO_i=\{|X_i|<3\Lambda_1\}$.
As $\partial_sX_i=\Delta X_i=H_i$, we have $(\partial_s-\Delta)\eta=-\tr_{TL^i_s}D^2\eta_{\Lambda_1}$,
while
$\nabla\eta$ and $(\partial_s-\Delta)\eta$
are equal to zero outside
$\{\Lambda_1\le|X_i|\le2\Lambda_1\}$.
Applying the formula
\[
(\partial_s-\Delta)f_i=\eta^2(\partial_s-\Delta)u_i^2+u_i^2\big(2\eta(\partial_s-\Delta)\eta-2|\nabla\eta|^2\big)
-8\eta u_i\langle\nabla\eta,\nabla u_i\rangle
\]
together with
$8\eta|u_i||\nabla\eta||H_i|\le\eta^2|H_i|^2+16u_i^2|\nabla\eta|^2$,
we get
\[
(\partial_s-\Delta)f_i\le-\eta^2|H_i|^2+\frac{C(n)}{\Lambda_1^2}\,u_i^2\,\mathbf 1_{\{\Lambda_1\le|X_i|\le2\Lambda_1\}} ,
\]
with $C(n)$ depending on $n$ and $C_0$ only.

\emph{The weighted formula.} For fixed $b\in[b_-,b_+]$ and $y\in\C^n$, we write $\rho_{y,b}$ for $\rho_{y,b}(X_i(\cdot,s),s)$. With respect to the rescaled variables, the kernel centred at $(x_0+\lambda_i^{-1}y,\,T+\lambda_i^{-2}b)$ times the area measure is then $\rho_{y,b}\,d\mu_{i,s}$. So, in light of the inequality $f_i\ge0$, the weighted variant of \eqref{eq:huisken} in the proof of Lemma~\ref{lem:lift}(d) gives
\[
\frac{d}{ds}\int_\Sigma f_i\,\rho_{y,b}\,d\mu_{i,s}\le\int_\Sigma\big((\partial_s-\Delta)f_i\big)\rho_{y,b}\,d\mu_{i,s}
\qquad(s_a\le s<b),
\]
and furthermore, from \eqref{eq:huisken} and the definition of $\Lambda_0$ there,
$\int_\Sigma\rho_{y,b}\,d\mu_{i,s}\le\Lambda_0$. We integrate on $[s_a,s]$ and then let $s\uparrow b$. At the time $s_a$ we employ $f_i\le u_i^2\mathbf 1_{\{|X_i|<2\Lambda_1\}}$ and $\rho_{y,b}\le(4\pi(b-s_a))^{-n/2}$. As $s\uparrow b$, because the flow remains smooth up to the time $T+\lambda_i^{-2}b<T$, the integral
$\int_\Sigma f_i\rho_{y,b}\,d\mu_{i,s}$ tends to
the finite sum of the values $f_i(x,b)$ over the $x$ satisfying $X_i(x,b)=y$. Hence, with
$\mathcal I_i(\Lambda_1,s_a):=\int_{\{|X_i(\cdot,s_a)|<2\Lambda_1\}}u_i(\cdot,s_a)^2\,d\mu_{i,s_a}$,
\[
\sum_{X_i(x,b)=y}f_i(x,b)+\int_{s_a}^b\int_\Sigma\eta^2|H_i|^2\rho_{y,b}\,d\mu_{i,s}\,ds
\le\frac{\mathcal I_i(\Lambda_1,s_a)}{(4\pi(b-s_a))^{n/2}}+\frac{4C(n)C_\theta^2\Lambda_0(b-s_a)}{\Lambda_1^2} .
\]

\emph{The initial term.} Steps~1--3 with $(s_a,\Lambda_1)$ in place of $(s_0,R)$ are valid throughout the whole sequence, not just for good times. The corresponding parameter set $\{|X_i(\cdot,s_a)|<4\Lambda_1\}$ includes $\{|X_i(\cdot,s_a)|<2\Lambda_1\}$, on which the labels of the components coincide with $\Theta_i(\cdot,s_a)$ for sufficiently large $i$. One derives for any $\kappa>0$ that the $\mu_{i,s_a}$-measure of $\{|X_i(\cdot,s_a)|<2\Lambda_1,\ |u_i(\cdot,s_a)|>\kappa\}$ tends to $0$. From the rescaled form of Lemma~\ref{lem:lift}(d) there comes also the inequality
$\mu_{i,s_a}(\{|X_i(\cdot,s_a)|<2\Lambda_1\})\le D_*(2\Lambda_1)^n$. Since $|u_i|\le2C_\theta$, we conclude
$\limsup_i\mathcal I_i(\Lambda_1,s_a)\le\kappa^2D_*(2\Lambda_1)^n$ for every $\kappa>0$. Consequently, $\mathcal I_i(\Lambda_1,s_a)\to0$.

Conclusion. Because $(4\pi(b-s_a))^{-n/2}\le(4\pi(b_--s_a))^{-n/2}$, and $b-s_a\le b_+-s_a$, the upper limit
as $i\to\infty$ of the left side of the last display, uniformly in $b\in[b_-,b_+]$ and
$y\in\C^n$, is at most $4C(n)C_\theta^2\Lambda_0(b_+-s_a)/\Lambda_1^2$. We put $b=s$, $y=X_i(x,s)$, $s\in[b_-,b_+]$, $|X_i(x,s)|<R_1$, so
$\eta_{\Lambda_1}(y)=1$. We have $u_i(x,s)^2$ in the sum. Furthermore, $\eta=1$ in $\{|X_i|<R_1\}$. $\Theta_i$ is independent of $\Lambda_1$, large $i$. In taking $\Lambda_1\to\infty$ we obtain the final two displays in (1). The first display is
$b_-=b_+=s_0$, $s_a=s_0-1$, $R_1=4R$, as the labels coincide at $s_0$ time.

\emph{(2).} The labels are from the finite set $\{(k,j):\ k\le N_{\mathrm{fib}},\ j\le N_k\}$, and therefore after passing to a subsequence we can assume that the label remains the same, namely $(k,j)$. \emph{The angle set.} Since the angle $\bar\theta=\bar\theta_j(q_k)$ is in $\spt\nu_{q_k,T}$, we have $m_j(q_k)\ge1$. We take a subsequence along which Proposition~\ref{fact:neves} is fulfilled at $x_0$ and then a further one along which a weak contact tangent flow of $F$ at $(q_k,T)$ exists. By \cite[Corollary~4.7]{PaperI} this flow has an angle set which contains $\bar\theta$, and the corresponding cone $\cC$ is non-zero (since its vertex density is $m_j(q_k)\ge1$). Thus Lemma~\ref{lem:tangent-compare} says that $\|\cC\|\le\sum_{j':\bar\theta^{\rm Lag}_{j'}=\bar\theta}m_{j'}\mu_{j'}$. As the left side of the inequality is non-zero, $\bar\theta$ is one of the $\bar\theta^{\rm Lag}_{j'}$, a set independent of the sequence. Here the comparison is carried out on the whole tangent flow at $q_k$, without using the chosen component. \emph{The rest.} The convergence in measure on $\Sigma_i$ and the uniform convergence of $b_i$ are a direct consequence of (1). To establish the last assertion, i.e.\ the behaviour of the primitive, we note that on $\Sigma_i$ we have
$|z_{q_k}(F_{t_i})|=2|b_i|\lambda_i^{-2}\le2(2|s_0|C_\theta+1)\lambda_i^{-2}$
and
$|\ell_0(\phi_{t_i})|\le\frac12|w_0||w-w_0|\le|w_0|4R/\lambda_i$.
Consequently,
$\dist_{\R/c_0\Z}(2\beta(\cdot,t_i),\mathfrak z_{q_k})\le C/\lambda_i$
uniformly on $\Sigma_i$. In particular, in the exact case, by \eqref{eq:c0} and Remark~\ref{rem:lift}(2), $2\beta$ is real-valued, and also
$\sup|2\beta|\le c_0/2-\frac12$,
where $c_0\ge1$. Choose the representative $\mathfrak z_{q_k}\in(-c_0/2,c_0/2]$, and decompose
$2\beta(\cdot,t_i)-\mathfrak z_{q_k}=c_0m_i(x)+e_i(x)$ on $\Sigma_i$, where
$m_i(x)\in\Z$ and $\sup_{\Sigma_i}|e_i|\le C/\lambda_i$.
As $|2\beta-\mathfrak z_{q_k}|\le c_0-\frac12$, for
$i$ with $\sup|e_i|<\frac14$ we conclude that $|c_0m_i(x)|<c_0$, i.e.\ $m_i(x)=0$ for all $x\in\Sigma_i$,
and $2\beta(\cdot,t_i)\to\mathfrak z_{q_k}$ as real numbers, uniformly on $\Sigma_i$.

\emph{(3), Step (i): good times on a subsequence.} For $m\in\N$ and $i$ with $m\lambda_i^{-2}\le T/2$ set
$I_i(m):=\int_{-m}^{-1/m}\int_{L^i_s\cap B_m}(|H|^2+|x^\perp|^2)\,d\cH^n\,ds$. Then
$I_i(m)\to0$ as $i\to\infty$ for each fixed $m$ (cf.\ \cite[Lemma~5.4]{nev07}, where the centre is a
singular point). This is because, thanks to Step~1 of the proof of
Proposition~\ref{fact:neves}, \eqref{eq:neves-energy} holds for our closed immersed flow (for
all $x_0\in\C^n$ and all sequences $\lambda_i\to\infty$), where the integrals over $L^i_s$ are taken on
$\Sigma$. We use it with $[s_-,s_+]=[-m,-1/m]$. On $B_m\times[-m,-1/m]$ the
backward Gaussian $(4\pi(-s))^{-n/2}e^{-|x|^2/(4(-s))}$ of that proof is bounded below by $(4\pi m)^{-n/2}e^{-m^3/4}$ and
$|x^\perp|^2\le m^2|x^\perp/s|^2$. So $I_i(m)$ is bounded by $m^2(4\pi m)^{n/2}e^{m^3/4}$ times
the integral in \eqref{eq:neves-energy}, which converges to $0$. By induction we fix
$i_1<i_2<\dots$ so that $I_{i_l}(m)\le2^{-l}$ for all $m\le l$ and $l\lambda_{i_l}^{-2}\le T/2$ (there are
only finitely many conditions at each step) and relabel. For each fixed $m$ we have
$\sum_{i\ge m}I_i(m)<\infty$, so by Fubini for a.e.\ $s_0\in[-m,-1/m]$ the inner integrals are
summable in $i$, so converge to $0$. The set $\cG$ of $s_0<0$ for which this is true for all
$m$ with $s_0\in[-m,-1/m]$ has full measure in $(-\infty,0)$. Taking first a subsequence
along which Proposition~\ref{fact:neves} holds at $x_0$, we still have both properties.
The hypothesis of (3) is satisfied for the parameter set $A_i$ of $L^i_{s_0}\cap B_{4R}$, for all
$R$, when $s_0\in\cG$.

\emph{Step (ii): the immersions.} Fix $s_0$, $R$, the components $\Sigma_i$, and the subsequence in (2). Let $\hat\phi_i:=\lambda_i(\phi_{t_i}-x_0)|_{\Sigma_i}\colon\Sigma_i\to B_{4R}$. If $x_*\in\partial\Sigma_i\subset\Sigma$, we have $\lambda_i|\phi_{t_i}(x_*)-x_0|=4R$. In fact, a boundary point with $\lambda_i|\phi_{t_i}(x_*)-x_0|<4R$ would lie inside $A_i$ and in the closure of the component, and thus would be contained in the component. So $\hat\phi_i$ is proper into $B_{4R}$, i.e., the preimage of any compact subset of $B_{4R}$ is closed in $\Sigma$. This map is a Lagrangian immersion with real angle $\vartheta_i:=\vartheta(\cdot,t_i)$, with $|\vartheta_i|\le C_\theta$, oriented by (Z), and with area measure $\hat\mu_i:=\lambda_i^n\mu_{t_i}|_{\Sigma_i}$. Lemma~\ref{lem:lift}(d), rescaled by $\lambda_i$, gives us
$\hat\mu_i(\hat\phi_i^{-1}(B_r(\zeta)))\le\lambda_i^n\cH^n(L_{t_i}\cap B_{r/\lambda_i}(x_0+\zeta/\lambda_i))\le D_*r^n$
for all $\zeta$, $r$, counting multiplicity. Furthermore,
$\int_{\Sigma_i}(|H_i|^2+|\hat\phi_i^\perp|^2)\,d\hat\mu_i\to0$,
where $\hat\phi_i^\perp$ is the normal component of the position vector.

\emph{Step (iii): varifold limit, stationarity, radial tangency.} Denote by $V^i$ the varifold
of $\hat\phi_i$ in $B_{4R}$, counting multiplicity, $\|V^i\|=(\hat\phi_i)_\#\hat\mu_i$. For
$Y\in C^1_c(B_{4R};\R^{2n})$ the function $Y\circ\hat\phi_i$ has compact support in $\Sigma_i$, so
$\delta V^i(Y)=-\int_{\Sigma_i}\langle H_i,Y\circ\hat\phi_i\rangle\,d\hat\mu_i$ and
$|\delta V^i(Y)|\le\|Y\|_\infty\hat\mu_i(\hat\phi_i^{-1}(\spt Y))^{1/2}(\int_{\Sigma_i}|H_i|^2d\hat\mu_i)^{1/2}\to0$.
Masses are bounded on compact subsets of $B_{4R}$. Allard's compactness theorem for
integer multiplicity varifolds \cite[42.7, 42.8]{si83} gives a subsequence with $V^i\to V$ in
$B_{4R}$, $V$ integral, and $\delta V(Y)=\lim\delta V^i(Y)=0$,
so that we conclude $V$ is stationary in $B_{4R}$. The
function $(\zeta,S)\mapsto|P_{S^\perp}\zeta|^2$ is continuous and bounded on the Grassmann
bundle over compact sets, so $\int\psi|P_{S^\perp}\zeta|^2\,dV=\lim\int\psi|P_{S^\perp}\zeta|^2\,dV^i\le\|\psi\|_\infty\lim\int_{\Sigma_i}|\hat\phi_i^\perp|^2d\hat\mu_i=0$
for $\psi\in C_c(B_{4R})$, $\psi\ge0$: the position vector is tangent $V$-a.e.

\emph{Step (iv): local homogeneity.} For any $\gamma\in C^1_c(B_{2R})$ and $\lambda\in(0,2)$, consider $Y_\lambda(\zeta):=\gamma(\zeta/\lambda)\zeta$, and note that $\spt Y_\lambda\subset B_{4R}$. Using that $P_S\zeta=\zeta$ $V$-a.e., one calculates as in \cite[(4.3), proof of Theorem~4.5(iv)]{PaperI}
$0=\delta V(Y_\lambda)=-\lambda^{n+1}\frac{d}{d\lambda}\big(\lambda^{-n}\int\gamma(\zeta/\lambda)\,d\|V\|\big)$.
It follows that $\|V\|(\lambda A)=\lambda^n\|V\|(A)$ for all Borel $A\subset B_{2R}$ and $\lambda\in(0,1]$.

\emph{Step (v): the calibrated current.} Orient $\Sigma_i$ as described in Step~(ii), and define
$\cT_i:=(\hat\phi_i)_\#[[\Sigma_i]]$ (for currents we use the notation $\cT$, the letter $T$ being the final time), so that $\cT_i(\omega):=\int_{\Sigma_i}\hat\phi_i^*\omega$, where $\omega$ runs over smooth $n$-forms with compact support in $B_{4R}$. This current is well defined due to the properness of $\hat\phi_i$. Using the area formula in local coordinates on $\Sigma_i$, we conclude that it is a current of integer multiplicity in $B_{4R}$, whose multiplicity at $\cH^n$-almost every point of $\hat\phi_i(\Sigma_i)$ equals a sum of $\pm1$ over the preimages, as shown in \cite[27.2(3)]{si83}. Moreover, $\partial\cT_i=0$ in $B_{4R}$, because $\Sigma_i$ does not have a boundary and $\hat\phi_i^*\psi$ is compactly supported in $\Sigma_i$ for every smooth compactly supported $(n-1)$-form $\psi$. Since $\hat\phi_i$ is an isometric immersion,
$|\cT_i(\omega)|\le\int_{\Sigma_i}\|\omega\|_*\circ\hat\phi_i\,d\hat\mu_i=\|V^i\|(\|\omega\|_*)$,
where $\|\omega\|_*$ is the comass. It follows that $\|\cT_i\|\le\|V^i\|$ (multiplicities may cancel), and due to Step~(ii)
$\mathbf M_W(\cT_i)\le\|V^i\|(W)\le D_*(4R)^n$ for any $W\Subset B_{4R}$. Thus, applying \cite[27.3]{si83},
we find a further subsequence so that $\cT_i\to\cT$, an integer multiplicity current in $B_{4R}$ with $\partial\cT=0$ there.

Define $\Omega^{\rm Re}:=\mathrm{Re}(e^{-i\bar\theta}\Omega)$, of comass $1$. By the definition
of the Lagrangian angle, $\hat\phi_i^*\Omega=e^{\sqrt{-1}\vartheta_i}d\hat\mu_i$ (where we write $\sqrt{-1}$ for the imaginary unit,
$i$ being the index), so $\hat\phi_i^*\Omega^{\rm Re}=\cos(\vartheta_i-\bar\theta)\,d\hat\mu_i$. For
$0\le\varphi\in C^\infty_c(B_{4R})$ and $\eta>0$, using $1-\cos x\le x^2/2$ and $1-\cos x\le2$, we obtain
\[
0\le\|V^i\|(\varphi)-\cT_i(\varphi\Omega^{\rm Re})
=\int_{\Sigma_i}\varphi\circ\hat\phi_i\,\big(1-\cos(\vartheta_i-\bar\theta)\big)\,d\hat\mu_i
\le\|\varphi\|_\infty\Big[\tfrac12\eta^2D_*(4R)^n+2\hat\mu_i\big(\Sigma_i\cap E_i(\eta)\big)\Big],
\]
and the last measure tends to $0$ by (2). Letting $i\to\infty$ and then $\eta\to0$ gives
$\cT(\varphi\Omega^{\rm Re})=\|V\|(\varphi)$. Moreover $|\cT(\omega)|=\lim_i|\cT_i(\omega)|\le\|V\|(\|\omega\|_*)$
for compactly supported smooth $\omega$, so $\|\cT\|\le\|V\|$. On the other hand,
$\|V\|(\varphi)=\cT(\varphi\Omega^{\rm Re})\le\|\cT\|(\varphi)$ for $\varphi\ge0$, as $\Omega^{\rm Re}$ has
comass $1$. Thus $\|\cT\|=\|V\|$ on $B_{4R}$, and $\int\varphi\,(1-\Omega^{\rm Re}(\vec\cT))\,d\|\cT\|=0$ for
all $\varphi\ge0$, so $\cT$ is calibrated by $\Omega^{\rm Re}$. We do not assume that the $\cT_i$ are free
of cancellation. For $f\in C(\R)$ and $\varphi\in C_c(B_{4R})$, the uniform continuity of $f$ on
$[-C_\theta,C_\theta]$ and (2) give
\[
\lim_i\int_{\Sigma_i}f(\vartheta_i)\,\varphi\circ\hat\phi_i\,d\hat\mu_i=f(\bar\theta)\lim_i\|V^i\|(\varphi)
=f(\bar\theta)\,\|\cT\|(\varphi).
\]
Put $\mathbf L:=\cT\llcorner B_{2R}$ (possibly zero). This is an integer multiplicity current in $B_{2R}$ with
$\partial \mathbf L=0$ there, calibrated by $\Omega^{\rm Re}$, with $\|\mathbf L\|=\|V\|$ on $B_{2R}$. For
$\varphi\in C_c(B_{2R})$ the limit formula reads $f(\bar\theta)\|\mathbf L\|(\varphi)$.

\emph{Step (vi): identification and dilation invariance.} From Step~(v), $\|\mathbf L\|=\|V\|$ on $B_{2R}$. So $\|V^i\|\to\|\mathbf L\|$ as Radon measures on $B_{2R}$, and from Step~(iv)
$\|\mathbf L\|(\lambda A)=\lambda^n\|\mathbf L\|(A)$ for Borel $A\subset B_{2R}$, $\lambda\in(0,1]$.
For every such $\lambda$, the push-forward $(D_\lambda)_\#(\mathbf L\llcorner B_{2R})$ is an integer multiplicity current in $B_{2\lambda R}$ calibrated by $\Omega^{\rm Re}$, for a homothety preserves oriented tangent planes and scales the mass and $\Omega^{\rm Re}$ by $\lambda^n$. Moreover, its mass measure is
$A\mapsto\lambda^n\|\mathbf L\|(D_\lambda^{-1}A)=\|\mathbf L\|(A)$ for $A\subset B_{2\lambda R}$.
Two integer multiplicity currents calibrated by the same form of comass $1$ and having the same mass measure agree, as in the proof of \cite[Theorem~4.5(vi)]{PaperI}. The rectifiable set, the multiplicity and the approximate tangent planes are determined by the mass measure; the orientation is determined because of the requirement that the form equal $1$ on it. Hence, $(D_\lambda)_\#\mathbf L=\mathbf L$ in $B_{2\lambda R}$.

Now, for $\lambda\ge1$, we can define
$\tilde{\mathbf L}_\lambda:=(D_\lambda)_\#(\mathbf L\llcorner B_{2R})$,
that is, a current in $B_{2\lambda R}$.
Suppose now $1\le\lambda\le\lambda'$. Then $D_{\lambda/\lambda'}$ maps $B_{2R}$ onto $B_{2\lambda R/\lambda'}$,
and $(D_{\lambda/\lambda'})_\#\mathbf L=\mathbf L$ there. So we have
$\tilde{\mathbf L}_{\lambda'}\llcorner B_{2\lambda R}=(D_{\lambda'})_\#(\mathbf L\llcorner B_{2\lambda R/\lambda'})=(D_{\lambda'})_\#(D_{\lambda/\lambda'})_\#(\mathbf L\llcorner B_{2R})=\tilde{\mathbf L}_\lambda$.
That is, the $\tilde{\mathbf L}_\lambda$ are compatible and define one current $\tilde{\mathbf L}$. Hence, we obtain a current on $\C^n$ which has locally finite
mass and integer multiplicity, is calibrated by $\Omega^{\rm Re}$ and is dilation invariant. An arbitrary
compactly supported test form is supported in some $B_{2\lambda R}$, where
$\partial\tilde{\mathbf L}_\lambda=(D_\lambda)_\#\partial(\mathbf L\llcorner B_{2R})$ vanishes because $\partial \mathbf L=0$ in
$B_{2R}$. That is, $\partial\tilde{\mathbf L}=0$, and so $\tilde{\mathbf L}$ is a special Lagrangian cone current with vertex
$0$, and $\mathbf L=\tilde{\mathbf L}\llcorner B_{2R}$.

\emph{(4).} Apart from the decay of $\int_{\Sigma_i}(|H_i|^2+|\hat\phi_i^\perp|^2)\,d\hat\mu_i$, the map $\hat\phi_i$, the measure $\hat\mu_i$ and their properties in Step~(ii) depend upon neither the
subsequence of (2) nor the hypothesis of (3). We thus apply Step~(ii) to the components $\Sigma_i$ of
(4). \emph{Case $n=1$}, under the hypothesis of (3). Since $\Sigma$ is a finite union of circles, each $\Sigma_i$ is an open arc
or a whole circle. If $\Sigma_i$ is a circle of length $\ell_i=\hat\mu_i(\Sigma_i)\le4RD_*$,
we parametrize $\hat\phi_i|_{\Sigma_i}$ by arclength with unit tangent $\tau(s)$, $s\in[0,\ell_i]$.
Then by $\int_0^{\ell_i}\tau\,ds=0$, there is $s_1$ such that $\tau(s_1)\cdot\tau(0)\le0$, hence
$|\tau(s_1)-\tau(0)|\ge\sqrt2\ge1$. Thus the total variation of $\tau$ on each of the two arcs between $0$ and $s_1$
is at least $1$. As $|\tau'|=|H_i|$, we get $\int_{\Sigma_i}|H_i|\,d\hat\mu_i\ge2$. This together with
the Cauchy--Schwarz inequality implies $4\le4RD_*\int_{\Sigma_i}|H_i|^2d\hat\mu_i\to0$, and a contradiction is reached for large $i$.
Hence $\Sigma_i$ is an open arc. By properness, $|\hat\phi_i|\to4R$ along each end, and the sub-arc
from a point $x_i\in\Sigma_i$ with $|\hat\phi_i(x_i)|<R$ to the first point where
$|\hat\phi_i|=3R/2$ has image in $\overline{B_{3R/2}}$ and length at least $R/2$. Since
$\hat\phi_i$ is an isometric immersion, $\hat\mu_i(\hat\phi_i^{-1}(\overline{B_{3R/2}}))\ge c_1R$, $c_1=\frac12$.

\emph{Case $n\ge2$.} Choose $x_i\in\Sigma_i$ such that $|\hat\phi_i(x_i)|<R$, let $d_i$ be the intrinsic
distance of $(\Sigma_i,\hat\phi_i^*g_{\rm euc})$ from $x_i$, and set $\cB_i(r):=\{d_i<r\}$. When $r\le R/2$, the
closure of $\cB_i(r)$ in $\Sigma$ is inside $\Sigma_i$: otherwise a limit point $x_*\in\partial\Sigma_i$ would have
$\lambda_i|\phi_{t_i}(x_*)-x_0|\le R+r<4R$. Therefore it is compact in $\Sigma_i$, and we conclude
$\hat\phi_i(\overline{\cB_i(r)})\subset\overline{B_{3R/2}}$. Consider $\theta^*_i:=\bar\theta_{j(\Sigma_i)}(q_{k(\Sigma_i)})$. By
the first display of (1), we know that $\cos(\vartheta_i-\theta^*_i)\ge\frac12$ on $\Sigma_i$ for large $i$. The form
$\Omega^*_i:=\mathrm{Re}(e^{-\sqrt{-1}\theta^*_i}\Omega)$ has constant coefficients and comass $1$. Then,
as in Step~(v), $\hat\phi_i^*\Omega^*_i=\cos(\vartheta_i-\theta^*_i)\,d\hat\mu_i\ge\frac12\,d\hat\mu_i$.

Fix $\eps\in(0,R/8)$. A convolution approximation procedure in the coordinate charts, which involves the use of a locally finite partition of unity, provides us with a function $\tilde d\in C^\infty(\Sigma_i)$ satisfying $|\tilde d-d_i|\le\eps$ and $|\nabla\tilde d|\le1+\eps$. For
$r\in(\eps,R/2-\eps)$, define $E_r:=\{\tilde d<r\}$. In that case,
$\cB_i(r-\eps)\subset E_r\subset\cB_i(r+\eps)\subset\cB_i(R/2)$, and hence $\overline{E_r}$ is compact in $\Sigma_i$
and $\psi(r):=\hat\mu_i(E_r)>0$. According to Sard's theorem, for a.e.\ such $r$ the level set $\{\tilde d=r\}$ is a
smooth compact hypersurface bounding $E_r$. For such $r$, $\cT_r:=(\hat\phi_i)_\#[[E_r]]$ is an
integer multiplicity $n$-current with a compact support in $\C^n$, such that
$\partial\cT_r=(\hat\phi_i)_\#[[\{\tilde d=r\}]]$. As $\hat\phi_i$ is an isometric immersion, $\mathbf M(\partial\cT_r)\le\cH^{n-1}(\{\tilde d=r\})$, where the
latter is considered with respect to the induced metric. Hence, as
$n\ge2$, the isoperimetric inequality in $\C^n=\R^{2n}$ \cite[30.1]{si83} provides an integer
multiplicity $n$-current $\mathcal S_r$ with a compact support, satisfying $\partial\mathcal S_r=\partial\cT_r$ and
$\mathbf M(\mathcal S_r)\le C_{\rm iso}(n)\mathbf M(\partial\cT_r)^{n/(n-1)}$. Due to its constant coefficients,
the closed form $\Omega^*_i$ admits a smooth primitive, i.e., $\Omega^*_i=d\alpha^*_i$ for an $(n-1)$-form $\alpha^*_i$ on $\C^n$. The fact that $\cT_r-\mathcal S_r$ has a
compact support and has no boundary implies that
$\cT_r(\Omega^*_i)=\mathcal S_r(\Omega^*_i)\le\mathbf M(\mathcal S_r)$.
Furthermore, $\cT_r(\Omega^*_i)=\int_{E_r}\hat\phi_i^*\Omega^*_i\ge\frac12\psi(r)$, and thereby
$\frac12\psi(r)\le C_{\rm iso}(n)\cH^{n-1}(\{\tilde d=r\})^{n/(n-1)}$. Note that $\psi$ is
non-decreasing. Moreover, due to the coarea formula,
$\psi'(r)\ge\int_{\{\tilde d=r\}}|\nabla\tilde d|^{-1}\,d\cH^{n-1}\ge(1+\eps)^{-1}\cH^{n-1}(\{\tilde d=r\})$ for
a.e.\ $r$. Therefore,
\[
\psi(r)^{(n-1)/n}\le\big(2C_{\rm iso}(n)\big)^{(n-1)/n}(1+\eps)\,\psi'(r)\qquad\text{for a.e.\ }r\in(\eps,R/2-\eps),
\]
so $\frac{d}{dr}\psi^{1/n}\ge\kappa_\eps:=\big(n(1+\eps)\big)^{-1}\big(2C_{\rm iso}(n)\big)^{-(n-1)/n}$ a.e.\ there.
Since $\psi^{1/n}$ is non-decreasing, this implies that $\psi(r)^{1/n}\ge\kappa_\eps(r-\eps)$ for $r\in(\eps,R/2-\eps)$, and thereby, as
$E_r\subset\cB_i(R/2)$, that $\hat\mu_i(\cB_i(R/2))\ge\kappa_\eps^n(R/2-2\eps)^n$. Taking the limit $\eps\downarrow0$, we obtain
\[
\hat\mu_i\big(\hat\phi_i^{-1}(\overline{B_{3R/2}})\big)\ge\hat\mu_i(\cB_i(R/2))\ge c_nR^n,\qquad
c_n:=(2n)^{-n}\big(2C_{\rm iso}(n)\big)^{1-n},
\]
for all sufficiently large $i$, along the full sequence. For $n=2$, in the presence of the hypothesis of (3), the Sobolev inequality of Lemma~\ref{lem:param-sobolev} offers a second proof. Indeed, applying it to the closed immersion $\lambda_i(\phi_{t_i}-x_0)$ of $\Sigma$, together with $\cB_i(r)\Subset\Sigma_i$, and using the absorption of \cite[Lemma~3.10(ii)]{nev11}, gives
$\psi_i(r)^{1/2}\le2c(2)\psi_i'(r)$ for a.e.\ $r\in(0,R/2]$,
where $\psi_i(r):=\hat\mu_i(\cB_i(r))$, assuming that $c(2)(\int_{\Sigma_i}|H_i|^2d\hat\mu_i)^{1/2}\le\frac12$.

\emph{Final step}. Since the closed ball $\overline{B_{3R/2}}\subset B_{2R}$ is compact, the sequence
of Radon measures $\|V^i\|\to\|\mathbf L\|$ on $B_{2R}$ (Step~(vi)). It holds $\|\mathbf L\|(\overline{B_{3R/2}})\ge
\limsup_i\|V^i\|(\overline{B_{3R/2}})\ge c_nR^n>0$ on the closed set $\overline{B_{3R/2}}$. Therefore
$\mathbf L\ne0$. According to Steps~(iii), (v) and~(vi), we have $\|\mathbf L\|=\|V\|$ on $B_{2R}$ where
$V$ is an integral stationary varifold in $B_{4R}$. Moreover, it holds $\|\mathbf L\|(\lambda A)=\lambda^n\|\mathbf
L\|(A)$ for a Borel set $A\subset B_{2R}$ and $\lambda\in(0,1]$; in particular $\|\mathbf L\|(\{0\})=0$.
Since $V$ is integral, then for some $y\in\spt\|\mathbf L\|\setminus\{0\}$ it holds
$\Theta^n(\|\mathbf L\|,y)\ge1$. Using dilation invariance, for any $t\in(0,1]$ we have
$\Theta^n(\|\mathbf L\|,ty)=\Theta^n(\|\mathbf L\|,y)\ge1$. Using the upper semicontinuity of the density of
a stationary varifold $V$ \cite[\S17]{si83}, we have $\Theta^n(\|\mathbf L\|,0)\ge1$. Using dilation invariance,
we obtain that $\|\mathbf L\|(B_r)/(\omega_nr^n)$ is independent of $r\in(0,2R]$. Therefore,
$\|\mathbf L\|(B_r)/(\omega_nr^n)=\Theta^n(\|\mathbf L\|,0)$. Consequently, $\|\mathbf L\|(B_r)\ge
\omega_nr^n$ for $0<r\le2R$.
\end{proof}

\begin{remark}\label{rem:single-angle-lag}
(1) Parts (1) and (2) form the Lagrangian version of Theorem~\ref{thm:single-angle}. At each fixed \(s_0<0\) and along the whole sequence, every local component lies in one height band of the lift (Lemma~\ref{lem:bands-general}). For each \(\eta>0\), the rescaled area of the set where the angle differs from its component label by more than \(\eta\) tends to zero. Part~(1) also shows, in every dimension \(n\geq1\), that the angle converges to its label uniformly on each component, and locally uniformly in space-time with the labels given by the height bands at each point. By \eqref{eq:rescaled-primitive}, half the rescaled height in the chart at the fibre point is a local Liouville primitive for the rescaled immersion, uniformly close on each component to the value determined by its label. Neves \cite[\S3]{nev07} related concentration of the Liouville primitive to concentration of the angle. Part (2) fixes the label along a subsequence. At good times part (3) gives a cone current along a further subsequence.

A related single-angle statement is \cite[Theorem~4.2]{nev11}, for zero-Maslov rational flows which, when \(n>2\), are almost calibrated. It states that, for almost every \(s_0\) and for \(\Sigma_i\subset L^i_{s_0}\) with \(\partial\Sigma_i\cap B_{3R}=\emptyset\) such that only one connected component of \(\Sigma_i\cap B_{2R}\) meets \(B_R\), after passing to a subsequence the measures \(f(\vartheta_{i,s_0})\,\cH^n\llcorner\Sigma_i\) converge on \(B_R\) to \(m\,f(\bar\theta^{\rm Lag}_j)\,\mu_j\) for one cone \(\mu_j\) of Proposition~\ref{fact:neves} and some \(m \leq m_j\). That theorem is proved with an application of an isoperimetric inequality; \cite[Theorem~B]{nev07} assumes the almost-calibrated condition in every dimension.

(2) Part (3) allows \(\mathbf L=0\). For components meeting the inner ball \(B_R\), part (4) gives \(\mathbf L\ne0\) in every dimension \(n \geq1\), without an almost-calibrated condition. Closed Lagrangian immersions in \(\C^n\) are never almost calibrated. Since \(\mathrm{Re}\,\Omega\) is exact, \(\int_\Sigma\phi_t^*\mathrm{Re}\,\Omega=0\). Under almost calibration, however, \(\phi_t^*\mathrm{Re}\,\Omega=\cos\vartheta\,d\mu_t\) with \(\cos\vartheta>0\) and \(\mu_t(\Sigma)>0\).

(3) The hypotheses concern real-valued Lagrangian angles, as in Remark~\ref{rem:lag}(1).
\end{remark}

\section*{AI Declaration}
The authors used ChatGPT (OpenAI) and Claude (Anthropic) to discuss the structure of
some proofs and check selected mathematical arguments and calculations. The authors
take full responsibility for the paper.

\bibliographystyle{amsalpha}
\bibliography{references}
\end{document}